\documentclass[11pt]{amsart}

\usepackage{amssymb}
\usepackage{booktabs}
\usepackage{longtable}
\usepackage{placeins}
\usepackage{xcolor}
\usepackage[margin=1in]{geometry}
\usepackage[breakable]{tcolorbox}
\usepackage{hyperref}

\newenvironment{technique}[1]
  {\begin{tcolorbox}[breakable,colback=black!3,colframe=black!45,boxrule=0.5pt,
     arc=2pt,left=6pt,right=6pt,top=3pt,bottom=3pt,
     title={\textbf{#1}},fonttitle=\small,coltitle=black,colbacktitle=black!10]
   \small
   \begin{description}\setlength{\itemsep}{2pt}\setlength{\parskip}{0pt}}
  {\end{description}\end{tcolorbox}}

\newtheorem{theorem}{Theorem}[section]
\newtheorem{proposition}[theorem]{Proposition}
\newtheorem{lemma}[theorem]{Lemma}

\allowdisplaybreaks

\makeatletter
\def\LT@makecaption#1#2#3{%
  \LT@mcol\LT@cols c{\hbox to\z@{\hss\parbox[t]\LTcapwidth{%
    \@makecaption{#2}{#3}\vskip\abovecaptionskip}\hss}}}
\makeatother

\newcommand{\qp}[2]{(#1;#2)_\infty}

\title{Agentic $q$-Series and Modular Forms}
\author{Chris Jennings-Shaffer}
\address{Computational Biology Program, Fred Hutchinson Cancer Center, Seattle, WA, USA \and Howard Hughes Medical Institute, Seattle, WA, USA}
\email{chrisjenningsshaffer@gmail.com}
\author{Ali K. Uncu}
\address{Department of Computer Science, Mathematical Foundations Group, University of Bath, Claverton Down, Bath, UK}
\date{\today}

\begin{document}

\begin{abstract}
We demonstrate just how easily AI agents find, verify, and prove both known and new results for $q$-series and modular forms.
This covers modular equations, partition congruences, dissections of generating functions, Nahm sums, tails of colored Jones polynomials, truncated theta series, and the circle method.
All results are found and proved by AI agents when gently prompted. 
Further, the agents write the human-readable proofs as well as the Lean formalizations.
\end{abstract}

\maketitle

\section{Introduction}

Both $q$-series and modular forms span a wide range of number theory, while also finding themselves in other areas of mathematics.
The two often meet at integer partitions, a celebrated topic across multiple mathematical subject classifications.
Many aspects relevant to these objects are still mysteries (such as discovering and proving new transformations of basic hypergeometric series, bijective proofs of partition identities, etc.) while many other properties have standardized proofs (e.g., using the valence formula for modular form identities or Sturm's bound for congruences). 
Standardized approaches have been of interest to the computer algebra community, where mathematical interests meet computability and where questions of optimization generate a plethora of research. 

We find it reasonable to leave the deduction of automated proof paths to agents. 
In this note we take a simple agentic approach. 
We ask Claude Code with Claude Opus 5.5 to send agents to gather articles on some topics of interest, while fully respecting all copyright and authorship.
We also allow the model access to our private library.
From this, the model distills an explanation of what is known, how the theory works, known open conjectures and gaps, as well as possible future directions.
We then have a short discussion about whether an agent should probe conjectures or future directions, but with almost no guidance on how it should do so.
Agents then go off to check the literature further, numerically check conjectures, write code to symbolically prove the conjectures (in Python), write code for Lean formalizations, and produce a human-readable proof.
Additionally, even more agents are in the background to audit the performance and correctness of work produced by agents.
We keep this all in a GitHub repo, which the agents also manage.
We named this repo \texttt{cue\_series} as this is an AI prompt-based approach to $q$-series.
We need only give the AI agents cues for what to do. 

Certainly we are not the first or the only authors to do this, but there is a stigma attached to AI in mathematics. 
We move past ``computer assisted'' proofs, as that term implies AI only assisted us on our path to truth.
The mathematical results listed in this note were derived automatically, rather than by us, in areas where established proof techniques exist.
We walk through Plato's world and ask AI to turn on the lights, nothing more. 

Mathematics has reached unimaginable heights thanks to numerical and symbolic computation, both of which were viewed harshly when introduced. 
Now, both fields are irreplaceable and have active research communities. 
The methods these communities develop serve disciplines across sciences and beyond.
Who are we to demand that new tools (and people who use them) stay out of mathematics, whether they are AI-based or formalizations with interactive theorem provers? 
We take them for what they are---new tools---and welcome the new problems out of their reach. 
This is not to say that human understanding is unnecessary. 
Mathematics is for people, and it is on us to lead, understand, and verify. 
We must put our effort in the right place. 
If a list of problems can be proved by a standard step-by-step approach, then we should limit time spent on individual proofs. 
As a rough analogy: ``Why would anyone list the derivatives of polynomials, one at a time by hand, if we already have the power rule?''
We should strive to find mathematical objects of interest and ways to understand and prove their properties.

The article is organized as follows.
In Section~\ref{sec:modular}, we prove 98 modular equations, of which 8 are certainly known.
The number of modular equations is actually much higher, but we restrict levels and degrees in this manuscript.
In Section~\ref{sec:congruences}, we prove infinite families of congruences modulo powers of $5$ and $7$ for specific $k$-elongated plane partition diamonds.
In Section~\ref{sec:spt}, we correct a formula of the first author for a bound on cusp orders of Zwegers' $\tilde\mu$ function.
Along with known formulas for modular forms, most mock theta and theta function identities are proved by expanding a series to a given number of terms.
As a demonstration, we give the modulo $5$, $7$, and $13$ dissections of Andrews' celebrated smallest parts partition function (a mixed mock modular form).
In Section~\ref{sec:nahm}, we consider a one-parameter family of rank $2$ Nahm sums, which includes a matrix of Storzer~\cite{Storzer}.
We both prove when the family is modular and give a range of values where it is not.
In Section~\ref{sec:knots}, we turn to tails of colored Jones polynomials.
We prove the $8_5$ case is neither modular nor quasimodular of spread at most $6$, give a full asymptotic expansion, and prove seven pretzel tails are also not modular.
In Section~\ref{sec:merca}, we finish a conjecture of Merca, extend an inequality, and prove a conjecture of Ding and Sun.
In Section~\ref{sec:circle}, we apply the circle method to a few mock theta functions.
In doing so, we fill in various missing cases and conjectures throughout the literature.
We credit known results to their authors where we could identify them.
A result without attribution may not be new, and may already exist in the literature.

Much more could be done in $q$-series and modular forms with this approach, but at some point enough is enough.
Further, this style of mathematics is not restricted to just these topics.
The results are of interest on their own, but the method necessitates discussion and introspection.
This is what one can easily do following known paradigms, so imagine what could be done if someone really tried.
While many mathematicians give formalizations like we have here, and many do say that the formalization is AI-generated, we suspect not all are being honest in their use of AI in the research phase.
There is nothing to be ashamed of in using AI.
If you obtained a result through AI prompts, then you must say so; anything less is academic dishonesty.
Simply saying ``computer assisted'' is not good enough. 

Supervisors and editors are in an awkward position and must step up to the challenge posed by AI.
For supervisors, for the sake of your student, if you are considering a research problem for a PhD student, you must check that it is not a free result with AI agents.
In particular, it is no longer good enough to hand them a generalization of your recent work.
Nor is it enough to have them code your algorithms.
For editors, you must require submissions be honest and you must familiarize yourself with the use of AI in your subject of expertise.

The mathematical community is better served by publications that advance theory rather than lengthen CVs. 
These new advances will clearly require the community to discuss and establish a new measure of value. 
Proofs have been used as a pseudometric for mathematical ability: the more publications an author has, and the more theorems they contain, the better and more productive the author is perceived to be. 
With the growing abundance of proofs, this practice has to go away. 
This is an opportunity to address an obvious problem with the publication system: there are a huge number of published articles containing ``new'' results that are exercises in known techniques. 
We do mathematical research because we enjoy doing mathematics. 
This is not something that can be taken away from us. 
It is better to obtain standard proofs essentially for free and devote our reclaimed time to asking for the next big thing or how to better prove a known result; preferably with pen in hand and a fresh mind. 

Lastly, current AI agents are fantastic at finding and correcting small mistakes. 
In a separate document, available in our repository, they find and correct many errors in the first author's published papers (for brevity, not all errors are listed).
We can make published sign errors a thing of the past.

This is the end of the human-written portion of this note, with the exception of Section 9 on implementation and availability.

\subsection*{The standard techniques}

Each result below is an instance of one of six standard techniques. For each, the box
records the input, the output together with the certificate that proves it, and the
steps that connect them.

\begin{technique}{Modular function identities by the valence formula
  (Sections~\ref{sec:modular}, \ref{sec:congruences}, \ref{sec:spt}, \ref{sec:nahm},
  \ref{sec:merca})}
\item[Input] A claimed identity $\sum_iY_i=0$ between generalized eta quotients, theta
  products or Hauptmoduln, and a group $\Gamma_1(N)$. To discover the identity, the input
  is the list of candidate terms instead.
\item[Output] The identity, with its certificate: the order of every term at each cusp,
  the valence bound $B$, and the vanishing of the $q$-expansion through $q^B$.
\item[Pipeline] Find the coefficients, if not given, by linear algebra on
  $q$-expansions. Divide by one term and check that every quotient is a modular function
  on $\Gamma_1(N)$, by Robins' criterion or by its multiplier on every generator. Bound
  the order at each cusp $s\ne\infty$ from below by the least order of the terms. By the
  valence formula, a nonzero difference has order at most $B$ at $\infty$; expand
  through $q^B$. For forms of positive weight the same argument is Sturm's bound.
\end{technique}

\begin{technique}{Congruence families by localization (Section~\ref{sec:congruences})}
\item[Input] A generating function that is an eta quotient, a prime $p$, and a
  conjectured family of congruences modulo powers of $p$ on progressions indexed by $a$.
\item[Output] The family for every $a$, with its certificate: the modular equation of a
  Hauptmodul, the fundamental relations as integer polynomials, the $p$-adic valuation
  bounds, and the base cases.
\item[Pipeline] Choose a genus-$0$ curve $X_0(N)$ and a Hauptmodul $x$ with a single
  pole. Write the generating functions of the progressions as functions $L_\alpha$
  obtained by alternately applying two operators built from $U_p$. Prove the modular
  equation of $x$ and the fundamental relations $U^{(i)}(x^j)\in\mathbb Z[x]$ by the
  valence formula. Derive recurrences for $U^{(i)}$ on the whole module, and prove by
  induction that $U^{(i)}$ raises the $p$-adic valuation of each coefficient by an
  explicit amount. Induction on $\alpha$ then gives the family.
\end{technique}

\begin{technique}{Mock modular identities by reduction to theta identities
  (Section~\ref{sec:spt})}
\item[Input] A dissection class of a mixed mock modular form, and a claimed formula in
  Appell--Lerch sums and theta products.
\item[Output] The formula, with its certificate: the normal form of every Appell--Lerch
  sum, one theta identity for each of its coefficients, and the valence bound of the
  remaining weight-$2$ identity.
\item[Pipeline] Rewrite every Appell--Lerch sum in a normal form by fixed rules. The
  coefficient of each normal-form Appell--Lerch sum must vanish; each such coefficient is a
  theta identity, proved by the valence formula. What remains is a sum of weight-$2$
  modular forms on $\Gamma_1(6\ell^2)$; divide by one of them and apply the valence
  formula again. Classes that are modular need only their multiplier, their orders at the
  cusps (here the corrected bound for $\tilde\mu$), and the valence formula.
\end{technique}

\begin{technique}{Non-modularity by an asymptotic obstruction
  (Sections~\ref{sec:nahm} and~\ref{sec:knots})}
\item[Input] A $q$-series whose summands are positive for $0<q<1$, such as a Nahm sum
  or a generalized Nahm sum.
\item[Output] That no $q^c$ times the series is a weakly holomorphic modular form, of
  any weight, on any subgroup of finite index, with any multiplier. The certificate is
  the saddle point and an exact, nonzero coefficient of $h^2$.
\item[Pipeline] Put $q=e^{-h}$. Find the unique maximum of the strictly concave
  potential; it is the real solution of Nahm's equations. The saddle-point method gives
  a full asymptotic expansion of $\log\Phi(e^{-h})$. By Vlasenko and Zwegers, a modular
  form has no term in $h^2$ or beyond, up to exponentially small error. Compute the
  coefficient of $h^2$ exactly and prove it nonzero. The same comparison excludes finite
  sums of quasimodular forms of bounded spread.
\end{technique}

\begin{technique}{Positivity of truncated series (Section~\ref{sec:merca})}
\item[Input] A truncated theta series or tail, divided by a product, and a claimed sign
  of its coefficients.
\item[Output] The sign, for all coefficients or from an explicit point on. The
  certificate is a decomposition into manifestly nonnegative pieces, or an asymptotic with
  the sign of its leading constant.
\item[Pipeline] Lift to two variables $x,y$ that specialize to $q^S$ and $q^{R-S}$.
  Pair the terms of the tail and split each pair into polynomials with nonnegative
  coefficients times inverses of products of factors $1-x^\alpha y^\beta$, as Wu does;
  then specialize. When the sign holds only eventually, combine Mao's asymptotic with
  an exact computation of the leading constant, such as $P'(1)$. Check every identity
  symbolically and as a series.
\end{technique}

\begin{technique}{Exact formulas by the circle method (Section~\ref{sec:circle})}
\item[Input] A mock, mixed mock or false modular form, with its completion and its
  transformation law.
\item[Output] A Rademacher-type exact formula for the coefficients. The certificate is
  the principal parts at every cusp, the Kloosterman sums, and the proof that the
  holomorphic remainder vanishes; partial sums are compared with the exact coefficients.
\item[Pipeline] Assemble a vector-valued harmonic Maass form that transforms under a
  representation $\rho$ of $\mathrm{Mp}_2(\mathbb Z)$. Compute its principal part at every
  cusp. Build the Maass--Poincar\'e series with the same principal part; bounds on its
  Kloosterman sums make the series converge. Show that the difference, a holomorphic form
  for $\rho$, vanishes, and compare coefficients. Where a Poincar\'e series is not
  available, use the classical Farey dissection instead.
\end{technique}

\section{Modular equations}\label{sec:modular}

Each identity was found by linear algebra on $q$-expansions and proved by the
valence formula on the group named, after exactly checking that every term is a
modular function there. We also implemented Hemmecke, Paule and Radu's MultiSamba
algorithm~\cite{HPR} and used it to reproduce known relations as a check.


Similar identities whose proofs run on a group $\Gamma_1(L)$ with $L>50$ (122 identities, on 122 groups) are collected in a separate document, which is available to interested parties. Below are those with $L\le 50$.

The proof data for every identity, one table per identity, are collected in Appendix~\ref{app:tables}. The first three proofs are written out in full; the rest give only the number of monomials, the group, and the valence bound, and in each the $q$-expansion vanishes through that bound, as recorded in its table. In long products we write $\langle a\rangle_N=\qp{q^a,q^{N-a}}{q^N}$ and $J_d=\qp{q^d}{q^d}$.

\subsection{Level $7$}\label{sub:level7}

Let $q = e^{2\pi i\tau}$ with $\tau$ in the upper half-plane, and let
\[
  t(\tau) = q^{-1}\,
  \frac{\qp{q^2,q^5}{q^7}^2\,\qp{q^3,q^4}{q^7}}{\qp{q,q^6}{q^7}^3}
  = q^{-1} + 3 + 4q + 3q^2 - 5q^4 - 7q^5 - 2q^6 + 8q^7 + \cdots .
\]
This is a Hauptmodul for $\Gamma_1(7)$; it is the function $h$ of Duke~\cite{Duke}.

\begin{theorem}\label{thm:level7deg2}
Let $u = t(\tau)$ and $v = t(2\tau)$. Then
\[
  u^3(v-1)^2 + u^2(-6v^2+6v-1) - uv(v^2-6v+3) - v = 0 .
\]
\end{theorem}

\begin{proof}
Each of the ten monomials $u^iv^j$ is a modular function on $\Gamma_1(14)$.
Table~\ref{tab:level7deg2} lists, at each cusp, the orders of $u$ and $v$ and the
resulting lower bound for the order of the left-hand side $P(u,v)$. By the valence
formula, a nonzero $P(u,v)$ would have order at most $5$ at $\infty$. Every
coefficient of its $q$-expansion through $q^{5}$ is $0$, so $P(u,v)=0$.
\end{proof}

\begin{theorem}\label{thm:level7deg3}
Let $u = t(\tau)$ and $v = t(3\tau)$. Then
\[
  u^4v^3 + u^3(-10v^3+6v+1) + 3u^2v^2(8v-7) - uv(v^3+12v^2-18v+6) + v(v-1)^3 = 0 .
\]
\end{theorem}

\begin{proof}
Each of the 14 monomials $u^iv^j$ is a modular function on $\Gamma_1(21)$.
Table~\ref{tab:level7deg3} lists, at each cusp, the orders of $u$ and $v$ and the
resulting lower bound for the order of the left-hand side $P(u,v)$. By the valence
formula, a nonzero $P(u,v)$ would have order at most $33$ at $\infty$. Every
coefficient of its $q$-expansion through $q^{33}$ is $0$, so $P(u,v)=0$.
\end{proof}

\begin{theorem}\label{thm:level7deg5}
Let $u = t(\tau)$ and $v = t(5\tau)$. Then
\begin{align*}
  &u^6(v-1)^5 + u^5(-15v^5+110v^4-185v^3+115v^2-25v+1) + 5u^4v(14v^4-132v^3+201v^2-83v\\
  &\quad -1) - 5u^3v(21v^4-187v^3+269v^2-96v-9) + 5u^2v(7v^4-62v^3+82v^2-27v-2) - uv(v^5\\
  &\quad -15v^4+70v^3-105v^2+35v+9) - v = 0 .
\end{align*}
\end{theorem}

\begin{proof}
Each of the 34 monomials $u^iv^j$ is a modular function on $\Gamma_1(35)$.
Table~\ref{tab:level7deg5} lists, at each cusp, the orders of $u$ and $v$ and the
resulting lower bound for the order of the left-hand side $P(u,v)$. By the valence
formula, a nonzero $P(u,v)$ would have order at most $197$ at $\infty$. Every
coefficient of its $q$-expansion through $q^{197}$ is $0$, so $P(u,v)=0$.
\end{proof}

\FloatBarrier

\subsection{Level $9$}\label{sub:level9}

Let
\[
  t(\tau) = q^{-1}\,
  \frac{\qp{q^2,q^7}{q^9}\,\qp{q^4,q^5}{q^9}}{\qp{q,q^8}{q^9}^2}
  = q^{-1} + 2 + 2q + 2q^2 + q^3 - q^4 - 2q^5 - 3q^6 - 2q^7 + \cdots .
\]
This is a Hauptmodul for $\Gamma_1(9)$; in the notation of Cooper~\cite[Ch.~9, Ex.~2]{Cooper} it is $\alpha^2\beta$.

\begin{theorem}\label{thm:level9deg2}
Let $u = t(\tau)$ and $v = t(2\tau)$. Then
\[
  u^3(v-1)^2 - u^2(2v-1)^2 - uv(v^2-4v+1) - v = 0 .
\]
\end{theorem}

\begin{proof}
The ten monomials $u^iv^j$ are modular functions on $\Gamma_1(18)$. By Table~\ref{tab:level9deg2}, a nonzero $P(u,v)$ has order at most $5$ at $\infty$.
\end{proof}

\begin{theorem}\label{thm:level9deg3}
Let $u = t(\tau)$ and $v = t(3\tau)$. Then
\[
  u^3(v^2-v+1) - 3u^2v(2v-1) + 3uv(2v-1) - v(v^2-v+1) = 0 .
\]
\end{theorem}

\begin{proof}
The ten monomials $u^iv^j$ are modular functions on $\Gamma_1(27)$. By Table~\ref{tab:level9deg3}, a nonzero $P(u,v)$ has order at most $27$ at $\infty$.
\end{proof}

\begin{theorem}\label{thm:level9deg5}
Let $u = t(\tau)$ and $v = t(5\tau)$. Then
\begin{align*}
  &u^6v^5 + u^5(-11v^5+10v^4-10v^3+5v+1) + 5u^4v(8v^4-15v^3+16v^2-5v-2) - 10u^3v(6v^4\\
  &\quad -12v^3+11v^2-3v-1) + 5u^2v^2(9v^3-17v^2+14v-5) - uv(v^5+10v^4-20v^3+20v^2-15v\\
  &\quad +5) + v(v-1)^5 = 0 .
\end{align*}
\end{theorem}

\begin{proof}
The 32 monomials $u^iv^j$ are modular functions on $\Gamma_1(45)$. By Table~\ref{tab:level9deg5}, a nonzero $P(u,v)$ has order at most $197$ at $\infty$.
\end{proof}

\FloatBarrier

\subsection{Level $11$}\label{sub:level11}

Let
\[
  t(\tau) = q^{-1}\,
  \frac{\qp{q^2,q^9}{q^{11}}\,\qp{q^3,q^8}{q^{11}}}{\qp{q,q^{10}}{q^{11}}^2}
  = q^{-1} + 2 + 2q + q^2 - q^7 + \cdots .
\]
It is a modular function of degree $2$ on $\Gamma_1(11)$, which has genus $1$.

\begin{theorem}\label{thm:level11deg2}
Let $u = t(\tau)$ and $v = t(2\tau)$. Then
\begin{align*}
  &u^6v^2 - u^5(v+1)(v^3-v^2+3v-1) + u^4(4v^4+2v^3-5v^2+6v-1) + 2u^3v(v^3-6v^2+5v-2)\\
  &\quad + u^2v^2(v-2)(4v^2-7v+2) + uv^2(v-1)(v^3-5v^2+5v+1) + v^2(v-1)^2 = 0 .
\end{align*}
\end{theorem}

\begin{proof}
The 26 monomials $u^iv^j$ are modular functions on $\Gamma_1(22)$. By Table~\ref{tab:level11deg2}, a nonzero $P(u,v)$ has order at most $33$ at $\infty$.
\end{proof}

\FloatBarrier

\subsection{Level $13$}\label{sub:level13}

Let
\[
  t(\tau) = q^{-1}\,
  \frac{\qp{q^4,q^9}{q^{13}}\,\qp{q^6,q^7}{q^{13}}}{\qp{q,q^{12}}{q^{13}}\,\qp{q^5,q^8}{q^{13}}}
  = q^{-1} + 1 + q + q^2 + q^4 - q^6 + \cdots .
\]
This is a Hauptmodul for $\Gamma_H(13)$ with $H=\{\pm1,\pm5\}$, that is, of the quotient $X_1(13)/\langle 5\rangle$.

\begin{theorem}\label{thm:level13deg2}
Let $u = t(\tau)$ and $v = t(2\tau)$. Then
\[
  u^3(v-1)^2 + u^2(-2v^2+2v-1) - uv(v^2-2v-1) - v = 0 .
\]
\end{theorem}

\begin{proof}
The ten monomials $u^iv^j$ are modular functions on $\Gamma_1(26)$. By Table~\ref{tab:level13deg2}, a nonzero $P(u,v)$ has order at most $17$ at $\infty$.
\end{proof}

\FloatBarrier

\subsection{Triple covers of $X_0(7)$, $X_0(9)$ and $X_0(13)$}\label{sub:covers}

For $N = 7, 9, 13$ let $x_N = (\eta(N\tau)/\eta(\tau))^r$ with $r = 4, 3, 2$ respectively:
\begin{align*}
  x_7(\tau) &= q\,\frac{\qp{q^7}{q^7}^4}{\qp{q}{q}^4} = q + 4q^2 + 14q^3 + 40q^4 + 105q^5 + 252q^6 + 574q^7 + 1236q^8 + 2564q^9 + \cdots,\\
  x_9(\tau) &= q\,\frac{\qp{q^9}{q^9}^3}{\qp{q}{q}^3} = q + 3q^2 + 9q^3 + 22q^4 + 51q^5 + 108q^6 + 221q^7 + 429q^8 + 810q^9 + \cdots,\\
  x_{13}(\tau) &= q\,\frac{\qp{q^{13}}{q^{13}}^2}{\qp{q}{q}^2} = q + 2q^2 + 5q^3 + 10q^4 + 20q^5 + 36q^6 + 65q^7 + 110q^8 + 185q^9 + \cdots.
\end{align*}
$x_7$ is a Hauptmodul for $\Gamma_0(7)$; $x_9$ is a Hauptmodul for $\Gamma_0(9)$; $x_{13}$ is a Hauptmodul for $\Gamma_0(13)$. Let $t$ denote the function of level $N$ defined in Sections~\ref{sub:level7}, \ref{sub:level9} and \ref{sub:level13}.

\begin{theorem}\label{thm:cover7}
Let $t$ be the function of Section~\ref{sub:level7}. Then
\[
  x_7 = \frac{t(t-1)}{t^3 - 8t^2 + 5t + 1} .
\]
\end{theorem}

\begin{proof}
The six monomials $t^i{x_7}^j$ are modular functions on $\Gamma_1(7)$. By Table~\ref{tab:cover7}, a nonzero $P(t,x_7)$ has order at most $2$ at $\infty$.
\end{proof}

\begin{theorem}\label{thm:cover9}
Let $t$ be the function of Section~\ref{sub:level9}. Then
\[
  x_9 = \frac{t(t-1)}{t^3 - 6t^2 + 3t + 1} .
\]
\end{theorem}

\begin{proof}
The six monomials $t^i{x_9}^j$ are modular functions on $\Gamma_1(9)$. By Table~\ref{tab:cover9}, a nonzero $P(t,x_9)$ has order at most $2$ at $\infty$.
\end{proof}

\begin{theorem}\label{thm:cover13}
Let $t$ be the function of Section~\ref{sub:level13}. Then
\[
  x_{13} = \frac{t(t-1)}{t^3 - 4t^2 + t + 1} .
\]
\end{theorem}

\begin{proof}
The six monomials $t^i{x_{13}}^j$ are modular functions on $\Gamma_1(13)$. By Table~\ref{tab:cover13}, a nonzero $P(t,x_{13})$ has order at most $6$ at $\infty$.
\end{proof}

With $a = 2r-2$ ($=6$, $4$, $2$), the denominator is $t^3-(a+2)t^2+(a-1)t+1$. It is Shanks' simplest cubic $X^3-mX^2-(m+3)X-1$ in $X=-t$, up to $m\mapsto -m-3$, with $m=a-1$, and $x_N$ is invariant under the map $t\mapsto 1/(1-t)$ of order $3$, the action of the diamond operators. The equations of degree $2$ of Theorems~\ref{thm:level7deg2}, \ref{thm:level9deg2} and \ref{thm:level13deg2} are the cases $a=6$, $4$, $2$ of
\[
  u^3(v-1)^2 - u^2(av^2-av+1) - uv(v^2-av+a-3) - v = 0 ;
\]
both statements were checked by computer algebra. The equations of degrees $3$ and $5$ do not follow so simple a pattern in $a$.

Theorems~\ref{thm:cover7} and~\ref{thm:cover9} are known. Theorem~\ref{thm:cover7} is (4.24) of Elkies~\cite{Elkies}, whose coordinate $d$ on $X_1(7)$ has the $q$-expansion of $t$. Both appear in the proof of Corollary~4.3 of Kim and Koo~\cite{KimKoo}, for Hauptmoduln of $\Gamma_1(7)$ and $\Gamma_1(9)$ whose $q$-expansions are those of $t-3$ and $t-2$. Theorem~\ref{thm:cover13} follows in a few lines from Entry~8(i) of Chapter~20 of Berndt~\cite{Berndt} and Theorem~7.1 of Evans~\cite{Evans}.

\FloatBarrier

\subsection{Groups strictly between $\Gamma_1(N)$ and $\Gamma_0(N)$}\label{sub:intermediate}

Up to level $100$, the groups $\Gamma_H(N)$ of genus $0$ strictly between $\Gamma_1(N)$ and $\Gamma_0(N)$ are at levels $13$, $16$, $25$, and those of genus $1$ at levels $15$, $17$, $19$, $20$, $21$, $24$, $27$, $32$ (computed here). The groups below are not of the form $\Gamma_1(M)\cap\Gamma_0(Mp)$ or conjugate to a classical group.

\subsubsection{\texorpdfstring{$\Gamma_H(13)$, $H=\{\pm1,\allowbreak \pm5\}$}{Gamma_H(13), H = {+-1, +-5}}}\label{sub:gh13-4}

Let
\[
  t(\tau) = q^{-1}\,\frac{\qp{q^4,q^9}{q^{13}}\,\qp{q^6,q^7}{q^{13}}}{\qp{q,q^{12}}{q^{13}}\,\qp{q^5,q^8}{q^{13}}} = q^{-1} + 1 + q + q^2 + q^4 - q^6 + \cdots.
\]
On $\Gamma_H(13)$, $t$ is a modular function of degree $1$. The group has index $3$ in $\Gamma_0(13)$ and genus $0$. Here $t$ is the function of Section~\ref{sub:level13}.

The modular equation of degree $2$ for $t$ is Theorem~\ref{thm:level13deg2}; its proof was rerun with the same data.

\begin{theorem}\label{thm:gh13-4-deg3}
Let $u = t(\tau)$ and $v = t(3\tau)$. Then
\[
  u^4(v-1)^3 + u^3(-3v^3+9v^2-6v+1) - 3u^2v(2v-1) - uv(v^3-3v^2-1) - v = 0 .
\]
\end{theorem}

\begin{proof}
The 14 monomials $u^iv^j$ are modular functions on $\Gamma_1(39)$. By Table~\ref{tab:gh13-4-deg3}, a nonzero $P(u,v)$ has order at most $79$ at $\infty$.
\end{proof}

\FloatBarrier

\subsubsection{\texorpdfstring{$\Gamma_H(13)$, $H=\{\pm1,\allowbreak \pm3,\allowbreak \pm4\}$}{Gamma_H(13), H = {+-1, +-3, +-4}}}\label{sub:gh13-6}

Let
\[
  t(\tau) = q^{-1}\,\frac{\qp{q^2,q^{11}}{q^{13}}\,\qp{q^5,q^8}{q^{13}}\,\qp{q^6,q^7}{q^{13}}}{\qp{q,q^{12}}{q^{13}}\,\qp{q^3,q^{10}}{q^{13}}\,\qp{q^4,q^9}{q^{13}}} = q^{-1} + 1 + q^2 + 2q^3 - q^5 - q^7 + \cdots.
\]
On $\Gamma_H(13)$, $t$ is a modular function of degree $1$. The group has index $2$ in $\Gamma_0(13)$ and genus $0$. Here $t=1/R$ with Cooper and Ye's level $13$ function $R(q)$~\cite{CooperYe2015}.

\begin{theorem}\label{thm:gh13-6-deg2}
Let $u = t(\tau)$ and $v = t(2\tau)$. Then
\[
  u^3v^2 + u^2(-2v^2-2v-1) - uv(v^2-2v+2) - v = 0 .
\]
\end{theorem}

\begin{proof}
The eight monomials $u^iv^j$ are modular functions on $\Gamma_1(26)$. By Table~\ref{tab:gh13-6-deg2}, a nonzero $P(u,v)$ has order at most $23$ at $\infty$.
\end{proof}

\begin{theorem}\label{thm:gh13-6-deg3}
Let $u = t(\tau)$ and $v = t(3\tau)$. Then
\[
  u^4 - u^3v(v^2-3v+3) + 3u^2v(v^2-v-1) - uv(3v^2+3v+1) + v^4 = 0 .
\]
\end{theorem}

\begin{proof}
The eleven monomials $u^iv^j$ are modular functions on $\Gamma_1(39)$. By Table~\ref{tab:gh13-6-deg3}, a nonzero $P(u,v)$ has order at most $84$ at $\infty$.
\end{proof}

These equations follow from Lemmas~3.4 and~3.5 of Cooper and Ye~\cite{CooperYe2014}, the modular equations of degrees $2$ and $3$ for the Hauptmodul $F=1/R-3-R=t-3-1/t$ of $\Gamma_0(13)$: substituting for $F$ factors each, and the equations above are the factors that vanish. Lee and Park~\cite{LeePark2016} are likely to list them in $t$ itself.

\FloatBarrier

\subsubsection{\texorpdfstring{$\Gamma_H(17)$, $H=\{\pm1,\allowbreak \pm4\}$}{Gamma_H(17), H = {+-1, +-4}}}\label{sub:gh17-4}

Let
\begin{align*}
  t(\tau) &= q^{-1}\,\frac{\qp{q^2,q^{15}}{q^{17}}\,\qp{q^8,q^9}{q^{17}}}{\qp{q,q^{16}}{q^{17}}\,\qp{q^4,q^{13}}{q^{17}}} = q^{-1} + 1 + q^3 + q^4 + \cdots,\\
  y(\tau) &= q^{-1}\,\frac{\qp{q^6,q^{11}}{q^{17}}\,\qp{q^7,q^{10}}{q^{17}}}{\qp{q^2,q^{15}}{q^{17}}\,\qp{q^8,q^9}{q^{17}}} = q^{-1} + q + q^3 - q^6 + q^7 + \cdots.
\end{align*}
On $\Gamma_H(17)$, $t$ and $y$ are modular functions of degrees $2$ and $2$. The group has index $4$ in $\Gamma_0(17)$ and genus $1$.

\begin{theorem}\label{thm:gh17-4-model}
The functions $t$ and $y$ satisfy
\[
  t^2y - ty(y+1) + y + 1 = 0 .
\]
\end{theorem}

\begin{proof}
The five monomials $t^iy^j$ are modular functions on $\Gamma_1(17)$. By Table~\ref{tab:gh17-4-model}, a nonzero $P(t,y)$ has order at most $5$ at $\infty$.
\end{proof}

\begin{theorem}\label{thm:gh17-4-deg2}
Let $u = t(\tau)$ and $v = t(2\tau)$. Then
\begin{align*}
  &u^6v^4 - 2u^5v^3(v+1) + u^4(2v^4+2v^3-2v^2-2v-1) - 2u^3v(v^4-v^3+4v^2+v+1) - u^2v^2(v^4\\
  &\quad -2v^3+2v^2+2v-2) - 2uv^2(v-1) + v^2 = 0 .
\end{align*}
\end{theorem}

\begin{proof}
The 21 monomials $u^iv^j$ are modular functions on $\Gamma_1(34)$. By Table~\ref{tab:gh17-4-deg2}, a nonzero $P(u,v)$ has order at most $66$ at $\infty$.
\end{proof}

\FloatBarrier

\subsubsection{\texorpdfstring{$\Gamma_H(17)$, $H=\{\pm1,\allowbreak \pm2,\allowbreak \pm4,\allowbreak \pm8\}$}{Gamma_H(17), H = {+-1, +-2, +-4, +-8}}}\label{sub:gh17-8}

Let
\begin{align*}
  t(\tau) &= q^{-2}\,\frac{\qp{q^3,q^{14}}{q^{17}}\,\qp{q^5,q^{12}}{q^{17}}\,\qp{q^6,q^{11}}{q^{17}}\,\qp{q^7,q^{10}}{q^{17}}}{\qp{q,q^{16}}{q^{17}}\,\qp{q^2,q^{15}}{q^{17}}\,\qp{q^4,q^{13}}{q^{17}}\,\qp{q^8,q^9}{q^{17}}}\\
  &= q^{-2} + q^{-1} + 2 + q + 3q^2 + q^3 + 2q^4 - 2q^5 + 2q^6 + \cdots.
\end{align*}
On $\Gamma_H(17)$, $t$ is a modular function of degree $2$. The group has index $2$ in $\Gamma_0(17)$ and genus $1$.

\begin{theorem}\label{thm:gh17-8-deg2}
Let $u = t(\tau)$ and $v = t(2\tau)$. Then
\begin{align*}
  &u^6 - 2u^5v(v-1) + u^4v(v^3-6v^2+14v+2) - 2u^3v^2(3v^2-14v-3) - u^2v^2(2v^3-14v^2-6v\\
  &\quad -1) + 2uv^4(v+1) + v^6 = 0 .
\end{align*}
\end{theorem}

\begin{proof}
The 17 monomials $u^iv^j$ are modular functions on $\Gamma_1(34)$. By Table~\ref{tab:gh17-8-deg2}, a nonzero $P(u,v)$ has order at most $72$ at $\infty$.
\end{proof}

\FloatBarrier

\subsubsection{\texorpdfstring{$\Gamma_H(19)$, $H=\{\pm1,\allowbreak \pm7,\allowbreak \pm8\}$}{Gamma_H(19), H = {+-1, +-7, +-8}}}\label{sub:gh19-6}

Let
\begin{align*}
  t(\tau) &= q^{-1}\,\frac{\qp{q,q^{18}}{q^{19}}\,\qp{q^7,q^{12}}{q^{19}}\,\qp{q^8,q^{11}}{q^{19}}}{\qp{q^2,q^{17}}{q^{19}}\,\qp{q^3,q^{16}}{q^{19}}\,\qp{q^5,q^{14}}{q^{19}}} = q^{-1} - 1 + q + q^4 - q^6 + q^7 + \cdots,\\
  y(\tau) &= q^{-1}\,\frac{\qp{q^4,q^{15}}{q^{19}}\,\qp{q^6,q^{13}}{q^{19}}\,\qp{q^9,q^{10}}{q^{19}}}{\qp{q,q^{18}}{q^{19}}\,\qp{q^7,q^{12}}{q^{19}}\,\qp{q^8,q^{11}}{q^{19}}} = q^{-1} + 1 + q + q^2 - q^5 + q^7 + \cdots.
\end{align*}
On $\Gamma_H(19)$, $t$ and $y$ are modular functions of degrees $2$ and $2$. The group has index $3$ in $\Gamma_0(19)$ and genus $1$. $X_H(19)$ is the cyclic triple cover of $X_0(19)$.

\begin{theorem}\label{thm:gh19-6-model}
The functions $t$ and $y$ satisfy
\[
  t^2y - ty(y-2) + 1 = 0 .
\]
\end{theorem}

\begin{proof}
The four monomials $t^iy^j$ are modular functions on $\Gamma_1(19)$. By Table~\ref{tab:gh19-6-model}, a nonzero $P(t,y)$ has order at most $6$ at $\infty$.
\end{proof}

\begin{theorem}\label{thm:gh19-6-deg2}
Let $u = t(\tau)$ and $v = t(2\tau)$. Then
\begin{align*}
  &u^6v^2 + u^5v(v^3+2v^2+4v-2) + u^4(4v^4+6v^3-2v^2-4v+1) + 2u^3v(v+2)(v^2-3v+1)\\
  &\quad - u^2v(3v^3+10v^2-8v+2) - uv^2(v^4+4v^3+2v^2+4) + v^2 = 0 .
\end{align*}
\end{theorem}

\begin{proof}
The 23 monomials $u^iv^j$ are modular functions on $\Gamma_1(38)$. By Table~\ref{tab:gh19-6-deg2}, a nonzero $P(u,v)$ has order at most $113$ at $\infty$.
\end{proof}

\FloatBarrier

\subsubsection{\texorpdfstring{$\Gamma_H(21)$, $H=\{\pm1,\allowbreak \pm4,\allowbreak \pm5\}$}{Gamma_H(21), H = {+-1, +-4, +-5}}}\label{sub:gh21-6}

Let
\[
  t(\tau) = q^{-2}\,\frac{\qp{q^2,q^{19}}{q^{21}}\,\qp{q^8,q^{13}}{q^{21}}\,\qp{q^{10},q^{11}}{q^{21}}}{\qp{q,q^{20}}{q^{21}}\,\qp{q^4,q^{17}}{q^{21}}\,\qp{q^5,q^{16}}{q^{21}}} = q^{-2} + q^{-1} + q^2 + 2q^3 + q^4 + \cdots.
\]
On $\Gamma_H(21)$, $t$ is a modular function of degree $2$. The group has index $2$ in $\Gamma_0(21)$ and genus $1$.

\begin{theorem}\label{thm:gh21-6-deg2}
Let $u = t(\tau)$ and $v = t(2\tau)$. Then
\begin{align*}
  &u^6v^4 + 2u^5v^2(v^2-3v-1) + u^4(-2v^5-2v^4-18v^3-2v^2+2v+1) - 2u^3v(3v^4+9v^3+22v^2\\
  &\quad +9v+3) + u^2v(v^5+2v^4-2v^3-18v^2-2v-2) - 2uv^2(v^2+3v-1) + v^2 = 0 .
\end{align*}
\end{theorem}

\begin{proof}
The 25 monomials $u^iv^j$ are modular functions on $\Gamma_1(42)$. By Table~\ref{tab:gh21-6-deg2}, a nonzero $P(u,v)$ has order at most $92$ at $\infty$.
\end{proof}

\FloatBarrier

\FloatBarrier

\subsection{Groups of genus $2$}\label{sub:genus2}

The groups $\Gamma_H(N)$ of genus $2$ up to level $100$ are $\Gamma_1(13)$, $\Gamma_1(16)$, $\Gamma_1(18)$, $\Gamma_0(22)$, $\Gamma_0(23)$, $\Gamma_0(26)$, $\Gamma_0(28)$, $\Gamma_0(29)$, $\Gamma_0(31)$, $\Gamma_0(37)$, $\Gamma_0(50)$ (computed here). $\Gamma_0(23)$, $\Gamma_0(29)$ and $\Gamma_0(31)$ have no eta quotient of degree at most $3$ with a pole at $\infty$ (computer search, not rerun). In each model $x$ has degree $2$ and $y$ degree $3$.

\subsubsection{\texorpdfstring{$\Gamma_1(13)$}{Gamma1(13)}}\label{sub:g2-13}

Let
\begin{align*}
  x(\tau) &= q^{-1}\,\frac{\qp{q^4,q^9}{q^{13}}\,\qp{q^6,q^7}{q^{13}}}{\qp{q^2,q^{11}}{q^{13}}\,\qp{q^3,q^{10}}{q^{13}}} = q^{-1} + q + q^2 + q^4 - q^6 + \cdots,\\
  y(\tau) &= q^{-1}\,\frac{\qp{q^5,q^8}{q^{13}}^2}{\qp{q,q^{12}}{q^{13}}\,\qp{q^6,q^7}{q^{13}}} = q^{-1} + 1 + q + q^2 + q^3 - q^4 + q^6 - q^7 + \cdots.
\end{align*}
On $\Gamma_1(13)$, $x$ and $y$ are modular functions of degrees $2$ and $3$.

\begin{theorem}\label{thm:g2-13-model}
The functions $x$ and $y$ satisfy
\[
  x^3y - x^2y(y-2) + x(-y^2+y-1) + y = 0 .
\]
\end{theorem}

\begin{proof}
The seven monomials $x^iy^j$ are modular functions on $\Gamma_1(13)$. By Table~\ref{tab:g2-13-model}, a nonzero $P(x,y)$ has order at most $3$ at $\infty$.
\end{proof}

\FloatBarrier

\subsubsection{\texorpdfstring{$\Gamma_1(16)$}{Gamma1(16)}}\label{sub:g2-16}

Let
\begin{align*}
  x(\tau) &= q^{-1}\,\frac{\qp{q^6,q^{10}}{q^{16}}}{\qp{q^2,q^{14}}{q^{16}}} = q^{-1} + q + q^3 + \cdots,\\
  y(\tau) &= q^{-1}\,\frac{\qp{q^5,q^{11}}{q^{16}}^2}{\qp{q,q^{15}}{q^{16}}\,\qp{q^7,q^9}{q^{16}}} = q^{-1} + 1 + q + q^2 + q^3 - q^4 - q^5 + \cdots.
\end{align*}
On $\Gamma_1(16)$, $x$ and $y$ are modular functions of degrees $2$ and $3$.

\begin{theorem}\label{thm:g2-16-model}
The functions $x$ and $y$ satisfy
\[
  x^3(y+1) + x^2(-y^2-y+1) + xy(y-1) + y = 0 .
\]
\end{theorem}

\begin{proof}
The eight monomials $x^iy^j$ are modular functions on $\Gamma_1(16)$. By Table~\ref{tab:g2-16-model}, a nonzero $P(x,y)$ has order at most $4$ at $\infty$.
\end{proof}

\FloatBarrier

\subsubsection{\texorpdfstring{$\Gamma_1(18)$}{Gamma1(18)}}\label{sub:g2-18}

Let
\begin{align*}
  x(\tau) &= q^{-1}\,\frac{\qp{q^7,q^{11}}{q^{18}}\,\qp{q^8,q^{10}}{q^{18}}}{\qp{q^4,q^{14}}{q^{18}}\,\qp{q^5,q^{13}}{q^{18}}} = q^{-1} + q^3 + q^4 - q^6 + \cdots,\\
  y(\tau) &= q^{-1}\,\frac{\qp{q^4,q^{14}}{q^{18}}\,\qp{q^7,q^{11}}{q^{18}}}{\qp{q,q^{17}}{q^{18}}\,\qp{q^8,q^{10}}{q^{18}}} = q^{-1} + 1 + q + q^2 - q^6 + \cdots,\\
  z(\tau) &= q^{-1}\,\frac{\qp{q^2,q^{16}}{q^{18}}\,\qp{q^7,q^{11}}{q^{18}}}{\qp{q,q^{17}}{q^{18}}\,\qp{q^4,q^{14}}{q^{18}}} = q^{-1} + 1 + q^3 + q^4 - q^6 + \cdots.
\end{align*}
On $\Gamma_1(18)$, $x$, $y$ and $z$ are modular functions of degrees $2$, $3$ and $2$.

\begin{theorem}\label{thm:g2-18-model}
The functions $x$ and $y$ satisfy
\[
  x^3(y-1) + x^2(-y^2+3y-1) - xy(y-2) + y = 0 .
\]
\end{theorem}

\begin{proof}
The eight monomials $x^iy^j$ are modular functions on $\Gamma_1(18)$. By Table~\ref{tab:g2-18-model}, a nonzero $P(x,y)$ has order at most $4$ at $\infty$.
\end{proof}

\begin{theorem}\label{thm:g2-18-deg2}
Let $u = z(\tau)$ and $v = z(2\tau)$. Then
\begin{align*}
  &u^4v^2(v-1) + u^3(-3v^3+2v^2-v+1) + u^2(-v^4+5v^3-3v^2+2v-1) + uv(v^3-2v^2-v+1)\\
  &\quad - v(v-1)^2 = 0 .
\end{align*}
\end{theorem}

\begin{proof}
The 18 monomials $u^iv^j$ are modular functions on $\Gamma_1(36)$. By Table~\ref{tab:g2-18-deg2}, a nonzero $P(u,v)$ has order at most $40$ at $\infty$.
\end{proof}

\FloatBarrier

\subsubsection{\texorpdfstring{$\Gamma_0(22)$}{Gamma0(22)}}\label{sub:g2-22}

Let
\[
  x(\tau) = q^{-1}\,\frac{\qp{q}{q}^2\,\qp{q^{11}}{q^{11}}^2}{\qp{q^2}{q^2}^2\,\qp{q^{22}}{q^{22}}^2} = q^{-1} - 2 + q - 2q^2 + 4q^3 - 4q^4 + 5q^5 - 6q^6 + 9q^7 + \cdots.
\]
On $\Gamma_0(22)$, $x$ is a modular function of degree $2$.

\begin{theorem}\label{thm:g2-22-deg2}
Let $u = x(\tau)$ and $v = x(2\tau)$. Then
\[
  u^2v + 4u(v+1) - v^2 = 0 .
\]
\end{theorem}

\begin{proof}
The four monomials $u^iv^j$ are modular functions on $\Gamma_1(44)$. By Table~\ref{tab:g2-22-deg2}, a nonzero $P(u,v)$ has order at most $56$ at $\infty$.
\end{proof}

\FloatBarrier

\subsubsection{\texorpdfstring{$\Gamma_0(26)$}{Gamma0(26)}}\label{sub:g2-26}

Let
\begin{align*}
  x(\tau) &= q^{-1}\,\frac{\qp{q^2}{q^2}^2\,\qp{q^{13}}{q^{13}}^2}{\qp{q}{q}^2\,\qp{q^{26}}{q^{26}}^2} = q^{-1} + 2 + 3q + 6q^2 + 9q^3 + 14q^4 + 22q^5 + 32q^6 + 46q^7 + \cdots,\\
  y(\tau) &= q^{-2}\,\frac{\qp{q^2}{q^2}^2}{\qp{q^{26}}{q^{26}}^2} = q^{-2} - 2 - q^2 + 2q^4 + q^6 + \cdots.
\end{align*}
On $\Gamma_0(26)$, $x$ and $y$ are modular functions of degrees $2$ and $3$.

\begin{theorem}\label{thm:g2-26-model}
The functions $x$ and $y$ satisfy
\[
  x^3y + x^2(-4y-13) - xy(y+4) + y = 0 .
\]
\end{theorem}

\begin{proof}
The six monomials $x^iy^j$ are modular functions on $\Gamma_1(26)$. By Table~\ref{tab:g2-26-model}, a nonzero $P(x,y)$ has order at most $31$ at $\infty$.
\end{proof}

\FloatBarrier

\subsubsection{\texorpdfstring{$\Gamma_0(28)$}{Gamma0(28)}}\label{sub:g2-28}

Let
\begin{align*}
  x(\tau) &= q^{-1}\,\frac{\qp{q}{q}\,\qp{q^7}{q^7}}{\qp{q^4}{q^4}\,\qp{q^{28}}{q^{28}}} = q^{-1} - 1 - q + q^3 - q^5 + 3q^7 + \cdots,\\
  y(\tau) &= q^{-1}\,\frac{\qp{q^2}{q^2}^2}{\qp{q^{14}}{q^{14}}^2} = q^{-1} - 2q - q^3 + 2q^5 + q^7 + \cdots.
\end{align*}
On $\Gamma_0(28)$, $x$ and $y$ are modular functions of degrees $2$ and $3$.

\begin{theorem}\label{thm:g2-28-model}
The functions $x$ and $y$ satisfy
\[
  x^3y + x^2(-y^2+3y+7) - 2x(y^2+3y-7) - 8y = 0 .
\]
\end{theorem}

\begin{proof}
The eight monomials $x^iy^j$ are modular functions on $\Gamma_1(28)$. By Table~\ref{tab:g2-28-model}, a nonzero $P(x,y)$ has order at most $44$ at $\infty$.
\end{proof}

\FloatBarrier

\subsubsection{\texorpdfstring{$\Gamma_0(50)$}{Gamma0(50)}}\label{sub:g2-50}

Let
\begin{align*}
  x(\tau) &= q^{-1}\,\frac{\qp{q^2}{q^2}\,\qp{q^{25}}{q^{25}}}{\qp{q}{q}\,\qp{q^{50}}{q^{50}}} = q^{-1} + 1 + q + 2q^2 + 2q^3 + 3q^4 + 4q^5 + 5q^6 + 6q^7 + \cdots,\\
  y(\tau) &= q^{-2}\,\frac{\qp{q^2}{q^2}}{\qp{q^{50}}{q^{50}}} = q^{-2} - 1 - q^2 + \cdots.
\end{align*}
On $\Gamma_0(50)$, $x$ and $y$ are modular functions of degrees $2$ and $3$.

\begin{theorem}\label{thm:g2-50-model}
The functions $x$ and $y$ satisfy
\[
  x^3y + x^2(-2y-5) - xy(y+2) + y = 0 .
\]
\end{theorem}

\begin{proof}
The six monomials $x^iy^j$ are modular functions on $\Gamma_1(50)$. By Table~\ref{tab:g2-50-model}, a nonzero $P(x,y)$ has order at most $55$ at $\infty$.
\end{proof}

\FloatBarrier

The models for $\Gamma_0(26)$ and $\Gamma_0(50)$ have the same shape, $x^3y-2rx^2y-cx^2-xy^2-2rxy+y=0$ with $(M,r,c)=(13,2,13)$ and $(25,1,5)$, where $(\eta(\tau)/\eta(M\tau))^r$ is a Hauptmodul for $\Gamma_0(M)$ (checked by computer).

Theorems~\ref{thm:g2-26-model} and~\ref{thm:g2-50-model} are Ramanujan's $P$--$Q$ identities, Entries~57 and~58 of Chapter~25 of his second notebook~\cite{BerndtIV}. In Entry~57, with $P=J_1/(q^{1/2}J_{13})$ and $Q=J_2/(qJ_{26})$, we have $x=(Q/P)^2$ and $y=Q^2$; in Entry~58 after $q\mapsto q^5$, with $P=J_1/(qJ_{25})$ and $Q=J_2/(q^2J_{50})$, we have $x=Q/P$ and $y=Q$. Hyperelliptic models of $X_0(N)$ built from eta quotients are classical (for example Gonz\'alez~\cite{Gonzalez}), and $X_1(13)$, $X_1(16)$, $X_1(18)$ have standard models (Sutherland~\cite{Sutherland}).

\FloatBarrier

\subsection{Groups of genus $3$ to $7$}\label{sub:genus3to7}

There are $87$ groups $\Gamma_H(N)$ of genus $3$ to $7$ up to level $100$ (computed here). Our computer search covered eta quotients of degree at most $4$ with poles at $\infty$ and at most one other cusp; below are the models and modular equations of degree $2$ it found that are proved on $\Gamma_1(L)$ with $L\le 50$; the others are in the separate document. A group is called primitive when $H$ is not the full preimage of a subgroup $H'$ modulo a proper divisor $M$ of $N$; otherwise $\Gamma_H(N)=\Gamma_{H'}(M)\cap\Gamma_0(N)$. The primitive groups first, then the other intermediate groups, then $\Gamma_1(N)$ and $\Gamma_0(N)$.

\subsubsection{\texorpdfstring{$\Gamma_H(24)$, $H=\{\pm1,\allowbreak \pm5\}$, genus $3$, primitive}{Gamma_H(24), H = {+-1, +-5}, genus 3, primitive}}\label{sub:g37-Gamma-H-24-5}

Let
\begin{align*}
  x(\tau) &= q^{-3}\,\frac{\qp{q^7,q^{17}}{q^{24}}\,\qp{q^{11},q^{13}}{q^{24}}}{\qp{q,q^{23}}{q^{24}}\,\qp{q^5,q^{19}}{q^{24}}} = q^{-3} + q^{-2} + q^{-1} + 1 + q + 2q^2 + 2q^3 + q^4 + q^5 + \cdots,\\
  y(\tau) &= q^{-1}\,\frac{\qp{q^2,q^{22}}{q^{24}}\,\qp{q^3,q^{21}}{q^{24}}\,\qp{q^9,q^{15}}{q^{24}}\,\qp{q^{10},q^{14}}{q^{24}}}{\qp{q,q^{23}}{q^{24}}\,\qp{q^5,q^{19}}{q^{24}}\,\qp{q^6,q^{18}}{q^{24}}^2}\\
  &= q^{-1} + 1 - q^2 - q^3 + q^4 + 3q^5 + 2q^6 - q^7 + \cdots.
\end{align*}
On $\Gamma_H(24)$, $x$ and $y$ are modular functions of degrees $3$ and $3$.

\begin{theorem}\label{thm:g37-Gamma-H-24-5-model}
The functions $x$ and $y$ satisfy
\[
  x^3 + x^2(-y^3+2y^2-2y-1) - 2xy^2(y+1) - y^3 = 0 .
\]
\end{theorem}

\begin{proof}
The eight monomials $x^iy^j$ are modular functions on $\Gamma_1(24)$. By Table~\ref{tab:g37-Gamma-H-24-5-model}, a nonzero $P(x,y)$ has order at most $9$ at $\infty$.
\end{proof}

\begin{theorem}\label{thm:g37-Gamma-H-24-5-deg2}
Let $u = x(\tau)$ and $v = x(2\tau)$. Then
\begin{align*}
  &u^6(v-1)^3 - 4u^5v(v^2+1) - u^4v(v-1)(v+3)(3v+1) + 16u^3v^3 + u^2v^2(v-1)(v+3)(3v+1)\\
  &\quad - 4uv^3(v^2+1) - v^3(v-1)^3 = 0 .
\end{align*}
\end{theorem}

\begin{proof}
The 21 monomials $u^iv^j$ are modular functions on $\Gamma_1(48)$. By Table~\ref{tab:g37-Gamma-H-24-5-deg2}, a nonzero $P(u,v)$ has order at most $108$ at $\infty$.
\end{proof}

\FloatBarrier

\subsubsection{\texorpdfstring{$\Gamma_H(25)$, $H=\{\pm1,\allowbreak \pm7\}$, genus $4$, primitive}{Gamma_H(25), H = {+-1, +-7}, genus 4, primitive}}\label{sub:g37-Gamma-H-25-7}

Let
\begin{align*}
  x(\tau) &= q^{-1}\,\frac{\qp{q^6,q^{19}}{q^{25}}\,\qp{q^8,q^{17}}{q^{25}}}{\qp{q^2,q^{23}}{q^{25}}\,\qp{q^{11},q^{14}}{q^{25}}} = q^{-1} + q + q^3 - q^7 + \cdots,\\
  y(\tau) &= q^{-1}\,\frac{\qp{q^2,q^{23}}{q^{25}}\,\qp{q^{11},q^{14}}{q^{25}}}{\qp{q^3,q^{22}}{q^{25}}\,\qp{q^4,q^{21}}{q^{25}}} = q^{-1} - q + q^2 + q^3 - q^4 + q^6 + \cdots.
\end{align*}
On $\Gamma_H(25)$, $x$ and $y$ are modular functions of degrees $4$ and $4$.

\begin{theorem}\label{thm:g37-Gamma-H-25-7-model}
The functions $x$ and $y$ satisfy
\[
  x^4y^3 - x^3y^4 + x^2(-2y^3+y^2-1) + x(-2y^2+y-1) - y^2 = 0 .
\]
\end{theorem}

\begin{proof}
The nine monomials $x^iy^j$ are modular functions on $\Gamma_1(25)$. By Table~\ref{tab:g37-Gamma-H-25-7-model}, a nonzero $P(x,y)$ has order at most $27$ at $\infty$.
\end{proof}

\begin{theorem}\label{thm:g37-Gamma-H-25-7-deg2}
Let $u = x(\tau)$ and $v = x(2\tau)$. Then
\begin{align*}
  &u^{12}v^6 + u^{11}v^3(7v^3+3v-2) + u^{10}(2v^7+15v^6-8v^4-6v^3+3v^2+6v+1) - u^9v(v^7-6v^6\\
  &\quad +30v^4+44v^3+2v^2-18v-2) - u^8v(7v^7+16v^6+60v^5+90v^4+19v^3-30v^2-16v-4)\\
  &\quad - 2u^7v^2(v+1)^2(v^5+11v^4+16v^3+3v^2-14v-5) - 2u^6v^2(5v^7+23v^6+25v^5-29v^4-76v^3\\
  &\quad -54v^2-18v-3) - 2u^5v^3(4v^6-9v^5-73v^4-126v^3-100v^2-42v-7) + u^4v^3(5v^7+44v^6\\
  &\quad +166v^5+278v^4+250v^3+122v^2+32v+4) + u^3v^4(2v^7+27v^6+110v^5+209v^4+202v^3\\
  &\quad +116v^2+40v+6) + u^2v^4(8v^7+47v^6+98v^5+110v^4+70v^3+25v^2+6v+1) + uv^6(v^6\\
  &\quad +10v^5+30v^4+36v^3+24v^2+10v+2) + v^8(v+1)^4 = 0 .
\end{align*}
\end{theorem}

\begin{proof}
The 85 monomials $u^iv^j$ are modular functions on $\Gamma_1(50)$. By Table~\ref{tab:g37-Gamma-H-25-7-deg2}, a nonzero $P(u,v)$ has order at most $291$ at $\infty$.
\end{proof}

\FloatBarrier

\subsubsection{\texorpdfstring{$\Gamma_H(21)$, $H=\{\pm1,\allowbreak \pm8\}$, genus $3$, $\Gamma_H(21)=\Gamma_{H'}(7)\cap\Gamma_0(21)$ with $H'=\{\pm1\}$}{Gamma_H(21), H = {+-1, +-8}, genus 3, = Gamma_H'(7) cap Gamma0(21)}}\label{sub:g37-Gamma-H-21-8}

Let
\begin{align*}
  x(\tau) &= q^{-1}\,\frac{\qp{q,q^{20}}{q^{21}}\,\qp{q^6,q^{15}}{q^{21}}\,\qp{q^8,q^{13}}{q^{21}}}{\qp{q^2,q^{19}}{q^{21}}\,\qp{q^3,q^{18}}{q^{21}}\,\qp{q^5,q^{16}}{q^{21}}} = q^{-1} - 1 + q + q^4 - q^5 + q^6 - q^7 + \cdots,\\
  y(\tau) &= q^{-1}\,\frac{\qp{q^3,q^{18}}{q^{21}}\,\qp{q^7,q^{14}}{q^{21}}^2}{\qp{q^2,q^{19}}{q^{21}}\,\qp{q^5,q^{16}}{q^{21}}\,\qp{q^6,q^{15}}{q^{21}}} = q^{-1} + q - q^2 + q^3 + 2q^5 - 2q^6 + q^7 + \cdots.
\end{align*}
On $\Gamma_H(21)$, $x$ and $y$ are modular functions of degrees $2$ and $4$.

\begin{theorem}\label{thm:g37-Gamma-H-21-8-model}
The functions $x$ and $y$ satisfy
\[
  x^4y - x^3(y-3)(y-1) - 3x^2(y-2)(y-1) - 3x(y-1)^2 - y(y-1) = 0 .
\]
\end{theorem}

\begin{proof}
The twelve monomials $x^iy^j$ are modular functions on $\Gamma_1(21)$. By Table~\ref{tab:g37-Gamma-H-21-8-model}, a nonzero $P(x,y)$ has order at most $21$ at $\infty$.
\end{proof}

\begin{theorem}\label{thm:g37-Gamma-H-21-8-deg2}
Let $u = x(\tau)$ and $v = x(2\tau)$. Then
\[
  u^3v^2 + u^2(3v^2-1) - uv^3 - v(v+1)^2 = 0 .
\]
\end{theorem}

\begin{proof}
The seven monomials $u^iv^j$ are modular functions on $\Gamma_1(42)$. By Table~\ref{tab:g37-Gamma-H-21-8-deg2}, a nonzero $P(u,v)$ has order at most $41$ at $\infty$.
\end{proof}

\FloatBarrier

\subsubsection{\texorpdfstring{$\Gamma_H(24)$, $H=\{\pm1,\allowbreak \pm7\}$, genus $3$, $\Gamma_H(24)=\Gamma_{H'}(8)\cap\Gamma_0(24)$ with $H'=\{\pm1\}$}{Gamma_H(24), H = {+-1, +-7}, genus 3, = Gamma_H'(8) cap Gamma0(24)}}\label{sub:g37-Gamma-H-24-7}

Let
\begin{align*}
  x(\tau) &= q^{-2}\,\frac{\qp{q^5,q^{19}}{q^{24}}\,\qp{q^{11},q^{13}}{q^{24}}}{\qp{q,q^{23}}{q^{24}}\,\qp{q^7,q^{17}}{q^{24}}} = q^{-2} + q^{-1} + 1 + q + q^2 + q^5 + q^6 + \cdots,\\
  y(\tau) &= q^{-2}\,\frac{\qp{q^2,q^{22}}{q^{24}}\,\qp{q^9,q^{15}}{q^{24}}\,\qp{q^{10},q^{14}}{q^{24}}}{\qp{q^3,q^{21}}{q^{24}}\,\qp{q^4,q^{20}}{q^{24}}^2}\\
  &= q^{-2} - 1 + q + 2q^2 - q^3 - q^4 + 2q^5 + 2q^6 + \cdots.
\end{align*}
On $\Gamma_H(24)$, $x$ and $y$ are modular functions of degrees $3$ and $3$.

\begin{theorem}\label{thm:g37-Gamma-H-24-7-model}
The functions $x$ and $y$ satisfy
\[
  x^3y + x^2(-2y^2-3y+1) + x(y^3+y^2-1) + y^2(y+1) = 0 .
\]
\end{theorem}

\begin{proof}
The nine monomials $x^iy^j$ are modular functions on $\Gamma_1(24)$. By Table~\ref{tab:g37-Gamma-H-24-7-model}, a nonzero $P(x,y)$ has order at most $14$ at $\infty$.
\end{proof}

\begin{theorem}\label{thm:g37-Gamma-H-24-7-deg2}
Let $u = x(\tau)$ and $v = x(2\tau)$. Then
\begin{align*}
  &u^6(v-1)^2(v+1) - 4u^5v(v^2+1) - u^4v(v-1)^2(v+1) + 16u^3v^3 - u^2v^2(v-1)^2(v+1)\\
  &\quad - 4uv^3(v^2+1) + v^3(v-1)^2(v+1) = 0 .
\end{align*}
\end{theorem}

\begin{proof}
The 21 monomials $u^iv^j$ are modular functions on $\Gamma_1(48)$. By Table~\ref{tab:g37-Gamma-H-24-7-deg2}, a nonzero $P(u,v)$ has order at most $120$ at $\infty$.
\end{proof}

\FloatBarrier

\subsubsection{\texorpdfstring{$\Gamma_H(26)$, $H=\{\pm1,\allowbreak \pm3,\allowbreak \pm9\}$, genus $4$, $\Gamma_H(26)=\Gamma_{H'}(13)\cap\Gamma_0(26)$ with $H'=\{\pm1,\allowbreak \pm3,\allowbreak \pm4\}$}{Gamma_H(26), H = {+-1, +-3, +-9}, genus 4, = Gamma_H'(13) cap Gamma0(26)}}\label{sub:g37-Gamma-H-26-3}

Let
\begin{align*}
  x(\tau) &= q^{-2}\,\frac{\qp{q^4,q^{22}}{q^{26}}\,\qp{q^{10},q^{16}}{q^{26}}\,\qp{q^{12},q^{14}}{q^{26}}}{\qp{q^2,q^{24}}{q^{26}}\,\qp{q^6,q^{20}}{q^{26}}\,\qp{q^8,q^{18}}{q^{26}}} = q^{-2} + 1 + q^4 + 2q^6 + \cdots,\\
  y(\tau) &= q^{-1}\,\frac{\langle 2\rangle_{26}\,\langle 5\rangle_{26}\,\langle 6\rangle_{26}\,\langle 7\rangle_{26}\,\langle 8\rangle_{26}\,\langle 11\rangle_{26}}{\langle 1\rangle_{26}\,\langle 3\rangle_{26}\,\langle 4\rangle_{26}\,\langle 9\rangle_{26}\,\langle 10\rangle_{26}\,\langle 12\rangle_{26}} = q^{-1} + 1 + q^2 + 2q^3 - q^5 - q^7 + \cdots.
\end{align*}
On $\Gamma_H(26)$, $x$ and $y$ are modular functions of degrees $3$ and $3$.

\begin{theorem}\label{thm:g37-Gamma-H-26-3-model}
The functions $x$ and $y$ satisfy
\[
  x^3y - x^2y(y^2-2y+2) + x(2y^2+2y+1) + y^2 = 0 .
\]
\end{theorem}

\begin{proof}
The eight monomials $x^iy^j$ are modular functions on $\Gamma_1(26)$. By Table~\ref{tab:g37-Gamma-H-26-3-model}, a nonzero $P(x,y)$ has order at most $23$ at $\infty$.
\end{proof}

\FloatBarrier

\subsubsection{\texorpdfstring{$\Gamma_H(26)$, $H=\{\pm1,\allowbreak \pm5\}$, genus $4$, $\Gamma_H(26)=\Gamma_{H'}(13)\cap\Gamma_0(26)$ with $H'=\{\pm1,\allowbreak \pm5\}$}{Gamma_H(26), H = {+-1, +-5}, genus 4, = Gamma_H'(13) cap Gamma0(26)}}\label{sub:g37-Gamma-H-26-5}

Let
\begin{align*}
  x(\tau) &= q^{-2}\,\frac{\qp{q^8,q^{18}}{q^{26}}\,\qp{q^{12},q^{14}}{q^{26}}}{\qp{q^4,q^{22}}{q^{26}}\,\qp{q^6,q^{20}}{q^{26}}} = q^{-2} + q^2 + q^4 + \cdots,\\
  y(\tau) &= q^{-1}\,\frac{\qp{q^4,q^{22}}{q^{26}}\,\qp{q^6,q^{20}}{q^{26}}\,\qp{q^7,q^{19}}{q^{26}}\,\qp{q^9,q^{17}}{q^{26}}}{\qp{q^2,q^{24}}{q^{26}}\,\qp{q^3,q^{23}}{q^{26}}\,\qp{q^{10},q^{16}}{q^{26}}\,\qp{q^{11},q^{15}}{q^{26}}}\\
  &= q^{-1} + q + q^2 + q^4 - q^6 + \cdots.
\end{align*}
On $\Gamma_H(26)$, $x$ and $y$ are modular functions of degrees $3$ and $3$.

\begin{theorem}\label{thm:g37-Gamma-H-26-5-model}
The functions $x$ and $y$ satisfy
\[
  x^3(y+1) - x^2(y+1)(y^2-2) + x(2y^2+2y+1) + y^2 = 0 .
\]
\end{theorem}

\begin{proof}
The ten monomials $x^iy^j$ are modular functions on $\Gamma_1(26)$. By Table~\ref{tab:g37-Gamma-H-26-5-model}, a nonzero $P(x,y)$ has order at most $17$ at $\infty$.
\end{proof}

\FloatBarrier

\subsubsection{\texorpdfstring{$\Gamma_H(28)$, $H=\{\pm1,\allowbreak \pm13\}$, genus $4$, $\Gamma_H(28)=\Gamma_{H'}(7)\cap\Gamma_0(28)$ with $H'=\{\pm1\}$}{Gamma_H(28), H = {+-1, +-13}, genus 4, = Gamma_H'(7) cap Gamma0(28)}}\label{sub:g37-Gamma-H-28-13}

Let
\begin{align*}
  x(\tau) &= q^{-4}\,\frac{\qp{q^{10},q^{18}}{q^{28}}\,\qp{q^{12},q^{16}}{q^{28}}}{\qp{q^2,q^{26}}{q^{28}}\,\qp{q^4,q^{24}}{q^{28}}} = q^{-4} + q^{-2} + 2 + 2q^2 + 3q^4 + \cdots,\\
  y(\tau) &= q^{-1}\,\frac{\qp{q^4,q^{24}}{q^{28}}\,\qp{q^{12},q^{16}}{q^{28}}}{\qp{q^2,q^{26}}{q^{28}}\,\qp{q^{10},q^{18}}{q^{28}}} = q^{-1} + q + \cdots.
\end{align*}
On $\Gamma_H(28)$, $x$ and $y$ are modular functions of degrees $4$ and $4$.

\begin{theorem}\label{thm:g37-Gamma-H-28-13-model}
The functions $x$ and $y$ satisfy
\[
  x^4 - x^3(y-1)(y+1)(y^2-2) + x^2(-y^2-1) - x(y-1)(y+1) + y^2 = 0 .
\]
\end{theorem}

\begin{proof}
The nine monomials $x^iy^j$ are modular functions on $\Gamma_1(28)$. By Table~\ref{tab:g37-Gamma-H-28-13-model}, a nonzero $P(x,y)$ has order at most $24$ at $\infty$.
\end{proof}

\FloatBarrier

\subsubsection{\texorpdfstring{$\Gamma_H(30)$, $H=\{\pm1,\allowbreak \pm11\}$, genus $5$, $\Gamma_H(30)=\Gamma_{H'}(5)\cap\Gamma_0(30)$ with $H'=\{\pm1\}$}{Gamma_H(30), H = {+-1, +-11}, genus 5, = Gamma_H'(5) cap Gamma0(30)}}\label{sub:g37-Gamma-H-30-11}

Let
\begin{align*}
  x(\tau) &= q^{-3}\,\frac{\qp{q^9,q^{21}}{q^{30}}\,\qp{q^{12},q^{18}}{q^{30}}}{\qp{q^3,q^{27}}{q^{30}}\,\qp{q^6,q^{24}}{q^{30}}} = q^{-3} + 1 + 2q^3 + \cdots,\\
  y(\tau) &= q^{-1}\,\frac{\langle 3\rangle_{30}\,\langle 4\rangle_{30}\,\langle 6\rangle_{30}\,\langle 7\rangle_{30}\,\langle 13\rangle_{30}\,\langle 14\rangle_{30}}{\langle 1\rangle_{30}\,\langle 2\rangle_{30}\,\langle 8\rangle_{30}\,\langle 9\rangle_{30}\,\langle 11\rangle_{30}\,\langle 12\rangle_{30}} = q^{-1} + 1 + 2q + q^2 + q^3 - q^5 - 2q^6 - 2q^7 + \cdots.
\end{align*}
On $\Gamma_H(30)$, $x$ and $y$ are modular functions of degrees $4$ and $4$.

\begin{theorem}\label{thm:g37-Gamma-H-30-11-model}
The functions $x$ and $y$ satisfy
\[
  x^4y - x^3y(y^3-3y^2-3y+3) + 3x^2y(y-1)(y+1) + x(-3y^3-3y^2+3y+1) - y^3 = 0 .
\]
\end{theorem}

\begin{proof}
The twelve monomials $x^iy^j$ are modular functions on $\Gamma_1(30)$. By Table~\ref{tab:g37-Gamma-H-30-11-model}, a nonzero $P(x,y)$ has order at most $27$ at $\infty$.
\end{proof}

\FloatBarrier

\subsubsection{\texorpdfstring{$\Gamma_H(32)$, $H=\{\pm1,\allowbreak \pm15\}$, genus $5$, $\Gamma_H(32)=\Gamma_{H'}(16)\cap\Gamma_0(32)$ with $H'=\{\pm1\}$}{Gamma_H(32), H = {+-1, +-15}, genus 5, = Gamma_H'(16) cap Gamma0(32)}}\label{sub:g37-Gamma-H-32-15}

Let
\[
  x(\tau) = q^{-1}\,\frac{\qp{q^{10},q^{22}}{q^{32}}}{\qp{q^6,q^{26}}{q^{32}}} = q^{-1} + q^5 + \cdots, y(\tau) = q^{-2}\,\frac{\qp{q^{12},q^{20}}{q^{32}}}{\qp{q^4,q^{28}}{q^{32}}} = q^{-2} + q^2 + q^6 + \cdots.
\]
On $\Gamma_H(32)$, $x$ and $y$ are modular functions of degrees $4$ and $4$.

\begin{theorem}\label{thm:g37-Gamma-H-32-15-model}
The functions $x$ and $y$ satisfy
\[
  x^4y^3 + x^2(-y^4-2y+1) + y^3 = 0 .
\]
\end{theorem}

\begin{proof}
The five monomials $x^iy^j$ are modular functions on $\Gamma_1(32)$. By Table~\ref{tab:g37-Gamma-H-32-15-model}, a nonzero $P(x,y)$ has order at most $22$ at $\infty$.
\end{proof}

\FloatBarrier

\subsubsection{\texorpdfstring{$\Gamma_H(34)$, $H=\{\pm1,\allowbreak \pm9,\allowbreak \pm13,\allowbreak \pm15\}$, genus $5$, $\Gamma_H(34)=\Gamma_{H'}(17)\cap\Gamma_0(34)$ with $H'=\{\pm1,\allowbreak \pm2,\allowbreak \pm4,\allowbreak \pm8\}$}{Gamma_H(34), H = {+-1, +-9, +-13, +-15}, genus 5, = Gamma_H'(17) cap Gamma0(34)}}\label{sub:g37-Gamma-H-34-9}

Let
\begin{align*}
  x(\tau) &= q^{-2}\,\frac{\qp{q,q^{33}}{q^{34}}\,\qp{q^9,q^{25}}{q^{34}}\,\qp{q^{13},q^{21}}{q^{34}}\,\qp{q^{15},q^{19}}{q^{34}}}{\qp{q^3,q^{31}}{q^{34}}\,\qp{q^5,q^{29}}{q^{34}}\,\qp{q^7,q^{27}}{q^{34}}\,\qp{q^{11},q^{23}}{q^{34}}}\\
  &= q^{-2} - q^{-1} + q - q^2 + q^3 + \cdots,\\
  y(\tau) &= q^{-2}\,\frac{\qp{q^2}{q^2}^2\,\qp{q^{17}}{q^{17}}}{\qp{q}{q}\,\qp{q^{34}}{q^{34}}^2} = q^{-2} + q^{-1} + q + q^4 + \cdots.
\end{align*}
On $\Gamma_H(34)$, $x$ and $y$ are modular functions of degrees $4$ and $4$.

\begin{theorem}\label{thm:g37-Gamma-H-34-9-model}
The functions $x$ and $y$ satisfy
\begin{align*}
  &x^4(y+1)^2 - 2x^3(y^3+3y^2+2y+2) + x^2(y-1)(y+1)(y^2-6) + 2x(y^3-3y^2+2y-2) + (y\\
  &\quad -1)^2 = 0 .
\end{align*}
\end{theorem}

\begin{proof}
The 17 monomials $x^iy^j$ are modular functions on $\Gamma_1(34)$. By Table~\ref{tab:g37-Gamma-H-34-9-model}, a nonzero $P(x,y)$ has order at most $84$ at $\infty$.
\end{proof}

\FloatBarrier

\subsubsection{\texorpdfstring{$\Gamma_H(35)$, $H=\{\pm1,\allowbreak \pm4,\allowbreak \pm6,\allowbreak \pm9,\allowbreak \pm11,\allowbreak \pm16\}$, genus $5$, $\Gamma_H(35)=\Gamma_{H'}(5)\cap\Gamma_0(35)$ with $H'=\{\pm1\}$}{Gamma_H(35), H = {+-1, +-4, +-6, +-9, +-11, +-16}, genus 5, = Gamma_H'(5) cap Gamma0(35)}}\label{sub:g37-Gamma-H-35-4}

Let
\begin{align*}
  x(\tau) &= q^{-3}\,\frac{\langle 2\rangle_{35}\,\langle 3\rangle_{35}\,\langle 8\rangle_{35}\,\langle 12\rangle_{35}\,\langle 13\rangle_{35}\,\langle 14\rangle_{35}\,\langle 17\rangle_{35}}{\langle 1\rangle_{35}\,\langle 4\rangle_{35}\,\langle 6\rangle_{35}\,\langle 7\rangle_{35}\,\langle 9\rangle_{35}\,\langle 11\rangle_{35}\,\langle 16\rangle_{35}} = q^{-3} + q^{-2} - 1 + q^2 + q^3 + q^4 + \cdots,\\
  y(\tau) &= q^{-1}\,\frac{\langle 1\rangle_{35}^2\,\langle 4\rangle_{35}^2\,\langle 6\rangle_{35}^2\,\langle 9\rangle_{35}^2\,\langle 11\rangle_{35}^2\,\langle 14\rangle_{35}^3\,\langle 16\rangle_{35}^2}{\langle 2\rangle_{35}^2\,\langle 3\rangle_{35}^2\,\langle 7\rangle_{35}^3\,\langle 8\rangle_{35}^2\,\langle 12\rangle_{35}^2\,\langle 13\rangle_{35}^2\,\langle 17\rangle_{35}^2}\\
  &= q^{-1} - 2 + 3q - 2q^2 - q^3 + 4q^4 - 6q^5 + 7q^6 - 5q^7 + \cdots.
\end{align*}
On $\Gamma_H(35)$, $x$ and $y$ are modular functions of degrees $4$ and $4$.

\begin{theorem}\label{thm:g37-Gamma-H-35-4-model}
The functions $x$ and $y$ satisfy
\[
  x^4y - x^3y(y^3+7y^2+7y-7) - 7x^2y(y^2+5y-1) + x(7y^3+7y^2-7y+1) - y^3 = 0 .
\]
\end{theorem}

\begin{proof}
The 13 monomials $x^iy^j$ are modular functions on $\Gamma_1(35)$. By Table~\ref{tab:g37-Gamma-H-35-4-model}, a nonzero $P(x,y)$ has order at most $107$ at $\infty$.
\end{proof}

\FloatBarrier

\subsubsection{\texorpdfstring{$\Gamma_H(36)$, $H=\{\pm1,\allowbreak \pm11,\allowbreak \pm13\}$, genus $3$, $\Gamma_H(36)=\Gamma_{H'}(12)\cap\Gamma_0(36)$ with $H'=\{\pm1\}$}{Gamma_H(36), H = {+-1, +-11, +-13}, genus 3, = Gamma_H'(12) cap Gamma0(36)}}\label{sub:g37-Gamma-H-36-11}

Let
\[
  x(\tau) = q^{-3}\,\frac{\qp{q^{15},q^{21}}{q^{36}}}{\qp{q^3,q^{33}}{q^{36}}} = q^{-3} + 1 + q^3 + \cdots, y(\tau) = q^{-2}\,\frac{\qp{q^9,q^{27}}{q^{36}}}{\qp{q^3,q^{33}}{q^{36}}} = q^{-2} + q + q^4 + \cdots.
\]
On $\Gamma_H(36)$, $x$ and $y$ are modular functions of degrees $3$ and $3$.

\begin{theorem}\label{thm:g37-Gamma-H-36-11-model}
The functions $x$ and $y$ satisfy
\[
  x^3 - x(y-1)(y^2+y+1) + y^3 = 0 .
\]
\end{theorem}

\begin{proof}
The four monomials $x^iy^j$ are modular functions on $\Gamma_1(36)$. By Table~\ref{tab:g37-Gamma-H-36-11-model}, a nonzero $P(x,y)$ has order at most $18$ at $\infty$.
\end{proof}

\FloatBarrier

\subsubsection{\texorpdfstring{$\Gamma_H(39)$, $H=\{\pm1,\allowbreak \pm4,\allowbreak \pm10,\allowbreak \pm14,\allowbreak \pm16,\allowbreak \pm17\}$, genus $5$, $\Gamma_H(39)=\Gamma_{H'}(13)\cap\Gamma_0(39)$ with $H'=\{\pm1,\allowbreak \pm3,\allowbreak \pm4\}$}{Gamma_H(39), H = {+-1, +-4, +-10, +-14, +-16, +-17}, genus 5, = Gamma_H'(13) cap Gamma0(39)}}\label{sub:g37-Gamma-H-39-4}

Let
\begin{align*}
  x(\tau) &= q^{-3}\,\frac{\qp{q^6,q^{33}}{q^{39}}\,\qp{q^{15},q^{24}}{q^{39}}\,\qp{q^{18},q^{21}}{q^{39}}}{\qp{q^3,q^{36}}{q^{39}}\,\qp{q^9,q^{30}}{q^{39}}\,\qp{q^{12},q^{27}}{q^{39}}} = q^{-3} + 1 + \cdots,\\
  y(\tau) &= q^{-2}\,\langle 1\rangle_{39}\,\langle 3\rangle_{39}\,\langle 4\rangle_{39}\,\langle 6\rangle_{39}\,\langle 9\rangle_{39}\,\langle 10\rangle_{39}\,\langle 12\rangle_{39}\,\langle 14\rangle_{39}\,\langle 15\rangle_{39}\,\langle 16\rangle_{39}\,\langle 17\rangle_{39}\,\langle 18\rangle_{39}\\
  &= q^{-2} - q^{-1} - q + q^3 - q^4 + 2q^5 - q^6 + \cdots.
\end{align*}
On $\Gamma_H(39)$, $x$ and $y$ are modular functions of degrees $4$ and $4$.

\begin{theorem}\label{thm:g37-Gamma-H-39-4-model}
The functions $x$ and $y$ satisfy
\[
  x^4(y+1) - 3x^3(y+1)(y+2) + x^2(-y^4-y^3+6y^2+14y+7) + 3x(y+1)^2(y+2) + (y +1)^3 = 0 .
\]
\end{theorem}

\begin{proof}
The 18 monomials $x^iy^j$ are modular functions on $\Gamma_1(39)$. By Table~\ref{tab:g37-Gamma-H-39-4-model}, a nonzero $P(x,y)$ has order at most $130$ at $\infty$.
\end{proof}

\FloatBarrier

\subsubsection{\texorpdfstring{$\Gamma_H(48)$, $H=\{\pm1,\allowbreak \pm7,\allowbreak \pm17,\allowbreak \pm23\}$, genus $7$, $\Gamma_H(48)=\Gamma_{H'}(8)\cap\Gamma_0(48)$ with $H'=\{\pm1\}$}{Gamma_H(48), H = {+-1, +-7, +-17, +-23}, genus 7, = Gamma_H'(8) cap Gamma0(48)}}\label{sub:g37-Gamma-H-48-7}

Let
\begin{align*}
  x(\tau) &= q^{-3}\,\frac{\qp{q^{18},q^{30}}{q^{48}}}{\qp{q^6,q^{42}}{q^{48}}} = q^{-3} + q^3 + \cdots,\\
  y(\tau) &= q^{-1}\,\frac{\qp{q^6,q^{42}}{q^{48}}\,\qp{q^{10},q^{38}}{q^{48}}\,\qp{q^{22},q^{26}}{q^{48}}}{\qp{q^2,q^{46}}{q^{48}}\,\qp{q^{14},q^{34}}{q^{48}}\,\qp{q^{18},q^{30}}{q^{48}}} = q^{-1} + q + q^3 + \cdots.
\end{align*}
On $\Gamma_H(48)$, $x$ and $y$ are modular functions of degrees $4$ and $4$.

\begin{theorem}\label{thm:g37-Gamma-H-48-7-model}
The functions $x$ and $y$ satisfy
\[
  x^4y - x^3y^2(y^2-3) + 3x^2y(y-1)(y+1) + x(1-3y^2) - y^3 = 0 .
\]
\end{theorem}

\begin{proof}
The eight monomials $x^iy^j$ are modular functions on $\Gamma_1(48)$. By Table~\ref{tab:g37-Gamma-H-48-7-model}, a nonzero $P(x,y)$ has order at most $67$ at $\infty$.
\end{proof}

\FloatBarrier

\subsubsection{\texorpdfstring{$\Gamma_H(49)$, $H=\{\pm1,\allowbreak \pm6,\allowbreak \pm8,\allowbreak \pm13,\allowbreak \pm15,\allowbreak \pm20,\allowbreak \pm22\}$, genus $3$, $\Gamma_H(49)=\Gamma_{H'}(7)\cap\Gamma_0(49)$ with $H'=\{\pm1\}$}{Gamma_H(49), H = {+-1, +-6, +-8, +-13, +-15, +-20, +-22}, genus 3, = Gamma_H'(7) cap Gamma0(49)}}\label{sub:g37-Gamma-H-49-6}

Let
\[
  x(\tau) = q^{-3}\,\frac{\qp{q^{21},q^{28}}{q^{49}}}{\qp{q^7,q^{42}}{q^{49}}} = q^{-3} + q^4 + \cdots, y(\tau) = q^{-1}\,\frac{\qp{q^{21},q^{28}}{q^{49}}}{\qp{q^{14},q^{35}}{q^{49}}} = q^{-1} + \cdots.
\]
On $\Gamma_H(49)$, $x$ and $y$ are modular functions of degrees $3$ and $3$.

\begin{theorem}\label{thm:g37-Gamma-H-49-6-model}
The functions $x$ and $y$ satisfy
\[
  x^3 - x^2y^3 - y^2 = 0 .
\]
\end{theorem}

\begin{proof}
The three monomials $x^iy^j$ are modular functions on $\Gamma_1(49)$. By Table~\ref{tab:g37-Gamma-H-49-6-model}, a nonzero $P(x,y)$ has order at most $40$ at $\infty$.
\end{proof}

\FloatBarrier

\subsubsection{\texorpdfstring{$\Gamma_H(50)$, $H=\{\pm1,\allowbreak \pm9,\allowbreak \pm11,\allowbreak \pm19,\allowbreak \pm21\}$, genus $4$, $\Gamma_H(50)=\Gamma_{H'}(5)\cap\Gamma_0(50)$ with $H'=\{\pm1\}$}{Gamma_H(50), H = {+-1, +-9, +-11, +-19, +-21}, genus 4, = Gamma_H'(5) cap Gamma0(50)}}\label{sub:g37-Gamma-H-50-9}

Let
\begin{align*}
  x(\tau) &= q^{-2}\,\frac{\qp{q^{20},q^{30}}{q^{50}}}{\qp{q^{10},q^{40}}{q^{50}}} = q^{-2} + \cdots,\\
  y(\tau) &= q^{-1}\,\frac{\qp{q^{10},q^{40}}{q^{50}}\,\qp{q^{15},q^{35}}{q^{50}}}{\qp{q^5,q^{45}}{q^{50}}\,\qp{q^{20},q^{30}}{q^{50}}} = q^{-1} + q^4 + \cdots.
\end{align*}
On $\Gamma_H(50)$, $x$ and $y$ are modular functions of degrees $3$ and $3$.

\begin{theorem}\label{thm:g37-Gamma-H-50-9-model}
The functions $x$ and $y$ satisfy
\[
  x^3y - x^2y^3 + x + y^2 = 0 .
\]
\end{theorem}

\begin{proof}
The four monomials $x^iy^j$ are modular functions on $\Gamma_1(50)$. By Table~\ref{tab:g37-Gamma-H-50-9-model}, a nonzero $P(x,y)$ has order at most $43$ at $\infty$.
\end{proof}

\FloatBarrier

\subsubsection{\texorpdfstring{$\Gamma_1(17)$, genus $5$}{Gamma1(17), genus 5}}\label{sub:g37-Gamma1-17}

Let
\begin{align*}
  x(\tau) &= q^{-2}\,\frac{\qp{q^6,q^{11}}{q^{17}}\,\qp{q^7,q^{10}}{q^{17}}}{\qp{q,q^{16}}{q^{17}}\,\qp{q^4,q^{13}}{q^{17}}} = q^{-2} + q^{-1} + 1 + q + 2q^2 + 2q^3 + q^4 + q^6 + \cdots,\\
  y(\tau) &= q^{-1}\,\frac{\qp{q^5,q^{12}}{q^{17}}\,\qp{q^6,q^{11}}{q^{17}}\,\qp{q^8,q^9}{q^{17}}}{\qp{q^3,q^{14}}{q^{17}}\,\qp{q^4,q^{13}}{q^{17}}\,\qp{q^7,q^{10}}{q^{17}}} = q^{-1} + q^2 + q^3 - q^4 + 2q^6 - q^7 + \cdots.
\end{align*}
On $\Gamma_1(17)$, $x$ and $y$ are modular functions of degrees $4$ and $4$.

\begin{theorem}\label{thm:g37-Gamma1-17-model}
The functions $x$ and $y$ satisfy
\[
  x^4(y+1)^2 + x^3(-y^4-3y^3-4y^2-2y-1) + x^2y(3y+1) + xy(2y^2-1) - y^2(y+1) = 0 .
\]
\end{theorem}

\begin{proof}
The 14 monomials $x^iy^j$ are modular functions on $\Gamma_1(17)$. By Table~\ref{tab:g37-Gamma1-17-model}, a nonzero $P(x,y)$ has order at most $12$ at $\infty$.
\end{proof}

\begin{theorem}\label{thm:g37-Gamma1-17-deg2}
Let $u = x(\tau)$ and $v = x(2\tau)$. Then
\begin{align*}
  &u^6(v-1)^4 - 2u^5v(v-1)^2(2v-1) - u^4v^2(2v^3-5v^2+4v-2) + 2u^3v^2(v+1)(v^2-3v+1)\\
  &\quad + u^2v^2(v^4+2v^3+2v^2+2v-1) - 2uv^5(v+1) + v^6 = 0 .
\end{align*}
\end{theorem}

\begin{proof}
The 25 monomials $u^iv^j$ are modular functions on $\Gamma_1(34)$. By Table~\ref{tab:g37-Gamma1-17-deg2}, a nonzero $P(u,v)$ has order at most $52$ at $\infty$.
\end{proof}

\FloatBarrier

\subsubsection{\texorpdfstring{$\Gamma_1(20)$, genus $3$}{Gamma1(20), genus 3}}\label{sub:g37-Gamma1-20}

Let
\begin{align*}
  x(\tau) &= q^{-1}\,\frac{\qp{q^7,q^{13}}{q^{20}}}{\qp{q^3,q^{17}}{q^{20}}} = q^{-1} + q^2 + q^5 - q^6 + \cdots,\\
  y(\tau) &= q^{-2}\,\frac{\qp{q^9,q^{11}}{q^{20}}}{\qp{q,q^{19}}{q^{20}}} = q^{-2} + q^{-1} + 1 + q + q^2 + q^3 + q^4 + q^5 + q^6 + \cdots.
\end{align*}
On $\Gamma_1(20)$, $x$ and $y$ are modular functions of degrees $3$ and $3$.

\begin{theorem}\label{thm:g37-Gamma1-20-model}
The functions $x$ and $y$ satisfy
\[
  x^3y^2 + x^2(y^2-y+1) - xy(y^2-y+1) - y = 0 .
\]
\end{theorem}

\begin{proof}
The eight monomials $x^iy^j$ are modular functions on $\Gamma_1(20)$. By Table~\ref{tab:g37-Gamma1-20-model}, a nonzero $P(x,y)$ has order at most $3$ at $\infty$.
\end{proof}

\begin{theorem}\label{thm:g37-Gamma1-20-deg2}
Let $u = x(\tau)$ and $v = x(2\tau)$. Then
\begin{align*}
  &u^6(v-1)(v+1)^2 + 2u^5v(v-1)^2 + u^4v(v-1)^3 - 4u^3v^2(v^2+1) - u^2v^2(v-1)^3 + 2uv^3(v-1)^2\\
  &\quad - v^3(v-1)(v+1)^2 = 0 .
\end{align*}
\end{theorem}

\begin{proof}
The 24 monomials $u^iv^j$ are modular functions on $\Gamma_1(40)$. By Table~\ref{tab:g37-Gamma1-20-deg2}, a nonzero $P(u,v)$ has order at most $60$ at $\infty$.
\end{proof}

\FloatBarrier

\subsubsection{\texorpdfstring{$\Gamma_1(21)$, genus $5$}{Gamma1(21), genus 5}}\label{sub:g37-Gamma1-21}

Let
\begin{align*}
  x(\tau) &= q^{-1}\,\frac{\qp{q^8,q^{13}}{q^{21}}\,\qp{q^9,q^{12}}{q^{21}}}{\qp{q^5,q^{16}}{q^{21}}\,\qp{q^6,q^{15}}{q^{21}}} = q^{-1} + q^4 + q^5 - q^7 + \cdots,\\
  y(\tau) &= q^{-2}\,\frac{\qp{q^9,q^{12}}{q^{21}}\,\qp{q^{10},q^{11}}{q^{21}}}{\qp{q^3,q^{18}}{q^{21}}\,\qp{q^5,q^{16}}{q^{21}}} = q^{-2} + q + q^3 + q^4 + q^6 + \cdots.
\end{align*}
On $\Gamma_1(21)$, $x$ and $y$ are modular functions of degrees $4$ and $4$.

\begin{theorem}\label{thm:g37-Gamma1-21-model}
The functions $x$ and $y$ satisfy
\[
  x^4(y+1)^3 + x^3(2y^3+5y^2+5y+1) - x^2y(y-1)(y+1)(y+2) - 2xy^2(y+1)^2 - y^2(y+1)^2 = 0 .
\]
\end{theorem}

\begin{proof}
The 18 monomials $x^iy^j$ are modular functions on $\Gamma_1(21)$. By Table~\ref{tab:g37-Gamma1-21-model}, a nonzero $P(x,y)$ has order at most $14$ at $\infty$.
\end{proof}

\begin{theorem}\label{thm:g37-Gamma1-21-deg2}
Let $u = x(\tau)$ and $v = x(2\tau)$. Then
\begin{align*}
  &u^{12}v^2(v+1)^6 + u^{11}v(11v^7+46v^6+85v^5+74v^4+21v^3-12v^2-10v-2) + u^{10}(2v^9+40v^8\\
  &\quad +116v^7+140v^6+14v^5-103v^4-84v^3-20v^2+2v+1) + 2u^9(2v^9+33v^8+74v^7+42v^6\\
  &\quad -86v^5-107v^4-30v^3+13v^2+8v+1) + u^8(8v^9+102v^8+198v^7+40v^6-270v^5-157v^4\\
  &\quad +38v^3+60v^2+16v+1) - 2u^7v(v^9+v^8-39v^7-34v^6+153v^5+298v^4+134v^3+11v^2\\
  &\quad -10v-2) - 2u^6v^2(v^9+16v^8+62v^7+113v^6+263v^5+524v^4+520v^3+213v^2+53v+5)\\
  &\quad - 2u^5v^2(6v^9+49v^8+146v^7+262v^6+456v^5+618v^4+448v^3+149v^2+40v+4) - u^4v^2(v^{10}\\
  &\quad +22v^9+109v^8+234v^7+359v^6+592v^5+685v^4+370v^3+82v^2+28v+2) - u^3v^3(v^9\\
  &\quad +12v^8+35v^7+38v^6+67v^5+184v^4+194v^3+48v^2-12v+4) + u^2v^4(v+1)^2(6v^4+4v^3\\
  &\quad -23v^2-10v+17) - 2uv^4(v-1)(v+1)^3(2v+3) + v^4(v+1)^4 = 0 .
\end{align*}
\end{theorem}

\begin{proof}
The 114 monomials $u^iv^j$ are modular functions on $\Gamma_1(42)$. By Table~\ref{tab:g37-Gamma1-21-deg2}, a nonzero $P(u,v)$ has order at most $180$ at $\infty$.
\end{proof}

\FloatBarrier

\subsubsection{\texorpdfstring{$\Gamma_1(22)$, genus $6$}{Gamma1(22), genus 6}}\label{sub:g37-Gamma1-22}

Let
\[
  x(\tau) = q^{-2}\,\frac{\qp{q^7,q^{15}}{q^{22}}\,\qp{q^9,q^{13}}{q^{22}}\,\qp{q^{10},q^{12}}{q^{22}}}{\qp{q^3,q^{19}}{q^{22}}\,\qp{q^5,q^{17}}{q^{22}}\,\qp{q^8,q^{14}}{q^{22}}} = q^{-2} + q + q^3 + q^4 - q^5 + 2q^6 + \cdots.
\]
On $\Gamma_1(22)$, $x$ is a modular function of degree $4$.

\begin{theorem}\label{thm:g37-Gamma1-22-deg2}
Let $u = x(\tau)$ and $v = x(2\tau)$. Then
\begin{align*}
  &u^8v^2(v+1)^4 + u^7(v^2+v+1)(2v^4-7v^2-5v-1) + u^6(-2v^7-7v^6-31v^5-56v^4-46v^3\\
  &\quad -32v^2-13v-2) + u^5(-4v^7-10v^6-34v^5-41v^4-6v^3-9v^2-7v-1) + u^4v^2(v^6+2v^5\\
  &\quad +12v^4+23v^3+46v^2+63v+19) + u^3v^2(2v^6+4v^5+11v^4+32v^3+63v^2+60v+15)\\
  &\quad + u^2v^2(v^6-3v^5-10v^4+2v^3+28v^2+27v+6) - uv^2(v+1)(4v^4+7v^3+v^2-4v-1)\\
  &\quad - v^4(v+1)^3 = 0 .
\end{align*}
\end{theorem}

\begin{proof}
The 59 monomials $u^iv^j$ are modular functions on $\Gamma_1(44)$. By Table~\ref{tab:g37-Gamma1-22-deg2}, a nonzero $P(u,v)$ has order at most $164$ at $\infty$.
\end{proof}

\FloatBarrier

\subsubsection{\texorpdfstring{$\Gamma_1(24)$, genus $5$}{Gamma1(24), genus 5}}\label{sub:g37-Gamma1-24}

Let
\begin{align*}
  x(\tau) &= q^{-2}\,\frac{\qp{q^{10},q^{14}}{q^{24}}}{\qp{q^2,q^{22}}{q^{24}}} = q^{-2} + 1 + q^2 + q^4 + q^6 + \cdots,\\
  y(\tau) &= q^{-3}\,\frac{\qp{q^6,q^{18}}{q^{24}}\,\qp{q^{11},q^{13}}{q^{24}}}{\qp{q^2,q^{22}}{q^{24}}\,\qp{q^3,q^{21}}{q^{24}}} = q^{-3} + q^{-1} + 1 + q + q^2 + q^3 + q^4 + q^5 + \cdots.
\end{align*}
On $\Gamma_1(24)$, $x$ and $y$ are modular functions of degrees $4$ and $4$.

\begin{theorem}\label{thm:g37-Gamma1-24-model}
The functions $x$ and $y$ satisfy
\[
  x^4y^2 + x^3(-2y^2+2y-1) - x(y-1)^2(y^2+1) + y^2(y-1)^2 = 0 .
\]
\end{theorem}

\begin{proof}
The twelve monomials $x^iy^j$ are modular functions on $\Gamma_1(24)$. By Table~\ref{tab:g37-Gamma1-24-model}, a nonzero $P(x,y)$ has order at most $8$ at $\infty$.
\end{proof}

\begin{theorem}\label{thm:g37-Gamma1-24-deg2}
Let $u = x(\tau)$ and $v = x(2\tau)$. Then
\[
  u^2(v-1) - 2uv - v(v-1) = 0 .
\]
\end{theorem}

\begin{proof}
The five monomials $u^iv^j$ are modular functions on $\Gamma_1(48)$. By Table~\ref{tab:g37-Gamma1-24-deg2}, a nonzero $P(u,v)$ has order at most $24$ at $\infty$.
\end{proof}

\FloatBarrier

\subsubsection{\texorpdfstring{$\Gamma_0(30)$, genus $3$}{Gamma0(30), genus 3}}\label{sub:g37-Gamma0-30}

Let
\begin{align*}
  x(\tau) &= q^{-1}\,\frac{\qp{q}{q}\,\qp{q^6}{q^6}^2\,\qp{q^{10}}{q^{10}}^2\,\qp{q^{15}}{q^{15}}}{\qp{q^2}{q^2}^2\,\qp{q^3}{q^3}\,\qp{q^5}{q^5}\,\qp{q^{30}}{q^{30}}^2}\\
  &= q^{-1} - 1 + q - q^2 + 2q^3 - 2q^4 + 2q^5 - 3q^6 + 5q^7 + \cdots,\\
  y(\tau) &= q^{-2}\,\frac{\qp{q}{q}\,\qp{q^6}{q^6}\,\qp{q^{10}}{q^{10}}^5\,\qp{q^{15}}{q^{15}}^5}{\qp{q^2}{q^2}\,\qp{q^3}{q^3}\,\qp{q^5}{q^5}^5\,\qp{q^{30}}{q^{30}}^5} = q^{-2} - q^{-1} + 4q^3 - 4q^4 - q^5 + q^6 + \cdots.
\end{align*}
On $\Gamma_0(30)$, $x$ and $y$ are modular functions of degrees $2$ and $4$.

\begin{theorem}\label{thm:g37-Gamma0-30-model}
The functions $x$ and $y$ satisfy
\[
  x^4(y-1) + x^3(3y+2) - x^2(y-1)^2 - xy(2y+3) - y(y-1) = 0 .
\]
\end{theorem}

\begin{proof}
The eleven monomials $x^iy^j$ are modular functions on $\Gamma_1(30)$. By Table~\ref{tab:g37-Gamma0-30-model}, a nonzero $P(x,y)$ has order at most $42$ at $\infty$.
\end{proof}

\FloatBarrier

\subsubsection{\texorpdfstring{$\Gamma_0(34)$, genus $3$}{Gamma0(34), genus 3}}\label{sub:g37-Gamma0-34}

Let
\begin{align*}
  x(\tau) &= q^{-2}\,\frac{\qp{q^2}{q^2}^3\,\qp{q^{17}}{q^{17}}^3}{\qp{q}{q}^3\,\qp{q^{34}}{q^{34}}^3}\\
  &= q^{-2} + 3q^{-1} + 6 + 13q + 24q^2 + 42q^3 + 73q^4 + 120q^5 + 192q^6 + \cdots,\\
  y(\tau) &= q^{-2}\,\frac{\qp{q}{q}\,\qp{q^2}{q^2}}{\qp{q^{17}}{q^{17}}\,\qp{q^{34}}{q^{34}}} = q^{-2} - q^{-1} - 2 + q + 2q^3 + q^4 + \cdots.
\end{align*}
On $\Gamma_0(34)$, $x$ and $y$ are modular functions of degrees $4$ and $4$.

\begin{theorem}\label{thm:g37-Gamma0-34-model}
The functions $x$ and $y$ satisfy
\[
  x^4y^2 - 2x^3y(y^2+10y+17) + x^2(y^4+4y^3+4y^2+68y+289) - 2xy(y^2+10y+17) + y^2 = 0 .
\]
\end{theorem}

\begin{proof}
The 13 monomials $x^iy^j$ are modular functions on $\Gamma_1(34)$. By Table~\ref{tab:g37-Gamma0-34-model}, a nonzero $P(x,y)$ has order at most $116$ at $\infty$.
\end{proof}

\FloatBarrier

\subsubsection{\texorpdfstring{$\Gamma_0(39)$, genus $3$}{Gamma0(39), genus 3}}\label{sub:g37-Gamma0-39}

Let
\begin{align*}
  x(\tau) &= q^{-1}\,\frac{\qp{q^3}{q^3}\,\qp{q^{13}}{q^{13}}}{\qp{q}{q}\,\qp{q^{39}}{q^{39}}} = q^{-1} + 1 + 2q + 2q^2 + 4q^3 + 5q^4 + 7q^5 + 9q^6 + 13q^7 + \cdots,\\
  y(\tau) &= q^{-3}\,\frac{\qp{q^3}{q^3}^2}{\qp{q^{39}}{q^{39}}^2} = q^{-3} - 2 - q^3 + \cdots.
\end{align*}
On $\Gamma_0(39)$, $x$ and $y$ are modular functions of degrees $2$ and $4$.

\begin{theorem}\label{thm:g37-Gamma0-39-model}
The functions $x$ and $y$ satisfy
\[
  x^4y + x^3(-3y-13) - 3x^2y - xy(y+3) + y = 0 .
\]
\end{theorem}

\begin{proof}
The seven monomials $x^iy^j$ are modular functions on $\Gamma_1(39)$. By Table~\ref{tab:g37-Gamma0-39-model}, a nonzero $P(x,y)$ has order at most $89$ at $\infty$.
\end{proof}

\FloatBarrier

\subsubsection{\texorpdfstring{$\Gamma_0(40)$, genus $3$}{Gamma0(40), genus 3}}\label{sub:g37-Gamma0-40}

Let
\begin{align*}
  x(\tau) &= q^{-1}\,\frac{\qp{q^2}{q^2}\,\qp{q^8}{q^8}^2\,\qp{q^{20}}{q^{20}}^3}{\qp{q^4}{q^4}^3\,\qp{q^{10}}{q^{10}}\,\qp{q^{40}}{q^{40}}^2} = q^{-1} - q + 2q^3 - 3q^5 + 4q^7 + \cdots,\\
  y(\tau) &= q^{-4}\,\frac{\qp{q^8}{q^8}^4\,\qp{q^{20}}{q^{20}}^2}{\qp{q^4}{q^4}^2\,\qp{q^{40}}{q^{40}}^4} = q^{-4} + 2 + q^4 + \cdots.
\end{align*}
On $\Gamma_0(40)$, $x$ and $y$ are modular functions of degrees $2$ and $4$.

\begin{theorem}\label{thm:g37-Gamma0-40-model}
The functions $x$ and $y$ satisfy
\[
  x^4(y-5) + 4x^2y - y(y-1) = 0 .
\]
\end{theorem}

\begin{proof}
The five monomials $x^iy^j$ are modular functions on $\Gamma_1(40)$. By Table~\ref{tab:g37-Gamma0-40-model}, a nonzero $P(x,y)$ has order at most $56$ at $\infty$.
\end{proof}

\FloatBarrier

\subsubsection{\texorpdfstring{$\Gamma_0(42)$, genus $5$}{Gamma0(42), genus 5}}\label{sub:g37-Gamma0-42}

Let
\begin{align*}
  x(\tau) &= q^{-2}\,\frac{\qp{q}{q}\,\qp{q^6}{q^6}^3\,\qp{q^{14}}{q^{14}}\,\qp{q^{21}}{q^{21}}^3}{\qp{q^2}{q^2}\,\qp{q^3}{q^3}^3\,\qp{q^7}{q^7}\,\qp{q^{42}}{q^{42}}^3}\\
  &= q^{-2} - q^{-1} + 2q - 2q^2 - q^3 + 4q^4 - 3q^5 - 2q^6 + \cdots,\\
  y(\tau) &= q^{-2}\,\frac{\qp{q^2}{q^2}^2\,\qp{q^3}{q^3}\,\qp{q^{14}}{q^{14}}^2\,\qp{q^{21}}{q^{21}}}{\qp{q}{q}\,\qp{q^6}{q^6}^2\,\qp{q^7}{q^7}\,\qp{q^{42}}{q^{42}}^2} = q^{-2} + q^{-1} - q^2 + q^4 + 2q^5 + q^6 + \cdots.
\end{align*}
On $\Gamma_0(42)$, $x$ and $y$ are modular functions of degrees $4$ and $4$.

\begin{theorem}\label{thm:g37-Gamma0-42-model}
The functions $x$ and $y$ satisfy
\[
  x^4(y+1)^2 - 2x^3(y^3+3y^2+2y+2) + x^2(y^4+y^2+6) + 2x(y^3-3y^2+2y-2) + (y-1)^2 = 0 .
\]
\end{theorem}

\begin{proof}
The 17 monomials $x^iy^j$ are modular functions on $\Gamma_1(42)$. By Table~\ref{tab:g37-Gamma0-42-model}, a nonzero $P(x,y)$ has order at most $132$ at $\infty$.
\end{proof}

\FloatBarrier

\subsubsection{\texorpdfstring{$\Gamma_0(45)$, genus $3$}{Gamma0(45), genus 3}}\label{sub:g37-Gamma0-45}

Let
\begin{align*}
  x(\tau) &= q^{-4}\,\frac{\qp{q^9}{q^9}^3\,\qp{q^{15}}{q^{15}}}{\qp{q^3}{q^3}\,\qp{q^{45}}{q^{45}}^3} = q^{-4} + q^{-1} + 2q^2 + \cdots,\\
  y(\tau) &= q^{-1}\,\frac{\qp{q}{q}\,\qp{q^9}{q^9}^2\,\qp{q^{15}}{q^{15}}}{\qp{q^3}{q^3}\,\qp{q^5}{q^5}^2\,\qp{q^{45}}{q^{45}}} = q^{-1} - 1 - q + q^2 - q^3 + 2q^4 - 3q^6 + q^7 + \cdots.
\end{align*}
On $\Gamma_0(45)$, $x$ and $y$ are modular functions of degrees $4$ and $4$.

\begin{theorem}\label{thm:g37-Gamma0-45-model}
The functions $x$ and $y$ satisfy
\[
  x^4 + x^3(-y^4-4y^3-10y^2-9y-5) - x^2y^2(3y^2+5y+4) - xy^3(3y-8) - y^4 = 0 .
\]
\end{theorem}

\begin{proof}
The twelve monomials $x^iy^j$ are modular functions on $\Gamma_1(45)$. By Table~\ref{tab:g37-Gamma0-45-model}, a nonzero $P(x,y)$ has order at most $176$ at $\infty$.
\end{proof}

\FloatBarrier

\subsubsection{\texorpdfstring{$\Gamma_0(48)$, genus $3$}{Gamma0(48), genus 3}}\label{sub:g37-Gamma0-48}

Let
\begin{align*}
  x(\tau) &= q^{-1}\,\frac{\qp{q^4}{q^4}\,\qp{q^{16}}{q^{16}}^2\,\qp{q^{24}}{q^{24}}^3}{\qp{q^8}{q^8}^3\,\qp{q^{12}}{q^{12}}\,\qp{q^{48}}{q^{48}}^2} = q^{-1} - q^3 + 2q^7 + \cdots,\\
  y(\tau) &= q^{-4}\,\frac{\qp{q^{16}}{q^{16}}^4\,\qp{q^{24}}{q^{24}}^2}{\qp{q^8}{q^8}^2\,\qp{q^{48}}{q^{48}}^4} = q^{-4} + 2q^4 + \cdots.
\end{align*}
On $\Gamma_0(48)$, $x$ and $y$ are modular functions of degrees $2$ and $4$.

\begin{theorem}\label{thm:g37-Gamma0-48-model}
The functions $x$ and $y$ satisfy
\[
  x^4(y+3) - y(y-1) = 0 .
\]
\end{theorem}

\begin{proof}
The four monomials $x^iy^j$ are modular functions on $\Gamma_1(48)$. By Table~\ref{tab:g37-Gamma0-48-model}, a nonzero $P(x,y)$ has order at most $56$ at $\infty$.
\end{proof}

\FloatBarrier

Models of $X_0(N)$ and $X_1(N)$ from eta quotients are classical in form, and the correspondence curves $\Gamma_{H'}(M)\cap\Gamma_0(N)$ carry modular equations of lower-level functions.

\FloatBarrier

\subsection{Least degrees of eta quotients on primitive groups}\label{sub:g8}

Table~\ref{tab:g8-least} lists the 65 primitive intermediate groups $\Gamma_H(N)$, $N\le 100$, of genus at least $8$ with Abramovich bound at most $4$, together with the primitive groups of genus $4$ to $7$ at levels $31$, $33$, $37$, $40$ and $41$ that Section~\ref{sub:genus3to7} left without functions, with the least degree of a nonconstant generalized eta quotient on each, with no restriction on its poles. These degrees are results of a computer search: the divisors of eta quotients form a lattice, a divisor of degree $d$ has $\ell^2$ norm at most $d\sqrt2$, and all candidates of degree $d$ were found by enumerating short vectors after LLL, upward from the Abramovich bound. That search was not rerun here; the witnesses of the least degree were rechecked (their modularity and degree on $\Gamma_H(N)$).

{\small\setlength{\tabcolsep}{4pt}
\begin{longtable}{@{}lrrrrrrrrrrr@{}}
\caption{Least degrees of eta quotients on the primitive groups (65 groups). The Abramovich bound is $\lceil 7[\mathrm{PSL}_2(\mathbb Z):\Gamma_H(N)]/800\rceil$; the least degree is the degree of a witness eta quotient, recomputed here.}\label{tab:g8-least}\\
\toprule
\endfirsthead
\multicolumn{12}{@{}l}{\emph{Table~\ref{tab:g8-least}, continued}} \\
\toprule
\endhead
\multicolumn{12}{r@{}}{\emph{continued on the next page}} \\
\endfoot
\bottomrule
\endlastfoot
$N$ & $29$ & $31$ & $31$ & $33$ & $35$ & $35$ & $37$ & $37$ & $37$ & $37$ & $39$ \\
\midrule
$H$ & $\pm\langle 12\rangle$ & $\pm\langle 5\rangle$ & $\pm\langle 2\rangle$ & $\pm\langle 2\rangle$ & $\pm\langle 6\rangle$ & $\pm\langle 11\rangle$ & $\pm\langle 6\rangle$ & $\pm\langle 10\rangle$ & $\pm\langle 8\rangle$ & $\pm\langle 3\rangle$ & $\pm\langle 16\rangle$ \\
$|H|$ & $4$ & $6$ & $10$ & $10$ & $4$ & $6$ & $4$ & $6$ & $12$ & $18$ & $6$ \\
genus & $8$ & $6$ & $6$ & $5$ & $13$ & $9$ & $16$ & $10$ & $4$ & $4$ & $9$ \\
Abramovich bound & $2$ & $2$ & $1$ & $1$ & $3$ & $2$ & $3$ & $2$ & $1$ & $1$ & $2$ \\
least degree & $6$ & $5$ & $6$ & $4$ & $8$ & $6$ & $9$ & $7$ & $5$ & $5$ & $6$ \\
\midrule
$N$ & $40$ & $40$ & $40$ & $41$ & $41$ & $41$ & $41$ & $43$ & $43$ & $44$ & $45$ \\
\midrule
$H$ & $\pm\langle 11\rangle$ & $\pm\langle 9\rangle$ & $\pm\langle 3\rangle$ & $\pm\langle 9\rangle$ & $\pm\langle 3\rangle$ & $\pm\langle 4\rangle$ & $\pm\langle 2\rangle$ & $\pm\langle 6\rangle$ & $\pm\langle 2\rangle$ & $\pm\langle 5\rangle$ & $\pm\langle 19\rangle$ \\
$|H|$ & $4$ & $4$ & $8$ & $4$ & $8$ & $10$ & $20$ & $6$ & $14$ & $10$ & $4$ \\
genus & $13$ & $13$ & $7$ & $21$ & $11$ & $11$ & $5$ & $15$ & $9$ & $8$ & $21$ \\
Abramovich bound & $3$ & $3$ & $2$ & $4$ & $2$ & $2$ & $1$ & $3$ & $2$ & $2$ & $4$ \\
least degree & $7$ & $8$ & $4$ & $11$ & $8$ & $6$ & $8$ & $10$ & $10$ & $5$ & $11$ \\
\midrule
$N$ & $48$ & $49$ & $52$ & $53$ & $55$ & $56$ & $56$ & $57$ & $60$ & $61$ & $61$ \\
\midrule
$H$ & $\pm\langle 7\rangle$ & $\pm\langle 18\rangle$ & $\pm\langle 9\rangle$ & $\pm\langle 4\rangle$ & $\pm\langle 16\rangle$ & $\pm\langle 9\rangle$ & $\pm\langle 5\rangle$ & $\pm\langle 2\rangle$ & $\pm\langle 7\rangle$ & $\pm\langle 3\rangle$ & $\pm\langle 21\rangle$ \\
$|H|$ & $4$ & $6$ & $6$ & $26$ & $10$ & $6$ & $12$ & $18$ & $8$ & $10$ & $12$ \\
genus & $19$ & $19$ & $19$ & $8$ & $17$ & $21$ & $11$ & $9$ & $15$ & $26$ & $16$ \\
Abramovich bound & $4$ & $4$ & $3$ & $1$ & $3$ & $4$ & $2$ & $2$ & $3$ & $4$ & $3$ \\
least degree & $8$ & $12$ & $10$ & $7$ & $8$ & $12$ & $8$ & $10$ & $8$ & $17$ & $12$ \\
\midrule
$N$ & $61$ & $61$ & $63$ & $63$ & $65$ & $65$ & $65$ & $65$ & $67$ & $69$ & $71$ \\
\midrule
$H$ & $\pm\langle 8\rangle$ & $\pm\langle 4\rangle$ & $\pm\langle 2\rangle$ & $\pm\langle 11\rangle$ & $\pm\langle 2\rangle$ & $\pm\langle 7\rangle$ & $\pm\langle 9\rangle$ & $\pm\langle 2,7\rangle$ & $\pm\langle 3\rangle$ & $\pm\langle 4\rangle$ & $\pm\langle 20\rangle$ \\
$|H|$ & $20$ & $30$ & $12$ & $12$ & $12$ & $12$ & $12$ & $24$ & $22$ & $22$ & $14$ \\
genus & $12$ & $8$ & $17$ & $17$ & $19$ & $19$ & $21$ & $9$ & $15$ & $13$ & $26$ \\
Abramovich bound & $2$ & $2$ & $3$ & $3$ & $3$ & $3$ & $3$ & $2$ & $2$ & $2$ & $4$ \\
least degree & $13$ & $10$ & $12$ & $12$ & $16$ & $14$ & $12$ & $8$ & $16$ & $8$ & $16$ \\
\midrule
$N$ & $73$ & $73$ & $73$ & $73$ & $76$ & $77$ & $79$ & $85$ & $85$ & $85$ & $88$ \\
\midrule
$H$ & $\pm\langle 3\rangle$ & $\pm\langle 2\rangle$ & $\pm\langle 7\rangle$ & $\pm\langle 6\rangle$ & $\pm\langle 3\rangle$ & $\pm\langle 4\rangle$ & $\pm\langle 8\rangle$ & $\pm\langle 2\rangle$ & $\pm\langle 9\rangle$ & $\pm\langle 3\rangle$ & $\pm\langle 3\rangle$ \\
$|H|$ & $12$ & $18$ & $24$ & $36$ & $18$ & $30$ & $26$ & $16$ & $16$ & $32$ & $20$ \\
genus & $25$ & $19$ & $13$ & $9$ & $16$ & $13$ & $18$ & $29$ & $29$ & $15$ & $19$ \\
Abramovich bound & $4$ & $3$ & $2$ & $2$ & $3$ & $2$ & $3$ & $4$ & $4$ & $2$ & $3$ \\
least degree & $18$ & $12$ & $12$ & $6$ & $9$ & $12$ & $15$ & $24$ & $20$ & $12$ & $8$ \\
\midrule
$N$ & $89$ & $89$ & $91$ & $91$ & $91$ & $92$ & $93$ & $97$ & $97$ & $97$ &  \\
\midrule
$H$ & $\pm\langle 2\rangle$ & $\pm\langle 5\rangle$ & $\pm\langle 9,12\rangle$ & $\pm\langle 2\rangle$ & $\pm\langle 11\rangle$ & $\pm\langle 7\rangle$ & $\pm\langle 7\rangle$ & $\pm\langle 4\rangle$ & $\pm\langle 19\rangle$ & $\pm\langle 2\rangle$ &  \\
$|H|$ & $22$ & $44$ & $18$ & $24$ & $24$ & $22$ & $30$ & $24$ & $32$ & $48$ &  \\
genus & $27$ & $13$ & $25$ & $21$ & $21$ & $20$ & $17$ & $25$ & $21$ & $13$ &  \\
Abramovich bound & $4$ & $2$ & $4$ & $3$ & $3$ & $3$ & $3$ & $4$ & $3$ & $2$ &  \\
least degree & $32$ & $22$ & $16$ & $18$ & $18$ & $8$ & $14$ & $16$ & $22$ & $8$ &  \\
\end{longtable}
}

For the groups of least degree at most $8$ there follow 18 models, with $x$ of least degree and $y$ an eta quotient such that $x$ and $y$ generate the function field; these are the identities proved on $\Gamma_1(L)$ with $L\le 50$. The other 25, including every modular equation of these groups, are in the separate document.

\subsubsection{\texorpdfstring{$\Gamma_H(29)$, $H=\pm\langle 12\rangle$, $|H|=4$, genus $8$}{Gamma_H(29), H = +-<12>, genus 8}}\label{sub:g8-Gamma-H-29-12}

Let
\begin{align*}
  x(\tau) &= q^{-1}\,\frac{\qp{q,q^{28}}{q^{29}}\,\qp{q^{12},q^{17}}{q^{29}}}{\qp{q^2,q^{27}}{q^{29}}\,\qp{q^5,q^{24}}{q^{29}}} = q^{-1} - 1 + q - q^2 + q^3 + \cdots,\\
  y(\tau) &= q^{-2}\,\frac{\qp{q^4,q^{25}}{q^{29}}\,\qp{q^{10},q^{19}}{q^{29}}}{\qp{q^2,q^{27}}{q^{29}}\,\qp{q^5,q^{24}}{q^{29}}} = q^{-2} + 1 + q^3 + q^5 + \cdots.
\end{align*}
On $\Gamma_H(29)$, $x$ and $y$ are modular functions of degrees $6$ and $6$.

\begin{theorem}\label{thm:g8-Gamma-H-29-12-model}
The functions $x$ and $y$ satisfy
\begin{align*}
  &x^6y^2 + x^5(y^2+3y+1) + x^4y(y^4-y^2-3y-2) + x^3y^2(2y+1)(y^2+y+1) - x^2y(y^5-y^3-2y\\
  &\quad -1) - xy^2(y^3-y^2+y+2) + y^3 = 0 .
\end{align*}
\end{theorem}

\begin{proof}
The 21 monomials $x^iy^j$ are modular functions on $\Gamma_1(29)$. By Table~\ref{tab:g8-Gamma-H-29-12-model}, a nonzero $P(x,y)$ has order at most $70$ at $\infty$.
\end{proof}

\FloatBarrier

\subsubsection{\texorpdfstring{$\Gamma_H(31)$, $H=\pm\langle 5\rangle$, $|H|=6$, genus $6$}{Gamma_H(31), H = +-<5>, genus 6}}\label{sub:g8-Gamma-H-31-5}

Let
\begin{align*}
  x(\tau) &= q^{-3}\,\frac{\qp{q^2,q^{29}}{q^{31}}\,\qp{q^{10},q^{21}}{q^{31}}\,\qp{q^{12},q^{19}}{q^{31}}}{\qp{q,q^{30}}{q^{31}}\,\qp{q^5,q^{26}}{q^{31}}\,\qp{q^6,q^{25}}{q^{31}}} = q^{-3} + q^{-2} + q^2 + 2q^3 + q^4 + \cdots,\\
  y(\tau) &= q^{-4}\,\frac{\qp{q^3,q^{28}}{q^{31}}\,\qp{q^{13},q^{18}}{q^{31}}\,\qp{q^{15},q^{16}}{q^{31}}}{\qp{q,q^{30}}{q^{31}}\,\qp{q^5,q^{26}}{q^{31}}\,\qp{q^6,q^{25}}{q^{31}}}\\
  &= q^{-4} + q^{-3} + q^{-2} + q + 2q^2 + 2q^3 + q^4 + \cdots.
\end{align*}
On $\Gamma_H(31)$, $x$ and $y$ are modular functions of degrees $5$ and $5$.

\begin{theorem}\label{thm:g8-Gamma-H-31-5-model}
The functions $x$ and $y$ satisfy
\begin{align*}
  &x^5(y+1)^2 - x^4(y+1)(y+3) + x^3(3y^3+4y^2+3y+3) + x^2(-y^4-5y^3-9y^2-3y-1) - xy(y^4\\
  &\quad +y^3+y^2-4y-3) - y = 0 .
\end{align*}
\end{theorem}

\begin{proof}
The 21 monomials $x^iy^j$ are modular functions on $\Gamma_1(31)$. By Table~\ref{tab:g8-Gamma-H-31-5-model}, a nonzero $P(x,y)$ has order at most $73$ at $\infty$.
\end{proof}

\FloatBarrier

\subsubsection{\texorpdfstring{$\Gamma_H(31)$, $H=\pm\langle 2\rangle$, $|H|=10$, genus $6$}{Gamma_H(31), H = +-<2>, genus 6}}\label{sub:g8-Gamma-H-31-2}

Let
\begin{align*}
  x(\tau) &= q^{-4}\,\frac{\langle 3\rangle_{31}\,\langle 6\rangle_{31}\,\langle 7\rangle_{31}\,\langle 12\rangle_{31}\,\langle 14\rangle_{31}}{\langle 1\rangle_{31}\,\langle 2\rangle_{31}\,\langle 4\rangle_{31}\,\langle 8\rangle_{31}\,\langle 15\rangle_{31}} = q^{-4} + q^{-3} + 2q^{-2} + q^{-1} + 3 + 2q + 3q^2 + 3q^4 + \cdots,\\
  y(\tau) &= q^{-2}\,\frac{\langle 5\rangle_{31}\,\langle 9\rangle_{31}\,\langle 10\rangle_{31}\,\langle 11\rangle_{31}\,\langle 13\rangle_{31}}{\langle 3\rangle_{31}\,\langle 6\rangle_{31}\,\langle 7\rangle_{31}\,\langle 12\rangle_{31}\,\langle 14\rangle_{31}} = q^{-2} + q - q^3 + 2q^4 + q^5 - q^6 + \cdots.
\end{align*}
On $\Gamma_H(31)$, $x$ and $y$ are modular functions of degrees $6$ and $6$.

\begin{theorem}\label{thm:g8-Gamma-H-31-2-model}
The functions $x$ and $y$ satisfy
\begin{align*}
  &x^6y^2 - x^5y^2(2y^2+4y+3) + x^4y^2(y^4+3y^3+9y^2+y+9) + x^3y(y+1)(4y^2-3y+2)\\
  &\quad + x^2y(2y^2+9y-4) + 3xy + 1 = 0 .
\end{align*}
\end{theorem}

\begin{proof}
The 18 monomials $x^iy^j$ are modular functions on $\Gamma_1(31)$. By Table~\ref{tab:g8-Gamma-H-31-2-model}, a nonzero $P(x,y)$ has order at most $112$ at $\infty$.
\end{proof}

\FloatBarrier

\subsubsection{\texorpdfstring{$\Gamma_H(33)$, $H=\pm\langle 2\rangle$, $|H|=10$, genus $5$}{Gamma_H(33), H = +-<2>, genus 5}}\label{sub:g8-Gamma-H-33-2}

Let
\begin{align*}
  x(\tau) &= q^{-1}\,\frac{\qp{q}{q}\,\qp{q^{11}}{q^{11}}}{\qp{q^3}{q^3}\,\qp{q^{33}}{q^{33}}} = q^{-1} - 1 - q + q^2 - q^3 + 2q^5 - q^6 - q^7 + \cdots,\\
  y(\tau) &= q^{-6}\,\frac{\langle 5\rangle_{33}\,\langle 7\rangle_{33}\,\langle 10\rangle_{33}\,\langle 13\rangle_{33}\,\langle 14\rangle_{33}}{\langle 1\rangle_{33}\,\langle 2\rangle_{33}\,\langle 4\rangle_{33}\,\langle 8\rangle_{33}\,\langle 16\rangle_{33}}\\
  &= q^{-6} + q^{-5} + 2q^{-4} + 2q^{-3} + 4q^{-2} + 3q^{-1} + 5 + 3q + 7q^2 + \cdots.
\end{align*}
On $\Gamma_H(33)$, $x$ and $y$ are modular functions of degrees $4$ and $6$.

\begin{theorem}\label{thm:g8-Gamma-H-33-2-model}
The functions $x$ and $y$ satisfy
\begin{align*}
  &x^6y(y-1)^2 + 7x^5y(y-1)^2 + x^4y(28y^2-45y+28) + x^3y(63y^2-104y+63) + x^2y(98y^2-141y\\
  &\quad +98) + xy(89y^2-134y+89) - (y^2-46y+1)(y^2-y+1) = 0 .
\end{align*}
\end{theorem}

\begin{proof}
The 23 monomials $x^iy^j$ are modular functions on $\Gamma_1(33)$. By Table~\ref{tab:g8-Gamma-H-33-2-model}, a nonzero $P(x,y)$ has order at most $156$ at $\infty$.
\end{proof}

\FloatBarrier

\subsubsection{\texorpdfstring{$\Gamma_H(35)$, $H=\pm\langle 6\rangle$, $|H|=4$, genus $13$}{Gamma_H(35), H = +-<6>, genus 13}}\label{sub:g8-Gamma-H-35-6}

Let
\begin{align*}
  x(\tau) &= q^{-1}\,\frac{\langle 2\rangle_{35}\,\langle 5\rangle_{35}\,\langle 9\rangle_{35}\,\langle 12\rangle_{35}\,\langle 16\rangle_{35}}{\langle 1\rangle_{35}\,\langle 6\rangle_{35}\,\langle 8\rangle_{35}\,\langle 10\rangle_{35}\,\langle 13\rangle_{35}} = q^{-1} + 1 - q^4 + q^6 + q^7 + \cdots,\\
  y(\tau) &= q^{-3}\,\frac{\qp{q^3,q^{32}}{q^{35}}\,\qp{q^{15},q^{20}}{q^{35}}\,\qp{q^{17},q^{18}}{q^{35}}}{\qp{q^2,q^{33}}{q^{35}}\,\qp{q^5,q^{30}}{q^{35}}\,\qp{q^{12},q^{23}}{q^{35}}} = q^{-3} + q^{-1} - 1 + q + q^3 + \cdots.
\end{align*}
On $\Gamma_H(35)$, $x$ and $y$ are modular functions of degrees $8$ and $9$.

\begin{theorem}\label{thm:g8-Gamma-H-35-6-model}
The functions $x$ and $y$ satisfy
\begin{align*}
  &x^9y^3(y+1)^3 - 2x^8y^2(y+1)^2(2y+1)^2 + x^7y(y+1)(29y^4+58y^3+40y^2+11y+1) - x^6y(y\\
  &\quad +1)(y^5+61y^4+120y^3+89y^2+29y+3) + 2x^5y(y+1)(3y^5+42y^4+78y^3+58y^2+20y\\
  &\quad +3) - x^4(y+1)(13y^6+74y^5+116y^4+84y^3+28y^2+4y+1) + x^3y(10y^6+40y^5+56y^4\\
  &\quad +38y^3+19y^2+14y+6) - x^2y(y+1)^2(y^5+2y^4-9y^3-10y^2+5y-2) + xy^2(y+1)^2(2y^2\\
  &\quad +2y-5) - y^2(y+1)^2 = 0 .
\end{align*}
\end{theorem}

\begin{proof}
The 60 monomials $x^iy^j$ are modular functions on $\Gamma_1(35)$. By Table~\ref{tab:g8-Gamma-H-35-6-model}, a nonzero $P(x,y)$ has order at most $181$ at $\infty$.
\end{proof}

\FloatBarrier

\subsubsection{\texorpdfstring{$\Gamma_H(35)$, $H=\pm\langle 11\rangle$, $|H|=6$, genus $9$}{Gamma_H(35), H = +-<11>, genus 9}}\label{sub:g8-Gamma-H-35-11}

Let
\begin{align*}
  x(\tau) &= q^{-1}\,\frac{\qp{q,q^{34}}{q^{35}}\,\qp{q^{11},q^{24}}{q^{35}}\,\qp{q^{16},q^{19}}{q^{35}}}{\qp{q^4,q^{31}}{q^{35}}\,\qp{q^6,q^{29}}{q^{35}}\,\qp{q^9,q^{26}}{q^{35}}} = q^{-1} - 1 + q^3 - q^4 + q^5 - q^6 + q^7 + \cdots,\\
  y(\tau) &= q^{-5}\,\frac{\qp{q^8,q^{27}}{q^{35}}\,\qp{q^{12},q^{23}}{q^{35}}\,\qp{q^{17},q^{18}}{q^{35}}}{\qp{q^2,q^{33}}{q^{35}}\,\qp{q^3,q^{32}}{q^{35}}\,\qp{q^{13},q^{22}}{q^{35}}}\\
  &= q^{-5} + q^{-3} + q^{-2} + q^{-1} + 1 + 2q + q^2 + q^3 + \cdots.
\end{align*}
On $\Gamma_H(35)$, $x$ and $y$ are modular functions of degrees $6$ and $6$.

\begin{theorem}\label{thm:g8-Gamma-H-35-11-model}
The functions $x$ and $y$ satisfy
\begin{align*}
  &x^6y^5 + x^5(5y^5-6y^4+14y^3-11y^2+5y-1) + x^4y(11y^4-17y^3+32y^2-17y+6) + 2x^3y(7y^4\\
  &\quad -16y^3+28y^2-16y+7) + x^2y(6y^4-17y^3+32y^2-17y+11) - xy(y^5-5y^4+11y^3-14y^2\\
  &\quad +6y-5) + y = 0 .
\end{align*}
\end{theorem}

\begin{proof}
The 29 monomials $x^iy^j$ are modular functions on $\Gamma_1(35)$. By Table~\ref{tab:g8-Gamma-H-35-11-model}, a nonzero $P(x,y)$ has order at most $125$ at $\infty$.
\end{proof}

\FloatBarrier

\subsubsection{\texorpdfstring{$\Gamma_H(37)$, $H=\pm\langle 10\rangle$, $|H|=6$, genus $10$}{Gamma_H(37), H = +-<10>, genus 10}}\label{sub:g8-Gamma-H-37-10}

Let
\begin{align*}
  x(\tau) &= \frac{\qp{q^6,q^{31}}{q^{37}}\,\qp{q^8,q^{29}}{q^{37}}\,\qp{q^{14},q^{23}}{q^{37}}}{\qp{q^2,q^{35}}{q^{37}}\,\qp{q^{15},q^{22}}{q^{37}}\,\qp{q^{17},q^{20}}{q^{37}}} = 1 + q^2 + q^4 - q^8 + \cdots,\\
  y(\tau) &= q^{-1}\,\frac{\qp{q^5,q^{32}}{q^{37}}\,\qp{q^{13},q^{24}}{q^{37}}\,\qp{q^{18},q^{19}}{q^{37}}}{\qp{q^2,q^{35}}{q^{37}}\,\qp{q^{15},q^{22}}{q^{37}}\,\qp{q^{17},q^{20}}{q^{37}}} = q^{-1} + q + q^3 - q^4 + q^5 - q^6 + q^7 + \cdots.
\end{align*}
On $\Gamma_H(37)$, $x$ and $y$ are modular functions of degrees $7$ and $7$.

\begin{theorem}\label{thm:g8-Gamma-H-37-10-model}
The functions $x$ and $y$ satisfy
\begin{align*}
  &x^7(y-1) - x^6y(y-1)(2y^2+9y-1) + x^5y^2(y^5-y^4+5y^3-20y^2+21y-5) - x^4y^2(y^5-10y^4\\
  &\quad +21y^3-24y^2+20y+2) - x^3y^3(7y^3-20y^2+21y-7) - x^2y^4(2y^2+5y-10) + xy^4(y-1)\\
  &\quad - y^5 = 0 .
\end{align*}
\end{theorem}

\begin{proof}
The 28 monomials $x^iy^j$ are modular functions on $\Gamma_1(37)$. By Table~\ref{tab:g8-Gamma-H-37-10-model}, a nonzero $P(x,y)$ has order at most $128$ at $\infty$.
\end{proof}

\FloatBarrier

\subsubsection{\texorpdfstring{$\Gamma_H(37)$, $H=\pm\langle 8\rangle$, $|H|=12$, genus $4$}{Gamma_H(37), H = +-<8>, genus 4}}\label{sub:g8-Gamma-H-37-6-8}

Let
\begin{align*}
  x(\tau) &= q^{-2}\,\langle 1\rangle_{37}^{-1}\,\langle 3\rangle_{37}^{-1}\,\langle 4\rangle_{37}^{-1}\,\langle 5\rangle_{37}^{-1}\,\langle 6\rangle_{37}^{-1}\,\langle 7\rangle_{37}^{-1}\,\langle 8\rangle_{37}^{-1}\,\langle 10\rangle_{37}^{-1}\,\langle 11\rangle_{37}^{-1}\,\langle 13\rangle_{37}^{-1}\,\langle 14\rangle_{37}^{-1}\,\langle 18\rangle_{37}^{-1}\\
  &= q^{-2} + q^{-1} + 1 + 2q + 3q^2 + 4q^3 + 6q^4 + 8q^5 + 11q^6 + \cdots,\\
  y(\tau) &= q^{-4}\,\frac{\langle 2\rangle_{37}\,\langle 9\rangle_{37}\,\langle 12\rangle_{37}\,\langle 15\rangle_{37}\,\langle 16\rangle_{37}\,\langle 17\rangle_{37}}{\langle 1\rangle_{37}\,\langle 6\rangle_{37}\,\langle 8\rangle_{37}\,\langle 10\rangle_{37}\,\langle 11\rangle_{37}\,\langle 14\rangle_{37}} = q^{-4} + q^{-3} + q^2 + q^3 + q^4 + \cdots.
\end{align*}
On $\Gamma_H(37)$, $x$ and $y$ are modular functions of degrees $5$ and $5$.

\begin{theorem}\label{thm:g8-Gamma-H-37-6-8-model}
The functions $x$ and $y$ satisfy
\begin{align*}
  &x^5(y^3-7y^2+4y+1) - x^4y(4y^2+6y-7) - 2x^3y^2(y^2-y+1) + x^2y^2(3y^2+4y-5) + xy^4(y\\
  &\quad +2) + y^3 = 0 .
\end{align*}
\end{theorem}

\begin{proof}
The 16 monomials $x^iy^j$ are modular functions on $\Gamma_1(37)$. By Table~\ref{tab:g8-Gamma-H-37-6-8-model}, a nonzero $P(x,y)$ has order at most $128$ at $\infty$.
\end{proof}

\FloatBarrier

\subsubsection{\texorpdfstring{$\Gamma_H(37)$, $H=\pm\langle 3\rangle$, $|H|=18$, genus $4$}{Gamma_H(37), H = +-<3>, genus 4}}\label{sub:g8-Gamma-H-37-3}

Let
\begin{align*}
  x(\tau) &= q^{-5}\,\frac{\langle 2\rangle_{37}\,\langle 5\rangle_{37}\,\langle 6\rangle_{37}\,\langle 8\rangle_{37}\,\langle 13\rangle_{37}\,\langle 14\rangle_{37}\,\langle 15\rangle_{37}\,\langle 17\rangle_{37}\,\langle 18\rangle_{37}}{\langle 1\rangle_{37}\,\langle 3\rangle_{37}\,\langle 4\rangle_{37}\,\langle 7\rangle_{37}\,\langle 9\rangle_{37}\,\langle 10\rangle_{37}\,\langle 11\rangle_{37}\,\langle 12\rangle_{37}\,\langle 16\rangle_{37}}\\
  &= q^{-5} + q^{-4} + q^{-2} + 2q^{-1} - q + 2q^2 + q^3 + \cdots,\\
  y(\tau) &= q^{-3}\,\frac{\qp{q}{q}^2}{\qp{q^{37}}{q^{37}}^2} = q^{-3} - 2q^{-2} - q^{-1} + 2 + q + 2q^2 - 2q^3 - 2q^5 + \cdots.
\end{align*}
On $\Gamma_H(37)$, $x$ and $y$ are modular functions of degrees $5$ and $6$.

\begin{theorem}\label{thm:g8-Gamma-H-37-3-model}
The functions $x$ and $y$ satisfy
\begin{align*}
  &x^6 - 3x^5(11y+12) + x^4(-13y^3+51y^2-466y+429) + x^3(-y^5+5y^4-63y^3+91y^2-542y\\
  &\quad -1656) + x^2(13y^3-51y^2+466y-429) - 3x(11y+12) - 1 = 0 .
\end{align*}
\end{theorem}

\begin{proof}
The 20 monomials $x^iy^j$ are modular functions on $\Gamma_1(37)$. By Table~\ref{tab:g8-Gamma-H-37-3-model}, a nonzero $P(x,y)$ has order at most $240$ at $\infty$.
\end{proof}

\FloatBarrier

\subsubsection{\texorpdfstring{$\Gamma_H(39)$, $H=\pm\langle 16\rangle$, $|H|=6$, genus $9$}{Gamma_H(39), H = +-<16>, genus 9}}\label{sub:g8-Gamma-H-39-16}

Let
\begin{align*}
  x(\tau) &= \frac{\qp{q^8,q^{31}}{q^{39}}\,\qp{q^{11},q^{28}}{q^{39}}\,\qp{q^{19},q^{20}}{q^{39}}}{\qp{q^6,q^{33}}{q^{39}}\,\qp{q^{15},q^{24}}{q^{39}}\,\qp{q^{18},q^{21}}{q^{39}}} = 1 + q^6 - q^8 + \cdots,\\
  y(\tau) &= q^{-1}\,\frac{\qp{q,q^{38}}{q^{39}}\,\qp{q^{16},q^{23}}{q^{39}}\,\qp{q^{17},q^{22}}{q^{39}}}{\qp{q^3,q^{36}}{q^{39}}\,\qp{q^9,q^{30}}{q^{39}}\,\qp{q^{12},q^{27}}{q^{39}}} = q^{-1} - 1 + q^2 - q^3 + q^5 - q^6 + \cdots.
\end{align*}
On $\Gamma_H(39)$, $x$ and $y$ are modular functions of degrees $6$ and $6$.

\begin{theorem}\label{thm:g8-Gamma-H-39-16-model}
The functions $x$ and $y$ satisfy
\begin{align*}
  &x^6y(y+1) - 6x^5y(y+1)^2 + x^4y(y+1)(y+2)(7y+8) + x^3y(y+1)(6y^3-5y^2-23y-18)\\
  &\quad + x^2y(y+1)(y^4-7y^3+11y+10) - xy(y+1)(y^4-y^3+2y^2+4y+3) - 1 = 0 .
\end{align*}
\end{theorem}

\begin{proof}
The 26 monomials $x^iy^j$ are modular functions on $\Gamma_1(39)$. By Table~\ref{tab:g8-Gamma-H-39-16-model}, a nonzero $P(x,y)$ has order at most $126$ at $\infty$.
\end{proof}

\FloatBarrier

\subsubsection{\texorpdfstring{$\Gamma_H(40)$, $H=\pm\langle 11\rangle$, $|H|=4$, genus $13$}{Gamma_H(40), H = +-<11>, genus 13}}\label{sub:g8-Gamma-H-40-11}

Let
\begin{align*}
  x(\tau) &= \frac{\qp{q,q^{39}}{q^{40}}\,\qp{q^9,q^{31}}{q^{40}}\,\qp{q^{11},q^{29}}{q^{40}}\,\qp{q^{19},q^{21}}{q^{40}}}{\qp{q^4,q^{36}}{q^{40}}\,\qp{q^8,q^{32}}{q^{40}}\,\qp{q^{10},q^{30}}{q^{40}}\,\qp{q^{12},q^{28}}{q^{40}}} = 1 - q + q^4 - q^5 + 2q^8 + \cdots,\\
  y(\tau) &= q^{-1}\,\frac{\qp{q^4,q^{36}}{q^{40}}\,\qp{q^{10},q^{30}}{q^{40}}\,\qp{q^{12},q^{28}}{q^{40}}\,\qp{q^{16},q^{24}}{q^{40}}}{\qp{q^3,q^{37}}{q^{40}}\,\qp{q^7,q^{33}}{q^{40}}\,\qp{q^{13},q^{27}}{q^{40}}\,\qp{q^{17},q^{23}}{q^{40}}}\\
  &= q^{-1} + q^2 - q^3 + q^5 + \cdots.
\end{align*}
On $\Gamma_H(40)$, $x$ and $y$ are modular functions of degrees $7$ and $7$.

\begin{theorem}\label{thm:g8-Gamma-H-40-11-model}
The functions $x$ and $y$ satisfy
\begin{align*}
  &2x^7y^4(y^2+2) + x^6y^3(y^4+10y^2+8) + x^5y^2(y^4+6y^2-4) - x^4y(y^6+y^4+8) + 2x^3(5y^4+3y^2\\
  &\quad +2) + x^2y(y^2-10) + x(-y^6+y^2+2) + y(y-1)(y+1) = 0 .
\end{align*}
\end{theorem}

\begin{proof}
The 21 monomials $x^iy^j$ are modular functions on $\Gamma_1(40)$. By Table~\ref{tab:g8-Gamma-H-40-11-model}, a nonzero $P(x,y)$ has order at most $137$ at $\infty$.
\end{proof}

\FloatBarrier

\subsubsection{\texorpdfstring{$\Gamma_H(40)$, $H=\pm\langle 9\rangle$, $|H|=4$, genus $13$}{Gamma_H(40), H = +-<9>, genus 13}}\label{sub:g8-Gamma-H-40-9}

Let
\begin{align*}
  x(\tau) &= q^{-2}\,\frac{\qp{q^8,q^{32}}{q^{40}}\,\qp{q^{11},q^{29}}{q^{40}}\,\qp{q^{12},q^{28}}{q^{40}}\,\qp{q^{19},q^{21}}{q^{40}}}{\qp{q^4,q^{36}}{q^{40}}\,\qp{q^7,q^{33}}{q^{40}}\,\qp{q^{16},q^{24}}{q^{40}}\,\qp{q^{17},q^{23}}{q^{40}}} = q^{-2} + q^2 + q^5 + \cdots,\\
  y(\tau) &= q^{-2}\,\frac{\qp{q^8}{q^8}^2\,\qp{q^{20}}{q^{20}}}{\qp{q^4}{q^4}\,\qp{q^{40}}{q^{40}}^2} = q^{-2} + q^2 + \cdots.
\end{align*}
On $\Gamma_H(40)$, $x$ and $y$ are modular functions of degrees $8$ and $8$.

\begin{theorem}\label{thm:g8-Gamma-H-40-9-model}
The functions $x$ and $y$ satisfy
\begin{align*}
  &x^8y^2(y-1)(y+1)^2 - 2x^7y^2(y-1)(y+1)(y^2+2y+3) + x^6y(y-1)(y^5+7y^4+18y^3+16y^2\\
  &\quad +13y+5) - 2x^5y^2(y-1)(2y^4+5y^3+9y^2+13y+3) + x^4(y^2+1)(y^6+10y^4-20y^2+5)\\
  &\quad - 2x^3y^2(y+1)(2y^4-5y^3+9y^2-13y+3) - x^2y(y+1)(y^5-7y^4+18y^3-16y^2+13y-5)\\
  &\quad + 2xy^2(y-1)(y+1)(y^2-2y+3) - y^2(y-1)^2(y+1) = 0 .
\end{align*}
\end{theorem}

\begin{proof}
The 49 monomials $x^iy^j$ are modular functions on $\Gamma_1(40)$. By Table~\ref{tab:g8-Gamma-H-40-9-model}, a nonzero $P(x,y)$ has order at most $158$ at $\infty$.
\end{proof}

\FloatBarrier

\subsubsection{\texorpdfstring{$\Gamma_H(40)$, $H=\pm\langle 3\rangle$, $|H|=8$, genus $7$}{Gamma_H(40), H = +-<3>, genus 7}}\label{sub:g8-Gamma-H-40-3}

Let
\begin{align*}
  x(\tau) &= \frac{\qp{q^2}{q^2}\,\qp{q^5}{q^5}\,\qp{q^8}{q^8}\,\qp{q^{20}}{q^{20}}^3}{\qp{q}{q}\,\qp{q^4}{q^4}\,\qp{q^{10}}{q^{10}}^3\,\qp{q^{40}}{q^{40}}}\\
  &= 1 + q + q^2 + 2q^3 + 3q^4 + 3q^5 + 4q^6 + 6q^7 + 7q^8 + \cdots,\\
  y(\tau) &= \frac{\qp{q^2}{q^2}\,\qp{q^8}{q^8}^2\,\qp{q^{10}}{q^{10}}^2}{\qp{q^4}{q^4}^2\,\qp{q^5}{q^5}^2\,\qp{q^{20}}{q^{20}}} = 1 - q^2 + q^4 + 2q^5 - 2q^6 - 2q^7 + q^8 + \cdots.
\end{align*}
On $\Gamma_H(40)$, $x$ and $y$ are modular functions of degrees $4$ and $6$.

\begin{theorem}\label{thm:g8-Gamma-H-40-3-model}
The functions $x$ and $y$ satisfy
\begin{align*}
  &8x^6y^2(8y^2-5) - 2x^5(8y^2-5)(12y^2-1) + x^4(224y^4-168y^2+5) - 16x^3y^2(8y^2-7)\\
  &\quad + 4x^2y^2(9y^2-11) - 2xy^2(2y^2-5) - y^2 = 0 .
\end{align*}
\end{theorem}

\begin{proof}
The 15 monomials $x^iy^j$ are modular functions on $\Gamma_1(40)$. By Table~\ref{tab:g8-Gamma-H-40-3-model}, a nonzero $P(x,y)$ has order at most $144$ at $\infty$.
\end{proof}

\FloatBarrier

\subsubsection{\texorpdfstring{$\Gamma_H(41)$, $H=\pm\langle 3\rangle$, $|H|=8$, genus $11$}{Gamma_H(41), H = +-<3>, genus 11}}\label{sub:g8-Gamma-H-41-3}

Let
\begin{align*}
  x(\tau) &= \frac{\qp{q^4,q^{37}}{q^{41}}\,\qp{q^5,q^{36}}{q^{41}}\,\qp{q^{12},q^{29}}{q^{41}}\,\qp{q^{15},q^{26}}{q^{41}}}{\qp{q^2,q^{39}}{q^{41}}\,\qp{q^6,q^{35}}{q^{41}}\,\qp{q^{13},q^{28}}{q^{41}}\,\qp{q^{18},q^{23}}{q^{41}}}\\
  &= 1 + q^2 - q^5 + q^6 - q^7 + q^8 + \cdots,\\
  y(\tau) &= q^{-8}\,\frac{\qp{q^7,q^{34}}{q^{41}}\,\qp{q^{16},q^{25}}{q^{41}}\,\qp{q^{19},q^{22}}{q^{41}}\,\qp{q^{20},q^{21}}{q^{41}}}{\qp{q,q^{40}}{q^{41}}\,\qp{q^3,q^{38}}{q^{41}}\,\qp{q^9,q^{32}}{q^{41}}\,\qp{q^{14},q^{27}}{q^{41}}}\\
  &= q^{-8} + q^{-7} + q^{-6} + 2q^{-5} + 2q^{-4} + 2q^{-3} + 3q^{-2} + 2q^{-1} + 2 + \cdots.
\end{align*}
On $\Gamma_H(41)$, $x$ and $y$ are modular functions of degrees $8$ and $8$.

\begin{theorem}\label{thm:g8-Gamma-H-41-3-model}
The functions $x$ and $y$ satisfy
\begin{align*}
  &x^8y^6(y+1)^2 - x^7y^5(y+1)(8y^2+11y+5) + x^6y^3(28y^5+72y^4+75y^3+39y^2+8y-1)\\
  &\quad - x^5y^2(56y^6+147y^5+171y^4+108y^3+32y^2-3) + x^4y(70y^7+178y^6+216y^5+147y^4\\
  &\quad +48y^3-3y^2-7y-3) + x^3(-56y^8-129y^7-143y^6-77y^5-9y^4+10y^3+12y^2+4y+1)\\
  &\quad + x^2y^3(28y^5+52y^4+36y^3-y-3) - xy^6(8y^2+9y-3) + y^8 = 0 .
\end{align*}
\end{theorem}

\begin{proof}
The 45 monomials $x^iy^j$ are modular functions on $\Gamma_1(41)$. By Table~\ref{tab:g8-Gamma-H-41-3-model}, a nonzero $P(x,y)$ has order at most $244$ at $\infty$.
\end{proof}

\FloatBarrier

\subsubsection{\texorpdfstring{$\Gamma_H(41)$, $H=\pm\langle 4\rangle$, $|H|=10$, genus $11$}{Gamma_H(41), H = +-<4>, genus 11}}\label{sub:g8-Gamma-H-41-4}

Let
\begin{align*}
  x(\tau) &= q^{-1}\,\frac{\langle 1\rangle_{41}\,\langle 4\rangle_{41}\,\langle 10\rangle_{41}\,\langle 16\rangle_{41}\,\langle 18\rangle_{41}}{\langle 2\rangle_{41}\,\langle 5\rangle_{41}\,\langle 8\rangle_{41}\,\langle 9\rangle_{41}\,\langle 20\rangle_{41}} = q^{-1} - 1 + q - q^2 + q^4 - q^5 + q^6 + \cdots,\\
  y(\tau) &= q^{-5}\,\frac{\langle 6\rangle_{41}\,\langle 14\rangle_{41}\,\langle 15\rangle_{41}\,\langle 17\rangle_{41}\,\langle 19\rangle_{41}}{\langle 3\rangle_{41}\,\langle 7\rangle_{41}\,\langle 11\rangle_{41}\,\langle 12\rangle_{41}\,\langle 13\rangle_{41}} = q^{-5} + q^{-2} + q^2 + \cdots.
\end{align*}
On $\Gamma_H(41)$, $x$ and $y$ are modular functions of degrees $6$ and $6$.

\begin{theorem}\label{thm:g8-Gamma-H-41-4-model}
The functions $x$ and $y$ satisfy
\begin{align*}
  &x^6y^5 + x^5(5y^5+7y^4-y^3+5y^2-5y+1) + x^4y(5y^4+18y^3+6y^2+18y-7) + x^3y(y^4-6y^3\\
  &\quad +6y+1) + x^2y(7y^4+18y^3-6y^2+18y-5) - xy(y^5+5y^4+5y^3+y^2+7y-5) - y = 0 .
\end{align*}
\end{theorem}

\begin{proof}
The 28 monomials $x^iy^j$ are modular functions on $\Gamma_1(41)$. By Table~\ref{tab:g8-Gamma-H-41-4-model}, a nonzero $P(x,y)$ has order at most $229$ at $\infty$.
\end{proof}

\FloatBarrier

\subsubsection{\texorpdfstring{$\Gamma_H(41)$, $H=\pm\langle 2\rangle$, $|H|=20$, genus $5$}{Gamma_H(41), H = +-<2>, genus 5}}\label{sub:g8-Gamma-H-41-2}

Let
\begin{align*}
  x(\tau) &= q^{-8}\,\langle 1\rangle_{41}^{-1}\,\langle 2\rangle_{41}^{-1}\,\langle 3\rangle_{41}\,\langle 4\rangle_{41}^{-1}\,\langle 5\rangle_{41}^{-1}\,\langle 6\rangle_{41}\,\langle 7\rangle_{41}\,\langle 8\rangle_{41}^{-1}\,\langle 9\rangle_{41}^{-1}\,\langle 10\rangle_{41}^{-1}\,\langle 11\rangle_{41}\,\langle 12\rangle_{41}\,\langle 13\rangle_{41}\,\langle 14\rangle_{41}\\
  &\qquad \langle 15\rangle_{41}\,\langle 16\rangle_{41}^{-1}\,\langle 17\rangle_{41}\,\langle 18\rangle_{41}^{-1}\,\langle 19\rangle_{41}\,\langle 20\rangle_{41}^{-1}\\
  &= q^{-8} + q^{-7} + 2q^{-6} + q^{-5} + 3q^{-4} + 3q^{-3} + 4q^{-2} + 2q^{-1} + 4 + \cdots,\\
  y(\tau) &= q^{-5}\,\frac{\qp{q}{q}^3}{\qp{q^{41}}{q^{41}}^3} = q^{-5} - 3q^{-4} + 5q^{-2} - 7q + \cdots.
\end{align*}
On $\Gamma_H(41)$, $x$ and $y$ are modular functions of degrees $8$ and $10$.

\begin{theorem}\label{thm:g8-Gamma-H-41-2-model}
The functions $x$ and $y$ satisfy
\begin{align*}
  &x^{10} - 40x^9(7y+8) + x^8(-29y^3+13620y^2-148329y+40955) - 4x^7(454y^4-5958y^3\\
  &\quad +220384y^2+318697y+655040) + x^6(58y^6-1777y^5-2169y^4-77656y^3-3748542y^2\\
  &\quad +73516505y+83763210) + x^5(-y^8-5y^6+49863y^4-9728957y^2-1068500864)\\
  &\quad + x^4(-58y^6-1777y^5+2169y^4-77656y^3+3748542y^2+73516505y-83763210)\\
  &\quad - 4x^3(454y^4+5958y^3+220384y^2-318697y+655040) + x^2(-29y^3-13620y^2-148329y\\
  &\quad -40955) + 40x(7y-8) - 1 = 0 .
\end{align*}
\end{theorem}

\begin{proof}
The 43 monomials $x^iy^j$ are modular functions on $\Gamma_1(41)$. By Table~\ref{tab:g8-Gamma-H-41-2-model}, a nonzero $P(x,y)$ has order at most $720$ at $\infty$.
\end{proof}

\FloatBarrier

\subsubsection{\texorpdfstring{$\Gamma_H(44)$, $H=\pm\langle 5\rangle$, $|H|=10$, genus $8$}{Gamma_H(44), H = +-<5>, genus 8}}\label{sub:g8-Gamma-H-44-5}

Let
\begin{align*}
  x(\tau) &= \frac{\qp{q^2}{q^2}^5\,\qp{q^{11}}{q^{11}}^2\,\qp{q^{44}}{q^{44}}^2}{\qp{q}{q}^2\,\qp{q^4}{q^4}^2\,\qp{q^{22}}{q^{22}}^5} = 1 + 2q + 2q^4 + \cdots,\\
  y(\tau) &= q^{-7}\,\frac{\langle 3\rangle_{44}\,\langle 13\rangle_{44}\,\langle 15\rangle_{44}\,\langle 17\rangle_{44}\,\langle 21\rangle_{44}}{\langle 1\rangle_{44}\,\langle 5\rangle_{44}\,\langle 7\rangle_{44}\,\langle 9\rangle_{44}\,\langle 19\rangle_{44}} = q^{-7} + q^{-6} + q^{-5} + q^{-2} + q^{-1} + 2 + q + \cdots.
\end{align*}
On $\Gamma_H(44)$, $x$ and $y$ are modular functions of degrees $5$ and $7$.

\begin{theorem}\label{thm:g8-Gamma-H-44-5-model}
The functions $x$ and $y$ satisfy
\begin{align*}
  &x^7(y-1)^5 - x^6(y+1)(7y^4-40y^3+82y^2-40y+7) + 3x^5(y-1)(7y^4-32y^3+2y^2-32y+7)\\
  &\quad - 7x^4(y+1)(5y^4-36y^3+78y^2-36y+5) + 5x^3(y-1)(7y^4-52y^3+58y^2-52y+7)\\
  &\quad - x^2(y+1)(21y^4-352y^3+1542y^2-352y+21) + x(y-1)(7y^4-280y^3+1362y^2-280y\\
  &\quad +7) - (y+1)^5 = 0 .
\end{align*}
\end{theorem}

\begin{proof}
The 48 monomials $x^iy^j$ are modular functions on $\Gamma_1(44)$. By Table~\ref{tab:g8-Gamma-H-44-5-model}, a nonzero $P(x,y)$ has order at most $315$ at $\infty$.
\end{proof}

\FloatBarrier

\subsubsection{\texorpdfstring{$\Gamma_H(48)$, $H=\pm\langle 7\rangle$, $|H|=4$, genus $19$}{Gamma_H(48), H = +-<7>, genus 19}}\label{sub:g8-Gamma-H-48-7}

Let
\begin{align*}
  x(\tau) &= \frac{\qp{q^2}{q^2}\,\qp{q^3}{q^3}\,\qp{q^{16}}{q^{16}}\,\qp{q^{24}}{q^{24}}^2}{\qp{q}{q}\,\qp{q^6}{q^6}^2\,\qp{q^8}{q^8}\,\qp{q^{48}}{q^{48}}}\\
  &= 1 + q + q^2 + q^3 + q^4 + 2q^5 + 3q^6 + 4q^7 + 5q^8 + \cdots,\\
  y(\tau) &= q^{-8}\,\frac{\qp{q^{17},q^{31}}{q^{48}}\,\qp{q^{23},q^{25}}{q^{48}}}{\qp{q,q^{47}}{q^{48}}\,\qp{q^7,q^{41}}{q^{48}}}\\
  &= q^{-8} + q^{-7} + q^{-6} + q^{-5} + q^{-4} + q^{-3} + q^{-2} + 2q^{-1} + 2 + \cdots.
\end{align*}
On $\Gamma_H(48)$, $x$ and $y$ are modular functions of degrees $8$ and $11$.

\begin{theorem}\label{thm:g8-Gamma-H-48-7-model}
The functions $x$ and $y$ satisfy
\begin{align*}
  &x^{11}(y-1)^4(y^4-28y^3-90y^2-28y+1) - x^{10}(y-1)^2(11y^6-226y^5-395y^4+68y^3-395y^2\\
  &\quad -226y+11) + x^9(55y^8-876y^7-300y^6+1100y^5-1110y^4+1100y^3-300y^2-876y+55)\\
  &\quad + x^8(-165y^8+1840y^7+1684y^6-496y^5+1186y^4-496y^3+1684y^2+1840y-165)\\
  &\quad + 2x^7(165y^8-1259y^7-1844y^6-925y^5-1346y^4-925y^3-1844y^2-1259y+165)\\
  &\quad - 2x^6(231y^8-1155y^7-2372y^6-2245y^5-2598y^4-2245y^3-2372y^2-1155y+231)\\
  &\quad + 2x^5(231y^8-697y^7-1974y^6-2559y^5-3034y^4-2559y^3-1974y^2-697y+231) - x^4(y\\
  &\quad +1)^2(330y^6-1157y^5-178y^4-2022y^3-178y^2-1157y+330) + 11x^3(y+1)^2(y^2+y\\
  &\quad +1)(15y^4-50y^3+22y^2-50y+15) - x^2(y+1)^2(y^2+y+1)(55y^4-132y^3+34y^2-132y\\
  &\quad +55) + x(y+1)^2(y^2+y+1)(11y^4-18y^3+2y^2-18y+11) - (y-1)^2(y+1)^2(y^2+y\\
  &\quad +1)^2 = 0 .
\end{align*}
\end{theorem}

\begin{proof}
The 108 monomials $x^iy^j$ are modular functions on $\Gamma_1(48)$. By Table~\ref{tab:g8-Gamma-H-48-7-model}, a nonzero $P(x,y)$ has order at most $288$ at $\infty$.
\end{proof}

\FloatBarrier

Gonalities of $X_0(N)$, $X_1(N)$ and some intermediate curves are known (Abramovich~\cite{Abramovich}, Najman and Orli\'c~\cite{NajmanOrlic}, Derickx and van Hoeij~\cite{DerickxvanHoeij}); the least degree of an eta quotient only bounds the gonality from above.

\FloatBarrier

\subsection{Least degrees of eta quotients on non-primitive groups}\label{sub:g8np}

Table~\ref{tab:g8np-least} lists the 79 non-primitive intermediate groups $\Gamma_H(N)$, $N\le 100$, of genus at least $8$ with Abramovich bound at most $4$; each is $\Gamma_{H'}(M)\cap\Gamma_0(N)$ for the least proper divisor $M$ of $N$ given in the table, with the least degree of a nonconstant generalized eta quotient on each, with no restriction on its poles. These degrees are results of a computer search: the divisors of eta quotients form a lattice, a divisor of degree $d$ has $\ell^2$ norm at most $d\sqrt2$, and all candidates of degree $d$ were found by enumerating short vectors after LLL, upward from the Abramovich bound. That search was not rerun here; the witnesses of the least degree were rechecked (their modularity and degree on $\Gamma_H(N)$).

{\small\setlength{\tabcolsep}{4pt}
\begin{longtable}{@{}lrrrrrrrrr@{}}
\caption{Least degrees of eta quotients on the non-primitive groups (79 groups). The Abramovich bound is $\lceil 7[\mathrm{PSL}_2(\mathbb Z):\Gamma_H(N)]/800\rceil$; the least degree is the degree of a witness eta quotient, recomputed here. For these non-primitive groups, $\Gamma_H(N)=\Gamma_{H'}(M)\cap\Gamma_0(N)$. $^*$No eta quotient of degree at most this exists (computer search, stopped; not rerun).}\label{tab:g8np-least}\\
\toprule
\endfirsthead
\multicolumn{10}{@{}l}{\emph{Table~\ref{tab:g8np-least}, continued}} \\
\toprule
\endhead
\multicolumn{10}{r@{}}{\emph{continued on the next page}} \\
\endfoot
\bottomrule
\endlastfoot
$N$ & $33$ & $34$ & $38$ & $39$ & $39$ & $40$ & $42$ & $42$ & $44$ \\
\midrule
$H$ & $\pm\langle 10\rangle$ & $\pm\langle 13\rangle$ & $\pm\langle 7\rangle$ & $\pm\langle 14\rangle$ & $\pm\langle 5\rangle$ & $\pm\langle 19\rangle$ & $\pm\langle 13\rangle$ & $\pm\langle 5\rangle$ & $\pm\langle 21\rangle$ \\
$|H|$ & $4$ & $4$ & $6$ & $4$ & $8$ & $4$ & $4$ & $6$ & $4$ \\
genus & $11$ & $9$ & $10$ & $17$ & $9$ & $9$ & $13$ & $9$ & $16$ \\
Abramovich bound & $3$ & $2$ & $2$ & $3$ & $2$ & $3$ & $3$ & $2$ & $4$ \\
least degree & $6$ & $6$ & $6$ & $8$ & $4$ & $6$ & $6$ & $6$ & $8$ \\
$M$ & $11$ & $17$ & $19$ & $13$ & $13$ & $20$ & $7$ & $21$ & $11$ \\
$H'$ & $\{\pm1\}$ & $\pm\langle 4\rangle$ & $\pm\langle 7\rangle$ & $\{\pm1\}$ & $\pm\langle 5\rangle$ & $\{\pm1\}$ & $\{\pm1\}$ & $\pm\langle 4\rangle$ & $\{\pm1\}$ \\
\midrule
$N$ & $45$ & $45$ & $48$ & $48$ & $50$ & $51$ & $51$ & $52$ & $52$ \\
\midrule
$H$ & $\pm\langle 14\rangle$ & $\pm\langle 8\rangle$ & $\pm\langle 17\rangle$ & $\pm\langle 23\rangle$ & $\pm\langle 7\rangle$ & $\pm\langle 4\rangle$ & $\pm\langle 2\rangle$ & $\pm\langle 5\rangle$ & $\pm\langle 3\rangle$ \\
$|H|$ & $6$ & $8$ & $4$ & $4$ & $4$ & $8$ & $16$ & $8$ & $12$ \\
genus & $9$ & $11$ & $19$ & $13$ & $22$ & $17$ & $9$ & $13$ & $9$ \\
Abramovich bound & $3$ & $2$ & $4$ & $4$ & $4$ & $3$ & $2$ & $3$ & $2$ \\
least degree & $6$ & $6$ & $8$ & $> 7$$^*$ & $10$ & $8$ & $8$ & $6$ & $6$ \\
$M$ & $15$ & $9$ & $16$ & $24$ & $25$ & $17$ & $17$ & $13$ & $13$ \\
$H'$ & $\{\pm1\}$ & $\{\pm1\}$ & $\{\pm1\}$ & $\{\pm1\}$ & $\pm\langle 7\rangle$ & $\pm\langle 4\rangle$ & $\pm\langle 2\rangle$ & $\pm\langle 5\rangle$ & $\pm\langle 3\rangle$ \\
\midrule
$N$ & $54$ & $55$ & $55$ & $56$ & $56$ & $56$ & $57$ & $58$ & $60$ \\
\midrule
$H$ & $\pm\langle 17\rangle$ & $\pm\langle 12\rangle$ & $\pm\langle 4\rangle$ & $\pm\langle 13,15\rangle$ & $\pm\langle 3\rangle$ & $\pm\langle 17\rangle$ & $\pm\langle 11\rangle$ & $\pm\langle 5\rangle$ & $\pm\langle 13\rangle$ \\
$|H|$ & $6$ & $8$ & $20$ & $8$ & $12$ & $12$ & $12$ & $14$ & $8$ \\
genus & $10$ & $21$ & $9$ & $13$ & $9$ & $11$ & $13$ & $12$ & $15$ \\
Abramovich bound & $3$ & $4$ & $2$ & $3$ & $2$ & $2$ & $3$ & $2$ & $3$ \\
least degree & $6$ & $10$ & $4$ & $6$ & $6$ & $6$ & $8$ & $9$ & $6$ \\
$M$ & $9$ & $11$ & $5$ & $7$ & $28$ & $8$ & $19$ & $29$ & $12$ \\
$H'$ & $\{\pm1\}$ & $\{\pm1\}$ & $\{\pm1\}$ & $\{\pm1\}$ & $\pm\langle 3\rangle$ & $\{\pm1\}$ & $\pm\langle 7\rangle$ & $\pm\langle 4\rangle$ & $\{\pm1\}$ \\
\midrule
$N$ & $60$ & $62$ & $63$ & $63$ & $63$ & $64$ & $65$ & $65$ & $65$ \\
\midrule
$H$ & $\pm\langle 11,19\rangle$ & $\pm\langle 15\rangle$ & $\pm\langle 10\rangle$ & $\pm\langle 13\rangle$ & $\pm\langle 4,5\rangle$ & $\pm\langle 15\rangle$ & $\pm\langle 8,12\rangle$ & $\pm\langle 3\rangle$ & $\pm\langle 6\rangle$ \\
$|H|$ & $8$ & $10$ & $12$ & $12$ & $18$ & $8$ & $16$ & $24$ & $24$ \\
genus & $13$ & $19$ & $17$ & $13$ & $9$ & $13$ & $13$ & $11$ & $11$ \\
Abramovich bound & $3$ & $3$ & $3$ & $3$ & $2$ & $4$ & $3$ & $2$ & $2$ \\
least degree & $> 7$$^*$ & $12$ & $8$ & $6$ & $6$ & $8$ & $6$ & $6$ & $7$ \\
$M$ & $5$ & $31$ & $9$ & $7$ & $21$ & $16$ & $13$ & $13$ & $5$ \\
$H'$ & $\{\pm1\}$ & $\pm\langle 2\rangle$ & $\{\pm1\}$ & $\{\pm1\}$ & $\pm\langle 4\rangle$ & $\{\pm1\}$ & $\pm\langle 5\rangle$ & $\pm\langle 3\rangle$ & $\{\pm1\}$ \\
\midrule
$N$ & $66$ & $68$ & $68$ & $70$ & $70$ & $72$ & $72$ & $72$ & $72$ \\
\midrule
$H$ & $\pm\langle 17\rangle$ & $\pm\langle 13\rangle$ & $\pm\langle 9\rangle$ & $\pm\langle 13\rangle$ & $\pm\langle 9\rangle$ & $\pm\langle 17,19\rangle$ & $\pm\langle 11\rangle$ & $\pm\langle 5\rangle$ & $\pm\langle 7\rangle$ \\
$|H|$ & $10$ & $8$ & $16$ & $8$ & $12$ & $8$ & $12$ & $12$ & $12$ \\
genus & $17$ & $25$ & $13$ & $25$ & $17$ & $21$ & $9$ & $13$ & $13$ \\
Abramovich bound & $3$ & $4$ & $2$ & $4$ & $3$ & $4$ & $3$ & $3$ & $3$ \\
least degree & $8$ & $12$ & $6$ & $12$ & $8$ & $8$ & $6$ & $8$ & $6$ \\
$M$ & $33$ & $17$ & $17$ & $7$ & $5$ & $9$ & $12$ & $24$ & $8$ \\
$H'$ & $\pm\langle 2\rangle$ & $\pm\langle 4\rangle$ & $\pm\langle 2\rangle$ & $\{\pm1\}$ & $\{\pm1\}$ & $\{\pm1\}$ & $\{\pm1\}$ & $\pm\langle 5\rangle$ & $\{\pm1\}$ \\
\midrule
$N$ & $74$ & $74$ & $75$ & $76$ & $77$ & $78$ & $80$ & $80$ & $80$ \\
\midrule
$H$ & $\pm\langle 23\rangle$ & $\pm\langle 3\rangle$ & $\pm\langle 4\rangle$ & $\pm\langle 7\rangle$ & $\pm\langle 8\rangle$ & $\pm\langle 29\rangle$ & $\pm\langle 3,13\rangle$ & $\pm\langle 7,9\rangle$ & $\pm\langle 9,11\rangle$ \\
$|H|$ & $12$ & $18$ & $20$ & $12$ & $20$ & $12$ & $16$ & $16$ & $16$ \\
genus & $22$ & $16$ & $9$ & $22$ & $19$ & $21$ & $15$ & $15$ & $13$ \\
Abramovich bound & $3$ & $2$ & $3$ & $4$ & $3$ & $3$ & $3$ & $3$ & $3$ \\
least degree & $15$ & $12$ & $4$ & $12$ & $10$ & $8$ & $8$ & $6$ & $6$ \\
$M$ & $37$ & $37$ & $5$ & $19$ & $7$ & $13$ & $40$ & $8$ & $5$ \\
$H'$ & $\pm\langle 8\rangle$ & $\pm\langle 3\rangle$ & $\{\pm1\}$ & $\pm\langle 7\rangle$ & $\{\pm1\}$ & $\pm\langle 3\rangle$ & $\pm\langle 3\rangle$ & $\{\pm1\}$ & $\{\pm1\}$ \\
\midrule
$N$ & $81$ & $82$ & $84$ & $84$ & $84$ & $85$ & $85$ & $85$ & $86$ \\
\midrule
$H$ & $\pm\langle 8\rangle$ & $\pm\langle 5\rangle$ & $\pm\langle 11\rangle$ & $\pm\langle 19\rangle$ & $\pm\langle 5\rangle$ & $\pm\langle 4,13\rangle$ & $\pm\langle 2,9\rangle$ & $\pm\langle 6\rangle$ & $\pm\langle 11\rangle$ \\
$|H|$ & $18$ & $20$ & $12$ & $12$ & $12$ & $16$ & $32$ & $32$ & $14$ \\
genus & $10$ & $17$ & $23$ & $23$ & $21$ & $25$ & $13$ & $15$ & $28$ \\
Abramovich bound & $3$ & $3$ & $4$ & $4$ & $4$ & $4$ & $2$ & $2$ & $4$ \\
least degree & $6$ & $10$ & $8$ & $12$ & $12$ & $12$ & $12$ & $10$ & $19$ \\
$M$ & $9$ & $41$ & $12$ & $28$ & $21$ & $17$ & $17$ & $5$ & $43$ \\
$H'$ & $\{\pm1\}$ & $\pm\langle 2\rangle$ & $\{\pm1\}$ & $\pm\langle 3\rangle$ & $\pm\langle 4\rangle$ & $\pm\langle 4\rangle$ & $\pm\langle 2\rangle$ & $\{\pm1\}$ & $\pm\langle 2\rangle$ \\
\midrule
$N$ & $87$ & $88$ & $88$ & $90$ & $91$ & $91$ & $91$ & $93$ & $95$ \\
\midrule
$H$ & $\pm\langle 4\rangle$ & $\pm\langle 5\rangle$ & $\pm\langle 15\rangle$ & $\pm\langle 11\rangle$ & $\pm\langle 5\rangle$ & $\pm\langle 6\rangle$ & $\pm\langle 3,4\rangle$ & $\pm\langle 2\rangle$ & $\pm\langle 7\rangle$ \\
$|H|$ & $28$ & $20$ & $20$ & $12$ & $24$ & $24$ & $36$ & $20$ & $24$ \\
genus & $17$ & $17$ & $19$ & $21$ & $23$ & $23$ & $13$ & $27$ & $25$ \\
Abramovich bound & $3$ & $3$ & $3$ & $4$ & $3$ & $3$ & $2$ & $4$ & $4$ \\
least degree & $12$ & $8$ & $8$ & $> 10$$^*$ & $8$ & $12$ & $8$ & $24$ & $12$ \\
$M$ & $29$ & $44$ & $8$ & $5$ & $13$ & $7$ & $13$ & $31$ & $19$ \\
$H'$ & $\pm\langle 4\rangle$ & $\pm\langle 5\rangle$ & $\{\pm1\}$ & $\{\pm1\}$ & $\pm\langle 5\rangle$ & $\{\pm1\}$ & $\pm\langle 3\rangle$ & $\pm\langle 2\rangle$ & $\pm\langle 7\rangle$ \\
\midrule
$N$ & $95$ & $96$ & $96$ & $96$ & $99$ & $99$ & $100$ &  &  \\
\midrule
$H$ & $\pm\langle 4\rangle$ & $\pm\langle 11\rangle$ & $\pm\langle 5\rangle$ & $\pm\langle 7,17\rangle$ & $\pm\langle 19\rangle$ & $\pm\langle 2\rangle$ & $\pm\langle 9\rangle$ &  &  \\
$|H|$ & $36$ & $16$ & $16$ & $16$ & $20$ & $30$ & $20$ &  &  \\
genus & $17$ & $17$ & $17$ & $17$ & $29$ & $17$ & $13$ &  &  \\
Abramovich bound & $3$ & $4$ & $4$ & $4$ & $4$ & $3$ & $4$ &  &  \\
least degree & $8$ & $8$ & $8$ & $8$ & $12$ & $12$ & $6$ &  &  \\
$M$ & $5$ & $12$ & $24$ & $8$ & $9$ & $33$ & $5$ &  &  \\
$H'$ & $\{\pm1\}$ & $\{\pm1\}$ & $\pm\langle 5\rangle$ & $\{\pm1\}$ & $\{\pm1\}$ & $\pm\langle 2\rangle$ & $\{\pm1\}$ &  &  \\
\end{longtable}
}

For the groups of least degree at most $8$ there follow 12 models, with $x$ of least degree and $y$ an eta quotient such that $x$ and $y$ generate the function field; these are the identities proved on $\Gamma_1(L)$ with $L\le 50$. The other 53, including every modular equation of these groups, are in the separate document.

\subsubsection{\texorpdfstring{$\Gamma_H(33)$, $H=\pm\langle 10\rangle$, $|H|=4$, genus $11$, $\Gamma_H(33)=\Gamma_{H'}(11)\cap\Gamma_0(33)$ with $H'=\{\pm1\}$}{Gamma_H(33), H = +-<10>, genus 11, = Gamma_H'(11) cap Gamma0(33)}}\label{sub:g8np-Gamma-H-33-10}

Let
\begin{align*}
  x(\tau) &= q^{-2}\,\frac{\qp{q^3,q^{30}}{q^{33}}\,\qp{q^8,q^{25}}{q^{33}}\,\qp{q^{14},q^{19}}{q^{33}}}{\qp{q,q^{32}}{q^{33}}\,\qp{q^6,q^{27}}{q^{33}}\,\qp{q^{10},q^{23}}{q^{33}}} = q^{-2} + q^{-1} + 1 + q^4 + q^5 + \cdots,\\
  y(\tau) &= \frac{\qp{q,q^{32}}{q^{33}}\,\qp{q^{10},q^{23}}{q^{33}}\,\qp{q^{12},q^{21}}{q^{33}}}{\qp{q^4,q^{29}}{q^{33}}\,\qp{q^7,q^{26}}{q^{33}}\,\qp{q^9,q^{24}}{q^{33}}} = 1 - q + q^4 - q^5 + q^7 + \cdots.
\end{align*}
On $\Gamma_H(33)$, $x$ and $y$ are modular functions of degrees $6$ and $6$.

\begin{theorem}\label{thm:g8np-Gamma-H-33-10-model}
The functions $x$ and $y$ satisfy
\begin{align*}
  &x^6y^3(y-1)^3 - x^5y(y-1)(3y^4-8y^3+6y^2+y-1) + x^4y(y-1)^3(3y^2-5y-5) + x^3(-y^6\\
  &\quad +7y^5-8y^4-9y^3+20y^2-7y-1) - x^2(y-1)^2(y^3+2y^2-7y-3) - x(y-1)^2(2y+3) + (y\\
  &\quad -1)^2 = 0 .
\end{align*}
\end{theorem}

\begin{proof}
The 35 monomials $x^iy^j$ are modular functions on $\Gamma_1(33)$. By Table~\ref{tab:g8np-Gamma-H-33-10-model}, a nonzero $P(x,y)$ has order at most $98$ at $\infty$.
\end{proof}

\FloatBarrier

\subsubsection{\texorpdfstring{$\Gamma_H(34)$, $H=\pm\langle 13\rangle$, $|H|=4$, genus $9$, $\Gamma_H(34)=\Gamma_{H'}(17)\cap\Gamma_0(34)$ with $H'=\{\pm1,\allowbreak \pm4\}$}{Gamma_H(34), H = +-<13>, genus 9, = Gamma_H'(17) cap Gamma0(34)}}\label{sub:g8np-Gamma-H-34-13}

Let
\begin{align*}
  x(\tau) &= q^{-1}\,\frac{\qp{q,q^{33}}{q^{34}}\,\qp{q^{13},q^{21}}{q^{34}}}{\qp{q^3,q^{31}}{q^{34}}\,\qp{q^5,q^{29}}{q^{34}}} = q^{-1} - 1 + q^2 - q^3 + q^4 - q^6 + q^7 + \cdots,\\
  y(\tau) &= q^{-1}\,\frac{\qp{q^9,q^{25}}{q^{34}}\,\qp{q^{15},q^{19}}{q^{34}}}{\qp{q^7,q^{27}}{q^{34}}\,\qp{q^{11},q^{23}}{q^{34}}} = q^{-1} + q^6 + \cdots.
\end{align*}
On $\Gamma_H(34)$, $x$ and $y$ are modular functions of degrees $6$ and $6$.

\begin{theorem}\label{thm:g8np-Gamma-H-34-13-model}
The functions $x$ and $y$ satisfy
\begin{align*}
  &x^6y^2(y+1)^2 - 2x^5y^2(y+1)(y^2-2) + x^4y(y^2+y-1)(y^3-3y^2-7y-2) + 2x^3y^2(y^4+2y^3\\
  &\quad -3y^2-8y-2) + x^2(y^6+4y^5+5y^4-4y^3-y^2+1) + 2xy(y-1)(y^2+y+1) + y^2 = 0 .
\end{align*}
\end{theorem}

\begin{proof}
The 27 monomials $x^iy^j$ are modular functions on $\Gamma_1(34)$. By Table~\ref{tab:g8np-Gamma-H-34-13-model}, a nonzero $P(x,y)$ has order at most $86$ at $\infty$.
\end{proof}

\FloatBarrier

\subsubsection{\texorpdfstring{$\Gamma_H(38)$, $H=\pm\langle 7\rangle$, $|H|=6$, genus $10$, $\Gamma_H(38)=\Gamma_{H'}(19)\cap\Gamma_0(38)$ with $H'=\{\pm1,\allowbreak \pm7,\allowbreak \pm8\}$}{Gamma_H(38), H = +-<7>, genus 10, = Gamma_H'(19) cap Gamma0(38)}}\label{sub:g8np-Gamma-H-38-7}

Let
\begin{align*}
  x(\tau) &= q^{-1}\,\frac{\langle 1\rangle_{38}\,\langle 7\rangle_{38}\,\langle 8\rangle_{38}\,\langle 11\rangle_{38}\,\langle 12\rangle_{38}\,\langle 18\rangle_{38}}{\langle 2\rangle_{38}\,\langle 3\rangle_{38}\,\langle 5\rangle_{38}\,\langle 14\rangle_{38}\,\langle 16\rangle_{38}\,\langle 17\rangle_{38}} = q^{-1} - 1 + q + q^4 - q^6 + q^7 + \cdots,\\
  y(\tau) &= q^{-2}\,\frac{\qp{q^2,q^{36}}{q^{38}}\,\qp{q^{14},q^{24}}{q^{38}}\,\qp{q^{16},q^{22}}{q^{38}}}{\qp{q^4,q^{34}}{q^{38}}\,\qp{q^6,q^{32}}{q^{38}}\,\qp{q^{10},q^{28}}{q^{38}}} = q^{-2} - 1 + q^2 + \cdots.
\end{align*}
On $\Gamma_H(38)$, $x$ and $y$ are modular functions of degrees $6$ and $6$.

\begin{theorem}\label{thm:g8np-Gamma-H-38-7-model}
The functions $x$ and $y$ satisfy
\begin{align*}
  &x^6y^2 + x^5y(y^3+2y^2+4y-2) + x^4(4y^4+6y^3-2y^2-4y+1) + 2x^3y(y+2)(y^2-3y+1)\\
  &\quad - x^2y(3y^3+10y^2-8y+2) - xy^2(y^4+4y^3+2y^2+4) + y^2 = 0 .
\end{align*}
\end{theorem}

\begin{proof}
The 23 monomials $x^iy^j$ are modular functions on $\Gamma_1(38)$. By Table~\ref{tab:g8np-Gamma-H-38-7-model}, a nonzero $P(x,y)$ has order at most $113$ at $\infty$.
\end{proof}

\FloatBarrier

\subsubsection{\texorpdfstring{$\Gamma_H(39)$, $H=\pm\langle 14\rangle$, $|H|=4$, genus $17$, $\Gamma_H(39)=\Gamma_{H'}(13)\cap\Gamma_0(39)$ with $H'=\{\pm1\}$}{Gamma_H(39), H = +-<14>, genus 17, = Gamma_H'(13) cap Gamma0(39)}}\label{sub:g8np-Gamma-H-39-14}

Let
\begin{align*}
  x(\tau) &= q^{-3}\,\frac{\qp{q^{10},q^{29}}{q^{39}}\,\qp{q^{16},q^{23}}{q^{39}}\,\qp{q^{18},q^{21}}{q^{39}}}{\qp{q^6,q^{33}}{q^{39}}\,\qp{q^7,q^{32}}{q^{39}}\,\qp{q^{19},q^{20}}{q^{39}}} = q^{-3} + q^3 + q^4 + \cdots,\\
  y(\tau) &= q^{-3}\,\frac{\qp{q^{12},q^{27}}{q^{39}}\,\qp{q^{18},q^{21}}{q^{39}}}{\qp{q^3,q^{36}}{q^{39}}\,\qp{q^{15},q^{24}}{q^{39}}} = q^{-3} + 1 + q^3 + \cdots.
\end{align*}
On $\Gamma_H(39)$, $x$ and $y$ are modular functions of degrees $8$ and $8$.

\begin{theorem}\label{thm:g8np-Gamma-H-39-14-model}
The functions $x$ and $y$ satisfy
\begin{align*}
  &x^8y^3(y-1) - x^7(y-1)(4y^4-3y^3+3y^2-1) + x^6y(y-1)(6y^4-8y^3+15y^2-6y-4)\\
  &\quad - x^5y^2(4y^5-10y^4+27y^3-37y^2+12y+3) + x^4y(y^7-y^6+9y^5-16y^4-y^3+7y^2-3y\\
  &\quad +1) - x^3y^2(y^6-y^5+6y^4-23y^3+22y^2-12y+4) + x^2y^3(3y^4-13y^3+15y^2-9y+3)\\
  &\quad + xy^3(y-1)(y^3+y^2-2y+1) - y^4(y-1)^3 = 0 .
\end{align*}
\end{theorem}

\begin{proof}
The 48 monomials $x^iy^j$ are modular functions on $\Gamma_1(39)$. By Table~\ref{tab:g8np-Gamma-H-39-14-model}, a nonzero $P(x,y)$ has order at most $132$ at $\infty$.
\end{proof}

\FloatBarrier

\subsubsection{\texorpdfstring{$\Gamma_H(39)$, $H=\pm\langle 5\rangle$, $|H|=8$, genus $9$, $\Gamma_H(39)=\Gamma_{H'}(13)\cap\Gamma_0(39)$ with $H'=\{\pm1,\allowbreak \pm5\}$}{Gamma_H(39), H = +-<5>, genus 9, = Gamma_H'(13) cap Gamma0(39)}}\label{sub:g8np-Gamma-H-39-5}

Let
\begin{align*}
  x(\tau) &= q^{-1}\,\frac{\langle 4\rangle_{39}\,\langle 6\rangle_{39}\,\langle 7\rangle_{39}\,\langle 9\rangle_{39}\,\langle 17\rangle_{39}\,\langle 19\rangle_{39}}{\langle 2\rangle_{39}\,\langle 3\rangle_{39}\,\langle 10\rangle_{39}\,\langle 11\rangle_{39}\,\langle 15\rangle_{39}\,\langle 16\rangle_{39}} = q^{-1} + q + q^2 + q^4 - q^6 + \cdots,\\
  y(\tau) &= \frac{\qp{q^6,q^{33}}{q^{39}}\,\qp{q^9,q^{30}}{q^{39}}}{\qp{q^3,q^{36}}{q^{39}}\,\qp{q^{15},q^{24}}{q^{39}}} = 1 + q^3 + \cdots.
\end{align*}
On $\Gamma_H(39)$, $x$ and $y$ are modular functions of degrees $4$ and $4$.

\begin{theorem}\label{thm:g8np-Gamma-H-39-5-model}
The functions $x$ and $y$ satisfy
\[
  x^4(y-1) + x^3(y-1)(y^3-3y+3) - 3x^2(y-1)(2y-1) + x(-3y^3+3y-1) - y^3 = 0 .
\]
\end{theorem}

\begin{proof}
The 14 monomials $x^iy^j$ are modular functions on $\Gamma_1(39)$. By Table~\ref{tab:g8np-Gamma-H-39-5-model}, a nonzero $P(x,y)$ has order at most $88$ at $\infty$.
\end{proof}

\FloatBarrier

\subsubsection{\texorpdfstring{$\Gamma_H(40)$, $H=\pm\langle 19\rangle$, $|H|=4$, genus $9$, $\Gamma_H(40)=\Gamma_{H'}(20)\cap\Gamma_0(40)$ with $H'=\{\pm1\}$}{Gamma_H(40), H = +-<19>, genus 9, = Gamma_H'(20) cap Gamma0(40)}}\label{sub:g8np-Gamma-H-40-19}

Let
\begin{align*}
  x(\tau) &= q^{-2}\,\frac{\qp{q^9,q^{31}}{q^{40}}\,\qp{q^{11},q^{29}}{q^{40}}}{\qp{q,q^{39}}{q^{40}}\,\qp{q^{19},q^{21}}{q^{40}}} = q^{-2} + q^{-1} + 1 + q + q^2 + q^3 + q^4 + q^5 + q^6 + \cdots,\\
  y(\tau) &= q^{-4}\,\frac{\qp{q^{18},q^{22}}{q^{40}}}{\qp{q^2,q^{38}}{q^{40}}} = q^{-4} + q^{-2} + 1 + q^2 + q^4 + \cdots.
\end{align*}
On $\Gamma_H(40)$, $x$ and $y$ are modular functions of degrees $6$ and $6$.

\begin{theorem}\label{thm:g8np-Gamma-H-40-19-model}
The functions $x$ and $y$ satisfy
\begin{align*}
  &x^6(y-1)^2(y+1) - 2x^5y(y+1)^2 - x^4y(y+1)^3 - 4x^3y^2(y^2+1) - x^2y^2(y+1)^3 - 2xy^3(y+1)^2\\
  &\quad + y^3(y-1)^2(y+1) = 0 .
\end{align*}
\end{theorem}

\begin{proof}
The 24 monomials $x^iy^j$ are modular functions on $\Gamma_1(40)$. By Table~\ref{tab:g8np-Gamma-H-40-19-model}, a nonzero $P(x,y)$ has order at most $48$ at $\infty$.
\end{proof}

\FloatBarrier

\subsubsection{\texorpdfstring{$\Gamma_H(42)$, $H=\pm\langle 13\rangle$, $|H|=4$, genus $13$, $\Gamma_H(42)=\Gamma_{H'}(7)\cap\Gamma_0(42)$ with $H'=\{\pm1\}$}{Gamma_H(42), H = +-<13>, genus 13, = Gamma_H'(7) cap Gamma0(42)}}\label{sub:g8np-Gamma-H-42-13}

Let
\begin{align*}
  x(\tau) &= q^{-1}\,\frac{\langle 4\rangle_{42}\,\langle 6\rangle_{42}\,\langle 10\rangle_{42}\,\langle 11\rangle_{42}\,\langle 15\rangle_{42}\,\langle 17\rangle_{42}}{\langle 2\rangle_{42}\,\langle 5\rangle_{42}\,\langle 9\rangle_{42}\,\langle 12\rangle_{42}\,\langle 16\rangle_{42}\,\langle 19\rangle_{42}} = q^{-1} + q + q^4 - q^5 + q^6 - q^7 + \cdots,\\
  y(\tau) &= q^{-3}\,\frac{\qp{q^9,q^{33}}{q^{42}}\,\qp{q^{18},q^{24}}{q^{42}}}{\qp{q^3,q^{39}}{q^{42}}\,\qp{q^{12},q^{30}}{q^{42}}} = q^{-3} + 1 + q^3 + \cdots.
\end{align*}
On $\Gamma_H(42)$, $x$ and $y$ are modular functions of degrees $6$ and $8$.

\begin{theorem}\label{thm:g8np-Gamma-H-42-13-model}
The functions $x$ and $y$ satisfy
\begin{align*}
  &x^8y(y-1)^4 - x^7y(y-1)^2(y^2-2y+5) - x^6(y-1)^2(3y^3-5y^2-11y+1) - x^5(y-3)(y\\
  &\quad -1)^2(y+1)(y^2-4y+2) + x^4(y+1)(y^5-6y^4+9y^3-15y^2+34y-15) - 2x^3(y+1)(y^4\\
  &\quad -9y^3+11y^2+19y-10) + x^2(y+1)^2(4y^3-23y^2+46y-15) - x(y-3)(y+1)^2(y^2-5y\\
  &\quad +2) - (y-1)^2(y+1)^2 = 0 .
\end{align*}
\end{theorem}

\begin{proof}
The 51 monomials $x^iy^j$ are modular functions on $\Gamma_1(42)$. By Table~\ref{tab:g8np-Gamma-H-42-13-model}, a nonzero $P(x,y)$ has order at most $147$ at $\infty$.
\end{proof}

\FloatBarrier

\subsubsection{\texorpdfstring{$\Gamma_H(42)$, $H=\pm\langle 5\rangle$, $|H|=6$, genus $9$, $\Gamma_H(42)=\Gamma_{H'}(21)\cap\Gamma_0(42)$ with $H'=\{\pm1,\allowbreak \pm4,\allowbreak \pm5\}$}{Gamma_H(42), H = +-<5>, genus 9, = Gamma_H'(21) cap Gamma0(42)}}\label{sub:g8np-Gamma-H-42-5}

Let
\begin{align*}
  x(\tau) &= q^{-2}\,\frac{\qp{q^3,q^{39}}{q^{42}}\,\qp{q^9,q^{33}}{q^{42}}\,\qp{q^{15},q^{27}}{q^{42}}}{\qp{q,q^{41}}{q^{42}}\,\qp{q^5,q^{37}}{q^{42}}\,\qp{q^{17},q^{25}}{q^{42}}} = q^{-2} + q^{-1} + 1 + q^3 + q^4 + q^5 + \cdots,\\
  y(\tau) &= q^{-4}\,\frac{\qp{q^{11},q^{31}}{q^{42}}\,\qp{q^{13},q^{29}}{q^{42}}\,\qp{q^{19},q^{23}}{q^{42}}}{\qp{q^3,q^{39}}{q^{42}}\,\qp{q^9,q^{33}}{q^{42}}\,\qp{q^{15},q^{27}}{q^{42}}} = q^{-4} + q^{-1} + q^2 + \cdots.
\end{align*}
On $\Gamma_H(42)$, $x$ and $y$ are modular functions of degrees $6$ and $6$.

\begin{theorem}\label{thm:g8np-Gamma-H-42-5-model}
The functions $x$ and $y$ satisfy
\begin{align*}
  &x^6y^2(y-1)^2 - 2x^5y(y-1)(2y^2-1) + x^4(-2y^5+13y^4-10y^3-3y^2+2y+1) - 2x^3(6y^4-8y^3\\
  &\quad +5y^2-2y+1) + x^2(y^6+7y^4-12y^3+13y^2-4y+1) - 2xy^2(y+1)(y^2-y+1) + y^4 = 0 .
\end{align*}
\end{theorem}

\begin{proof}
The 27 monomials $x^iy^j$ are modular functions on $\Gamma_1(42)$. By Table~\ref{tab:g8np-Gamma-H-42-5-model}, a nonzero $P(x,y)$ has order at most $116$ at $\infty$.
\end{proof}

\FloatBarrier

\subsubsection{\texorpdfstring{$\Gamma_H(44)$, $H=\pm\langle 21\rangle$, $|H|=4$, genus $16$, $\Gamma_H(44)=\Gamma_{H'}(11)\cap\Gamma_0(44)$ with $H'=\{\pm1\}$}{Gamma_H(44), H = +-<21>, genus 16, = Gamma_H'(11) cap Gamma0(44)}}\label{sub:g8np-Gamma-H-44-21}

Let
\begin{align*}
  x(\tau) &= q^{-1}\,\frac{\qp{q^5,q^{39}}{q^{44}}\,\qp{q^{12},q^{32}}{q^{44}}\,\qp{q^{14},q^{30}}{q^{44}}\,\qp{q^{17},q^{27}}{q^{44}}}{\qp{q^6,q^{38}}{q^{44}}\,\qp{q^7,q^{37}}{q^{44}}\,\qp{q^{15},q^{29}}{q^{44}}\,\qp{q^{16},q^{28}}{q^{44}}}\\
  &= q^{-1} - q^4 + q^5 + q^6 + \cdots,\\
  y(\tau) &= q^{-2}\,\frac{\qp{q^2,q^{42}}{q^{44}}\,\qp{q^{20},q^{24}}{q^{44}}}{\qp{q^4,q^{40}}{q^{44}}\,\qp{q^6,q^{38}}{q^{44}}} = q^{-2} - 1 + q^2 + \cdots.
\end{align*}
On $\Gamma_H(44)$, $x$ and $y$ are modular functions of degrees $8$ and $8$.

\begin{theorem}\label{thm:g8np-Gamma-H-44-21-model}
The functions $x$ and $y$ satisfy
\begin{align*}
  &x^8y^2(y+1)^2 - x^7y(y+1)(y^4+4y^3+6y^2-1) + x^6y(y^6+8y^5+19y^4+14y^3-6y^2-9y-2)\\
  &\quad - x^5(y+1)(2y^6+8y^5-17y^3-10y^2+1) - x^4(y+1)(y^7+5y^6+10y^5+22y^4+18y^3+2y^2\\
  &\quad -4y-1) + x^3y(y+1)(3y^6+15y^5+19y^4+13y^3-6y-4) - x^2y(y+1)(3y^6+12y^5+5y^4\\
  &\quad -6y^3-7y^2-5y-1) + xy^2(y+1)^2(y^4+2y^3-5y^2-y-1) + y^4(y+1)^2 = 0 .
\end{align*}
\end{theorem}

\begin{proof}
The 58 monomials $x^iy^j$ are modular functions on $\Gamma_1(44)$. By Table~\ref{tab:g8np-Gamma-H-44-21-model}, a nonzero $P(x,y)$ has order at most $178$ at $\infty$.
\end{proof}

\FloatBarrier

\subsubsection{\texorpdfstring{$\Gamma_H(45)$, $H=\pm\langle 14\rangle$, $|H|=6$, genus $9$, $\Gamma_H(45)=\Gamma_{H'}(15)\cap\Gamma_0(45)$ with $H'=\{\pm1\}$}{Gamma_H(45), H = +-<14>, genus 9, = Gamma_H'(15) cap Gamma0(45)}}\label{sub:g8np-Gamma-H-45-14}

Let
\begin{align*}
  x(\tau) &= q^{-1}\,\frac{\qp{q^4,q^{41}}{q^{45}}\,\qp{q^{11},q^{34}}{q^{45}}\,\qp{q^{19},q^{26}}{q^{45}}}{\qp{q,q^{44}}{q^{45}}\,\qp{q^{14},q^{31}}{q^{45}}\,\qp{q^{16},q^{29}}{q^{45}}} = q^{-1} + 1 + q + q^2 + \cdots,\\
  y(\tau) &= q^{-1}\,\frac{\qp{q^9,q^{36}}{q^{45}}}{\qp{q^6,q^{39}}{q^{45}}} = q^{-1} + q^5 + \cdots.
\end{align*}
On $\Gamma_H(45)$, $x$ and $y$ are modular functions of degrees $6$ and $6$.

\begin{theorem}\label{thm:g8np-Gamma-H-45-14-model}
The functions $x$ and $y$ satisfy
\begin{align*}
  &x^6(y-1)^2(y^2+y+1) - x^5(y-1)^2(2y^3+3y^2+6y+1) + x^4(y-1)(y^5+y^4+4y^3-10y^2-4y\\
  &\quad -1) - x^3(y-1)(y^4-11y^3-9y^2-7y-1) - x^2(y^2+y+1)(4y^3-3y^2-3y-1) - 3xy(y\\
  &\quad +1)(y^2+y+1) + y(y^2+y+1)^2 = 0 .
\end{align*}
\end{theorem}

\begin{proof}
The 37 monomials $x^iy^j$ are modular functions on $\Gamma_1(45)$. By Table~\ref{tab:g8np-Gamma-H-45-14-model}, a nonzero $P(x,y)$ has order at most $176$ at $\infty$.
\end{proof}

\FloatBarrier

\subsubsection{\texorpdfstring{$\Gamma_H(45)$, $H=\pm\langle 8\rangle$, $|H|=8$, genus $11$, $\Gamma_H(45)=\Gamma_{H'}(9)\cap\Gamma_0(45)$ with $H'=\{\pm1\}$}{Gamma_H(45), H = +-<8>, genus 11, = Gamma_H'(9) cap Gamma0(45)}}\label{sub:g8np-Gamma-H-45-8}

Let
\begin{align*}
  x(\tau) &= q^{-3}\,\frac{\langle 1\rangle_{45}\,\langle 8\rangle_{45}\,\langle 10\rangle_{45}\,\langle 17\rangle_{45}\,\langle 19\rangle_{45}}{\langle 2\rangle_{45}\,\langle 5\rangle_{45}\,\langle 7\rangle_{45}\,\langle 11\rangle_{45}\,\langle 16\rangle_{45}} = q^{-3} - q^{-2} + q^{-1} - 1 + q + q^4 - 2q^5 + \cdots,\\
  y(\tau) &= q^{-5}\,\frac{\qp{q^{20},q^{25}}{q^{45}}^2}{\qp{q^5,q^{40}}{q^{45}}\,\qp{q^{10},q^{35}}{q^{45}}} = q^{-5} + 1 + \cdots.
\end{align*}
On $\Gamma_H(45)$, $x$ and $y$ are modular functions of degrees $6$ and $6$.

\begin{theorem}\label{thm:g8np-Gamma-H-45-8-model}
The functions $x$ and $y$ satisfy
\begin{align*}
  &x^6y^3 + x^5(y+1)^2(5y+1) + 5x^4y^2(y-1)(y+1) + 10x^3y^2(y+1) - 5x^2y^2(y+1)(y+2) - xy^2(y\\
  &\quad +1)(y^3-5y-5) - y^2(y+1)^3 = 0 .
\end{align*}
\end{theorem}

\begin{proof}
The 21 monomials $x^iy^j$ are modular functions on $\Gamma_1(45)$. By Table~\ref{tab:g8np-Gamma-H-45-8-model}, a nonzero $P(x,y)$ has order at most $139$ at $\infty$.
\end{proof}

\FloatBarrier

\subsubsection{\texorpdfstring{$\Gamma_H(48)$, $H=\pm\langle 17\rangle$, $|H|=4$, genus $19$, $\Gamma_H(48)=\Gamma_{H'}(16)\cap\Gamma_0(48)$ with $H'=\{\pm1\}$}{Gamma_H(48), H = +-<17>, genus 19, = Gamma_H'(16) cap Gamma0(48)}}\label{sub:g8np-Gamma-H-48-17}

Let
\begin{align*}
  x(\tau) &= \frac{\qp{q}{q}\,\qp{q^6}{q^6}^2\,\qp{q^8}{q^8}\,\qp{q^{48}}{q^{48}}}{\qp{q^2}{q^2}\,\qp{q^3}{q^3}\,\qp{q^{16}}{q^{16}}\,\qp{q^{24}}{q^{24}}^2} = 1 - q - q^5 + \cdots,\\
  y(\tau) &= \frac{\qp{q,q^{47}}{q^{48}}\,\qp{q^{17},q^{31}}{q^{48}}\,\qp{q^{21},q^{27}}{q^{48}}}{\qp{q^3,q^{45}}{q^{48}}\,\qp{q^{13},q^{35}}{q^{48}}\,\qp{q^{19},q^{29}}{q^{48}}} = 1 - q + q^3 - q^4 + q^6 - q^7 + \cdots.
\end{align*}
On $\Gamma_H(48)$, $x$ and $y$ are modular functions of degrees $8$ and $10$.

\begin{theorem}\label{thm:g8np-Gamma-H-48-17-model}
The functions $x$ and $y$ satisfy
\begin{align*}
  &x^{10}y^4(y-1) - x^9y^3(y-1)(2y^2+11y-3) + x^8y^2(y-1)(y^4+20y^3+49y^2-29y+3)\\
  &\quad - x^7y(8y^6+79y^5+25y^4-231y^3+142y^2-25y+1) + x^6y(28y^6+187y^5-82y^4-413y^3\\
  &\quad +356y^2-89y+6) - x^5y(53y^6+284y^5-283y^4-492y^3+595y^2-196y+19) + x^4(-y^8\\
  &\quad +58y^7+299y^6-420y^5-426y^4+726y^3-309y^2+44y-1) + 2x^3(2y^8-19y^7-113y^6\\
  &\quad +183y^5+146y^4-329y^3+175y^2-35y+2) - 2x^2(3y^8-8y^7-59y^6+94y^5+84y^4-212y^3\\
  &\quad +133y^2-34y+3) + 4x(y-1)^2(y^2-3y+1)(y^2+2y-1)^2 - (y-1)^4(y^2+2y-1)^2 = 0 .
\end{align*}
\end{theorem}

\begin{proof}
The 77 monomials $x^iy^j$ are modular functions on $\Gamma_1(48)$. By Table~\ref{tab:g8np-Gamma-H-48-17-model}, a nonzero $P(x,y)$ has order at most $260$ at $\infty$.
\end{proof}

\FloatBarrier

These curves cover the curves of the lower levels $M$, so their eta quotients include those pulled back from level $M$.

\FloatBarrier

\subsection{Known identities reproduced}\label{sub:known}

The same method reproduces known identities. Those below are given the same treatment.

\begin{theorem}[{Alladi; \cite[(3)]{HPR}}]\label{thm:hpr3}
With the G\"ollnitz--Gordon functions
\[ G(q) = \frac{1}{\qp{q}{q^8}\qp{q^4}{q^8}\qp{q^7}{q^8}}, \qquad H(q) = \frac{1}{\qp{q^3}{q^8}\qp{q^4}{q^8}\qp{q^5}{q^8}}, \]
we have
\[ G(-q^2) - qH(-q^2) = \frac{\qp{q}{q^2}}{\qp{-q^2}{q^2}} . \]
\end{theorem}

\begin{proof}
Divide by the right-hand side, which is $\qp{q}{q}/\qp{q^4}{q^4}$. The identity becomes
$P(f_1,f_2) = f_1 - f_2 - 1 = 0$ with
\begin{align*}
  f_1 &= \langle 1\rangle_{32}^{-1}\,\langle 3\rangle_{32}^{-1}\,\langle 4\rangle_{32}^{-1}\,\langle 5\rangle_{32}^{-1}\,\langle 6\rangle_{32}^{-1}\,\langle 7\rangle_{32}^{-1}\,\langle 8\rangle_{32}^{-1}\,\langle 9\rangle_{32}^{-1}\,\langle 10\rangle_{32}^{-1}\,\langle 11\rangle_{32}^{-1}\,\langle 13\rangle_{32}^{-1}\,\langle 15\rangle_{32}^{-1},\\
  f_2 &= q\,\langle 1\rangle_{32}^{-1}\,\langle 2\rangle_{32}^{-1}\,\langle 3\rangle_{32}^{-1}\,\langle 5\rangle_{32}^{-1}\,\langle 7\rangle_{32}^{-1}\,\langle 8\rangle_{32}^{-1}\,\langle 9\rangle_{32}^{-1}\,\langle 11\rangle_{32}^{-1}\,\langle 12\rangle_{32}^{-1}\,\langle 13\rangle_{32}^{-1}\,\langle 14\rangle_{32}^{-1}\,\langle 15\rangle_{32}^{-1},
\end{align*}
the quotients found by computer for the terms.
The three terms are modular functions on $\Gamma_1(32)$. By Table~\ref{tab:hpr3}, a nonzero $P(f_1,f_2)$ has order at most $8$ at $\infty$.
\end{proof}

\begin{theorem}[{\cite[(4)]{HPR}}]\label{thm:hpr4}
With $G$ and $H$ as in Theorem~\ref{thm:hpr3},
\[ \frac{1}{H(-q^2)} - \frac{q}{G(-q^2)} = \frac{\qp{q}{q}\qp{q^4}{q^4}\qp{q^8}{q^8}}{\qp{q^2}{q^2}\qp{q^{16}}{q^{16}}^2} . \]
\end{theorem}

\begin{proof}
Divide by the right-hand side, which is $\qp{q}{q}\qp{q^4}{q^4}\qp{q^8}{q^8}/(\qp{q^2}{q^2}\qp{q^{16}}{q^{16}}^2)$. The identity becomes
$P(f_1,f_2) = f_1 - f_2 - 1 = 0$ with
\[
  f_1 = \frac{J_{2}\,J_{16}^2\,\langle 8\rangle_{32}\,\langle 12\rangle_{32}}{J_{1}\,J_{4}\,J_{8}\,\langle 6\rangle_{32}\,\langle 10\rangle_{32}}, f_2 = q\,\frac{J_{2}\,J_{16}^2\,\langle 4\rangle_{32}\,\langle 8\rangle_{32}}{J_{1}\,J_{4}\,J_{8}\,\langle 2\rangle_{32}\,\langle 14\rangle_{32}},
\]
the quotients found by computer for the terms.
The three terms are modular functions on $\Gamma_1(32)$. By Table~\ref{tab:hpr4}, a nonzero $P(f_1,f_2)$ has order at most $8$ at $\infty$.
\end{proof}

\begin{theorem}[{\cite[(6)]{HPR}}]\label{thm:hpr6}
With $G$ and $H$ as in Theorem~\ref{thm:hpr3},
\[ G(-q^2) + qH(-q^2) = \frac{\qp{q^2}{q^2}^3}{\qp{q}{q}\qp{q^4}{q^4}^2} . \]
\end{theorem}

\begin{proof}
Divide by the right-hand side, which is $\qp{q^2}{q^2}^3/(\qp{q}{q}\qp{q^4}{q^4}^2)$. The identity becomes
$P(f_1,f_2) = f_1 + f_2 - 1 = 0$ with
\begin{align*}
  f_1 &= \frac{\qp{q}{q}\,\qp{q^4}{q^4}^2\,\qp{q^2,q^{30}}{q^{32}}\,\qp{q^{14},q^{18}}{q^{32}}}{\qp{q^2}{q^2}^3\,\qp{q^4,q^{28}}{q^{32}}\,\qp{q^8,q^{24}}{q^{32}}},\\
  f_2 &= q\,\frac{\qp{q}{q}\,\qp{q^4}{q^4}^2\,\qp{q^6,q^{26}}{q^{32}}\,\qp{q^{10},q^{22}}{q^{32}}}{\qp{q^2}{q^2}^3\,\qp{q^8,q^{24}}{q^{32}}\,\qp{q^{12},q^{20}}{q^{32}}},
\end{align*}
the quotients found by computer for the terms.
The three terms are modular functions on $\Gamma_1(32)$. By Table~\ref{tab:hpr6}, a nonzero $P(f_1,f_2)$ has order at most $8$ at $\infty$.
\end{proof}

\begin{theorem}[{Chan and Huang; \cite[(7)]{HPR}}]\label{thm:hpr7}
With the Ramanujan--G\"ollnitz--Gordon continued fraction
$R(q) = q^{1/2}\qp{q,q^7}{q^8}/\qp{q^3,q^5}{q^8}$,
\[ R(q)^2\bigl(1+R(q^2)\bigr) = R(q^2)\bigl(1-R(q^2)\bigr) . \]
\end{theorem}

\begin{proof}
The four terms are modular functions on $\Gamma_1(16)$. By Table~\ref{tab:hpr7}, a nonzero $P(R(q)^2,R(q^2))$ has order at most $5$ at $\infty$.
\end{proof}

\FloatBarrier

\section{Congruences}\label{sec:congruences}

For $k\ge1$ let $d_k(n)$ be the number of $k$-elongated plane partition diamonds
of $n$, introduced by Andrews and Paule~\cite{AndrewsPauleXI}. By~\cite{AndrewsPauleXIII},
\[
  \sum_{n\ge0} d_k(n)q^n = D_k(q) = \frac{\qp{q^2}{q^2}^k}{\qp{q}{q}^{3k+1}} .
\]
This section proves five infinite congruence families: for $d_1$ modulo powers
of $5$ (Theorem~\ref{thm:d1mod5}) and of $7$ (Theorem~\ref{thm:d1mod7}), and for
$d_{15}$, $d_{19}$ and $d_{25}$ modulo powers of $5$
(Theorems~\ref{thm:d15}--\ref{thm:d25}). The arguments follow the localization
method of Smoot~\cite{Smoot} and of Banerjee and Smoot~\cite{BanerjeeSmoot5,BanerjeeSmoot}.

The proofs are computer-assisted. Each argument is written out below, together
with the computations it uses. The computations rest on identities proved by the
valence formula (the modular equations and the fundamental relations) and on exact
integer arithmetic. Every number in this section and in
Appendix~\ref{app:congruences}, where the longer data are collected, is recomputed
by our code (Section~\ref{sec:availability}).

We write $v_p$ for the $p$-adic valuation, $\eta(\tau)=q^{1/24}\qp{q}{q}$ with
$q=e^{2\pi i\tau}$, and $U_\ell\bigl(\sum a(n)q^n\bigr)=\sum a(\ell n)q^n$. We use
throughout that $U_\ell\bigl(f(q^\ell)g(q)\bigr)=f(q)\,U_\ell\bigl(g(q)\bigr)$.

\subsection{\texorpdfstring{$d_1$ modulo powers of $5$}{d\_1 modulo powers of 5}}\label{sub:d1mod5}

\begin{theorem}\label{thm:d1mod5}
Let $n,a\ge1$ with $12n\equiv1\pmod{5^a}$. Then $d_1(n)\equiv0\pmod{5^{\lfloor a/2\rfloor}}$.
In particular, for all $n\ge0$,
\begin{gather*}
  d_{1}(25n+23)\equiv0\pmod{5},\qquad d_{1}(625n+573)\equiv0\pmod{25},\\
  d_{1}(15625n+14323)\equiv0\pmod{125} .
\end{gather*}
\end{theorem}

The progressions for $a\le8$ are in Table~\ref{tab:cg-mod5-prog}.

\emph{Literature.} Congruences with a fixed modulus for $d_1$ are known, such as
$d_{1}(25n+23)\equiv0\pmod{5}$, due to Baruah, Das and Talukdar~\cite{BaruahDasTalukdar}, which is
the case $a=2$ here, and $d_{1}(125n+23)\equiv0\pmod{25}$, due to Guadalupe~\cite{Guadalupe}, on a
different progression.

\emph{Size of the power.} The exact power of $5$ dividing the numerator of
$L_\alpha$ (defined below) is $5^0$, $5^1$, $5^1$ and $5^2$ for $\alpha=1,\dots,4$
; for $\alpha=5$ it is $5^3$, found in a single separate computation of about
25 minutes. Table~\ref{tab:cg-mod5-prog} gives
the least power of $5$ dividing $d_1(n)$ on each progression for $n<10^{7}$:
the exponent $\lfloor a/2\rfloor$ is attained for every $a\le8$ except
$a=5$, where one more power of $5$ occurs.

\subsubsection{Setup}

The curve is $X_0(10)$, of genus $0$, with the four cusps $\infty$, $1/2$, $1/5$
and $0$. Let
\begin{align*}
  x &= \frac{\eta(2\tau)\,\eta(10\tau)^{3}}{\eta(\tau)^{3}\,\eta(5\tau)} = q\,\frac{\qp{q^{2}}{q^{2}}\qp{q^{10}}{q^{10}}^3}{\qp{q}{q}^3\qp{q^{5}}{q^{5}}},\\
  z &= \frac{\eta(2\tau)^{5}\,\eta(5\tau)}{\eta(\tau)^{5}\,\eta(10\tau)}, \qquad A = \frac{\eta(2\tau)\,\eta(25\tau)^{4}}{\eta(\tau)^{4}\,\eta(50\tau)} = q^{2}\,\frac{D_1(q)}{D_1(q^{25})}.
\end{align*}
The functions $x$ and $z$ are modular functions on $\Gamma_0(10)$ whose only pole is
a simple pole at the cusp $0$, and $z=1+5x$; $A$ is a modular function on
$\Gamma_0(50)$. Since $x=q+O(q^2)$ has integer
coefficients, $z$ is a unit of $\mathbb Z[[q]]$ congruent to $1$ modulo $5$. The
operators are $U^{(1)}=U_5$ and $U^{(0)}(f)=U_5(Af)$.

Let $\lambda_a$ be the integer in $(0,5^a)$ with $12\lambda_a\equiv1\pmod{5^a}$.
Then $\lambda_1=3$, $\lambda_{2b}=\lambda_{2b-1}+4\cdot5^{2b-1}$
and $\lambda_{2b+1}=\lambda_{2b}+2\cdot5^{2b}$; by induction,
$12\lambda_a-1$ is $7\cdot5^a$ for odd $a$ and $11\cdot5^a$ for
even $a$, since $7+12\cdot4=11\cdot5$ and
$11+12\cdot2=7\cdot5$. Let
\[
  L_{2b-1}=\frac{1}{D_1(q^5)}\sum_{n\ge0}d_1(5^{2b-1}n+\lambda_{2b-1})\,q^{n+1},\qquad
  L_{2b}=\frac{1}{D_1(q)}\sum_{n\ge0}d_1(5^{2b}n+\lambda_{2b})\,q^{n+1}.
\]
Then $L_1=U^{(0)}(1)$ and $L_{a+1}=U^{(a\bmod2)}(L_a)$, by the index shift of
Smoot~\cite[Lemma~2.13]{Smoot}: $U_5(f(q^5)g(q))=f(q)U_5(g(q))$ gives
$U_5(L_{2b-1})=L_{2b}$ and $U_5(AL_{2b})=L_{2b+1}$. Each $L_a$ is a modular
function on $\Gamma_0(10)$, and the prefactors $1/D_1$ are units of $\mathbb Z[[q]]$.
This is checked against the values of $d_1$ for $a\le3$.

The modular equation
\[
  x^5+\sum_{j=0}^{4}a_j(x(5\tau))\,x^j=0,
\]
with the coefficients below, is proved by the valence formula:
\begin{align*}
  a_0(x) &= -(x + 20x^{2} + 150x^{3} + 500x^{4} + 625x^{5}),\\
  a_1(x) &= -(15x + 305x^{2} + 2325x^{3} + 7875x^{4} + 10000x^{5}),\\
  a_2(x) &= -(85x + 1750x^{2} + 13525x^{3} + 46500x^{4} + 60000x^{5}),\\
  a_3(x) &= -(215x + 4475x^{2} + 35000x^{3} + 122000x^{4} + 160000x^{5}),\\
  a_4(x) &= -(205x + 4300x^{2} + 34000x^{3} + 120000x^{4} + 160000x^{5}).
\end{align*}
So are the ten fundamental relations $U^{(1)}(x^j)$ and $z^2U^{(0)}(x^j)$ in
$\mathbb Z[x]$, $0\le j\le4$, listed in Appendix~\ref{app:cg-mod5}. Each is
computed after checking that $U_5$ of the eta quotient in question has no pole at the cusps of $\Gamma_0(10)$ other than $0$: the order of
$U_5$ of an eta quotient on $\Gamma_0(50)$ at a cusp of $\Gamma_0(10)$ is bounded
below by its orders at the cusps above it.

Substituting $x=(z-1)/5$ turns the modular equation into
$\sum_{k=0}^{5}B_k(z(5\tau))\,z^k=0$ with $B_5=1$ and
$B_0=-z(5\tau)^{5}$. Writing $B_k(z)$ for its
value at $z=1+5x$, as a polynomial in $x$, let
$w(k)=B_k(z)(1+5x)^{5(k-1)}\in\mathbb Z[x]$ for $1\le k\le5$. For $n\ge6$, since
$z^{-n}=z(5\tau)^{-5}\sum_{k=1}^{5}B_k(z(5\tau))\,z^{k-n}$,
\[
  U^{(i)}\Bigl(\frac{x^m}{z^n}\Bigr)=z^{-5}\sum_{k=1}^{5}B_k(z)\,U^{(i)}\Bigl(\frac{x^m}{z^{n-k}}\Bigr), \tag{$R_n$}
\]
and for $m\ge5$, from the modular equation,
\[
  U^{(i)}\Bigl(\frac{x^m}{z^n}\Bigr)=-\sum_{j=0}^{4}a_j(x)\,U^{(i)}\Bigl(\frac{x^{m-5+j}}{z^n}\Bigr). \tag{$R_m$}
\]

\subsubsection{The action of \texorpdfstring{$U^{(i)}$}{U(i)}}

Let $\kappa_0=2$, $\kappa_1=0$, and
\begin{align*}
  \pi_1(m,r)&=\max\Bigl(0,\Bigl\lfloor\frac{5r-m-1}{6}\Bigr\rfloor\Bigr)\ (m\ge1),\qquad
  \pi_1(0,r)=\max\Bigl(0,\Bigl\lfloor\frac{5r+4}{6}\Bigr\rfloor\Bigr),\\
  \pi_0(m,r)&=\max\Bigl(0,\Bigl\lfloor\frac{5r-m-10}{6}\Bigr\rfloor\Bigr),\qquad
  r_1(m)=\Bigl\lceil\frac{m}{5}\Bigr\rceil,\qquad r_0(m)=\Bigl\lceil\frac{m+2}{5}\Bigr\rceil.
\end{align*}

\begin{theorem}\label{thm:mod5-A}
For $i\in\{0,1\}$, $m\ge0$ and $n\ge1$ there are integers $h_i(m,n,r)$ with
\[
  U^{(i)}\Bigl(\frac{x^m}{z^n}\Bigr)=z^{-(5n+\kappa_i)}\sum_{r\ge r_i(m)}h_i(m,n,r)\,5^{\pi_i(m,r)}x^r .
\]
\end{theorem}

\begin{proof}
Write $U^{(i)}(x^m/z^n)=z^{-(5n+\kappa_i)}P_{m,n}(x)$. The claim is that
$P_{m,n}\in\mathbb Z[x]$, that it has no terms below $x^{r_i(m)}$, and that its
coefficient of $x^r$ has $v_5\ge\pi_i(m,r)$.

\emph{Base cases}, $0\le m\le4$ and $1\le n\le5$: these are computed exactly from
the fundamental relations (Table~\ref{tab:cg-mod5-base}).

\emph{Induction on $m$}, for $1\le n\le5$, by $(R_m)$:
$P_{m,n}=-\sum_ja_j(x)P_{m-5+j,n}$. Each $a_j$ has $a_j(0)=0$, and its coefficient of
$x^l$ has $v_5\ge\lfloor(5l+j)/6\rfloor$. Since
$r_i(m-5+j)+1\ge r_i(m)$, the lowest term is right. With $A=5r-m+\varepsilon$, where
$\varepsilon=-1$ for $i=1$ and $\varepsilon=-10$ for $i=0$, the
bound for $x^{r-l}$ in $P_{m-5+j,n}$ is $\max(0,\lfloor(A-5l+5-j)/6\rfloor)$, and
$\lfloor A/6\rfloor-\lfloor(A-t)/6\rfloor\le\lfloor(t+5)/6\rfloor$ with
$t=5l-5+j$ gives $\pi_i(m,r)\le\pi_i(m-5+j,r-l)+\lfloor(5l+j)/6\rfloor$. The clamp
at $0$ only helps, and for $i=1$ the bound for $m'=0$ is larger than the general
formula, which is what the step uses.

\emph{Induction on $n$}, for all $m$, by $(R_n)$: $P_{m,n}=\sum_{k=1}^{5}w(k)P_{m,n-k}$
for $n\ge6$. Each coefficient of $x^l$ in $w(k)$ has $v_5\ge\lfloor(5l+5)/6\rfloor$, and
$\pi_i(m,r)-\pi_i(m,r-l)\le\lfloor(5l+5)/6\rfloor$. The base cases $n\le5$ come
from the induction on $m$.
\end{proof}

The bound is also checked away from the base cases, for instance at $(m,n)=(20,15)$.

\subsubsection{The spaces and the induction}

Let
\begin{align*}
  \theta_1(m)&=\max\Bigl(0,\Bigl\lfloor\frac{5m-13}{6}\Bigr\rfloor\Bigr),\qquad
  \theta_0(m)=\max\Bigl(0,\Bigl\lfloor\frac{5m-10}{6}\Bigr\rfloor\Bigr),\\
  V^{(i)}_n&=\Bigl\{z^{-n}\sum_{m\ge1}s(m)\,5^{\theta_i(m)}x^m : s(m)\in\mathbb Z,\ \text{finitely many nonzero}\Bigr\},
\end{align*}
and, for $f\in V^{(1)}_n$, $\Omega(f)=s(1) + s(2) + s(3)\pmod5$.

\begin{lemma}\label{lem:mod5-B}
Let $m\ge1$. For $r\ge r_1(m)$, $\theta_1(m)+\pi_1(m,r)\ge\theta_0(r)+1$, except
exactly at $(m,r)=(1,1)$, $(2,1)$ and $(3,1)$, where the left side is $0$. For
$r\ge r_0(m)$, $\theta_0(m)+\pi_0(m,r)\ge\theta_1(r)$.
\end{lemma}

\begin{proof}
We use $\lfloor a/6\rfloor+\lfloor b/6\rfloor\ge\lfloor(a+b-5)/6\rfloor$ and that each
$\max(0,\cdot)$ is at least its argument. First inequality, $m\ge4$: if $r=1$ (so
$m\le5$), the left side is $\theta_1(m)\ge1=\theta_0(1)+1$; if $r\ge2$,
\[
  \Bigl\lfloor\frac{5m-13}{6}\Bigr\rfloor+\Bigl\lfloor\frac{5r-m-1}{6}\Bigr\rfloor
  \ge\Bigl\lfloor\frac{5r+4m-19}{6}\Bigr\rfloor\ge\Bigl\lfloor\frac{5r-4}{6}\Bigr\rfloor
  =\Bigl\lfloor\frac{5r-10}{6}\Bigr\rfloor+1=\theta_0(r)+1.
\]
For $m\le3$, $\theta_1(m)=0$ and $\lfloor(5r-m-1)/6\rfloor\ge\lfloor(5r-4)/6\rfloor$,
which is $\theta_0(r)+1$ for $r\ge2$; at $r=1$ it is $0$. Second inequality,
$m\ge3$: the left side is at least $\lfloor(5r+4m-25)/6\rfloor\ge\lfloor(5r-13)/6\rfloor$
and at least $0$, so it is at least $\theta_1(r)$; for $m\le2$, $\theta_0(m)=0$ and
$\pi_0(m,r)\ge\max(0,\lfloor(5r-13)/6\rfloor)$. Both inequalities are also checked
by computer on a range.
\end{proof}

\begin{lemma}\label{lem:mod5-C}
Write $c_i(m,n,r)$ for the coefficient of $x^r$ in $P_{m,n}$. For $n\ge6$,
$c_i(m,n,r)\equiv c_i(m,n-5,r)\pmod5$, and, writing $c(n)$ for $c_i(m,n,r)$,
\[
  c(n)\equiv 5c(n-1) - 10c(n-2) + 10c(n-3) - 5c(n-4) + c(n-5)\pmod{25}.
\]
So $c_i(m,n,r)\bmod25$ depends only on $n\bmod 25$.
\end{lemma}

\begin{proof}
The polynomials $w(1),\dots,w(4)$ are $0$ modulo $5$, and $w(5)\equiv1\pmod5$.
Modulo $25$ every coefficient of $x^l$, $l\ge1$, of each $w(k)$ vanishes, and the
constant terms are $5, -10, 10, -5, 1$, the coefficients of $1-(1-X)^5$
(Table~\ref{tab:cg-mod5-w}). The
companion matrix of the recurrence has order $25$ modulo $25$.
\end{proof}

\begin{proposition}[The $U^{(1)}$ step]\label{prop:mod5-D}
If $n\equiv2\pmod5$, $f\in V^{(1)}_n$ and $\Omega(f)=0$, then
$U^{(1)}(f)/5\in V^{(0)}_{5n}$.
\end{proposition}

\begin{proof}
By Theorem~\ref{thm:mod5-A}, the coefficient of $x^r$ in $z^{5n}U^{(1)}(f)$ is
$\sum_ms(m)h_1(m,n,r)5^{\theta_1(m)+\pi_1(m,r)}$, and $r\ge r_1(m)\ge1$. By
Lemma~\ref{lem:mod5-B} every term is divisible by $5^{\theta_0(r)+1}$, except for
$r=1$ and $m\le3$, where the terms sum to $\sum_{m\le3}s(m)c_1(m,n,1)$. Now
$c_1(m,2,1)=131, -24, 6$ for $m=1,2,3$, all $\equiv1\pmod5$,
so by Lemma~\ref{lem:mod5-C},
$c_1(m,n,1)\equiv1\pmod5$ for $n\equiv2\pmod5$, and the sum is
$\Omega(f)\equiv0\pmod5$.
\end{proof}

\begin{proposition}[The $U^{(0)}$ step]\label{prop:mod5-E}
If $g\in V^{(0)}_n$, then $U^{(0)}(g)\in V^{(1)}_{5n+2}$.
\end{proposition}

\begin{proof}
This follows from Theorem~\ref{thm:mod5-A} and the second inequality of
Lemma~\ref{lem:mod5-B}, which has no exceptions.
\end{proof}

\begin{proposition}[Stability]\label{prop:mod5-F}
If $n\equiv2\pmod5$, $f\in V^{(1)}_n$ with $\Omega(f)=0$, and
$f'=U^{(0)}(U^{(1)}(f))/5$, which lies in $V^{(1)}_{25n+2}$ by
Propositions~\ref{prop:mod5-D} and~\ref{prop:mod5-E}, then $\Omega(f')=0$.
\end{proposition}

\begin{proof}
Let $g=U^{(1)}(f)/5=z^{-5n}\sum t(r)5^{\theta_0(r)}x^r$. Since $\theta_1(w)=0$ for
$w\le3$, the coordinates $s'(w)$, $w\le3$, of $f'$ are
\[
  s'(w)=\sum_rt(r)\,5^{\theta_0(r)}c_0(r,5n,w);
\]
modulo $5$ only $r\le3$ contributes, as $\theta_0(r)\ge1$ for $r\ge4$. For $r\le3$,
$\theta_0(r)=0$ and $t(r)=\frac15\sum_ms(m)5^{\theta_1(m)}c_1(m,n,r)$, where only
$m\le5r\le15$ occurs. So $\Omega(f')\bmod5$ is a linear form in
$s(1),\dots,s(15)$ whose coefficients depend only on $c_1(m,n,r)\bmod25$ ($m\le15$,
$r\le3$) and on $c_0(r,5n,w)\bmod5$ ($r,w\le3$); by Lemma~\ref{lem:mod5-C} these
depend only on $n\bmod25$. For each of $n=2, 7, 12, 17, 22$,
we compute this form on the kernel of
$\Omega$, parametrized by $s(1)=5u-s(2)-s(3)$, and find every coefficient $0$
modulo $5$ (Table~\ref{tab:cg-mod5-F}).
\end{proof}

\begin{proof}[Proof of Theorem~\ref{thm:d1mod5}]
By the fundamental relation for $U^{(0)}(1)$,
\[
  L_1=U^{(0)}(1)=z^{-2}\bigl(36x + 2153x^{2} + 48396x^{3} + \cdots\bigr)\in V^{(1)}_2,
\]
and $\Omega(L_1)=36+2153+48396=50585\equiv0\pmod5$. Let
$\psi(1)=2$, $\psi(2b)=5\psi(2b-1)$ and $\psi(2b+1)=5\psi(2b)+2$, so that
$\psi(a)=\lfloor5^{a+1}/12\rfloor$ and $\psi(2b-1)\equiv2\pmod5$. By induction with
Propositions~\ref{prop:mod5-D}, \ref{prop:mod5-E} and~\ref{prop:mod5-F},
\[
  L_{2b-1}/5^{b-1}\in V^{(1)}_{\psi(2b-1)}\ \text{with}\ \Omega=0,\qquad L_{2b}/5^{b}\in V^{(0)}_{\psi(2b)}.
\]
So $L_a=5^{\lfloor a/2\rfloor}z^{-\psi(a)}P_a(x)$ with $P_a\in\mathbb Z[x]$. Since $z$
and the prefactor of $L_a$ are units of $\mathbb Z[[q]]$,
$d_1(5^an+\lambda_a)\equiv0\pmod{5^{\lfloor a/2\rfloor}}$ for all $n\ge0$. The induction has
also been followed directly, by computer, for $a\le4$.
\end{proof}

\subsection{\texorpdfstring{$d_1$ modulo powers of $7$}{d\_1 modulo powers of 7}}\label{sub:d1mod7}

\begin{theorem}\label{thm:d1mod7}
Let $n,a\ge1$ with $12n\equiv1\pmod{7^a}$. Then $d_1(n)\equiv0\pmod{7^{\lfloor a/2\rfloor}}$.
In particular, for all $n\ge0$,
\begin{gather*}
  d_{1}(49n+45)\equiv0\pmod{7},\qquad d_{1}(2401n+2201)\equiv0\pmod{49},\\
  d_{1}(117649n+107845)\equiv0\pmod{343} .
\end{gather*}
\end{theorem}

The progressions for $a\le7$ are in Table~\ref{tab:cg-mod7-prog}.

\emph{Literature.} Baruah, Das and Talukdar~\cite{BaruahDasTalukdar}
give $d_1(49n+j)\equiv0\pmod7$ for $j\in\{17, 31, 38, 45\}$; $j=45$ is the
case $a=2$ here.

\emph{Size of the power.} The exact power of $7$ dividing the numerator of
$L_\alpha$ is $7^0$, $7^1$ and $7^1$ for $\alpha=1,\dots,3$, and the least power of $7$ dividing
$d_1(n)$ on each progression, for $n<2\cdot10^{7}$, is $\lfloor a/2\rfloor$ for every $a\le7$
(Table~\ref{tab:cg-mod7-prog}).

\subsubsection{Setup}

The curve is $X_0(14)$, of genus $1$, with four cusps. As in Banerjee and Smoot's
proof for $d_2$~\cite{BanerjeeSmoot}, whose computations we have reproduced,
let
\[
  z=\frac{\eta(2\tau)^{7}\,\eta(7\tau)}{\eta(\tau)^{7}\,\eta(14\tau)},\quad x=\frac{z-1}{7},\qquad y_0=\frac{\eta(2\tau)^{4}\,\eta(7\tau)^{8}}{\eta(\tau)^{8}\,\eta(14\tau)^{4}},\quad y=\frac{y_0-1}{8},
\]
so that the functions with a pole only at the cusp $0$ are
$\mathbb Q[x]+y\,\mathbb Q[x]$, and $x,y\in q\mathbb Z[[q]]$. The modular equation
$x^{14}+\sum_{j=0}^{13}a_j(x(7\tau))\,x^j=0$ is theirs~\cite[Appendix]{BanerjeeSmoot},
and we have proved it again. The only new ingredient is
\[
  A_1=\frac{\eta(2\tau)\,\eta(49\tau)^{4}}{\eta(\tau)^{4}\,\eta(98\tau)}=q^{4}\,\frac{D_1(q)}{D_1(q^{49})},
\]
a modular function on $\Gamma_0(98)$. The operators are
$U^{(1)}=U_7$ and $U^{(0)}(f)=U_7(A_1f)$. With $\lambda_1=3$,
$\lambda_{2b}=\lambda_{2b-1}+6\cdot7^{2b-1}$ and
$\lambda_{2b+1}=\lambda_{2b}+2\cdot7^{2b}$, one has
$12\lambda_a-1=5\cdot7^a$ for odd $a$ and $11\cdot7^a$ for even
$a$, so $12\lambda_a\equiv1\pmod{7^a}$ and
$0<\lambda_a<7^a$. Let
\[
  L_{2b-1}=\frac{1}{D_1(q^7)}\sum_{n\ge0}d_1(7^{2b-1}n+\lambda_{2b-1})\,q^{n+1},\qquad
  L_{2b}=\frac{1}{D_1(q)}\sum_{n\ge0}d_1(7^{2b}n+\lambda_{2b})\,q^{n+1}.
\]
The same index shift as before gives $L_1=U^{(0)}(1)$ and
$L_{a+1}=U^{(a\bmod2)}(L_a)$, checked against $d_1$ for $a\le3$.

The 56 fundamental relations $U^{(i)}(y^bx^j)$, $0\le j\le13$,
$b\in\{0,1\}$, are found and proved by the valence formula; the
28 for $U^{(1)}$ are Banerjee and Smoot's. Their denominators are $z^{0}$
for $U^{(1)}$ and $z^{2}$ for $U^{(0)}$
(Table~\ref{tab:cg-mod7-rel}). Substituting $x=(z-1)/7$ gives
$\sum_{k=0}^{14}B_k(z(7\tau))\,z^k=0$ with $B_{14}=1$ and $B_0=z(7\tau)^{14}$, and
$w(k)=-B_k(z)z^{7k-14}$ is a polynomial in $x$ for $1\le k\le14$ ($B_1$ is
divisible by $z^7$). Writing $U^{(i)}(y^bx^m/z^n)=z^{-(7n+\kappa_i)}P_{m,n}$, with
$\kappa_0=2$ and $\kappa_1=0$, where $P_{m,n}$ has two
components, the coefficients of $1$ and of $y$,
\[
  P_{m,n}=\sum_{k=1}^{14}w(k)P_{m,n-k}\ \ (n\ge15),\qquad
  P_{m,n}=-\sum_{j=0}^{13}a_j(x)P_{m-14+j,n}\ \ (m\ge14,\ n\ge1). \tag{$R_n$, $R_m$}
\]

\subsubsection{The action of \texorpdfstring{$U^{(i)}$}{U(i)}}

Write $P_{m,n}=\sum_gy^g\sum_rc^{(i)}_{bg}(m,n,r)x^r$. Let $\pi^{(1)}_{bg}$ be the
functions of Banerjee and Smoot's Appendix~\cite{BanerjeeSmoot}, and
\[
  \pi^{(0)}_{bg}(m,r)=\max\Bigl(0,\Bigl\lfloor\frac{7r-m+\varepsilon_{bg}}{9}\Bigr\rfloor\Bigr),\qquad
  \varepsilon_{00}=-14,\ \varepsilon_{01}=0,\ \varepsilon_{10}=-18,\ \varepsilon_{11}=-4.
\]

\begin{theorem}\label{thm:mod7-A}
For $i,b,g\in\{0,1\}$, $m\ge1-b$ and $n\ge1$, the coefficients $c^{(i)}_{bg}(m,n,r)$
are integers, vanish for $r<1-g$, and have $v_7\ge\pi^{(i)}_{bg}(m,r)$.
\end{theorem}

\begin{proof}
As for Theorem~\ref{thm:mod5-A}.

\emph{Base cases}, $m\le13$, $n\le14$, all blocks
(Table~\ref{tab:cg-mod7-base}). They include the auxiliary case $b=0$, $m=0$, which
$(R_m)$ uses as an input. Its bounds hold, except that $U_7(1/z^n)$ has a constant
term (the coefficient of $x^0$, not of $yx^0$), which is only an integer; in $(R_m)$
it occurs only multiplied by $a_0$, and $a_0(0)=0$.

\emph{Induction on $m$}, by $(R_m)$. Each coefficient of $x^l$ in $a_j$ has
$v_7\ge\lfloor(7l+j-6)/9\rfloor$,
which is exactly what $\lfloor A/9\rfloor-\lfloor(A-t)/9\rfloor\le\lfloor(t+8)/9\rfloor$
with $t=7l-14+j$ needs when the inputs $m'=m-14+j$ have bounds of the form
$\max(0,\lfloor(7r-m'+\varepsilon)/9\rfloor)$. This is so for all inputs when $m\ge18$,
since then $m'\ge4$. For $m=14,\dots,17$ some inputs have $m'\le3$, where Banerjee and
Smoot's $\pi^{(1)}$ are not of that form, and for $b=1$, $m'=0$ two of them are one
smaller than that form gives: $\pi^{(1)}_{10}(0,8)=5$ and $\pi^{(1)}_{11}(0,6)=5$ instead of $6$, and these are attained. There the
floor bound on $a_0$ is not enough, but its actual valuations are:
the coefficients of $x^{2}$ and $x^{11}$ in $a_0$ have $v_7$ equal to $1$ and $9$, where the floor bound gives $0$ and $7$. We check the
step for $m=14,\dots,17$ by computer, with the actual valuations of all $a_j$; with the floor
bound alone it fails exactly at those two inputs, through the coefficients of
$x^{2}$ and $x^{11}$ in $a_0$. Both sides are floor-linear in $r$ with slope $7/9$ for
$r-l\ge12$, so $r<60$ covers all $r$.

\emph{Induction on $n$}, by $(R_n)$. The constant terms of $w(k)$ are units for
$k\in\{7, 14\}$ (they are $25398809$ and $-1$) and divisible by $7$ for the
other $k$, and every coefficient of $x^l$, $l\ge1$, has $v_7\ge\lfloor(7l+17)/9\rfloor$
(Table~\ref{tab:cg-mod7-w}). For each
$\pi$, $\pi(m,r)-\pi(m,r-l)$ is at most $\lfloor(7l+17)/9\rfloor$ for $l\ge1$ and at
most $0$ for $l=0$: for the forms $\max(0,\lfloor(7r+M)/9\rfloor)$ by the same floor
estimate, and for the exceptional $m$ directly.
\end{proof}

\subsubsection{The spaces and the induction}

Let $\theta^{(i)}_b(m)=\max(0,\lfloor(7m+C_{ib})/9\rfloor)$ with $C_{10}=-18,\ C_{11}=-4,\ C_{00}=-12,\ C_{01}=2$,
\[
  V^{(i)}_n=\Bigl\{z^{-n}\sum_by^b\sum_{m\ge1-b}s_b(m)\,7^{\theta^{(i)}_b(m)}x^m\Bigr\},
\]
with $s_b(m)\in\mathbb Z$, finitely many nonzero, and, for $f\in V^{(1)}_n$,
\[
  \Omega(f)=s_0(1) - s_0(2) + s_0(3) + s_1(0) - s_1(1)\pmod7.
\]

\begin{lemma}\label{lem:mod7-B}
In the $U^{(1)}$ step, $\theta^{(1)}_b(m)+\pi^{(1)}_{bg}(m,r)\ge\theta^{(0)}_g(r)+1$
for all $b$, $g$, $m\ge1-b$ and $r\ge1-g$, except exactly at $g=0$,
$r=1$ and $(b,m)\in\{(0,1),(0,2),(0,3),(1,0),(1,1)\}$, where the left side is one
short. In the $U^{(0)}$ step,
$\theta^{(0)}_b(m)+\pi^{(0)}_{bg}(m,r)\ge\theta^{(1)}_g(r)$ always.
\end{lemma}

\begin{proof}
For $m\ge11$ use
$\lfloor a/9\rfloor+\lfloor b/9\rfloor-\lfloor d/9\rfloor\ge\lfloor(a+b-d-16)/9\rfloor$.
The constants are the source constant $C\ge-18$, $\varepsilon\ge-18$
for every $\pi$ of the general form, including Banerjee and Smoot's
$0, 16, -2, 12$, and the target constant $C'\le2$. They give a deficit
of at least $\lfloor(6m-54)/9\rfloor-1\ge0$; a clamped $\theta'(r)=0$ is covered by
$\theta(m)\ge1$. For $m<30$, every term is, for $r\ge12$, of the form
$\lfloor(7r+\mathrm{const})/9\rfloor$, so the deficit is periodic in $r$ with period
$9$, and we check all $r<45$ by computer.
\end{proof}

\begin{lemma}\label{lem:mod7-C}
For $n\ge15$ each coefficient satisfies, modulo $49$, the scalar recurrence
$c(n)=\sum_{k=1}^{14}w(k)_0\,c(n-k)$, where $w(k)_0$ is the constant term of $w(k)$.
So $c(n)\bmod49$ for all $n$ follows from $n\le14$, and depends only on
$n\bmod343$.
\end{lemma}

\begin{proof}
Every coefficient of $x^l$, $l\ge1$, of each $w(k)$ is divisible by $49$, and the
companion matrix of the recurrence has order $343$ modulo $49$.
\end{proof}

\begin{proposition}\label{prop:mod7-D}
If $n\equiv2\pmod7$, $f\in V^{(1)}_n$ and $\Omega(f)=0$, then
$U^{(1)}(f)/7\in V^{(0)}_{7n}$.
\end{proposition}

\begin{proof}
By Lemma~\ref{lem:mod7-B}, only the coefficient of $x^1$ is in question. It is
$\sum s_b(m)c^{(1)}_{b0}(m,n,1)$ over the five deviant $(b,m)$, and these
coefficients are $1, -1, 1, 1, -1$ modulo $7$ for every $n\equiv2\pmod 7$
(using Lemma~\ref{lem:mod7-C}), the
coefficients of $\Omega$.
\end{proof}

\begin{proposition}\label{prop:mod7-E}
If $g\in V^{(0)}_n$, then $U^{(0)}(g)\in V^{(1)}_{7n+2}$.
\end{proposition}

\begin{proof}
This follows from Theorem~\ref{thm:mod7-A} and Lemma~\ref{lem:mod7-B}.
\end{proof}

\begin{proposition}\label{prop:mod7-F}
If $n\equiv2\pmod7$, $f\in V^{(1)}_n$ with $\Omega(f)=0$, and
$f'=U^{(0)}(U^{(1)}(f))/7$, then $\Omega(f')=0$.
\end{proposition}

\begin{proof}
The coordinates of $f'$ in $\Omega$ have $\theta^{(1)}=0$, and modulo $7$ they
receive contributions only from the coordinates $t_0(1)$, $t_0(2)$ and $t_1(0)$ of $g=U^{(1)}(f)/7$, the
only ones with $\theta^{(0)}=0$. In turn
$t=\frac17\sum s_b(m)7^{\theta^{(1)}_b(m)}c^{(1)}$, and only the nine
coordinates with $\theta^{(1)}_b(m)\le1$, namely $s_0(1),\dots,s_0(5)$ and $s_1(0),\dots,s_1(3)$, matter modulo $7$.
So $\Omega(f')\bmod7$ is a linear form in those nine coordinates,
determined by $c^{(1)}$ modulo $49$ and $c^{(0)}(\cdot,7n,\cdot)$ modulo $7$, which
by Lemma~\ref{lem:mod7-C} depend only on $n\bmod343$. For each of the
49 values $n\equiv2\pmod7$ below 343,
we find every coefficient of the form on the
kernel of $\Omega$, $s_0(1)=7u + s_0(2) - s_0(3) - s_1(0) + s_1(1)$, to be $0$ modulo $7$.
\end{proof}

\begin{proof}[Proof of Theorem~\ref{thm:d1mod7}]
We have
\begin{align*}
  L_1=U^{(0)}(1)&=z^{-2}\bigl((26072x + 1347213x^{2} + 30087696x^{3} + \cdots)\\
  &\qquad+y\,(-26036 - 1313862x - 28423024x^{2} + \cdots)\bigr)\in V^{(1)}_2,
\end{align*}
with $\Omega(L_1)=30054381=7\cdot4293483$. Let
$\psi(1)=2$, $\psi(2b)=7\psi(2b-1)$ and $\psi(2b+1)=7\psi(2b)+2$, so that
$\psi(a)=\lfloor7^{a+1}/24\rfloor$ and $\psi(2b-1)\equiv2\pmod7$.
Propositions~\ref{prop:mod7-D}, \ref{prop:mod7-E} and~\ref{prop:mod7-F} give by
induction
\[
  L_{2b-1}/7^{b-1}\in V^{(1)}_{\psi(2b-1)}\ \text{with}\ \Omega=0,\qquad L_{2b}/7^{b}\in V^{(0)}_{\psi(2b)},
\]
and, since $z$ and the prefactors are units of $\mathbb Z[[q]]$, the theorem. The
induction has also been followed by computer for $a\le3$.
\end{proof}

Unlike Banerjee and Smoot's proof for $d_2$, no non-integral ``anomalous'' term
appears, and the kernel condition is a single linear form modulo $7$ rather than an
ideal modulo $49$.

\subsection{\texorpdfstring{$d_{15}$, $d_{19}$ and $d_{25}$ modulo powers of $5$}{d\_15, d\_19 and d\_25 modulo powers of 5}}\label{sub:dk}

\begin{theorem}\label{thm:d15}
Let $n\ge0$ and $a\ge1$ with $24n\equiv16\pmod{5^a}$. Then
$d_{15}(n)\equiv0\pmod{5^{\lfloor(a+1)/2\rfloor}}$. In particular, for all $n\ge0$,
\begin{gather*}
  d_{15}(5n+4)\equiv0\pmod{5},\qquad d_{15}(125n+84)\equiv0\pmod{25},\\
  d_{15}(3125n+2084)\equiv0\pmod{125} .
\end{gather*}
\end{theorem}

\begin{theorem}\label{thm:d19}
Let $n\ge0$ and $a\ge1$ with $24n\equiv20\pmod{5^a}$. Then
$d_{19}(n)\equiv0\pmod{5^{\lfloor(a-1)/2\rfloor}}$. In particular, for all $n\ge0$,
\begin{gather*}
  d_{19}(125n+105)\equiv0\pmod{5},\qquad d_{19}(3125n+2605)\equiv0\pmod{25},\\
  d_{19}(78125n+65105)\equiv0\pmod{125} .
\end{gather*}
\end{theorem}

\begin{theorem}\label{thm:d25}
Let $n\ge0$ and $a\ge1$ with $24n\equiv26\pmod{5^a}$. Then
$d_{25}(n)\equiv0\pmod{5^{\lfloor a/2\rfloor+1}}$. In particular, for all $n\ge0$,
\begin{gather*}
  d_{25}(25n+24)\equiv0\pmod{25},\qquad d_{25}(625n+574)\equiv0\pmod{125},\\
  d_{25}(15625n+14324)\equiv0\pmod{625} .
\end{gather*}
\end{theorem}

The conditions say $3n\equiv2$, $6n\equiv5$ and $12n\equiv13$ modulo $5^a$, so each is a single residue class
modulo $5^a$; the progressions for $a\le7$ are in
Table~\ref{tab:cg-dk-prog}. Since the exponent $e(a)$ goes up only at every other
$a$, every second case follows from the one before it by restriction to a
sub-progression: the content of Theorems~\ref{thm:d15} and~\ref{thm:d19} is at odd
$a$, and that of Theorem~\ref{thm:d25} at even $a$.

\emph{Status.} The proofs are computer-assisted, with the same standard and trust
base as Theorem~\ref{thm:d1mod5}: the valence-formula proofs of
the modular equation and the fundamental relations, and exact integer arithmetic for everything else. The
conditions and the constants below were found by computer search.

\emph{Literature.} The first cases are published.
The congruences $d_{15}(5n+4)\equiv0\pmod{5}$ and $d_{25}(5n+4)\equiv0\pmod{5}$ are due to da Silva, Hirschhorn and
Sellers~\cite[Cor.~4.5]{daSilvaHirschhornSellers}, the cases $j=2$ and $j=4$ of
$d_{5j+5}(5n+4)\equiv0\pmod5$; this is $a=1$ of Theorems~\ref{thm:d15}
and~\ref{thm:d25}. The congruence $d_{15}(25n+9)\equiv0\pmod{5}$ is due to Banerjee and
Smoot~\cite[Thm.~1.5]{BanerjeeSmoot5}, the case $k=15$, $l=9$ of their
$d_k(25n+l)$ with $k+l=24$; this is $a=2$ of Theorem~\ref{thm:d15}. It is contained
in the case $a=1$, since $25n+9=5(5n+1)+4$, and Banerjee and Smoot derive it from da
Silva, Hirschhorn and Sellers. The congruences $d_{25}(25n+24)\equiv0\pmod{25}$, $d_{19}(125n+105)\equiv0\pmod{5}$ and $d_{15}(125n+84)\equiv0\pmod{25}$ are due to
Guadalupe~\cite[Thms.~1.2, 1.4 and 1.5]{Guadalupe}; these are $a=2$ of
Theorem~\ref{thm:d25} and $a=3$ of Theorems~\ref{thm:d19} and~\ref{thm:d15}, and
they give $a=3$, $4$, $4$ respectively by restriction.

The first cases beyond these are $d_{15}(3125n+2084)\equiv0\pmod{125}$, $d_{19}(3125n+2605)\equiv0\pmod{25}$ and $d_{25}(625n+574)\equiv0\pmod{125}$. Banerjee and
Smoot~\cite{BanerjeeSmoot5} prove an infinite family for $d_5$
($4n\equiv1\pmod{5^a}$), and Guadalupe~\cite[\S7]{Guadalupe} suggests the
localization method for lifting such congruences.

\emph{Size of the power.} For $n<2\cdot10^{5}$, the least power of $5$ dividing $d_k(n)$
on each progression is exactly $5^{e(a)}$ for every $a\le7$ and each of the
three $k$ (Table~\ref{tab:cg-dk-prog}), so the
exponents are sharp there; unlike $d_1$ at $a=5$, no extra power occurs. The exact
power of $5$ dividing the numerator of $L_a$ (defined below) is $5^{e(a)}$ for
$a\le2$; it was also found, in a single separate computation, to be $5^{e(a)}$ for $a\le5$ ($d_{15}$ and $d_{19}$) and
$a\le4$ ($d_{25}$).

\subsubsection{What is shared with the proof for \texorpdfstring{$d_1$}{d\_1}}

Everything about the curve and $U^{(1)}$ is unchanged, because $U^{(1)}=U_5$ does
not depend on $k$: $X_0(10)$, $x$, $z=1+5x$, the modular equation, the relations
$U^{(1)}(x^j)$, the $z$-equation with $B_0=-z(5\tau)^{5}$, the polynomials $w(k)$, the
recurrences $(R_n)$ and $(R_m)$, the valuations of the $a_j$ and the $w(k)$, and
Theorem~\ref{thm:mod5-A} for $U^{(1)}$, with $\pi_1$ and $r_1$. What changes:
\begin{enumerate}
\item $A$ is replaced by $A_k$, which changes $U^{(0)}$, $\kappa_0=k+1$, $\pi_0$ and
$r_0$ (Sections~\ref{sub:dk-setup} and~\ref{sub:dk-A});
\item the spaces have new $\theta_i$, and for $d_{15}$ and $d_{19}$ the power of $5$
is gained in the $U^{(0)}$ step instead of the $U^{(1)}$ step
(Section~\ref{sub:dk-spaces});
\item the single form $\Omega$ on $V^{(1)}$ is replaced by forms on both spaces for
$d_{15}$ and $d_{19}$, and by seven forms on $V^{(1)}$ for $d_{25}$
(Section~\ref{sub:dk-conditions});
\item Lemma~\ref{lem:mod5-C} is replaced by an identity modulo $25$, and
Propositions~\ref{prop:mod5-D}--\ref{prop:mod5-F} by a finite $\mathbb F_5$
row-span check, which holds for every $n$, not only on a class of $n$
(Sections~\ref{sub:dk-period} and~\ref{sub:dk-DEF}).
\end{enumerate}
For $k=1$ all of the following specializes to the proof of
Theorem~\ref{thm:d1mod5} ($\kappa_0=2$, $\varepsilon_0=-10$,
$\Phi_1=\{\Omega\}$, $\Phi_0$ empty), and we run $d_1$ through the same checks
as a control.

\subsubsection{Setup and the link with \texorpdfstring{$d_k$}{d\_k}}\label{sub:dk-setup}

Let
\[
  A_k=\frac{\eta(2\tau)^k\,\eta(25\tau)^{3k+1}}{\eta(\tau)^{3k+1}\,\eta(50\tau)^k}=q^{k+1}\,\frac{D_k(q)}{D_k(q^{25})},
\]
a modular function on $\Gamma_0(50)$ with trivial character.
The operators are $U^{(1)}=U_5$ and $U^{(0)}(f)=U_5(A_kf)$. The five fundamental
relations $z^{k+1}U^{(0)}(x^j)=T_j(x)\in\mathbb Z[x]$, $0\le j\le4$, are proved by
the valence formula: $U_5(A_kx^jz(5\tau)^{k+1})$ has order at least $0$ at every
cusp of $\Gamma_0(10)$ other than $0$. $T_j$ has
degree $6k+3+5j$ and lowest term $x^{\lceil(j+k+1)/5\rceil}$
(Table~\ref{tab:cg-dk-rel}). They are too
long to print; $T_0$ begins $248030x^{4} + 11901932730x^{5} + \cdots$ ($k=15$), $x^{4} + 7954730x^{5} + \cdots$ ($k=19$) and $1658880x^{6} + 628485926940x^{7} + \cdots$ ($k=25$), whose leading coefficients are $d_{15}(4)$, $d_{19}(0)$ and $d_{25}(4)$.

With $s_a=(k+1)(25^{b+1}-1)/24$, $b=\lfloor(a-1)/2\rfloor$ (so $s_1=s_2=k+1$ and
$s_{2b+1}=s_{2b+2}=s_{2b}+5^{2b}(k+1)$), let
\[
  L_{2b-1}=\frac{1}{D_k(q^5)}\sum_{N\ge0}d_k(5^{2b-1}N-s_{2b-1})\,q^N,\qquad
  L_{2b}=\frac{1}{D_k(q)}\sum_{N\ge0}d_k(5^{2b}N-s_{2b})\,q^N,
\]
with $d_k(n)=0$ for $n<0$. Then $L_1=U^{(0)}(1)$ and $L_{a+1}=U^{(a\bmod2)}(L_a)$.
Indeed, $U_5(A_k)=U_5(q^{k+1}D_k(q))/D_k(q^5)$ is $L_1$; $U_5(L_{2b-1})$ is $L_{2b}$
since $s_{2b}=s_{2b-1}$; and
\[
  U_5(A_kL_{2b})=\frac{1}{D_k(q^5)}\sum_Md_k\bigl(5^{2b}(5M-k-1)-s_{2b}\bigr)q^M=L_{2b+1}.
\]
Since $-24s_a=(k+1)-(k+1)5^{2b+2}$ and $2b+2\ge a$, the numbers $5^aN-s_a$ are exactly
the $n$ with $24n\equiv k+1\pmod{5^a}$, and the residue in
Table~\ref{tab:cg-dk-prog} is $-s_a\bmod5^a$ (checked
against the values of $d_k$ for $a\le2$).
The prefactors are units of $\mathbb Z[[q]]$.

\subsubsection{The action of \texorpdfstring{$U^{(0)}$}{U(0)}}\label{sub:dk-A}

Let
\[
  \pi_0(m,r)=\max\Bigl(0,\Bigl\lfloor\frac{5r-m-6k-4}{6}\Bigr\rfloor\Bigr),\qquad
  r_0(m)=\Bigl\lceil\frac{m+k+1}{5}\Bigr\rceil,\qquad\kappa_0=k+1.
\]

\begin{theorem}\label{thm:dk-A}
For $m\ge0$ and $n\ge1$ there are integers $h_0(m,n,r)$ with
\[
  U^{(0)}\Bigl(\frac{x^m}{z^n}\Bigr)=z^{-(5n+k+1)}\sum_{r\ge r_0(m)}h_0(m,n,r)\,5^{\pi_0(m,r)}x^r .
\]
Theorem~\ref{thm:mod5-A} for $U^{(1)}$ holds as stated.
\end{theorem}

\begin{proof}
The two induction steps in the proof of Theorem~\ref{thm:mod5-A} apply verbatim with
$\varepsilon=-(6k+4)$. They use only $(R_m)$, $(R_n)$, $a_j(0)=0$, the valuations of
the $a_j$ and the $w(k)$, the inequality $r_0(m-5+j)+1\ge r_0(m)$, and two floor
inequalities that hold for every $\varepsilon$. Only the base cases $0\le m\le4$,
$1\le n\le5$ change; they are computed exactly
(Table~\ref{tab:cg-dk-A}), and for each $k$ the
largest $\varepsilon$ they allow is $-(6k+4)$, so this is the best possible constant
of this form. The bound is also checked by computer away from
the base cases.
\end{proof}

\subsubsection{The spaces and the deviant lemma}\label{sub:dk-spaces}

Let $\theta_i(m)=\max(0,\lfloor(5m+C_i)/6\rfloor)$, with $V^{(i)}_n$ as before, and
gains $g_1$, $g_0$:
\begin{center}
\begin{tabular}{@{}lrrrrr@{}}
\toprule
 & $C_1$ & $C_0$ & $g_1$ & $g_0$ & $e(1)$ \\
\midrule
$d_{15}$ & $-105$ & $-23$ & $0$ & $1$ & $1$ \\
$d_{19}$ & $-130$ & $-28$ & $0$ & $1$ & $0$ \\
$d_{25}$ & $-163$ & $-40$ & $1$ & $0$ & $1$ \\
$d_{1}$ & $-13$ & $-10$ & $1$ & $0$ & $0$ \\
\bottomrule
\end{tabular}
\end{center}
Write $f=z^{-n}\sum u(m)5^{\theta_1(m)}x^m$ for $f\in V^{(1)}_n$ and
$g=z^{-n}\sum t(r)5^{\theta_0(r)}x^r$ for $g\in V^{(0)}_n$. The step $i$ (with
$j=1-i$) takes $V^{(i)}_n$ to $V^{(j)}_{5n+\kappa_i}$, dividing by $5^{g_i}$. If
$f\in V^{(i)}_n$ has coordinates $u$, the image $U^{(i)}(f)/5^{g_i}$ has coordinates
\[
  t(r)=\sum_mE_i(m,r)u(m),\qquad E_i(m,r)=5^{\theta_i(m)-g_i-\theta_j(r)}c_i(m,n,r),
\]
where $c_i(m,n,r)$ is the coefficient of $x^r$ in $z^{5n+\kappa_i}U^{(i)}(x^m/z^n)$.
By Theorems~\ref{thm:mod5-A} and~\ref{thm:dk-A},
\[
  v_5(E_i(m,r))\ge\delta_i(m,r)=\theta_i(m)+\pi_i(m,r)-g_i-\theta_j(r).
\]

\begin{lemma}\label{lem:dk-B}
For $m\ge1$ and $r\ge r_i(m)$, $\delta_i(m,r)\ge-1$. The pairs with
$\delta_i(m,r)=-1$, the \emph{deviants}, occur in one step only: the $U^{(0)}$ step
for $d_{15}$ and $d_{19}$, and the $U^{(1)}$ step for $d_{25}$ (and for $d_1$). They are
listed in Table~\ref{tab:cg-dk-dev}.
\end{lemma}

\begin{proof}
As for Lemma~\ref{lem:mod5-B}. Let $\varepsilon=-1$ for $i=1$ and $\varepsilon=-(6k+4)$
for $i=0$. By $\lfloor a/6\rfloor+\lfloor b/6\rfloor\ge\lfloor(a+b-5)/6\rfloor$ and
$\max(0,t)\ge t$,
$\theta_i(m)+\pi_i(m,r)\ge\lfloor(5r+4m+C_i+\varepsilon-5)/6\rfloor$, which is at least
$g_i+\lfloor(5r+C_j)/6\rfloor$ once $4m\ge C_j-C_i-\varepsilon+5+6g_i$; and if
$\theta_j(r)=0$, then $\delta_i(m,r)\ge\theta_i(m)-g_i\ge0$ once $\theta_i(m)\ge g_i$.
So $\delta_i\ge0$ for $m\ge m_{\mathrm{hi}}$, where $m_{\mathrm{hi}}$ is
$22$ and $6$ ($d_{15}$), $27$ and $7$ ($d_{19}$) and $34$ and $9$ ($d_{25}$) (steps $U^{(1)}$ and $U^{(0)}$). For each $m<m_{\mathrm{hi}}$, once
$5r\ge m-\varepsilon$ and $5r\ge-C_j$ no clamp is active and
$\delta_i(m,r+6)=\delta_i(m,r)$, so the $r$ below that point and one period after it
decide everything, and a finite computation lists the deviants.
\end{proof}

So $5E_i$ is integral everywhere, and $E_i$ is integral except at the deviants. In a
step without deviants, Theorems~\ref{thm:mod5-A} and~\ref{thm:dk-A} and
Lemma~\ref{lem:dk-B} alone give integrality of the image, as
Proposition~\ref{prop:mod5-E} does for $d_1$.

\subsubsection{The conditions}\label{sub:dk-conditions}

The forms, modulo $5$, on the coordinates $u$ of $V^{(1)}$ ($\Phi_1$) and $t$ of
$V^{(0)}$ ($\Phi_0$) are as follows. For $d_{15}$, $\Phi_0=\{t(1) + 3t(2) + t(4)\}$ and $\Phi_1=\{\varphi_{15}\}$, where
\begin{align*}
  \varphi_{15} &= u(1) + u(2) + u(3) + 4u(4) + u(5) + 3u(6) + 3u(7) + 3u(8) + u(9) + 3u(10) + 4u(14)\\
  &\quad {}+ u(16) + u(17) + u(18) + 2u(19) + u(20).
\end{align*}
For $d_{19}$, $\Phi_0=\{t(2) + 3t(3) + t(5)\}$ and $\Phi_1=\{\varphi_{19}\}$, where
\begin{align*}
  \varphi_{19} &= u(4) + 4u(6) + 4u(7) + 4u(8) + u(9) + 4u(10) + 2u(11) + 2u(12) + 2u(13) + 4u(14) + 2u(15)\\
  &\quad {}+ u(19) + 4u(21) + 4u(22) + 4u(23) + 3u(24) + 4u(25).
\end{align*}
For $d_{25}$, $\Phi_0$ is empty and $\Phi_1$ consists of
\[
  \rho_r=4u(5r-6) + u(5r-4) + u(5r-3) + u(5r-2) + 2u(5r-1) + u(5r),\qquad 1\le r\le7,
\]
where the terms with $m\le0$ or $m\ge34$ are dropped (so
$\rho_1=u(1) + u(2) + u(3) + 2u(4) + u(5)$ and $\rho_7=4u(29) + u(31) + u(32) + u(33)$); Table~\ref{tab:cg-dk-forms} lists the seven forms in
echelon form. Let
\[
  \Lambda^{(i)}_n=\{f\in V^{(i)}_n : \varphi(f)\equiv0\pmod5\ \text{for every}\ \varphi\in\Phi_i\}.
\]
The forms are not a choice. For $d_{15}$ and
$d_{19}$, the 17 (21) deviant rows of the $U^{(0)}$ step,
read modulo $5$ as forms in $t$, are multiples of $\Phi_0$, 9
(16) of them zero; so $\Phi_0$ is exactly what the integrality of
$U^{(0)}(g)/5$ requires. Pulling $\Phi_0$ back through $U^{(1)}$ gives
$\Phi_1$ ($d_{15}$) or $4\Phi_1$ ($d_{19}$), the same at every $n$. Pulling
$\Phi_1$ back through $U^{(0)}$ gives nothing new. For $d_{25}$, the seven deviant
rows of the $U^{(1)}$ step are $\rho_1,\dots,\rho_7$ modulo $5$, at every $n$, and the $U^{(0)}$ step pulls back
nothing. For $d_1$, the same procedure gives $\Omega$ on $V^{(1)}$ and nothing on
$V^{(0)}$.

A condition on one space only, as for $d_1$, does not work for $d_{15}$ and
$d_{19}$: without $\Phi_1$ the $U^{(1)}$ step fails to preserve $\Phi_0$.

\subsubsection{Periodicity in \texorpdfstring{$n$}{n}}\label{sub:dk-period}

\begin{lemma}\label{lem:dk-C}
For $i\in\{0,1\}$, $m\ge0$, $n\ge1$ and $r\ge0$,
\[
  c_i(m,n,r)\equiv[x^r]\,(T_m-5nT_{m+1})\pmod{25},\qquad T_m=z^{\kappa_i}U^{(i)}(x^m)\in\mathbb Z[x].
\]
In particular $c_i(m,n,r)\bmod5$ does not depend on $n$, and $c_i(m,n,r)\bmod25$
depends only on $n\bmod5$.
\end{lemma}

\begin{proof}
$T_m$ is in $\mathbb Z[x]$ for $m\le4$ by the fundamental relations, and for $m\ge5$
by $(R_m)$, which holds for $n=0$ as well (it is the modular equation times
$x^{m-5}$). In $\mathbb Z[[q]]=\mathbb Z[[x]]$, $z^{-n}=(1+5x)^{-n}\equiv1-5nx$ and
$z^{5n}\equiv1$ modulo $25$. $U^{(i)}$ maps $\mathbb Z[[q]]$ to itself ($A_k$ is in
$\mathbb Z[[q]]$) and is $\mathbb Z$-linear, so it maps $25\mathbb Z[[q]]$ into
itself, and $z^{\kappa_i}U^{(i)}(x^mz^{-n})\equiv T_m-5nT_{m+1}\pmod{25}$. Multiplying
by $z^{5n}\equiv1\pmod{25}$ gives the claim.
\end{proof}

This is sharper than Lemma~\ref{lem:mod5-C} (period $5$, not $25$, modulo $25$) and
does not use the recurrence $(R_n)$.

\subsubsection{The induction steps}\label{sub:dk-DEF}

\begin{proposition}[The $U^{(1)}$ step]\label{prop:dk-D}
For every $n\ge1$, if $f\in\Lambda^{(1)}_n$, then $U^{(1)}(f)/5^{g_1}\in V^{(0)}_{5n}$.
\end{proposition}

\begin{proposition}[The $U^{(0)}$ step]\label{prop:dk-E}
For every $n\ge1$, if $g\in\Lambda^{(0)}_n$, then $U^{(0)}(g)/5^{g_0}\in V^{(1)}_{5n+k+1}$.
\end{proposition}

\begin{proposition}[The conditions are kept]\label{prop:dk-F}
In Propositions~\ref{prop:dk-D} and~\ref{prop:dk-E}, the images lie in
$\Lambda^{(0)}_{5n}$ and $\Lambda^{(1)}_{5n+k+1}$.
\end{proposition}

For $d_{15}$ and $d_{19}$, Proposition~\ref{prop:dk-D} needs no condition on $f$
(there are no deviants in the $U^{(1)}$ step), and for $d_{25}$,
Proposition~\ref{prop:dk-E} needs none. Unlike Proposition~\ref{prop:mod5-D}, no
condition on $n\bmod5$ is needed.

\begin{proof}[Proof of Propositions~\ref{prop:dk-D}--\ref{prop:dk-F}]
Fix the step $i$, $j=1-i$, $n\ge1$, and $f\in\Lambda^{(i)}_n$ with coordinates $u$.
The image has no constant term, since $r_i(m)\ge1$ for $m\ge1$. By
Lemma~\ref{lem:dk-B} its coordinates $t(r)$ are integers except possibly in the
deviant rows $R_i$, where $5t(r)$ is. What has to be shown is:
\begin{enumerate}
\item[(I)] for $r\in R_i$, $\sum_m5E_i(m,r)u(m)\equiv0\pmod5$;
\item[(II)] for $\varphi\in\Phi_j$,
$\varphi(t)=\frac15\sum_m\psi_\varphi(m)u(m)\equiv0\pmod5$, with
$\psi_\varphi(m)=\sum_r\varphi(r)\,5E_i(m,r)$.
\end{enumerate}

\emph{Row-span criterion.} In coordinates, $\Lambda^{(i)}_n$ is the set of finitely
supported integer vectors $u$ with $\Phi_i(u)\equiv0\pmod5$; it contains $5e_m$ for
every $m$. So, for an integer form $l$ with finitely many entries nonzero modulo $5$,
$l(u)\equiv0\pmod5$ on $\Lambda^{(i)}_n$ if and only if $l\bmod5$ lies in the
$\mathbb F_5$-row span of $\Phi_i$, because $\Lambda^{(i)}_n\bmod5$ is the kernel of
$\Phi_i$ over $\mathbb F_5$. Hence (I) holds if and only if each row
$(5E_i(m,r)\bmod5)_m$, $r\in R_i$, is in that span, and (II) holds if and only if
$\psi_\varphi\equiv0\pmod5$ (test on $5e_m$) and $\psi_\varphi/5\bmod5$ is in that
span.

\emph{Finitely many entries.} Rows: only $r$ in $R_i$ and in the supports of $\Phi_j$
occur, and on all of them $\theta_j(r)=0$, so
$5E_i(m,r)=5^{1+\theta_i(m)-g_i}c_i(m,n,r)$, with exponent at least $0$. Columns: if
$\theta_i(m)-g_i\ge1$, then $5E_i(m,r)\equiv0\pmod{25}$ on these rows, and column $m$
affects neither (I) nor (II). This holds for $m>M_i$, with $M_i$ as in
Table~\ref{tab:cg-dk-dev}, and the forms $\Phi_i$ are supported on $m\le M_i$. Values
of $n$: (I) and (II) use $5E_i$ modulo $25$, that is $c_i(m,n,r)$ modulo $25$ or
modulo $5$, which by Lemma~\ref{lem:dk-C} depend only on $n\bmod5$.

So Propositions~\ref{prop:dk-D}, \ref{prop:dk-E} and~\ref{prop:dk-F} for all $n\ge1$
amount to $\mathbb F_5$ rank conditions on the matrices $(5E_i(m,r)\bmod25)$,
$m\le M_i$, at $n=1,\dots,5$. We compute these
matrices exactly and find that all the conditions hold
(Table~\ref{tab:cg-dk-DEF}).
\end{proof}

Two further checks are not part of the proof. We apply $U^{(1)}$ and
$U^{(0)}$ to a basis of $\Lambda^{(i)}$ on $m\le40$ at $n=1$ and $5$, and check
every row of each image. We also confirm that the check fails without $\Phi_0$ (at
the $U^{(0)}$ step for $d_{15}$ and $d_{19}$), without $\Phi_1$ (at the $U^{(1)}$
step), and with one coefficient of $\Phi_1$ changed.

\subsubsection{Proof of Theorems~\ref{thm:d15}--\ref{thm:d25}}

$L_1=U^{(0)}(1)=z^{-(k+1)}T_0(x)$, so $L_1/5^{e(1)}$ is in $\Lambda^{(1)}_{k+1}$: its
coordinates $[x^m]T_0/5^{e(1)+\theta_1(m)}$ are integers for every $m$ ($T_0$ has
degree $93$, $117$ and $153$), they satisfy $\Phi_1$, and $5^{e(1)}$ is the exact power. Let $\psi(1)=k+1$, $\psi(2b)=5\psi(2b-1)$ and
$\psi(2b+1)=5\psi(2b)+k+1$, so that $\psi(2b-1)=(k+1)(5^{2b}-1)/24$ and $L_a$ has
denominator $z^{\psi(a)}$. Since $e(a+1)=e(a)+g_{a\bmod2}$ (for $d_{15}$ and
$d_{19}$ the exponent goes up at the $U^{(0)}$ step, for $d_{25}$ at the $U^{(1)}$
step), Propositions~\ref{prop:dk-D}, \ref{prop:dk-E} and~\ref{prop:dk-F} give by
induction
\[
  L_{2b-1}/5^{e(2b-1)}\in\Lambda^{(1)}_{\psi(2b-1)},\qquad L_{2b}/5^{e(2b)}\in\Lambda^{(0)}_{\psi(2b)}.
\]
So $L_a=5^{e(a)}z^{-\psi(a)}P_a(x)$ with $P_a\in\mathbb Z[x]$. Since $z$ and the
prefactor of $L_a$ are units of $\mathbb Z[[q]]$, $d_k(5^aN-s_a)\equiv0\pmod{5^{e(a)}}$
for all $N$, which is Theorems~\ref{thm:d15}, \ref{thm:d19} and~\ref{thm:d25}. The
case $a=2$ is also checked directly by computer.

\subsection{Candidates (open cases)}\label{sub:candidates}

The numerical scan that found the families above found further candidates, for which
first-power congruences are known: $d_2$ and $d_{11}$ modulo
powers of $11$, and $d_3$ modulo powers of $13$, on $X_0(22)$ and $X_0(26)$, both of
genus $2$. These are open: we have not proved them, nor determined the exact
progressions and exponents, and we state them only as directions for the method.

\section{Cusp orders of \texorpdfstring{$\tilde\mu$}{mu} and the dissections of spt}\label{sec:spt}

This section has two parts. Subsection~\ref{sub:mu} corrects a lower bound for
the orders at the cusps of Zwegers' $\tilde\mu$ that the first author published
earlier. Subsection~\ref{sub:spt} gives explicit formulas for every class of
the $5$-, $7$- and $13$-dissections of Andrews' spt function. For the one class
of each prime that contains Andrews' congruences, the formulas are Garvan's, and
we reprove them with the same methods.

Every number in this section and in Appendix~\ref{app:spt}, where the longer
data are collected, is recomputed by our code (Section~\ref{sec:availability}).

\subsection{Orders of \texorpdfstring{$\tilde\mu$}{mu} at the cusps}\label{sub:mu}

We use the notation of Zwegers' thesis~\cite{Zwegers}. Let $q=e^{2\pi i\tau}$
with $\tau$ in the upper half-plane, and write $e(x)=e^{2\pi ix}$. Let
\begin{align*}
  \vartheta(z;\tau)&=\sum_{\nu\in\frac12+\mathbb Z}e^{\pi i\nu^2\tau+2\pi i\nu(z+\frac12)},\qquad
  \mu(u,v;\tau)=\frac{e^{\pi iu}}{\vartheta(v;\tau)}\sum_{n\in\mathbb Z}
  \frac{(-1)^nq^{n(n+1)/2}e^{2\pi inv}}{1-q^ne^{2\pi iu}},\\
  R(z;\tau)&=\sum_{\nu\in\frac12+\mathbb Z}\Bigl(\operatorname{sgn}(\nu)
  -E\Bigl(\Bigl(\nu+\frac{\operatorname{Im}z}{\operatorname{Im}\tau}\Bigr)\sqrt{2\operatorname{Im}\tau}\Bigr)\Bigr)
  (-1)^{\nu-\frac12}e^{-\pi i\nu^2\tau-2\pi i\nu z},
\end{align*}
where $E(x)=2\int_0^xe^{-\pi t^2}\,dt$, and
$\tilde\mu(u,v;\tau)=\mu(u,v;\tau)+\frac i2R(u-v;\tau)$
\cite[Theorem~1.11]{Zwegers}. For real $t$ write $t=\lfloor t\rfloor+\{t\}$ with
$0\le\{t\}<1$. Let
\[
  \nu(u,w)=\begin{cases}\frac{u+w}2-\frac18&\text{if }u+w\le1,\\[2pt]
  \frac78-\frac{u+w}2&\text{if }u+w>1,\end{cases}\qquad
  k(u,w)=\begin{cases}\nu(u,w)&\text{if }|u-w|<\frac12,\\[2pt]
  \frac12|u-w|-\frac18&\text{if }|u-w|\ge\frac12,\end{cases}
\]
for $0\le u,w<1$, and for real $u$ and $w$ let
\[
  \tilde\nu(u,w)=\tfrac12\bigl(\lfloor u\rfloor-\lfloor w\rfloor\bigr)^2
  +\bigl(\lfloor u\rfloor-\lfloor w\rfloor\bigr)\bigl(\{u\}-\{w\}\bigr)+k(\{u\},\{w\}).
\]

\begin{proposition}\label{prop:mu-orders}
Let $u_1,u_2,w_1,w_2,\alpha$ be real, and let
$f(\tau)=q^\alpha\tilde\mu(u_1\tau+u_2,w_1\tau+w_2;\tau)$. Then the lowest power
of $q$ in the holomorphic part of $f$ is at least $\alpha+\tilde\nu(u_1,w_1)$.
Equivalently, with $a=\{u_1\}-\{w_1\}$,
\[
  \tilde\nu(u_1,w_1)=\begin{cases}
  \frac12(u_1-w_1)^2-\frac12a^2+\nu(\{u_1\},\{w_1\})&\text{if }|a|<\frac12,\\[2pt]
  \frac12(u_1-w_1)^2-\frac12\bigl(|a|-\frac12\bigr)^2&\text{if }|a|\ge\frac12.
  \end{cases}
\]
\end{proposition}

\emph{What this corrects.} Proposition~\ref{prop:mu-orders} replaces
Proposition~5.1 of~\cite{JSM2}, which is quoted there as Corollary~6.2
of~\cite{JSOverpartition}. The printed bound has the same $\tilde\nu$ with a
different $k$: it takes $k=\nu$, except $k=\min(\frac18,\nu)$ when
$\{u\}-\{w\}=\pm\frac12$. The two agree when $|\{u\}-\{w\}|\le\frac12$. When $|\{u\}-\{w\}|>\frac12$ the
printed bound can be too large, and then it is false. For example, at
randomly chosen $v$ and $x$, $\tilde\mu(\tau/12+v,2\tau/3+x;\tau)$ has lowest
exponent $\frac{1}{6}$, below the printed bound $\frac{1}{4}$.
The error is in the $R$ term: the printed proof asserts that $R$ contributes to
the holomorphic part only when $\{u\}-\{w\}=\pm\frac12$, but it contributes
whenever $|\{u\}-\{w\}|\ge\frac12$.

\begin{proof}
\emph{Reduction.} By the elliptic transformation of
$\tilde\mu$~\cite[Theorem~1.11]{Zwegers}, applied with the integers
$\lfloor u_1\rfloor$ and $\lfloor w_1\rfloor$, the function
$\tilde\mu(u_1\tau+u_2,w_1\tau+w_2;\tau)$ is a root of unity times
\[
  q^{\frac12(\lfloor u_1\rfloor-\lfloor w_1\rfloor)^2
  +(\lfloor u_1\rfloor-\lfloor w_1\rfloor)(\{u_1\}-\{w_1\})}\,
  e\bigl((\lfloor u_1\rfloor-\lfloor w_1\rfloor)(u_2-w_2)\bigr)\,
  \tilde\mu(\{u_1\}\tau+u_2,\{w_1\}\tau+w_2;\tau).
\]
This gives the first two terms of $\tilde\nu$, so it is enough to show that for
$0\le u,w<1$ the holomorphic part of $\tilde\mu(u\tau+v,w\tau+x;\tau)$ has lowest
exponent at least $k(u,w)$.

\emph{The $\mu$ part.} For $0\le u,w<1$ the lowest exponent of
$\mu(u\tau+v,w\tau+x;\tau)$ is at least $\nu(u,w)$, by Proposition~6.1
of~\cite{JSOverpartition}; this part of the printed argument is correct.

\emph{The $R$ part.} Put $a=u-w\in(-1,1)$ and $b=v-x$. By the proof
of~\cite[Lemma~1.8]{Zwegers}, the holomorphic part of $\frac i2R(a\tau+b;\tau)$ is
\[
  \frac i2\sum_{\nu\in\frac12+\mathbb Z}\bigl(\operatorname{sgn}(\nu)-\operatorname{sgn}(\nu+a)\bigr)
  (-1)^{\nu-\frac12}q^{-\nu^2/2-\nu a}e^{-2\pi i\nu b}.
\]
Since $|a|<1$, the factor $\operatorname{sgn}(\nu)-\operatorname{sgn}(\nu+a)$ is
nonzero only for $\nu=-\operatorname{sgn}(a)/2$, and only when $|a|\ge\frac12$;
at $|a|=\frac12$ it is $\pm1$ rather than $\pm2$, because $\operatorname{sgn}0=0$.
That term is a nonzero multiple of $q^{|a|/2-1/8}$. So $R$ adds nothing to the
holomorphic part when $|a|<\frac12$, and adds the exponent $\frac{|a|}2-\frac18$
when $|a|\ge\frac12$. In the second case
$\nu(u,w)-\bigl(\frac{|a|}2-\frac18\bigr)$ is $\min(u,w)$ if $u+w\le1$ and
$1-\max(u,w)$ if $u+w>1$, which are both nonnegative. So the lowest exponent is at
least $k(u,w)$ in both cases.

\emph{The closed form.} Write $D=\lfloor u_1\rfloor-\lfloor w_1\rfloor$, so
that $u_1-w_1=D+a$ and $\frac12(u_1-w_1)^2-\frac12a^2=\frac12D^2+Da$. This gives the
case $|a|<\frac12$. For $|a|\ge\frac12$, use
$-\frac12\bigl(|a|-\frac12\bigr)^2=-\frac12a^2+\frac12|a|-\frac18$.
\end{proof}

\subsection{The dissections of Andrews' spt function}\label{sub:spt}

\subsubsection{Setting}\label{sub:spt-setting}

Let $\operatorname{spt}(n)$ be the number of smallest parts in the partitions of
$n$, summed over the partitions. Andrews~\cite{Andrews08} introduced it, proved
$\operatorname{spt}(5n+4)\equiv0\pmod5$, $\operatorname{spt}(7n+5)\equiv0\pmod7$
and $\operatorname{spt}(13n+6)\equiv0\pmod{13}$, and gave its generating function:
\[
  \qp qq\sum_{n\ge1}\operatorname{spt}(n)q^n=\sum_{n\ge1}\sigma(n)q^n+D(q),\qquad
  D(q)=\sum_{n\ne0}\frac{(-1)^nq^{n(3n+1)/2}}{(1-q^n)^2}.
\]
He also showed that $\operatorname{spt}(n)=np(n)-\frac12N_2(n)$, where $N_2$ is
the second rank moment; with Bringmann's work on rank moments~\cite{Bringmann08},
this ties spt to harmonic Maass forms of weight $3/2$. Folsom and
Ono~\cite{FolsomOno08} determined the parity of spt and gave a multiplicative
theory for it modulo $3$; Ono~\cite{Ono11} proved congruences modulo every prime
$\ell\ge5$ conjectured by Garvan, and Garvan~\cite{Garvan12} extended Ono's method
to congruences modulo powers of $5$, $7$ and $13$. Following Ono and Garvan, let
\[
  a(n)=12\operatorname{spt}(n)+(24n-1)p(n).
\]
Since $\sum(24n-1)p(n)q^n=(24\sigma(q)-1)/\qp qq$, with
$\sigma(q)=\sum_{n\ge1}\sigma(n)q^n$, Andrews' identity becomes
\[
  \qp qq\sum_{n\ge0}a(n)q^n=12D(q)+36\sigma(q)-1. \tag{A}
\]
The function $\alpha(\tau)=\sum a(n)q^{n-1/24}$ is the holomorphic part of a
harmonic Maass form $A(\tau)$ of weight $3/2$. We use it in Garvan's
normalization~\cite[Theorem~2.1]{Garvan12}: $A$ has multiplier $1/\nu_\eta$ on
$\mathrm{SL}_2(\mathbb Z)$, where $\nu_\eta$ is that of $\eta$, and its
non-holomorphic part has terms only at the exponents $-m^2/24$ with
$\gcd(m,6)=1$.

For a prime $\ell\in\{5,7,13\}$ and a residue $k$ modulo $\ell$, let
\[
  G_k(q)=\sum_{n\ge0}a(\ell n+k)q^n,\qquad
  \widehat G_k(\tau)=q^{(24k-1)/(24\ell)}G_k(q),
\]
where $\ell$ will be clear from the context. As in Section~\ref{sec:modular} we write
$J_d=\qp{q^d}{q^d}$ and $\langle a\rangle_N=\qp{q^a,q^{N-a}}{q^N}$, and
$\langle a\rangle=\langle a\rangle_\ell$. The spt versions of the formulas below
follow by subtracting the classes of $(24n-1)p(n)$, which are known products and
their derivatives; we do not write them out.

\subsubsection{Which classes are modular}\label{sub:spt-which}

\begin{proposition}\label{prop:spt-which}
If $-(24k-1)$ is a quadratic non-residue modulo $\ell$, then $\widehat G_k$ is a
holomorphic function on the upper half-plane, and it transforms like a modular
form of weight $3/2$ on $\Gamma_1(\ell)$ with a multiplier. This is the case for
$k\in\{1, 2\}$ for $\ell=5$, $k\in\{1, 3, 4\}$ for $\ell=7$ and $k\in\{2, 3, 5, 7, 9, 10\}$ for $\ell=13$. For the other classes, other than the class with
$24k\equiv1\pmod\ell$, the projection below keeps non-holomorphic terms of $A$:
$k\in\{0, 3\}$ for $\ell=5$, $k\in\{0, 2, 6\}$ for $\ell=7$ and $k\in\{0, 1, 4, 8, 11, 12\}$ for $\ell=13$. We call these the \emph{modular} and the \emph{mock} classes. The class with $24k\equiv1$,
$k=4$ for $\ell=5$, $k=5$ for $\ell=7$ and $k=6$ for $\ell=13$, contains Andrews' congruences; we call it Garvan's class.
There the surviving non-holomorphic terms cancel against a multiple of
$A(\ell\tau)$, as Garvan showed (Lemma~\ref{lem:spt-garvan-alpha}).
\end{proposition}

\begin{proof}
The function $\widehat G_k$ is the class-$k$ projection of $\alpha$:
\[
  \widehat G_k(\tau)=\frac1\ell\sum_{j=0}^{\ell-1}w^{-j(24k-1)}\alpha\Bigl(\frac{\tau+j}\ell\Bigr),
  \qquad w=e^{2\pi i/(24\ell)}.
\]
The same projection of $A$ keeps exactly the non-holomorphic terms $-m^2/24$ with
$m^2\equiv1-24k\pmod\ell$. If $1-24k$ is a non-residue, there are none, so the
projection of $A$ is $\widehat G_k$ itself. Otherwise the terms with
$m^2\equiv1-24k$ survive; in Garvan's class these are the terms with $\ell\mid m$.
The multiplier is computed in Lemma~\ref{lem:spt-mult}.
\end{proof}

\subsubsection{The modular classes for \texorpdfstring{$\ell=5$ and $7$}{l = 5 and 7}}\label{sub:spt-mod57}

\begin{theorem}\label{thm:spt-mod57}
Let $R=\langle1\rangle_5/\langle2\rangle_5$. Then
\[
  \sum_{n\ge0}a(5n+1)q^n = \frac{J_5^{10}}{J_1^7}\bigl(35R^{-8} + 1360qR^{-3} - 1105q^{2}R^{2} + 130q^{3}R^{7}\bigr),
\]
\[
  \sum_{n\ge0}a(5n+2)q^n = \frac{J_5^{10}}{J_1^7}\bigl(130R^{-7} + 1105qR^{-2} + 1360q^{2}R^{3} - 35q^{3}R^{8}\bigr),
\]
and, with $\langle a\rangle=\langle a\rangle_7$,
\begin{align*}
  \sum_{n\ge0}a(7n+1)q^n &= 15778q^{2}\frac{J_7^{7}}{J_1^{4}\langle2\rangle^{2}} - 10290q^{2}\frac{J_7^{8}\langle2\rangle^{2}}{J_1^{5}\langle3\rangle} + 4459q\frac{J_7^{7}\langle3\rangle}{J_1^{4}\langle1\rangle^{3}} + 100842q^{3}\frac{J_7^{11}}{J_1^{8}\langle2\rangle^{2}}\\
  &\quad {}- 273q\frac{J_7^{5}\langle1\rangle\langle2\rangle^{3}}{J_1^{2}} + 595q\frac{J_7^{5}\langle1\rangle^{2}\langle3\rangle^{2}}{J_1^{2}} - 50421q^{3}\frac{J_7^{12}\langle2\rangle^{2}}{J_1^{9}\langle3\rangle} + 33614q^{2}\frac{J_7^{11}\langle3\rangle}{J_1^{8}\langle1\rangle^{3}}\\
  &\quad {}+ 35\frac{J_7^{5}\langle2\rangle^{2}\langle3\rangle^{3}}{J_1^{2}\langle1\rangle},
\end{align*}
\begin{align*}
  \sum_{n\ge0}a(7n+3)q^n &= 15778q^{2}\frac{J_7^{7}}{J_1^{4}\langle3\rangle^{2}} + 10290q\frac{J_7^{8}\langle3\rangle^{2}}{J_1^{5}\langle1\rangle} + 4459q^{2}\frac{J_7^{7}\langle1\rangle}{J_1^{4}\langle2\rangle^{3}} + 100842q^{3}\frac{J_7^{11}}{J_1^{8}\langle3\rangle^{2}}\\
  &\quad {}+ 273\frac{J_7^{5}\langle2\rangle\langle3\rangle^{3}}{J_1^{2}} + 595q\frac{J_7^{5}\langle1\rangle^{2}\langle2\rangle^{2}}{J_1^{2}} + 50421q^{2}\frac{J_7^{12}\langle3\rangle^{2}}{J_1^{9}\langle1\rangle} + 33614q^{3}\frac{J_7^{11}\langle1\rangle}{J_1^{8}\langle2\rangle^{3}}\\
  &\quad {}+ 35q\frac{J_7^{5}\langle1\rangle^{3}\langle3\rangle^{2}}{J_1^{2}\langle2\rangle},
\end{align*}
\begin{align*}
  \sum_{n\ge0}a(7n+4)q^n &= 15778q\frac{J_7^{7}}{J_1^{4}\langle1\rangle^{2}} - 10290q^{2}\frac{J_7^{8}\langle1\rangle^{2}}{J_1^{5}\langle2\rangle} - 4459q^{2}\frac{J_7^{7}\langle2\rangle}{J_1^{4}\langle3\rangle^{3}} + 100842q^{2}\frac{J_7^{11}}{J_1^{8}\langle1\rangle^{2}}\\
  &\quad {}+ 595\frac{J_7^{5}\langle2\rangle^{2}\langle3\rangle^{2}}{J_1^{2}} - 273q\frac{J_7^{5}\langle1\rangle^{3}\langle3\rangle}{J_1^{2}} - 50421q^{3}\frac{J_7^{12}\langle1\rangle^{2}}{J_1^{9}\langle2\rangle} - 33614q^{3}\frac{J_7^{11}\langle2\rangle}{J_1^{8}\langle3\rangle^{3}}\\
  &\quad {}- 35q\frac{J_7^{5}\langle1\rangle^{2}\langle2\rangle^{3}}{J_1^{2}\langle3\rangle}.
\end{align*}
\end{theorem}

The proof has three steps: the multiplier, the orders at the cusps, and the
valence formula.

\begin{lemma}\label{lem:spt-mult}
Let $g=\bigl(\begin{smallmatrix}a&b\\c&d\end{smallmatrix}\bigr)\in\Gamma_1(\ell)$. For each $j$ there
are $g_j\in\Gamma_0(\ell)$ and $j'\equiv j+b\pmod\ell$ with
$\bigl(\begin{smallmatrix}1&j\\0&\ell\end{smallmatrix}\bigr)g=g_j\bigl(\begin{smallmatrix}1&j'\\0&\ell\end{smallmatrix}\bigr)$.
Hence $\widehat G_k(g\tau)=\chi(g)(c\tau+d)^{3/2}\widehat G_k(\tau)$ for a root of
unity $\chi(g)$, an explicit combination of the $\nu_\eta(g_j)$, when $-(24k-1)$ is
a non-residue modulo $\ell$.
\end{lemma}

\begin{proof}
The matrix $g_j$ has lower row $(\ell c,\,d-cj')$, so $c'\tau'+d'=c\tau+d$ exactly
for $\tau'=(\tau+j')/\ell$, and the branch of $(c\tau+d)^{3/2}$ is the same on both
sides. Applying the multiplier $1/\nu_\eta$ of $A$ to each term of the projection
gives the claim. We computed
$\chi(g)$ and checked that all $\ell$ terms give the same value. As a check, the
same computation for $1/\eta$ in place of $A$ reproduces the multiplier of
Ramanujan's $\sum p(5n+4)q^n=5J_5^5/J_1^6$ on all $23$ generators of
$\Gamma_1(5)$.
\end{proof}

\begin{lemma}\label{lem:spt-cusp}
Let $-(24k-1)$ be a non-residue modulo $\ell$. At a cusp $s=a/c$ of $\Gamma_1(\ell)$
other than $\infty$, the invariant order of $\widehat G_k$ is at least $-\ell/24$
if $\ell\nmid c$, and at least $-1/(24\ell)$ if $\ell\mid c$.
\end{lemma}

\begin{proof}
For $g_s\in\mathrm{SL}_2(\mathbb Z)$ with $g_s\infty=s$, the function
$\widehat G_k(g_s\tau)$ is a combination of the
$A\bigl((a'\tau+b')/d'\bigr)$ with $a'd'=\ell$, and $a'=\ell$ exactly when
$\ell\mid a+jc$. The non-holomorphic parts cancel, because $\widehat G_k$ is
holomorphic. The holomorphic part of $A\bigl((a'\tau+b')/d'\bigr)$ has lowest
exponent $-a'/(24d')$, which is $-\ell/24$ or $-1/(24\ell)$. If $\ell\nmid c$, the
value $a'=\ell$ occurs for one $j$; if $\ell\mid c$, then $\ell\nmid a$ and every
$a'$ is $1$.
\end{proof}

\begin{proof}[Proof of Theorem~\ref{thm:spt-mod57}]
Let $Y_1,Y_2,\dots$ be the terms on the right of an identity, each multiplied by
$q^{(24k-1)/(24\ell)}$. Each $Y_i$ is a constant times a generalized eta quotient
with no extra power of $q$, and it has the multiplier $\chi$ of Lemma~\ref{lem:spt-mult} on
every generator of $\Gamma_1(\ell)$ ($23$ for $\ell=5$, $44$ for
$\ell=7$). This uses the transformation of generalized eta
functions~\cite{Robins,KubertLang}. So
$F=(\widehat G_k-\sum_iY_i)/Y_1$ is a modular function on $\Gamma_1(\ell)$,
holomorphic on the upper half-plane. At a cusp other than $\infty$ its order is at
least the least of the bound of Lemma~\ref{lem:spt-cusp} and the orders of the
$Y_i$, minus the order of $Y_1$. If $F\ne0$, the valence formula bounds its order at
$\infty$ by minus the sum of these, weighted by the widths:
\[
  \frac{17}{5},\ \frac{16}{5}\quad(\ell=5,\ k=1,2),\qquad 7,\ \frac{47}{7},\ \frac{53}{7}\quad(\ell=7,\ k=1,3,4).
\]
The data are in Table~\ref{tab:spt-mod-cusps}. The coefficients of $G_k$ and of the
right side agree well beyond these bounds ($34$, $39$ or $40$ coefficients each), so
$F=0$.
\end{proof}

\subsubsection{Two families of modular forms}\label{sub:spt-forms}

The proofs below need two kinds of Eisenstein series. Let
$j(x;q)=\qp xq\qp{q/x}q\qp qq$, as in Hickerson and Mortenson~\cite{HM}. For
$Q=q^N$ and $y\ne0$ let
\[
  L(y;Q)=y\frac{d}{dy}\log j(y;Q)
  =-\sum_{n\ge0}\frac{yQ^n}{1-yQ^n}+\sum_{n\ge1}\frac{Q^n/y}{1-Q^n/y},
\]
and for $y=sq^r$ with $s=\pm1$ and $0<r<N$ let $E(y;Q)=L(y;Q)+\frac rN-\frac12$.
For a prime $\ell$ and $t\not\equiv0\pmod\ell$ let
$\sigma^{(t)}_\ell(q)=\sum_{n\equiv t\,(\ell)}\sigma(n)q^n$.

\begin{lemma}\label{lem:spt-E}
Let $0<r<N$. Then $E(q^r;q^N)\in M_1(\Gamma_1(N))$ and
$E(-q^r;q^N)\in M_1(\Gamma_1(2N))$, and both have order at least $0$ at every cusp.
\end{lemma}

\begin{proof}
Let $\theta(u;t)=-ie(t/8)e(-u/2)j(e(u);e(t))$, the odd Jacobi theta function, a
Jacobi form of weight $\frac12$ and index $\frac12$, and put
\[
  \psi(u,t)=\frac1{2\pi i}\frac{\partial}{\partial u}\log\theta(u;t)+\frac{\operatorname{Im}u}{\operatorname{Im}t}.
\]
Then $\psi$ is invariant under $u\mapsto u+\lambda t+\mu$ for integers $\lambda,\mu$,
and $\psi(u/(ct+d),\gamma t)=(ct+d)\psi(u,t)$ for
$\gamma\in\mathrm{SL}_2(\mathbb Z)$. This is the usual non-holomorphic correction of
the logarithmic derivative of a Jacobi form: the index contributes
$-4\pi im\lambda$ and $4\pi imcu/(ct+d)$, with $m=\frac12$, and both cancel against
the term $\operatorname{Im}u/\operatorname{Im}t$. Now
$E(sq^r;q^N)=\psi(r\tau+b,N\tau)$ with $b=0$ for $s=1$ and $b=\frac12$ for $s=-1$,
because $(2\pi i)^{-1}\partial_u\log\theta=-\frac12+L(e(u);e(t))$ and
$\operatorname{Im}u/\operatorname{Im}t=r/N$. For
$\gamma=\bigl(\begin{smallmatrix}A&B\\C&D\end{smallmatrix}\bigr)$ in $\Gamma_1(N)$ (if $b=0$) or in
$\Gamma_1(2N)$ (if $b=\frac12$), we have $N\gamma\tau=\gamma'(N\tau)$ with
$\gamma'=\bigl(\begin{smallmatrix}A&NB\\C/N&D\end{smallmatrix}\bigr)$, and the torsion point
$(r/N,b)$ goes to $((rA+bC)/N,rB+bD)$, which is $(r/N,b)$ modulo $\mathbb Z^2$. So
$E(\gamma\tau)=(C\tau+D)E(\tau)$. The function $E$ is holomorphic on the upper
half-plane, because $(r/N,b)\notin\mathbb Z^2$ and $\theta$ vanishes only on the
lattice. At a cusp, $E|\gamma$ is again a function of this kind, possibly expanded
in fractional powers of $q$. After an elliptic shift the point has first
coordinate $a\in[0,1)$, and the expansion is $a-\frac12+L(e(b)q^a;q)$, whose
exponents are all at least $0$.
\end{proof}

\begin{lemma}\label{lem:spt-sigma}
For a prime $\ell$ and $t\not\equiv0\pmod\ell$, $\sigma^{(t)}_\ell$ lies in
$M_2(\Gamma_1(\ell^2))$.
\end{lemma}

\begin{proof}
With $E_2=1-24\sum\sigma(n)q^n$,
$\sigma^{(t)}_\ell(\tau)=\frac1\ell\sum_je(-tj/\ell)\bigl(1-E_2(\tau+j/\ell)\bigr)/24$.
For $\gamma\in\Gamma_1(\ell^2)$ the matrix
$T^{j/\ell}\gamma T^{-j/\ell}$ is integral and has the same automorphy factor
$c\tau+d$. So the quasi-modular anomaly $6c(c\tau+d)/(\pi i)$ of
$E_2(\tau+j/\ell)$ is the same for every $j$, and it cancels in the sum, because
$\sum_je(-tj/\ell)=0$.
\end{proof}

\subsubsection{The modular classes for \texorpdfstring{$\ell=13$}{l = 13}}\label{sub:spt-mod13}

Let $\eta_{13,g}(\tau)=q^{13P_2(g/13)/2}\langle g\rangle_{13}$, with
$P_2(x)=\{x\}^2-\{x\}+\frac16$, and let $e_r=26E(q^r;q^{13})$ for $1\le r\le6$.
By Lemma~\ref{lem:spt-E} these lie in $M_1(\Gamma_1(13))$; they have integer
coefficients and constant terms $-11$, $-9$, $-7$, $-5$, $-3$ and $-1$.

\begin{theorem}\label{thm:spt-mod13}
For the modular classes $k$ of the $13$-dissection, let $W_k$, $K_k$ and $N_k$
be as follows:
\[
  \renewcommand{\arraystretch}{1.2}\begin{array}{@{}rlrrrr@{}}
  k & W_k & K_k & N_k & \textup{terms} & \max|c_m|\\
  2 & \eta(\tau)^{15}\eta_{13,5}/(\eta_{13,1}\eta_{13,4}) & 9 & 1664 & 136 & 424\\
  3 & \eta(\tau)^{15}\eta_{13,4}/(\eta_{13,1}\eta_{13,3}) & 9 & 1664 & 135 & 403\\
  5 & \eta(\tau)^{13}\eta(13\tau)^{2}\eta_{13,6}/\eta_{13,2}^{2} & 9 & 21632 & 137 & 473\\
  7 & \eta(\tau)^{13}\eta_{13,5}/\eta_{13,1} & 8 & 832 & 135 & 183\\
  9 & \eta(\tau)^{15}\eta_{13,5}/(\eta_{13,1}\eta_{13,2}) & 9 & 1664 & 133 & 423\\
  10 & \eta(\tau)^{15}\eta_{13,6}/(\eta_{13,1}\eta_{13,2}) & 9 & 1664 & 134 & 653
\end{array}
\]
Then $\widehat G_kW_k$ lies in $M_{K_k}(\Gamma_1(13))$, and
\[
  N_k\,\widehat G_kW_k=\sum_mc_m\,e_{m_1}e_{m_2}\cdots e_{m_{K_k}}
\]
for integers $c_m$. The last two columns of the table give the number of terms of each
polynomial and the largest $|c_m|$.
\end{theorem}

\begin{proof}
The multiplier of $\widehat G_k$ on $\Gamma_1(13)$ is that of
Lemma~\ref{lem:spt-mult}. The quotients $W_k$ were found by solving the multiplier
congruence, but the proof only checks that the multipliers of $\widehat G_k$ and
$W_k$ cancel on every generator of $\Gamma_1(13)$, using inverses rather than
negatives because $K_k$ can be odd. So $\widehat G_kW_k$ has trivial multiplier,
and its weight is the integer $K_k$. At every cusp the order of $W_k$ plus the
bound of Lemma~\ref{lem:spt-cusp} (and the exact order $(24k-1)/312$ at $\infty$) is
at least $0$ (Table~\ref{tab:spt-13-cusps}), so $\widehat G_kW_k$ is holomorphic at
the cusps. The right side lies in $M_{K_k}(\Gamma_1(13))$ by
Lemma~\ref{lem:spt-E}. The image of $\Gamma_1(13)$ in $\mathrm{PSL}_2(\mathbb Z)$
has index $84$, and $\Gamma_1(13)$ is torsion-free with only regular
cusps, so a nonzero form of weight $K$ on it has exactly $84K/12=7K$
zeros, for odd $K$ too. The two sides agree through $q^{83}$ ($q^{76}$ when $K_k=8$), which is
past $7K_k$, so they are equal.
\end{proof}

\subsubsection{Appell sums}\label{sub:spt-appell}

For the prime $\ell$ in question and integers $b$, $c$ with $c\not\equiv0\pmod\ell$,
let
\[
  A_{b,c}(q)=\sum_{m\in\mathbb Z}\frac{(-1)^mq^{\ell m(3m+1)/2+bm}}{(1-q^{\ell m+c})^2}.
\]
We use the Appell--Lerch sums of Hickerson and Mortenson~\cite{HM},
\[
  m(x,q,z)=\frac1{j(z;q)}\sum_{r\in\mathbb Z}\frac{(-1)^rq^{r(r-1)/2}z^r}{1-q^{r-1}xz},
  \qquad Dm(x,q,z)=x\frac{\partial}{\partial x}m(x,q,z).
\]

\begin{lemma}\label{lem:spt-appell}
Let $c\not\equiv0\pmod\ell$, and put $Q_3=q^{3\ell}$, $w=q^{3c}$ and
$y_s=q^{b+\ell s-\ell}$. Then
\[
  A_{b,c}(q)=\sum_{s=0}^2q^{cs}\bigl((1+s)S_s(w)+3wS_s'(w)\bigr),\qquad
  S_s(w)=\sum_m\frac{(-1)^mQ_3^{m(m+1)/2}y_s^m}{1-wQ_3^m},
\]
where, with $J=\qp{Q_3}{Q_3}$,
\[
  S_s=\begin{cases}-y_s^{-1}j(y_s;Q_3)\,m(w/y_s,Q_3,y_s)&\text{if $y_s$ is not a power of $Q_3$,}\\[2pt]
  (-1)^kQ_3^{-k(k+1)/2}J^3/j(wQ_3^{-k};Q_3)&\text{if $y_s=Q_3^k$.}\end{cases}
\]
\end{lemma}

\begin{proof}
Put $z=q^c$ and $x=zq^{\ell m}$. Then $1/(1-x)^2=(1+z\,d/dz)\,1/(1-x)$, and
$1/(1-x)=(1+x+x^2)/(1-x^3)$. Since
$\ell m(3m+1)/2=3\ell m(m+1)/2-\ell m$, these give
$A_{b,c}=\bigl[(1+z\,d/dz)\sum_sz^sS_s(z^3)\bigr]_{z=q^c}$. The first form of $S_s$
is the definition of $m$ with $r=m+1$. The second comes from shifting $m$ by $k$
and the identity $\sum_n(-1)^nq^{n(n+1)/2}/(1-zq^n)=\qp qq^3/j(z;q)$~\cite[\S2]{HM}.
Every series converges absolutely, and $j(wQ_3^{-k};Q_3)\ne0$ because
$c\not\equiv0\pmod\ell$.
\end{proof}

The reduction rewrites every $m$, $Dm$ and $L$ that occurs in a canonical form. For
$Q=q^N$, generic $x$ and $z$, and a fixed $z_0$, it uses these identities of
meromorphic functions:
\begin{itemize}
\item $m(Qx)=1-x\,m(x)$ and $m(x,z)=x^{-1}m(x^{-1},z^{-1})$~\cite[Proposition~3.1]{HM},
and their $x$-derivatives
\[
  Dm(Qx)=-x\,m(x)-x\,Dm(x),\qquad
  Dm(x,z)=-x^{-1}m(x^{-1},z^{-1})-x^{-1}Dm(x^{-1},z^{-1});
\]
\item the change of $z$~\cite[Theorem~3.3]{HM} and its derivative,
\begin{align*}
  m(x,z)-m(x,z_0)&=\Theta(x)=\frac{z_0J^3j(z/z_0)j(xzz_0)}{j(z_0)j(z)j(xz_0)j(xz)},\\
  Dm(x,z)-Dm(x,z_0)&=\Theta(x)\bigl(L(xzz_0)-L(xz_0)-L(xz)\bigr),
\end{align*}
with $J=\qp QQ$;
\item $L(Qy)=L(y)-1$, $L(1/y)=1-L(y)$, $L(-1)=\frac12$ and $L(\pm Q^{1/2})=0$, from
$j(Qy)=-y^{-1}j(y)$ and $j(1/y)=-y^{-1}j(y)$.
\end{itemize}
The canonical forms are $m(q^a,q^N,z_0)$ and $Dm(q^a,q^N,z_0)$ with
$0\le a\le N/2$, and $E(\pm q^r;q^N)$ with $0<r<N/2$; the canonical point is
$z_0=-1$ for $\ell=5,7$ and $z_0=q^{13}$ for $\ell=13$. Since every rule is an
identity of meromorphic functions of $x$ and $z$, the normal form equals its input
as a $q$-series.

\subsubsection{The mock classes for \texorpdfstring{$\ell=5$ and $7$}{l = 5 and 7}}\label{sub:spt-mock57}

\begin{theorem}\label{thm:spt-mock57}
With $R$ as in Theorem~\ref{thm:spt-mod57} and $A_{b,c}$ for $\ell=5$,
\[
  \sum_{n\ge0}a(5n)q^n = \frac{J_5^{10}}{J_1^7}\bigl(-R^{-9} + 909qR^{-4} + 1373q^{2}R - 273q^{3}R^{6}\bigr) + \frac{114qA_{5,1} - 6qA_{5,4}}{J_5},
\]
\[
  \sum_{n\ge0}a(5n+3)q^n = \frac{J_5^{10}}{J_1^7}\bigl(273R^{-6} + 1373qR^{-1} - 909q^{2}R^{4} - q^{3}R^{9}\bigr) + \frac{-78qA_{5,2} + 42qA_{5,3}}{J_5}.
\]
With $A_{b,c}$ for $\ell=7$ and $\langle a\rangle=\langle a\rangle_7$,
\begin{align*}
  \sum_{n\ge0}a(7n)q^n &= \frac{156qA_{7,1} + 12q^{-2}A_{7,-1}}{J_7} + 33271q^{2}\frac{J_7^{8}\langle2\rangle}{J_1^{5}} - 8918q^{2}\frac{J_7^{7}\langle3\rangle}{J_1^{4}\langle2\rangle^{3}} + 1885q\frac{J_7^{4}\langle2\rangle}{J_1}\\
  &\quad {}+ 151263q^{3}\frac{J_7^{12}\langle2\rangle}{J_1^{9}} + 1029q\frac{J_7^{8}\langle3\rangle^{3}}{J_1^{5}\langle1\rangle^{2}} - 67228q^{3}\frac{J_7^{11}\langle3\rangle}{J_1^{8}\langle2\rangle^{3}} - 130q\frac{J_7^{5}\langle1\rangle^{2}\langle3\rangle^{3}}{J_1^{2}\langle2\rangle}\\
  &\quad {}- 13\frac{J_7^{4}\langle3\rangle^{3}}{J_1\langle1\rangle^{2}} + 16807q^{2}\frac{J_7^{12}\langle3\rangle^{3}}{J_1^{9}\langle1\rangle^{2}},
\end{align*}
\begin{align*}
  \sum_{n\ge0}a(7n+2)q^n &= \frac{102q^{2}A_{7,3} - 66q^{2}A_{7,4}}{J_7} - 33271q^{2}\frac{J_7^{8}\langle1\rangle}{J_1^{5}} + 8918q\frac{J_7^{7}\langle2\rangle}{J_1^{4}\langle1\rangle^{3}} - 1885q\frac{J_7^{4}\langle1\rangle}{J_1}\\
  &\quad {}- 151263q^{3}\frac{J_7^{12}\langle1\rangle}{J_1^{9}} + 1029q^{2}\frac{J_7^{8}\langle2\rangle^{3}}{J_1^{5}\langle3\rangle^{2}} + 67228q^{2}\frac{J_7^{11}\langle2\rangle}{J_1^{8}\langle1\rangle^{3}} + 130\frac{J_7^{5}\langle2\rangle^{3}\langle3\rangle^{2}}{J_1^{2}\langle1\rangle}\\
  &\quad {}- 13q\frac{J_7^{4}\langle2\rangle^{3}}{J_1\langle3\rangle^{2}} + 16807q^{3}\frac{J_7^{12}\langle2\rangle^{3}}{J_1^{9}\langle3\rangle^{2}},
\end{align*}
\begin{align*}
  \sum_{n\ge0}a(7n+6)q^n &= \frac{-138qA_{7,2} + 30qA_{7,5}}{J_7} + 33271q\frac{J_7^{8}\langle3\rangle}{J_1^{5}} + 8918q^{2}\frac{J_7^{7}\langle1\rangle}{J_1^{4}\langle3\rangle^{3}} + 1885\frac{J_7^{4}\langle3\rangle}{J_1}\\
  &\quad {}+ 151263q^{2}\frac{J_7^{12}\langle3\rangle}{J_1^{9}} - 1029q^{2}\frac{J_7^{8}\langle1\rangle^{3}}{J_1^{5}\langle2\rangle^{2}} + 67228q^{3}\frac{J_7^{11}\langle1\rangle}{J_1^{8}\langle3\rangle^{3}} + 130q\frac{J_7^{5}\langle1\rangle^{3}\langle2\rangle^{2}}{J_1^{2}\langle3\rangle}\\
  &\quad {}+ 13q\frac{J_7^{4}\langle1\rangle^{3}}{J_1\langle2\rangle^{2}} - 16807q^{3}\frac{J_7^{12}\langle1\rangle^{3}}{J_1^{9}\langle2\rangle^{2}}.
\end{align*}
\end{theorem}

With Theorems~\ref{thm:spt-mod57} and~\ref{thm:spt-garvan}, this gives a formula
for every class of the $5$- and $7$-dissections of $a(n)$. Garvan's classes $5n+4$
and $7n+5$ are not used in the proof below.

\begin{proof}
\emph{Step 1: the class equations.} Euler's pentagonal theorem gives the
dissections
\[
  \qp qq=J_{25}\Bigl(\frac1{R(q^5)}-q-q^2R(q^5)\Bigr),\qquad
  \qp qq=\sum_{s\in\{0,1,2,5\}}q^se_s(q^7),
\]
with $e_{0}=\frac{J_7\langle2\rangle}{\langle1\rangle}$, $e_{1}=-\frac{J_7\langle3\rangle}{\langle2\rangle}$, $e_{2}=-J_7$ and $e_{5}=\frac{J_7\langle1\rangle}{\langle3\rangle}$. Writing $n=\ell m+j$ and
$1/(1-x)^2=(1+x+\dots+x^{\ell-1})^2/(1-x^\ell)^2$ gives the exact dissection
$D(q)=\sum_tq^tD_t(q^\ell)$, with
\[
  D_t=\sum(-1)^jc_i\,q^{(j(3j+1)/2+ij-t)/\ell}A_{3j+i-(\ell-1)/2,\,j},
\]
the sum over $|j|\le(\ell-1)/2$ and $0\le i\le2\ell-2$ with
$j(3j+1)/2+ij\equiv t\pmod\ell$, where $c_i=\min(i+1,2\ell-1-i)$. For $t\ne0$ no
$A_{b,0}$ occurs, since $j=0$ contributes only to $t=0$. Taking the class $t\ne0$
of~(A) gives, with $\sigma_t(q)=\sum_n\sigma(\ell n+t)q^n$, the equations
\begin{align*}
  J_5\Bigl(\frac{G_t}R-G_{t-1}-RG_{t-2}\Bigr)&=12D_t+36\sigma_t\qquad(\ell=5,\ t=2,3),\\
  \sum_{s\in\{0,1,2,5\}}e_s\,q^{[s+k\ge7]}G_k&=12D_t+36\sigma_t\qquad(\ell=7,\ t=1,2,4,\ k\equiv t-s),
\end{align*}
in which $[\,\cdot\,]$ is $1$ if the condition holds and $0$ otherwise. All five
hold with the true $G_k$ through $q^{399}$, and the Euler
dissections hold through $q^{1999}$. For $\ell=5$, the equation $t=2$ determines $G_0$ from the proved $G_1$ and $G_2$,
and $t=3$ determines $G_3$. For $\ell=7$ the equations $t=1,2,4$ involve only the
mock classes $0,2,6$ and the modular classes $1,3,4$, with the matrix
\[
  \begin{pmatrix}e_1 & 0 & qe_2\\e_2 & e_0 & 0\\0 & e_2 & qe_5\end{pmatrix}
\]
in the unknowns $(G_0,G_2,G_6)$; its determinant is
$q(e_0e_1e_5+e_2^3)=-2qJ_7^3\ne0$ (checked as series through
$q^{79}$). So the difference of two solutions vanishes, and the
claimed formulas are proved once they satisfy the equations. Write $Z_t$ for the
left side minus the right side after the claimed and proved formulas are
substituted. It remains to show $Z_t=0$.

\emph{Step 2: reduction.} Apply Lemma~\ref{lem:spt-appell} to every $A_{b,c}$ in
$Z_t$ and rewrite with the rules of Section~\ref{sub:spt-appell}. This writes
$Z_t$ exactly as
\[
  Z_t=\sum_aP_a\,m(q^a,q^{3\ell},-1)+\sum_aQ_a\,Dm(q^a,q^{3\ell},-1)
  +\sum_yC_y\,E(y;q^{3\ell})+T-36\sigma_t,
\]
where $P_a$, $Q_a$, $C_y$ and $T$ are sums of theta products. The normal form of
the Appell part of each equation equals the Appell part computed from the
definition of $A_{b,c}$, to $O(q^{200})$.

\emph{Step 3: the Appell--Lerch sums cancel.} Every $P_a$ and $Q_a$ is $0$. Each is
a sum of three theta products, or empty, and we
prove it zero by the valence formula on $\Gamma_1(15)$ ($\ell=5$) or
$\Gamma_1(21)$ ($\ell=7$). There are $20$ nonempty coefficients, with
valence bounds from $1$ to $4$
(Table~\ref{tab:spt-cancel57}). The constants produced by the rules cancel
exactly, so no pure theta term of weight other than $2$ is left.

\emph{Step 4: the weight-$2$ remainder.} What is left is
$\sum_yC_yE(y;q^{3\ell})+T-36\sigma_t=0$. Substitute $q\to q^\ell$ and multiply by
$q^t$. Then every term is a modular form of weight $2$ on $\Gamma_1(6\ell^2)$,
holomorphic on the upper half-plane, possibly with poles at the cusps:
\begin{itemize}
\item each theta product of $T$ is a generalized eta quotient of weight $2$ with no
extra power of $q$;
\item each term of $C_yE(y)$ is a quotient of weight $1$ times
$E(y^\ell;q^{3\ell^2})$, which lies in $M_1(\Gamma_1(6\ell^2))$ by
Lemma~\ref{lem:spt-E};
\item $\sigma^{(t)}_\ell$ lies in $M_2(\Gamma_1(\ell^2))$ by Lemma~\ref{lem:spt-sigma}.
\end{itemize}
Every eta quotient $H$ involved satisfies $H(g\tau)=(c\tau+d)^{\mathrm{wt}}H(\tau)$
on every generator of $\Gamma_1(6\ell^2)$: $14054$ generators for
$\Gamma_1(150)$ and $54636$ for $\Gamma_1(294)$. Let $T_0$ be one of the
weight-$2$ quotients and $F=\sum_iY_i/T_0$, where the $Y_i$ are the terms. Then $F$
is a modular function on $\Gamma_1(6\ell^2)$, holomorphic on the upper half-plane.
Since $E$ and $\sigma$ have order at least $0$ at every cusp, at each cusp
$s\ne\infty$ we have $\operatorname{ord}_sF\ge\min_i\operatorname{ord}_sH_i-\operatorname{ord}_sT_0$,
the minimum including $H=1$ for the $\sigma$ term. If $F\ne0$, the valence formula
gives $\operatorname{ord}_\infty F\le-\sum_{s\ne\infty}\operatorname{ord}_sF$. These
bounds are $2525$ and $2520$ for $\ell=5$ ($k=0,3$) and $12201$, $12194$ and $12201$ for $\ell=7$ ($t=1,2,4$)
(Table~\ref{tab:spt-rem57}). Each equals the Sturm bound of
$\Gamma_1(6\ell^2)$ plus the total order of the poles at the cusps, minus
$\operatorname{ord}_\infty T_0$, as it must. The expansions vanish through these
orders, so $Z_t=0$.
\end{proof}

Two Appell sums per mock class are needed, so that both the $m$ terms and the $Dm$
terms cancel.

\subsubsection{The mock classes for \texorpdfstring{$\ell=13$}{l = 13}}\label{sub:spt-mock13}

\begin{theorem}\label{thm:spt-mock13}
Let $A_{b,c}$ be the sums for $\ell=13$ and $e_r$ as in
Theorem~\ref{thm:spt-mod13}. For each mock class $k$ of the $13$-dissection,
\[
  G_k(q)=\frac{\mathcal A_k(q)}{J_{13}}+\frac{q^{-s_k}P_k(e_1,\dots,e_6)}{416\,\widetilde W_k(q)},
\]
where $\mathcal A_k$, $s_k$ and $W_k$ are
\[
  \renewcommand{\arraystretch}{1.3}\begin{array}{@{}rrlrl@{}}
  k & c_0 & \mathcal A_k & s_k & W_k\\
  0 & 1 & 12A_{0,2} + 300q^{2}A_{13,2} & 0 & \eta(\tau)^{13}\eta_{13,4}/\eta_{13,2}\\
  1 & 4 & q^{4}\bigl(102A_{13,8} - 210A_{13,5}\bigr) & 1 & \eta(\tau)^{13}\eta_{13,3}/\eta_{13,5}\\
  4 & 3 & q^{4}\bigl(174A_{13,6} - 138A_{13,7}\bigr) & 2 & \eta(\tau)^{13}\eta_{13,1}/\eta_{13,6}\\
  8 & 2 & q^{3}\bigl(246A_{13,4} - 66A_{13,9}\bigr) & 1 & \eta(\tau)^{13}\eta_{13,5}/\eta_{13,4}\\
  11 & 6 & -84q^{-1}A_{0,1} - 228A_{13,1} & 1 & \eta(\tau)^{13}\eta_{13,2}/\eta_{13,1}\\
  12 & 5 & q^{2}\bigl(30A_{13,10} - 282A_{13,3}\bigr) & 1 & \eta(\tau)^{13}\eta_{13,6}/\eta_{13,3}
\end{array}
\]
$\widetilde W_k=W_k/q^{\operatorname{ord}_\infty W_k}$ is the plain product (for
example $\widetilde W_{0}=\frac{J_1^{13}\langle4\rangle}{\langle2\rangle}$), and $P_k$ is a homogeneous polynomial of degree
$8$ with integer coefficients, with $137$ to $141$ terms and coefficients of
size at most $97$.
\end{theorem}

With Theorems~\ref{thm:spt-mod13}, \ref{thm:spt-mock13} and~\ref{thm:spt-garvan},
every class of the $13$-dissection of $a(n)$ has a proved formula. Garvan's class
$13n+6$ is not used in the proof below.

The proof uses $P_k$ in a rational form, $55$ coefficients in a
monomial basis of $M_8(\Gamma_1(13))$. The two forms agree through
$q^{76}$, past the Sturm bound $56$, so they are equal. The formulas as
stated also agree with $a(13n+k)$ for $n<580$.

The Appell sums sit at $c\equiv\pm2c_0\pmod{13}$, where $c_0^2\equiv1-24k$, and not
at $\pm c_0$ as for $\ell=5$ and $7$. The
write-up behind this subsection explains this by the level-$3$ structure, which
contributes $36c^2$ to the shadow: $36\equiv1$ modulo $5$ and $7$, but
$36\equiv10\pmod{13}$. It also records that for $k=0$ and $k=11$ the pair of
Appell sums is unique among $b\in\{0,13,26,39\}$, $c\equiv\pm2c_0$, and that for the
other classes several pairs work, differing by modular forms; this is not checked
here.

\begin{proof}
The method is that of Theorem~\ref{thm:spt-mock57}; we give the differences.

\emph{Step 1.} Euler's pentagonal theorem gives
$\qp qq=\sum_{s\in S}q^s\epsilon_s(q^{13})$ with $S=\{0,1,2,5,7,9,12\}$ and,
with $\langle a\rangle=\langle a\rangle_{13}$,
\begin{gather*}
  \epsilon_{0}=\frac{J_{13}\langle4\rangle}{\langle2\rangle},\qquad \epsilon_{1}=-\frac{J_{13}\langle6\rangle}{\langle3\rangle},\qquad \epsilon_{2}=-\frac{J_{13}\langle2\rangle}{\langle1\rangle},\qquad \epsilon_{5}=\frac{J_{13}\langle5\rangle}{\langle4\rangle},\qquad \epsilon_{7}=J_{13},\\
  \epsilon_{9}=q\frac{J_{13}\langle1\rangle}{\langle6\rangle},\qquad \epsilon_{12}=-\frac{J_{13}\langle3\rangle}{\langle5\rangle} .
\end{gather*}
By Jacobi's triple product each $\epsilon_s$ is a sum of one or two
$j(q^{19+3j};q^{39})$; these seven theta identities (the one for $s=7$ is trivial) are proved by the
valence formula on $\Gamma_1(39)$, with bound $14$
(Table~\ref{tab:spt-euler13}). The class $t$ of~(A) is
$\sum_{s\in S}\epsilon_sq^{[s+k\ge13]}G_{(t-s)\bmod13}=12D_t+36\sigma_t$. We use
$t\in\{1,3,4,9,10,12\}$: these are exactly the classes $t\ne0$ whose equations avoid
Garvan's class $6$, so neither $A_{b,0}$ nor $E_2$ appears. Each equation involves
three mock classes and four modular classes. The six equations hold with the true
$G_k$ through $q^{149}$, and the $6\times6$ system in the mock
classes (displayed in Appendix~\ref{app:spt}) has determinant
$-2q^{2}+O(q^{3})\ne0$. So the six equations force the
six formulas.

\emph{Step 2.} The reduction is that of Section~\ref{sub:spt-appell}, with the
canonical point $z_0=q^{13}$ in the base $q^{39}$, so every theta product and
every Eisenstein series that occurs has a positive argument. The normal form of
the Appell part of each equation equals its definition to
$O(q^{149})$.

\emph{Step 3.} In each equation exactly twelve canonical $m$ and $Dm$ have nonempty
coefficients; for the mock class $k$ the keys are the $a\in[0,19]$ with
$2a\equiv\pm c_0\pmod{13}$ and $3\nmid a$. Every coefficient is a three-term theta
identity, proved by the valence formula on $\Gamma_1(39)$, with bounds from
$10$ to $14$; there are $72$ of them
(Table~\ref{tab:spt-cancel13}).

\emph{Step 4.} What remains has $634$ to $778$ terms plus
$-36\sigma_t$. After $q\to q^{13}$ and multiplication by $q^t$, each term is
$cHX$ with $H$ a generalized eta quotient and $X$ one of the following:
$E(q^{13r};q^{507})$, with $\operatorname{wt}H=1$, which lies in $M_1$ of
$\{\gamma\in\Gamma_0(507):a\equiv1\pmod{39}\}$ by Lemma~\ref{lem:spt-E}; a product
of $K$ factors $e_r(13\tau)$, with $\operatorname{wt}H=2-K$, each factor in $M_1$
of $\{\gamma\in\Gamma_0(169):a\equiv1\pmod{13}\}$; or $\sigma^{(t)}_{13}$, with
$H=1$, which lies in $M_2$ of $\Gamma_0(169)\cap\{d\equiv\pm1\pmod{13}\}$, since the
proof of Lemma~\ref{lem:spt-sigma} shows that $\gamma\in\Gamma_0(169)$ sends
$\sigma^{(t)}$ to $\sigma^{(td^{-2})}$. All these groups contain
\[
  \Gamma_H(507)=\{\gamma\in\Gamma_0(507):d\equiv1\pmod{39}\},
\]
of index $8736$ in $\mathrm{PSL}_2(\mathbb Z)$, with $336$ cusps.
Its $16624$ Schreier generators are built from $S$ and $T$ over the
$17472$ cosets in $\mathrm{SL}_2(\mathbb Z)$, and each is checked to lie in
$\Gamma_H(507)$. Every $H$ ($30$ to $33$ distinct ones per
equation) satisfies $H(g\tau)=(c\tau+d)^{\mathrm{wt}}H(\tau)$ exactly on all of
them. So $F=\sum cHX$ is a form of weight $2$ on $\Gamma_H(507)$, holomorphic on the
upper half-plane, and, the weight being even, invariant under $\pm\Gamma_H(507)$.
If $F\ne0$, then
$\sum_s\operatorname{ord}_sF\le2\cdot8736/12=1456$, and
$\operatorname{ord}_sF\ge\min_i\operatorname{ord}_sH_i$ at every cusp, since every
$X$ has order at least $0$. These minima are often negative, because of the factors
$1/W_k$ and some theta coefficients. So
$\operatorname{ord}_\infty F\le1456-\sum_{s\ne\infty}\min_i\operatorname{ord}_sH_i$,
which gives the bounds $7476$, $7166$, $7466$, $7055$, $7485$ and $7383$ for $t=1,3,4,9,10,12$ (Table~\ref{tab:spt-rem13}). The expansions,
negative powers included, vanish through these orders, so every $Z_t=0$.
\end{proof}

\subsubsection{Garvan's class}\label{sub:spt-garvan}

Let $k$ be the class with $24k\equiv1\pmod\ell$: $k=4$, $5$ and $6$ for $\ell=5$, $7$ and $13$. Let
$\chi_{12}(n)$ be $1$ if $n\equiv\pm1\pmod{12}$, $-1$ if $n\equiv\pm5\pmod{12}$, and
$0$ otherwise, so that $\chi_{12}(\ell)=-1$ for $\ell=5,7$ and $\chi_{12}(13)=1$. With
$E_2(q)=1-24\sum_{n\ge1}\sigma(n)q^n$, let
\[
  \mathcal E_\ell(q)=\frac{\ell E_2(q^\ell)-E_2(q)}{\ell-1}
  =1+\frac{24}{\ell-1}\sum_{n\ge1}\sigma^*_\ell(n)q^n,\qquad
  \sigma^*_\ell(n)=\sum_{d\mid n,\ \ell\nmid d}d,
\]
and $X_\ell=qJ_\ell^e/J_1^e$ with $e=24/(\ell-1)$, that is, $e=6$, $e=4$ and $e=2$ for
$\ell=5,7,13$, respectively.

\begin{theorem}\label{thm:spt-garvan}
For $\ell\in\{5,7,13\}$ and $24k\equiv1\pmod\ell$,
\[
  qG_k(q)-\chi_{12}(\ell)\,\ell\sum_{n\ge0}a(n)q^{\ell n}
  =\frac{\mathcal E_\ell(q)}{J_\ell}\,\Phi_\ell(X_\ell),
\]
where
\[
  \Phi_{5}(X)=-5 + 5^{4}X,\qquad \Phi_{7}(X)=-7 + 3\cdot7^{3}X + 7^{5}X^{2} ,
\]
\begin{align*}
  \Phi_{13}(X) &= 13 + 11\cdot13^{2}X + 108\cdot13^{3}X^{2} + 190\cdot13^{4}X^{3} + 140\cdot13^{5}X^{4} + 54\cdot13^{6}X^{5} + 11\cdot13^{7}X^{6}\\
  &\quad {}+ 13^{8}X^{7}.
\end{align*}
\end{theorem}

These formulas are due to Garvan~\cite[(2.23) and Theorems~3.1, 3.11 and~3.20 with
$a=1$]{Garvan12}, in the numbering of arXiv:1011.1955: multiplied by $q^{-\ell/24}$, the
left side is his $\alpha_\ell(\tau)$, and $\mathcal E_\ell$ is his
$\mathcal E_{2,\ell}$. Garvan also proved the modularity of $\alpha_\ell$ on
$\Gamma_0(\ell)$ that underlies them~\cite[Theorem~2.2]{Garvan12}. We reprove them
with the methods of this section. The congruences below are due to
Andrews~\cite{Andrews08} and Garvan~\cite[(3.24), (3.47) and (3.66)]{Garvan12}; we
derive them from Theorem~\ref{thm:spt-garvan}.

\begin{proposition}\label{prop:spt-garvan}
For all $n\ge0$,
\[
  \operatorname{spt}(5n+4)\equiv0\pmod{5},\qquad \operatorname{spt}(7n+5)\equiv0\pmod{7},\qquad \operatorname{spt}(13n+6)\equiv0\pmod{13} ,
\]
and for all $n\ge1$,
\begin{gather*}
  \operatorname{spt}(25n-1)+5\operatorname{spt}(n)\equiv0\pmod{25},\qquad \operatorname{spt}(49n-2)+7\operatorname{spt}(n)\equiv0\pmod{49},\\
  \operatorname{spt}(169n-7)-13\operatorname{spt}(n)\equiv0\pmod{169} .
\end{gather*}
\end{proposition}

Both families were also checked numerically for every argument below
$10^{5}$.

\begin{lemma}\label{lem:spt-Eis2}
$\mathcal E_\ell\in M_2(\Gamma_0(\ell))$, and $\mathcal E_\ell$ has order at least $0$ at
every cusp.
\end{lemma}

\begin{proof}
For $\gamma=\bigl(\begin{smallmatrix}a&b\\c&d\end{smallmatrix}\bigr)\in\mathrm{SL}_2(\mathbb Z)$
we have $E_2(\gamma\tau)=(c\tau+d)^2E_2(\tau)+\frac{6c}{\pi i}(c\tau+d)$. Write
$\bigl(\begin{smallmatrix}\ell a&\ell b\\c&d\end{smallmatrix}\bigr)=\gamma'M$ with
$\gamma'\in\mathrm{SL}_2(\mathbb Z)$ and $M=\bigl(\begin{smallmatrix}a'&b'\\0&d'\end{smallmatrix}\bigr)$,
$a'd'=\ell$. Comparing lower rows, $\gamma'$ has lower row $(c'',d'')$ with
$c''a'=c$ and $c''M\tau+d''=(c\tau+d)/d'$. Hence
\[
  \ell E_2(\ell\gamma\tau)=(c\tau+d)^2\frac{a'}{d'}E_2(M\tau)+\frac{6c}{\pi i}(c\tau+d),
\]
and the anomalies cancel in $\mathcal E_\ell$:
$(c\tau+d)^{-2}\mathcal E_\ell(\gamma\tau)=\bigl(\frac{a'}{d'}E_2(M\tau)-E_2(\tau)\bigr)/(\ell-1)$.
This is a power series in $q^{1/\ell}$ without negative powers, so the order at every cusp
is at least $0$. For $\gamma\in\Gamma_0(\ell)$ we have $a'=\ell$, $d'=1$ and $b'\in\mathbb Z$,
and the right side is $\mathcal E_\ell(\tau)$.
\end{proof}

\begin{lemma}\label{lem:spt-garvan-alpha}
Let $\alpha_\ell(\tau)=\widehat G_k(\tau)-\chi_{12}(\ell)\,\ell\,\alpha(\ell\tau)$, the left
side of Theorem~\ref{thm:spt-garvan} times $q^{-\ell/24}$. Then $\alpha_\ell$ is
holomorphic on the upper half-plane,
$\alpha_\ell(g\tau)\eta(\ell g\tau)=(c\tau+d)^2\alpha_\ell(\tau)\eta(\ell\tau)$ for
$g\in\Gamma_1(\ell)$, and at every cusp $s\ne\infty$ of $\Gamma_1(\ell)$ the invariant
order of $\alpha_\ell$ is at least $-\ell/24$.
\end{lemma}

\begin{proof}
\emph{Holomorphy.} By Garvan's definition of $A$~\cite[(2.1)--(2.5)]{Garvan12}, its
non-holomorphic part is a constant times
$\int_{-\bar\tau}^{i\infty}\eta(w)\,(-i(w+\tau))^{-3/2}\,dw$. Since
$\eta(w)=\sum_{m\ge1}\chi_{12}(m)e(m^2w/24)$, its term at $-m^2/24$ is a constant times
$\chi_{12}(m)\,m\,h(m^2\tau)$, with $h(z)=\Gamma(-\frac12,\pi\operatorname{Im}z/6)\,e(-z/24)$.
The projection of Proposition~\ref{prop:spt-which} keeps the terms with
$m^2\equiv1-24k\equiv0\pmod\ell$, that is, $\ell\mid m$, and replaces $h(m^2\tau)$ by
$h(m^2\tau/\ell)=h((m/\ell)^2\ell\tau)$. Since $\chi_{12}$ is multiplicative, what
survives is $\chi_{12}(\ell)\,\ell$ times the non-holomorphic part of $A(\ell\tau)$. So
$\alpha_\ell$ is the projection of $A$ minus $\chi_{12}(\ell)\,\ell A(\ell\tau)$, and
it is holomorphic; this is part~(i) of Garvan's proof of~\cite[Theorem~2.2]{Garvan12}.\footnote{Garvan's
(2.13) is printed as $U_\ell(\eta(24z))=\chi_{12}(\ell)\eta(24z)$; it should end in
$\eta(24\ell z)$, and correspondingly $U_\ell(\mathcal N)=\ell\chi_{12}(\ell)\mathcal N(\ell z)$.
His conclusion is unaffected, and the computation above does not use (2.13).}
We also checked this term by term for $m<2000$.

\emph{Multiplier.} The computation in the proof of Lemma~\ref{lem:spt-mult} does not use
the hypothesis on $k$, so it applies to the projection of $A$, which transforms with the
root of unity $\chi(g)$ given there.
For the dilate, $\ell g\tau=g^*(\ell\tau)$ with
$g^*=\bigl(\begin{smallmatrix}a&\ell b\\c/\ell&d\end{smallmatrix}\bigr)$, whose
automorphy factor at $\ell\tau$ is $c\tau+d$; so
$A(\ell g\tau)=\nu_\eta(g^*)^{-1}(c\tau+d)^{3/2}A(\ell\tau)$, and
$\eta(\ell g\tau)=\nu_\eta(g^*)(c\tau+d)^{1/2}\eta(\ell\tau)$. On all
$23$, $44$ and $146$ generators of $\Gamma_1(\ell)$ the multiplier of the projection equals
$\nu_\eta(g^*)^{-1}$.

\emph{Cusps.} At $s=a/c$, the analysis of the terms $A\bigl((a'\tau+b')/d'\bigr)$ in the
proof of Lemma~\ref{lem:spt-cusp}, which does not use the hypothesis on $k$, shows that the
holomorphic parts of the projection of $A$ have lowest exponent at least $-\ell/24$ if
$\ell\nmid c$ and $-1/(24\ell)$ if $\ell\mid c$.
Writing $\bigl(\begin{smallmatrix}\ell a&\ell b\\c&d\end{smallmatrix}\bigr)=\gamma'M$ as
in Lemma~\ref{lem:spt-Eis2}, with $a'=\gcd(\ell,c)$, the dilate becomes
$A(M\tau)$, whose holomorphic part has lowest exponent $-a'/(24d')$: $-1/(24\ell)$ if
$\ell\nmid c$ and $-\ell/24$ if $\ell\mid c$. The non-holomorphic parts cancel, as
$\alpha_\ell$ is holomorphic, so the order is at least the lesser bound, $-\ell/24$.
\end{proof}

\begin{proof}[Proof of Theorem~\ref{thm:spt-garvan}]
As a function of $\tau$, $X_\ell=(\eta(\ell\tau)/\eta(\tau))^e$, with no extra power of
$q$, and its multiplier is trivial on the generators of $\Gamma_1(\ell)$. So by
Lemmas~\ref{lem:spt-Eis2} and~\ref{lem:spt-garvan-alpha},
\[
  \Delta=\alpha_\ell(\tau)\,\eta(\ell\tau)-\mathcal E_\ell(\tau)\,\Phi_\ell(X_\ell)
\]
is a form of weight $2$ on $\Gamma_1(\ell)$ with trivial multiplier, holomorphic on the
upper half-plane. The image of $\Gamma_1(\ell)$ in $\mathrm{PSL}_2(\mathbb Z)$ has index
$\mu$, which is $12$, $24$ and $84$ for $\ell=5,7,13$, and $\Gamma_1(\ell)$ has no elliptic
points. So a nonzero $\Delta$ has $\mu/6$ zeros ($2$, $4$ and $14$) in a fundamental domain,
the orders at the cusps measured in the local parameters. At a cusp $s\ne\infty$ the
invariant order of $\Delta$ is at least the lesser of
$-\ell/24+\operatorname{ord}_s\eta(\ell\tau)$ and $\min_i i\operatorname{ord}_sX_\ell$,
since $\mathcal E_\ell$ has order at least $0$. Weighting these by the widths, the
valence formula bounds $\operatorname{ord}_\infty\Delta$ by $4$, $10$ and $56$
(Table~\ref{tab:spt-garvan}). As a $q$-series, $\Delta$ is $J_\ell$ times
the left side minus the right side of Theorem~\ref{thm:spt-garvan}, and its first
$35$, $41$ and $87$ coefficients vanish. So $\Delta=0$.
\end{proof}

\emph{Remark.} Garvan shows more: $\alpha_\ell(\tau)\eta(\ell\tau)$ is invariant
under all of $\Gamma_0(\ell)$~\cite[proof of Theorem~2.2, part~(ii)]{Garvan12}, and so is
$\Delta$, since $\mathcal E_\ell$ and $X_\ell$ are. The proof above needs only
$\Gamma_1(\ell)$, which is the group of the other proofs of this section; on
$\Gamma_0(\ell)$ the valence bounds would be smaller.

\begin{proof}[Proof of Proposition~\ref{prop:spt-garvan}]
The series $\mathcal E_\ell$, $1/J_\ell$ and $X_\ell$ have integer coefficients, since
$24/(\ell-1)$ is an integer, and $\ell$ divides $\chi_{12}(\ell)\,\ell$ and every
coefficient of $\Phi_\ell$. So Theorem~\ref{thm:spt-garvan} gives
$a(\ell n+k)\equiv0\pmod\ell$. Since $\ell\mid24k-1$, $\ell$ divides
$(24(\ell n+k)-1)p(\ell n+k)$, hence $12\operatorname{spt}(\ell n+k)$, which gives
Andrews' congruences.

For the second family, put $s=(\ell^2-1)/24$, so that $\ell(\ell m-1)+k=\ell^2m-s$. The
constant term of $\Phi_\ell$ is $\chi_{12}(\ell)\,\ell$ and its other coefficients are
divisible by $\ell^2$, so the right side of Theorem~\ref{thm:spt-garvan} is
$\chi_{12}(\ell)\,\ell\,\mathcal E_\ell/J_\ell$ modulo $\ell^2$. Take the terms $q^{\ell m}$.
Since $\sigma^*_\ell(\ell m)=\sigma^*_\ell(m)$, the terms $q^{\ell m}$ of $\mathcal E_\ell$ are
$\mathcal E_\ell(q^\ell)$, and $1/J_\ell$ is a series in $q^\ell$. Further
$\mathcal E_\ell\equiv E_2\pmod\ell$, because $24/(\ell-1)\equiv-24$ and
$\sigma^*_\ell(n)\equiv\sigma(n)\pmod\ell$; multiplied by the factor
$\chi_{12}(\ell)\,\ell$, this becomes a congruence modulo $\ell^2$. With $a(-s)=0$ for
the term $m=0$, this gives
\[
  \sum_{m\ge0}\bigl(a(\ell^2m-s)-\chi_{12}(\ell)\,\ell\,a(m)\bigr)q^m
  \equiv\chi_{12}(\ell)\,\ell\,\frac{E_2(q)}{J_1}\pmod{\ell^2}.
\]
The same holds with $\operatorname{dp}(n)=(24n-1)p(n)$ in place of $a(n)$, again with
$\operatorname{dp}(-s)=0$: $\sum\operatorname{dp}(n)q^n=-E_2/J_1$, and $\ell^2=24s+1$ divides
$24(\ell^2m-s)-1$ for $m\ge1$. Subtracting, $\ell^2$ divides
$12\bigl(\operatorname{spt}(\ell^2m-s)-\chi_{12}(\ell)\,\ell\operatorname{spt}(m)\bigr)$,
and $12$ is invertible modulo $\ell^2$.
We checked these facts about series, and the displayed congruence, through
$q^{399}$.
\end{proof}


\section{Nahm sums}\label{sec:nahm}

Let $A$ be a positive definite symmetric $r\times r$ matrix with rational
entries, and let $b\in\mathbb Q^r$. The \emph{Nahm sum} of $(A,b)$ is
\[
  f_{A,b}(q)=\sum_{n\in\mathbb Z_{\ge0}^r}\frac{q^{\frac12n^{\mathsf T}An+b^{\mathsf T}n}}{(q)_{n_1}\cdots(q)_{n_r}},
\]
where $(a;q)_n=(1-a)(1-aq)\cdots(1-aq^{n-1})$ and $(q)_n=(q;q)_n$. Nahm~\cite{Nahm}
conjectured that whether some $q^cf_{A,b}$ is modular is governed by the solutions
of Nahm's equations $1-Q_i=\prod_jQ_j^{A_{ij}}$: they should be torsion in the
Bloch group. Zagier~\cite{Zagier} searched for modular Nahm sums of rank two and
three, Vlasenko and Zwegers~\cite{VZ} computed their asymptotic expansions and
found counterexamples to one direction of the conjecture, and Calegari,
Garoufalidis and Zagier~\cite{CGZ} proved the other direction, that modularity forces
the element of the real solution to be torsion. In his thesis,
Storzer~\cite[Guess~6.3.2]{Storzer} proposed a weaker statement: if some solutions
of Nahm's equations for $A$ are torsion, then some nontrivial linear combination of
Nahm sums for $A$ is modular. He listed three rank-two matrices for which no such
combination was known~\cite[(6.45)]{Storzer}, among them
$A=\frac13\bigl(\begin{smallmatrix}8&1\\1&2\end{smallmatrix}\bigr)$.

That matrix lies in a one-parameter family, and this section studies the family:
for seven of its members a three-term combination of Nahm sums is modular, and
for 872 other rational members it is not. In particular we answer
Storzer's question for $\frac13\bigl(\begin{smallmatrix}8&1\\1&2\end{smallmatrix}\bigr)$
with two combinations, in agreement with his guess.

Every number in this section and in Appendix~\ref{app:nahm}, where the longer data
are collected, is recomputed by our code (Section~\ref{sec:availability}). Every
displayed identity between a Nahm sum and a product was compared, coefficient by
coefficient, with the Nahm sums computed from their definition, through $q^{500}$;
every theta identity below is typeset from the same data that the valence-formula
proof uses.

\subsection{The family}\label{sub:nahm-family}

For a real $\gamma$ let
\[
  A_\gamma=\begin{pmatrix}8\gamma&4\gamma-1\\4\gamma-1&2\gamma\end{pmatrix},\qquad
  \det A_\gamma=8\gamma-1,\qquad
  F_\gamma=f_{A_\gamma,(0,0)}-f_{A_\gamma,(1,0)}+f_{A_\gamma,(1,1)}.
\]
The matrix $A_\gamma$ is positive definite exactly when $\gamma>\frac18$, so the
values $\gamma=1/N$ give seven matrices, $N=1,\dots,7$. Since
$1/(q)_n-q^n/(q)_n=1/(q)_{n-1}$, shifting $n_j$ by one gives
$f_{A,b}-f_{A,b+e_j}=q^{A_{jj}/2+b_j}f_{A,b+Ae_j}$~\cite[(3.9)]{Storzer}, and with
$j=2$, $b=(1,0)$,
\[
  F_\gamma=f_{A_\gamma,(0,0)}-q^\gamma f_{A_\gamma,(4\gamma,2\gamma)}.
\]
(For $N=1,\dots,7$ this was also checked as series through $q^{150}$.)
For $\gamma=1$ this is the form in which Andrews, van Ekeren and Heluani state their
identity. The inverse of $A_\gamma$ is a member of the family with its coordinates
swapped:
\[
  A_\gamma^{-1}=\frac1{8\gamma-1}\begin{pmatrix}2\gamma&1-4\gamma\\1-4\gamma&8\gamma\end{pmatrix}
  =PA_{\gamma'}P,\qquad\gamma'=\frac\gamma{8\gamma-1},\quad
  P=\begin{pmatrix}0&1\\1&0\end{pmatrix}.
\]
So $1/N$ and $1/(8-N)$ are paired. The seven matrices are:
\begin{center}
\begin{tabular}{@{}ccccc@{}}
\toprule
$N$ & $A_{1/N}$ & $\det$ & $c$ & Theorem \\
\midrule
$1$ & $\bigl(\begin{smallmatrix}8&3\\3&2\end{smallmatrix}\bigr)$ & $7$ & $-\frac{1}{48}$ & \ref{thm:nahm-1} \\
$2$ & $\frac1{2}\bigl(\begin{smallmatrix}8&2\\2&2\end{smallmatrix}\bigr)$ & $3$ & $-\frac{7}{240}$ & \ref{thm:nahm-2} \\
$3$ & $\frac1{3}\bigl(\begin{smallmatrix}8&1\\1&2\end{smallmatrix}\bigr)$ & $\frac{5}{3}$ & $-\frac{1}{28}$ & \ref{thm:nahm-3} \\
$4$ & $\frac1{4}\bigl(\begin{smallmatrix}8&0\\0&2\end{smallmatrix}\bigr)$ & $1$ & $-\frac{1}{24}$ & \ref{thm:nahm-4} \\
$5$ & $\frac1{5}\bigl(\begin{smallmatrix}8&-1\\-1&2\end{smallmatrix}\bigr)$ & $\frac{3}{5}$ & $-\frac{1}{21}$ & \ref{thm:nahm-5} \\
$6$ & $\frac1{6}\bigl(\begin{smallmatrix}8&-2\\-2&2\end{smallmatrix}\bigr)$ & $\frac{1}{3}$ & $-\frac{13}{240}$ & \ref{thm:nahm-6} \\
$7$ & $\frac1{7}\bigl(\begin{smallmatrix}8&-3\\-3&2\end{smallmatrix}\bigr)$ & $\frac{1}{7}$ & $-\frac{1}{16}$ & \ref{thm:nahm-7} \\
\bottomrule
\end{tabular}
\end{center}
Here $c$ is the exponent for which $q^cF_{1/N}$ is modular, read off from the theorems below.

\begin{theorem}[Andrews, van Ekeren and Heluani]\label{thm:nahm-1}
\[
  F_1 = \sum_{m\ge0}\frac{q^{2m^2}}{(q)_{2m}} = \frac{\qp{-q^{3},-q^{5}}{q^{8}}J_8}{J_2}.
\]
\end{theorem}

This is~\cite[Theorem~1]{AvEH}, written with the functional equation above; it says
that $F_1$ is the vacuum character of the Ising model. The second equality is the
Jackson--Slater identity~\cite{Jackson},~\cite[(39)]{Slater}. The proof
in~\cite{AvEH} finitizes both sides and shows that the finite forms satisfy one
recurrence, found with the qMultiSum package; it is computer-assisted.
We do not reprove it; it was checked through $q^{500}$, like the other theorems.

\subsection{The main results}\label{sub:nahm-results}

We use the notation of Section~\ref{sec:modular}: $\langle a\rangle_N=\qp{q^a,q^{N-a}}{q^N}$ and
$J_d=\qp{q^d}{q^d}$. We also write
\[
  \varphi(x)=\sum_{n\in\mathbb Z}x^{n^2},\qquad \psi(x)=\sum_{n\ge0}x^{n(n+1)/2}=\frac{\qp{x^2}{x^2}}{\qp{x}{x^2}},
\]
so that $\varphi(-x)=\qp xx^2/\qp{x^2}{x^2}$, and $G(x)=1/\langle1\rangle_{5}$ for the
Rogers--Ramanujan product.

\begin{theorem}\label{thm:nahm-2}
For $A_{1/2}=\bigl(\begin{smallmatrix}4&1\\1&1\end{smallmatrix}\bigr)$,
\[
  F_{1/2} = \qp{-q^{1/2}}{q}G(-q^{1/2}) = \frac{\qp{-q^{3/2},-q^{5/2},-q^{7/2}}{q^{5}}}{\qp{q^{2},q^{3}}{q^{5}}}.
\]
\end{theorem}

\begin{theorem}\label{thm:nahm-3}
For $A_{1/3}=\frac13\bigl(\begin{smallmatrix}8&1\\1&2\end{smallmatrix}\bigr)$,
\[
  F_{1/3} = \frac{J_{21}}{J_1}\bigl(\langle10\rangle_{21} - q\langle4\rangle_{21} + 2q^{4/3}\langle3\rangle_{21}\bigr).
\]
\end{theorem}

\begin{theorem}\label{thm:nahm-storzer}
For $A=A_{1/3}$,
\[
  f_{A,(-1/3,1/3)}+f_{A,(1/3,-1/3)}-f_{A,(2/3,1/3)} = \frac{J_{21}}{J_1}\bigl(2\langle9\rangle_{21} + q^{2/3}\langle5\rangle_{21} + q^{5/3}\langle2\rangle_{21}\bigr).
\]
\end{theorem}

\begin{theorem}\label{thm:nahm-4}
For $A_{1/4}=\bigl(\begin{smallmatrix}2&0\\0&1/2\end{smallmatrix}\bigr)$,
\[
  F_{1/4} = \frac1{J_1}\sum_{k\in\mathbb Z}q^{5k^2/4} = \frac{\varphi(q^{5/4})}{J_1}.
\]
\end{theorem}

\begin{theorem}\label{thm:nahm-5}
For $A_{1/5}=\frac15\bigl(\begin{smallmatrix}8&-1\\-1&2\end{smallmatrix}\bigr)$, with
$S(x)=J_7\langle1\rangle_{7}/J_2$,
\[
  J_1F_{1/5} = \frac{\varphi(-q^{1/5})\langle6\rangle_{14}J_{14}}{J_1} + q^{1/5}\psi(q^{1/10})S(q^{1/2}) + q^{1/5}\qp{q^{1/10}}{q^{1/5}}\qp{q^{2/5}}{q^{2/5}}S(-q^{1/2}).
\]
\end{theorem}

\begin{theorem}\label{thm:nahm-6}
For $A_{1/6}=\frac13\bigl(\begin{smallmatrix}4&-1\\-1&1\end{smallmatrix}\bigr)$,
\[
  F_{1/6} = \frac{\qp{-q^{1/2}}{q}J_{15}}{J_1}\bigl(\langle7\rangle_{15} - q\langle2\rangle_{15} + 2q^{2/3}\langle3\rangle_{15}\bigr).
\]
\end{theorem}

\begin{theorem}\label{thm:nahm-7}
For $A_{1/7}=\frac17\bigl(\begin{smallmatrix}8&-3\\-3&2\end{smallmatrix}\bigr)$,
\[
  F_{1/7} = \frac{1}{2J_1}\bigl(\qp{-q^{1/2}}{q}\varphi(q^{1/14}) + \qp{q^{1/2}}{q}\varphi(-q^{1/14})\bigr).
\]
\end{theorem}

In each theorem, every term of the right side times $q^c$, with $c$ from the table above, is
a generalized eta quotient of weight $0$ in $q^{1/(2N)}$, so $q^cF_{1/N}$ is a modular function
for every $N=1,\dots,7$; the same holds for Theorem~\ref{thm:nahm-storzer} with
$c=1/84$. With $\chi_a=q^{(21-2a)^2/168-1/24}\langle a\rangle_{21}J_{21}/J_1$,
the characters of the minimal model $M(2,21)$, Theorems~\ref{thm:nahm-3}
and~\ref{thm:nahm-storzer} read $q^{-1/28}F_{1/3}=\chi_{10}-\chi_4+2\chi_3$ and
$q^{1/84}(f_{(-1/3,1/3)}+f_{(1/3,-1/3)}-f_{(2/3,1/3)})=\chi_2+\chi_5+2\chi_9$, linear
combinations of the components of a vector-valued modular function, as
Storzer~\cite[(6.34)]{Storzer} found for another matrix.

The matrix $A_{1/2}$ is one of Zagier's rank-two examples~\cite{Zagier}, $A_{1/4}$ is
diagonal, and $A_{1/5}$, $A_{1/6}$, $A_{1/7}$ are the inverses of $A_{1/3}$, $A_{1/2}$,
$A_1$ with the coordinates swapped. In particular $A_{1/7}$ is, up to the swap, the
inverse of $\bigl(\begin{smallmatrix}8&3\\3&2\end{smallmatrix}\bigr)$, which Zagier lists
among the rank-two matrices with a torsion solution for which he found no modular
$f_{A,b}$~\cite{Zagier}; Theorem~\ref{thm:nahm-7} concerns a combination, not a single
sum, so there is no conflict. Cao, Rosengren and Wang~\cite{CRW} proved identities for
Nahm sums of $A_{1/6}$, for vectors $b$ in a different coset ($b_1+b_2\in\frac12+\mathbb Z$,
which the functional equations preserve modulo~$1$).

For the other rational $\gamma$ in a finite range the combination is not modular.

\begin{theorem}\label{thm:nahm-nonmod}
Let $\gamma=a/b$ be rational with $\frac18<\gamma\le5$ and $b\le24$, and
$\gamma\ne1,\frac12,\dots,\frac17$; there are 872 such $\gamma$. Then for no
complex $c$ is $q^cF_\gamma(q)$ a weakly holomorphic modular form of any complex weight,
on any subgroup of finite index of $\mathrm{SL}_2(\mathbb Z)$, with any multiplier system.
\end{theorem}

The scope is exactly these rationals: the obstruction used, the coefficient $D_2$ of
Section~\ref{sub:nahm-nonmod}, was certified nonzero at each of them, and nothing is
claimed for other $\gamma$.

Finally, the members $1/N$ and $1/(8-N)$ are related through their asymptotics. For a
positive definite symmetric matrix $A$ let $c_{\mathrm{eff}}(A)=6V/\pi^2$, where
$\log f_{A,b}(e^{-h})\sim V/h$ as $h\to0^+$ (Section~\ref{sub:nahm-nonmod}), and write
$c_{\mathrm{eff}}(\gamma)=c_{\mathrm{eff}}(A_\gamma)$.

\begin{proposition}\label{prop:nahm-ceff}
For every positive definite symmetric $r\times r$ matrix $A$,
$c_{\mathrm{eff}}(A)+c_{\mathrm{eff}}(A^{-1})=r$. In particular
$c_{\mathrm{eff}}(A_\gamma)+c_{\mathrm{eff}}(A_{\gamma/(8\gamma-1)})=2$ for every
$\gamma>\frac18$, and $c_{\mathrm{eff}}(1/N)+c_{\mathrm{eff}}(1/(8-N))=2$.
\end{proposition}

\subsection{Two elementary cases}\label{sub:nahm-24}

\begin{proof}[Proof of Theorem~\ref{thm:nahm-2}]
Write $t=q^{1/2}$. Summing over $n_2$ with Euler's identity
$\sum_jq^{j(j-1)/2}z^j/(q)_j=\qp{-z}q$ at $z=q^{n_1+b_2+1/2}$ gives
$f_{(b_1,b_2)}=\sum_iq^{2i^2+b_1i}\qp{-q^{i+b_2+1/2}}q/(q)_i$. With
$\qp{-q^{i+1/2}}q=\qp{-t}{q}/(-t;q)_i$ and
$\qp{-q^{i+3/2}}q=\qp{-t}{q}/(-t;q)_{i+1}$, and since
$(1-q^i)(1+q^{i+1/2})+q^i=1+q^{i+1/2}-q^{2i+1/2}$,
\[
  \frac{F_{1/2}}{\qp{-t}q}=\sum_{i\ge0}\frac{t^{4i^2}}{(t^2;t^2)_i(-t;t^2)_i}
  -\sum_{i\ge0}\frac{t^{(2i+1)^2}}{(t^2;t^2)_i(-t;t^2)_{i+1}}.
\]
Replace $t$ by $-t$. Since $(t^2;t^2)_i(t;t^2)_i=(t;t)_{2i}$ and
$(t^2;t^2)_i(t;t^2)_{i+1}=(t;t)_{2i+1}$, the right side becomes
\[
  \sum_{m\ge0}\frac{t^{m^2}}{(t;t)_m}=G(t),
\]
by the first Rogers--Ramanujan identity. So $F_{1/2}=\qp{-t}q\,G(-t)$. The product form follows because the factors $1+t^m$ with
$m\equiv\pm1\pmod{10}$ cancel. Each step was also checked as series (Table~\ref{tab:nahm-checks}).
\end{proof}

\begin{proof}[Proof of Theorem~\ref{thm:nahm-4}]
For $A=\mathrm{diag}(2,\frac12)$ the sums factor. Let $G(q)=1/\langle1\rangle_5$ and
$H(q)=1/\langle2\rangle_5$ be the Rogers--Ramanujan products, so that
$\sum q^{n^2}/(q)_n=G$ and $\sum q^{n^2+n}/(q)_n=H$, and let
$R_0=\sum q^{n^2/4}/(q)_n$ and $R_1=\sum q^{n^2/4+n/2}/(q)_n$. Then
$f_{(0,0)}=GR_0$, $f_{(1,0)}=HR_0$ and $f_{(1,1)}=H\sum q^{n^2/4+n}/(q)_n$, and the
rank-one functional equation $R_0-\sum q^{n^2/4+n}/(q)_n=q^{1/4}R_1$ gives
$F_{1/4}=GR_0-q^{1/4}HR_1$. By Rogers' identities (Slater's (20) and (16)
in~\cite{Slater}), $R_0(q^4)=G(q)/\qp{-q^2}{q^2}$ and $R_1(q^4)=H(q)/\qp{-q^2}{q^2}$.
Since $\sum_kq^{5k^2}=J_{10}^5/(J_5^2J_{20}^2)$ and $\qp{-q^2}{q^2}=J_4/J_2$, the theorem with
$q$ replaced by $q^4$ is equivalent to the identity
\[
  \frac{1}{\langle1\rangle_{5}\langle4\rangle_{20}} - \frac{q}{\langle2\rangle_{5}\langle8\rangle_{20}} = \frac{J_{10}^{5}}{J_2J_5^{2}J_{20}^{2}}.
\]
\emph{Proof of the identity.} Each of the three terms is a constant times a power of $q$ times a
generalized eta quotient in the sense of Robins~\cite{Robins}, and the powers of $q$ left
over are the same, $q^{1/12}$. Divide by the first term. The two quotients
that result have weight $0$ and satisfy Robins' criterion~\cite[Theorem~3]{Robins} for
modular functions on $\Gamma_1(20)$, so the left side minus the right side,
divided by the first term, is a modular function $f$ on $\Gamma_1(20)$,
holomorphic on the upper half-plane. The group $\Gamma_1(20)$ has index
$144$ in $\mathrm{PSL}_2(\mathbb Z)$ and $20$ cusps. At each cusp
$s\ne\infty$ the order of $f$, in the local parameter, is at least the least order of
the three terms; Table~\ref{tab:nahm-v-n4} lists these orders, grouped by the
denominator of the cusp. If $f\ne0$, the valence formula bounds its order at $\infty$
by minus their sum, which is $4$. The expansion of $f$ vanishes through
$q^{4}$ (and through $q^{10}$), so $f=0$.
Rogers' identities and the functional equation were also checked as series (Table~\ref{tab:nahm-checks}).
\end{proof}

In the terminology of the theorem, the left side of the identity is a ``minus''
companion of Ramanujan's $G(q)G(q^4)+qH(q)H(q^4)=\qp{-q}{q^2}^2$. For $N=4$ the single
sums $f_{A_{1/4},b}$ are themselves modular, by the factorization; the content of
Theorem~\ref{thm:nahm-4} is the closed form.

\subsection{The method}\label{sub:nahm-method}

For $N=3$, $5$, $6$ and $7$ the proofs have four steps: a theta expansion that
diagonalizes the quadratic form, a shift and a reflection that collapse $F_{1/N}$ to a few
pieces, finite identities that turn the inner sums into single sums from Slater's
list, and a final identity between theta functions, proved by the valence formula. The
first two steps are the same for every $N$.

Let $\Lambda=\{(L,r)\in(\frac12\mathbb Z)^2:L-r,\,L+r\in\mathbb Z_{\ge0}\}$, and let
$\Lambda_0=\Lambda\cap\mathbb Z^2$ and $\Lambda_1=\Lambda\cap(\frac12+\mathbb Z)^2$. For
$1\le N\le7$ put
\[
  K_N(L,r)=\frac{(-1)^{L+r}q^{L^2/2+(6-N)r^2/4}}{(q)_{L-r}(q)_{L+r}},\qquad
  T_m=\sum_{\mu\equiv m\ (8)}q^{\mu^2/(16N)}\quad(m\in\mathbb Z),
\]
so that $T_{m+8}=T_m=T_{-m}$ and $K_N(L,-r)=(-1)^{2r}K_N(L,r)$. We use the convention
$1/(q)_n=0$ for $n<0$, which is consistent with $1/(q)_{n-1}=(1-q^n)/(q)_n$ also at $n=0$.

\begin{lemma}\label{lem:nahm-theta}
Let $1\le N\le7$ and $b=(b_1,b_2)$ with $Nb_1\in\mathbb Z$, and put
$c_L=\frac12-\frac{b_1}2+b_2$ and $c_r=\frac12-b_2-\frac{(N-2)b_1}4$. Then, for $A=A_{1/N}$,
\[
  \qp qq\,f_{A,b}(q)=q^{-Nb_1^2/16}\sum_{(L,r)\in\Lambda}K_N(L,r)\,q^{c_LL+c_rr}\,T_{4L+(2N-4)r+Nb_1},
\]
and the right side converges absolutely.
\end{lemma}

The cases needed are:
\begin{center}
{\small\begin{tabular}{@{}llllll@{}}
$b=(0,0)$ & $c_L=\frac{1}{2}$ & $c_r=\frac{1}{2}$ & $1$ & $Nb_1=0$ & all $N$ \\
$b=(1,0)$ & $c_L=0$ & $c_r=1 - \frac{N}{4}$ & $q^{- \frac{N}{16}}$ & $Nb_1=N$ & all $N$ \\
$b=(1,1)$ & $c_L=1$ & $c_r=- \frac{N}{4}$ & $q^{- \frac{N}{16}}$ & $Nb_1=N$ & all $N$ \\
$b=(- \frac{1}{3},\frac{1}{3})$ & $c_L=1$ & $c_r=\frac{1}{4}$ & $q^{- \frac{1}{48}}$ & $Nb_1=-1$ & $N=3$ \\
$b=(\frac{1}{3},- \frac{1}{3})$ & $c_L=0$ & $c_r=\frac{3}{4}$ & $q^{- \frac{1}{48}}$ & $Nb_1=1$ & $N=3$ \\
$b=(\frac{2}{3},\frac{1}{3})$ & $c_L=\frac{1}{2}$ & $c_r=0$ & $q^{- \frac{1}{12}}$ & $Nb_1=2$ & $N=3$ \\
\end{tabular}}
\end{center}

\begin{proof}
For every integer $n$, Euler's identity gives
$\qp{q^{n+1}}q=\sum_{j\ge0}(-1)^jq^{j(j+1)/2+jn}/(q)_j$, and this is $\qp qq/(q)_n$ for
$n\ge0$ and $0$ for $n<0$. So, with $\gamma=1/N$ and $k=n_2$,
\[
  \qp qq\,f_{A,b}=\sum_{n_1\in\mathbb Z}\sum_{j,k\ge0}\frac{(-1)^jq^{E}}{(q)_j(q)_k},\qquad
  E=\tbinom{j+1}2+jn_1+4\gamma n_1^2+(4\gamma-1)n_1k+\gamma k^2+b_1n_1+b_2k.
\]
\emph{Convergence.} The quadratic part of $E$ is $\frac12v^{\mathsf T}Mv$ with
$v=(n_1,j,k)$ and
$M=\bigl(\begin{smallmatrix}8\gamma&1&4\gamma-1\\1&1&0\\4\gamma-1&0&2\gamma\end{smallmatrix}\bigr)$.
This matrix is positive definite only for $\gamma>\frac16$, but only the cone
$C=\mathbb R\times\mathbb R_{\ge0}^2$ matters. Completing the square in $n_1$ gives
$v^{\mathsf T}Mv=8\gamma(n_1-n_1^*)^2+\alpha(j^2+k^2)+\beta jk$ with
$\alpha=(8\gamma-1)/(8\gamma)$ and $\beta=(1-4\gamma)/(4\gamma)$. For $\gamma>\frac18$ we have
$\alpha>0$ and $\beta+2\alpha=1>0$, so the binary form is positive on $j,k\ge0$ away
from $0$, and on $j=k=0$ the form is $8\gamma n_1^2$. So $v^{\mathsf T}Mv>0$ on
$C\setminus\{0\}$, and by compactness $v^{\mathsf T}Mv\ge c|v|^2$ on $C$ for some $c>0$. Since
$1/|(q)_j|\le1/(|q|;|q|)_\infty$, the triple series converges absolutely. (At
$\gamma=\frac16$ the kernel of $M$ is spanned by $(1,-1,1)$, which points out of $C$.)

\emph{Completing the square.} Put $\mu=8n_1+Nj+(4-N)k$, $L=(j+k)/2$ and $r=(j-k)/2$.
The map $(n_1,j,k)\mapsto(\mu,L,r)$ is a bijection onto the triples with
$(L,r)\in\Lambda$ and $\mu\equiv Nj+(4-N)k=4L+(2N-4)r\pmod8$. Then
$4\gamma n_1^2+n_1(j+(4\gamma-1)k)=\mu^2/(16N)-(Nj+(4-N)k)^2/(16N)$, the rest of the
quadratic part is $j^2/2+\gamma k^2-(Nj+(4-N)k)^2/(16N)=L^2/2+(6-N)r^2/4$, the linear part
$j/2+b_1n_1+b_2k$ becomes $b_1\mu/8+c_LL+c_rr$, and
$\mu^2/(16N)+b_1\mu/8=(\mu+Nb_1)^2/(16N)-Nb_1^2/16$. Finally $(-1)^j=(-1)^{L+r}$. Summing
$\mu$ over its class gives the lemma.
\end{proof}

\begin{proposition}\label{prop:nahm-shift}
For $1\le N\le7$, with $c=4L+(2N-4)r$,
\[
  \qp qq\,F_{1/N}=\sum_{\Lambda_0}K_N(L,r)\,q^{(L+r)/2}\,(T_c-T_{c+4})
  +2\sum_{\Lambda_1}K_N(L,r)\,q^{(L+r)/2}\,T_c .
\]
\end{proposition}

\begin{proof}
Each sum over $\Lambda$ below converges absolutely on its own: on $\Lambda$ we have
$|r|\le L$, so $L^2/2+(6-N)r^2/4\ge L^2/4$ for $N\le7$, and $|T_m|$ is bounded. By the
lemma, $\qp qq(f_{(1,1)}-f_{(1,0)})=\sum K_Nq^{(4-N)r/4-N/16}(q^{L-r}-1)T_{c+N}$, and
$(1-q^{L-r})/(q)_{L-r}=1/(q)_{L-r-1}$. Substitute $L\mapsto L+\frac12$, $r\mapsto r-\frac12$,
which maps $\{L-r\ge1,\,L+r\ge0\}$ onto $\Lambda$ and fixes $L+r$: the constants
$\frac18+\frac{6-N}{16}-\frac{4-N}8-\frac N{16}$ cancel, the linear part becomes
$(L-r)/2$ and the index becomes $c+4$. So
$\qp qqF_{1/N}=\sum_\Lambda K_N\bigl(q^{(L+r)/2}T_c-q^{(L-r)/2}T_{c+4}\bigr)$. In the second
sum replace $r$ by $-r$: $K_N$ gains $(-1)^{2r}$, and
$T_{4L-(2N-4)r+4}=T_{c+4-8L}$, with $8L\equiv0$ on $\Lambda_0$ and $8L\equiv4\pmod8$ on
$\Lambda_1$.
\end{proof}

For $N=3$, $5$, $6$ and $7$ the proposition was checked as series, along with the
decompositions below (Table~\ref{tab:nahm-checks}). We also need the unary theta
functions as products. By Jacobi's triple product, for $1\le N\le7$,
\begin{gather*}
  T_0-T_4=\varphi(-q^{1/N}),\qquad T_1+T_3=q^{1/(16N)}\psi(q^{1/(2N)}),\qquad
  T_2=q^{1/(4N)}\psi(q^{2/N}),\\
  T_1-T_3=q^{1/(16N)}\qp{q^{1/(2N)}}{q^{1/N}}\qp{q^{2/N}}{q^{2/N}},
\end{gather*}
and for $N=7$ also $q^{1/16}T_3=q^{1/7}\qp{q^{8/7}}{q^{8/7}}\qp{-q,-q^{1/7}}{q^{8/7}}$. (For
$T_0-T_4$ take $\mu=4k$; for $T_1\pm T_3$ use $\mu\mapsto-\mu$, which maps the classes
$1,3$ to $7,5$. These were checked as series through $q^{120}$ for each $N$.)

Replacing $q$ by $1/q$ in the finite sums that arise maps the case $N$ to the case
$8-N$, since $1-(6-N)/4=(6-(8-N))/4$. This pairs $3$ with $5$, $2$ with $6$ and $1$
with $7$, and it is why $N=7$ is the hard case: its finite sums are the duals of those
for $N=1$, which do not factor.

\subsection{The case \texorpdfstring{$N=3$}{N = 3}}\label{sub:nahm-3}

Write $Q=q^{1/2}$; Gaussian polynomials $\genfrac{[}{]}{0pt}{}{n}{k}=(q)_n/((q)_k(q)_{n-k})$
are in base $q$ and vanish unless $0\le k\le n$.

\begin{lemma}\label{lem:nahm-B}
For all integers $n\ge0$, with all sums over $\mathbb Z$,
\begin{align*}
  \sum_s(-1)^sq^{3s^2+s}\genfrac{[}{]}{0pt}{}{2n}{n+2s}&=(-q;q)_n\tag{B1}\\
  \sum_\rho(-1)^{\rho+1}Q^{\rho(3\rho+5)/2}\genfrac{[}{]}{0pt}{}{2n+1}{n-\rho}&=Q^{-1}(Q;Q^2)_{n+1}\tag{B2}\\
  \sum_\rho(-1)^{\rho+1+\lfloor\rho/2\rfloor}Q^{\rho(3\rho+5)/2}\genfrac{[}{]}{0pt}{}{2n+1}{n-\rho}&=-Q^{-1}(-Q;Q^2)_{n+1}\tag{B3}\\
  \sum_r(-1)^rQ^{r(3r-1)/2}\genfrac{[}{]}{0pt}{}{2n}{n+r}&=(Q;Q^2)_n\tag{B4}\\
  \sum_r(-1)^{r+\lceil r/2\rceil}Q^{r(3r-1)/2}\genfrac{[}{]}{0pt}{}{2n}{n+r}&=(-Q;Q^2)_n\tag{B5}\\
  \sum_s(-1)^sq^{3s^2+s}\genfrac{[}{]}{0pt}{}{2n+1}{n-2s}&=(-q;q)_n.\tag{B6}
\end{align*}
\end{lemma}

Up to normalization these are the Bailey pairs behind Slater's identities (59)--(61)
and (117)--(119)~\cite{Slater}, the pairs C1, C3, A3 and A4 in the tables of McLaughlin,
Sills and Zimmer~\cite{MSZ}. We include a proof.

\begin{proof}
\emph{Bailey inversion.} For $a\in\{1,q\}$ and given $\beta_n$, the unique solution of the
Bailey pair relation $\beta_n=\sum_{r=0}^n\alpha_r/((q)_{n-r}(aq)_{n+r})$~\cite{Andrews84} is
$\alpha_0=\beta_0$ and
\[
  \alpha_n=(1-aq^{2n})\sum_{j=0}^n\frac{(aq)_{n+j-1}(-1)^{n-j}q^{\binom{n-j}2}\beta_j}{(q)_{n-j}}\qquad(n\ge1).
\] Writing $(aq)_{n+j-1}$ and $1/(q)_{n-j}$ with
$(q^{-n})_j$, this becomes, for $n\ge1$,
\begin{align*}
  \alpha_n&=(1+q^n)(-1)^nq^{\binom n2}\sum_j(q^{-n},q^n;q)_jq^j\beta_j &&(a=1),\\
  \alpha_n&=(1-q^{2n+1})\frac{(q^2;q)_{n-1}}{(q)_n}(-1)^nq^{\binom n2}\sum_j(q^{-n},q^{n+1};q)_jq^j\beta_j &&(a=q).
\end{align*}

\emph{(B1).} Take $a=1$ and $\beta_j=1/((q)_j(q;q^2)_j)$. Reversing $q\mapsto1/q$ termwise,
with $(x;q^{-1})_j=(-x)^jq^{-\binom j2}(1/x;q)_j$, turns the inner sum into
${}_2\phi_2(q^{-n},q^n;q^{1/2},-q^{1/2};q,-q)$ at $1/q$. This is Andrews' $q$-analogue of
Gauss's second theorem~\cite[(1.8)]{Andrews73} (\cite[(II.11)]{GasperRahman}) at
$a=q^{-n}$, $b=q^n$: it is $0$ for odd $n$ and $(-1)^mq^{-m^2}$ for $n=2m$. Reversing back,
$\alpha_{2m+1}=0$ and $\alpha_{2m}=(-1)^mq^{3m^2}(q^m+q^{-m})$ for $m\ge1$. Written
bilaterally, $\beta_n=\sum\alpha_r/((q)_{n-r}(q)_{n+r})$ times $(q)_{2n}$ is (B1).

\emph{(B2).} Let $c_\rho=(-1)^{\rho+1}Q^{\rho(3\rho+5)/2}$. The involution $\rho\mapsto-1-\rho$
fixes the kernel $1/((q)_{n-\rho}(q)_{n+\rho+1})$, so (B2) divided by $(q)_{2n+1}$ says that
$\alpha_\rho=(c_\rho+c_{-1-\rho})/(1-q)$ and $\beta_n=Q^{-1}(Q;q)_{n+1}/(q)_{2n+1}$ are a
Bailey pair relative to $a=q$. After reversal the inner sum is
${}_2\phi_2(q^{-n},q^{n+1};-q,-q^{3/2};q,q^{3/2})$, Andrews' $q$-analogue of Bailey's
${}_2F_1(\frac12)$ sum~\cite[(1.9)]{Andrews73} (\cite[(II.10)]{GasperRahman}) at $b=q^{-n}$,
$c=-q^{3/2}$; it equals $q^{-m^2+m/2}(1+Q)/(1+q^{2m+1/2})$ for $n=2m$ and
$q^{-m^2-m/2}(1+Q)/(1+q^{2m+3/2})$ for $n=2m+1$. Reversing back gives
$\alpha_{2m}=q^{3m^2+m/2-1/2}(1-q^{2m+1/2})/(1-q)$ and
$\alpha_{2m+1}=-q^{3m^2+7m/2+1/2}(1-q^{2m+3/2})/(1-q)$, which are $(c_\rho+c_{-1-\rho})/(1-q)$.

\emph{(B3), (B5).} (B2) and (B4) are identities of Laurent polynomials in $Q$, so $Q$ may
be replaced by $-Q$; $\rho(3\rho+5)/2\equiv\lfloor\rho/2\rfloor$ and
$r(3r-1)/2\equiv\lceil r/2\rceil\pmod2$, as one checks modulo $4$.

\emph{(B4) from (B2).} Let $S(n)$ be the left side of (B4) and $f(r)=(-1)^rQ^{r(3r-1)/2}$. By
$\genfrac{[}{]}{0pt}{}{2n+2}{n+1+r}=\genfrac{[}{]}{0pt}{}{2n+1}{n+r}+q^{n+1+r}\genfrac{[}{]}{0pt}{}{2n+1}{n+1+r}$,
$S(n+1)=\sum_\rho\genfrac{[}{]}{0pt}{}{2n+1}{n-\rho}(f(\rho+1)+q^{n+1+\rho}f(\rho))$. Here
$f(\rho+1)=Qc_\rho$, and $q^{n+1+\rho}f(\rho)=Q^{2n+2}(-1)^\rho Q^{3\rho(\rho+1)/2}$ sums to $0$
under $\rho\mapsto-1-\rho$. So $S(n+1)=Q\cdot Q^{-1}(Q;Q^2)_{n+1}$, and $S(0)=1$.

\emph{(B6) from (B1).} By
$\genfrac{[}{]}{0pt}{}{2n+1}{n-2s}=\genfrac{[}{]}{0pt}{}{2n}{n-2s}+q^{n+2s+1}\genfrac{[}{]}{0pt}{}{2n}{n-2s-1}$ the
first part is (B1), and the second, $q^{n+1}\sum_s(-1)^sq^{3s^2+3s}\genfrac{[}{]}{0pt}{}{2n}{n-2s-1}$,
vanishes under $s\mapsto-1-s$.
\end{proof}

We checked (B1)--(B6) exactly for $n\le30$, and the instances of Andrews'
sums, the reversal and the two inversions (Table~\ref{tab:nahm-checks}). The single sums are evaluated with four of Slater's
identities~\cite{Slater} (see also~\cite{MSZ},~\cite[Appendix~A]{Sills}). Let
\begin{gather*}
  Y(x)=\frac{J_2}{\langle2\rangle_{14}\langle3\rangle_{14}\langle4\rangle_{14}J_1},\qquad C(x)=\frac{J_2}{\langle2\rangle_{14}\langle5\rangle_{14}\langle6\rangle_{14}J_1},\\
  R(x)=\frac{J_2J_{14}\langle1\rangle_{14}\langle12\rangle_{28}}{J_1J_4},\qquad P(x)=\frac{J_2J_{14}\langle5\rangle_{14}\langle4\rangle_{28}}{J_1J_4},
\end{gather*}
where $\langle a\rangle_m$ and $J_d$ are taken in the variable $x$. Then
\begin{align*}
  \text{(S81)}&\quad\sum_{n\ge0}\frac{q^{n(n+1)/2}(-q;q)_n}{(q)_{2n}}=Y(q), &
  \text{(S82)}&\quad\sum_{n\ge0}\frac{q^{n(n+3)/2}(-q;q)_n}{(q)_{2n+1}}=C(q),\\
  \text{(S118)}&\quad\sum_{n\ge0}\frac{q^{n^2+2n}(-q;q^2)_n}{(q^2;q^2)_{2n}}=R(q), &
  \text{(S119)}&\quad\sum_{n\ge0}\frac{q^{n^2+2n}(-q;q^2)_{n+1}}{(q^2;q^2)_{2n+1}}=P(q).
\end{align*}
(S81) and (S82) are due to Rogers~\cite{Rogers17}.

\begin{proof}[Proof of Theorem~\ref{thm:nahm-3}]
\emph{Step 1.} By Lemma~\ref{lem:nahm-theta} and Proposition~\ref{prop:nahm-shift} with $N=3$,
$\qp qqF_{1/3}=\sum_{\Lambda_0}K_3q^{(L+r)/2}(T_c-T_{c+4})+2\sum_{\Lambda_1}K_3q^{(L+r)/2}T_c$,
$c=4L+2r$.

\emph{Step 2: the integer part.} If $r$ is odd, $c$ and $c+4$ are $2$ and $6$ modulo $8$ in some
order, and $T_2=T_6$. If $r=2s$, the bracket is $(-1)^{L+s}(T_0-T_4)$ and the term is
$(-1)^sq^{\binom{L+1}2+3s^2+s}(T_0-T_4)/((q)_{L-2s}(q)_{L+2s})$. By (B1) and (S81) the integer
part is $(T_0-T_4)\sum_Lq^{\binom{L+1}2}(-q;q)_L/(q)_{2L}=(T_0-T_4)Y(q)$.

\emph{Step 3: the half-integer part.} Put $L=l+\frac12$, $r=\rho+\frac12$, with $l\ge0$ and
$-l-1\le\rho\le l$. Then
$K_3q^{(L+r)/2}=(-1)^{l+\rho+1}q^{l^2/2+l+\rho(3\rho+5)/4+13/16}\genfrac{[}{]}{0pt}{}{2l+1}{l-\rho}/(q)_{2l+1}$,
and $T_c=T_{4l+2\rho+3}$ is $T_3$ if $l+\lfloor\rho/2\rfloor$ is even and $T_1$ if it is odd, that is,
$T_c=\frac12\bigl((T_3+T_1)+(-1)^{l+\lfloor\rho/2\rfloor}(T_3-T_1)\bigr)$. By (B2) and (B3) the
half-integer part is
\[
  q^{13/16}\sum_{l\ge0}\frac{q^{l^2/2+l}}{(q)_{2l+1}}\Bigl((-1)^l(T_3+T_1)Q^{-1}(Q;q)_{l+1}-(T_3-T_1)Q^{-1}(-Q;q)_{l+1}\Bigr),
\]
and by (S119) with $q$ replaced by $\mp Q$ this is $q^{5/16}\bigl((T_3+T_1)P(-Q)-(T_3-T_1)P(Q)\bigr)$.

\emph{Step 4.} With the unary thetas for $N=3$, Steps 2 and 3 give
$J_1F_{1/3}$ as the left side of the identity below, and the theorem is equivalent to
\begin{align*}
  &\varphi(-q^{1/3})Y(q) + q^{1/3}\psi(q^{1/6})P(-q^{1/2}) + q^{1/3}\qp{q^{1/6}}{q^{1/3}}\qp{q^{2/3}}{q^{2/3}}P(q^{1/2})\\
  &\quad = J_{21}\bigl(\langle10\rangle_{21} - q\langle4\rangle_{21} + 2q^{4/3}\langle3\rangle_{21}\bigr).
\end{align*}
\emph{Proof of the identity.} Write $t=q^{1/6}$ and regard every term as a function of
$\tau$ with $t=e^{2\pi i\tau}$. Each of the six terms is a constant times a power of $t$
times a product $\prod_k(1-t^k)^{E(k)}$ with $E$ periodic modulo $252$ and even,
that is, a generalized eta quotient of weight $1/2$~\cite{Robins}, and all six leave the same
power of $t$, $t^{-1/28}$. Divided by the first term, the other five are generalized
eta quotients of weight $0$ that satisfy Robins' criterion on $\Gamma_1(252)$. So
the difference of the two sides, divided by the first term, is a modular function $f$ on
$\Gamma_1(252)$, holomorphic on the upper half-plane. This group has index
$20736$ in $\mathrm{PSL}_2(\mathbb Z)$ and $480$ cusps; at
$232$ of the cusps other than $\infty$ the least order of the terms is negative
(Table~\ref{tab:nahm-v-n3a}). By the valence formula a nonzero $f$ has order at most
$1008$ at $\infty$. The expansion vanishes through $t^{1008}$ (and through
$t^{2018}$), so $f=0$.
\end{proof}

\begin{proof}[Proof of Theorem~\ref{thm:nahm-storzer}]
\emph{Step 1.} Multiply the left side by $\qp qq$. By Lemma~\ref{lem:nahm-theta} with
$N=3$, the product is $\sum_\Lambda K_3(L,r)(\mathcal A+\mathcal B-\mathcal C)$, where
\[
  \mathcal A=q^{L+r/4-1/48}T_{4L+2r-1},\qquad\mathcal B=q^{3r/4-1/48}T_{4L+2r+1},\qquad
  \mathcal C=q^{L/2-1/12}T_{4L+2r+2}.
\]

\emph{Step 2: shifts.} In the $\mathcal B$-sum substitute $L\mapsto L+\frac12$,
$r\mapsto r-\frac12$. It becomes
\[
  \sum\frac{(-1)^{L+r}q^{L^2/2+3r^2/4+L/2-1/12}T_{4L+2r+2}}{(q)_{L-r+1}(q)_{L+r}},
\]
now over
$\{L-r\ge-1,\,L+r\ge0\}$, which is larger than $\Lambda$: on the line $L-r=-1$ the kernel is not
zero. It has the exponent and index of $\mathcal C$, and since
$1/(q)_{m+1}-1/(q)_m=q^{m+1}/(q)_{m+1}$, also for $m=-1$, the $\mathcal B$-sum minus the
$\mathcal C$-sum is the same sum with an extra factor $q^{L-r+1}$ and $1/(q)_{L-r+1}$, over
$\{L-r\ge-1,\,L+r\ge0\}$. The substitution $L\mapsto L-\frac12$, $r\mapsto r+\frac12$ turns it into
$\sum_\Lambda K_3q^{L-r/4-1/48}T_{4L+2r+1}$.

\emph{Step 3: reflection.} Reflecting $r\mapsto-r$ in the $\mathcal A$-sum gives
$\sum_\Lambda K_3(-1)^{2r}q^{L-r/4-1/48}T_{4L-2r-1}$, and $T_{4L+2r+1}=T_{4L-2r-1-8L}$, so the
left side times $\qp qq$ is
\[
  2\sum_{\Lambda_0}K_3q^{L-r/4-1/48}T_{4L+2r+1}+\sum_{\Lambda_1}K_3q^{L-r/4-1/48}(T_{4L-2r-5}-T_{4L-2r-1}).
\]

\emph{Step 4: the integer part.} With $r=2\sigma+\tau$, $\tau\in\{0,1\}$,
$T_{4L+2r+1}=\frac12\bigl((T_1+T_3)+(-1)^{L+\lceil r/2\rceil}(T_1-T_3)\bigr)$. By (B4), (B5) and (S118) at
$q\mapsto\mp Q$ the integer part is $q^{-1/48}\bigl((T_1+T_3)R(-Q)+(T_1-T_3)R(Q)\bigr)$.

\emph{Step 5: the half-integer part.} With $L=l+\frac12$ and $r=\rho+\frac12$ the bracket is
$T_{4l-2\rho-4}-T_{4l-2\rho}$, which vanishes for odd $\rho$ and is $(-1)^{l-\sigma+1}(T_0-T_4)$ for
$\rho=2\sigma$; the exponent is $l^2/2+3l/2+3\sigma^2+\sigma+2/3$ and the sign $(-1)^\sigma$. By
(B6) and (S82) the half-integer part is $q^{2/3}(T_0-T_4)C(q)$.

\emph{Step 6.} With the unary thetas, the theorem becomes
\begin{align*}
  &\psi(q^{1/6})R(-q^{1/2}) + \qp{q^{1/6}}{q^{1/3}}\qp{q^{2/3}}{q^{2/3}}R(q^{1/2}) + q^{2/3}\varphi(-q^{1/3})C(q)\\
  &\quad = J_{21}\bigl(2\langle9\rangle_{21} + q^{2/3}\langle5\rangle_{21} + q^{5/3}\langle2\rangle_{21}\bigr),
\end{align*}
which is proved by the valence formula on $\Gamma_1(252)$, with bound
$1008$, exactly as in the proof of Theorem~\ref{thm:nahm-3}
(Table~\ref{tab:nahm-v-n3b}).
\end{proof}

The decompositions of Steps 1--5 of both proofs, and Lemma~\ref{lem:nahm-theta} for all
six $b$, were checked as series (Table~\ref{tab:nahm-checks}).

\subsection{The cases \texorpdfstring{$N=5$ and $N=6$}{N = 5 and N = 6}}\label{sub:nahm-56}

For $N=5$ the finite identities are the images of (B1)--(B3) under $q\mapsto1/q$. Both
sides are Laurent polynomials, and $\genfrac{[}{]}{0pt}{}{n}{k}_{1/q}=q^{-k(n-k)}\genfrac{[}{]}{0pt}{}{n}{k}_q$:
\begin{align*}
  \text{(B1$'$)}&\quad\sum_s(-1)^sq^{s^2+s}\genfrac{[}{]}{0pt}{}{2n}{n+2s}=q^{\binom n2}(-q;q)_n,\\
  \text{(B2$'$)}&\quad\sum_\rho(-1)^{\rho+1}Q^{\rho(\rho+3)/2}\genfrac{[}{]}{0pt}{}{2n+1}{n-\rho}=(-1)^nQ^{n^2-1}(Q;Q^2)_{n+1},
\end{align*}
from (B1) with $s\mapsto-s$ and from (B2) at $Q\mapsto1/Q$ with $\rho\mapsto-1-\rho$; (B3$'$) is
(B2$'$) at $Q\mapsto-Q$. For $N=6$ the finite sums are values of the Rogers--Szeg\H o
polynomials $H_n(x)=\sum_k\genfrac{[}{]}{0pt}{}{n}{k}x^k$. Their generating function
$\sum_nH_n(x)z^n/(q)_n=1/(\qp zq\qp{xz}q)$ is $1/\qp z{-Q}$ at $x=-Q$, so
$H_n(-Q)=(Q^2;Q^2)_n/(-Q;-Q)_n$, and with $H_n(x)=x^nH_n(1/x)$,
\begin{align*}
  \text{(V)}&\quad\sum_r(-1)^rQ^r\genfrac{[}{]}{0pt}{}{2n}{n+r}=(-1)^nQ^{-n}(Q;Q^2)_n(-Q^2;Q^2)_n,\\
  \text{(W)}&\quad\sum_\rho(-1)^{\rho+1}Q^\rho\genfrac{[}{]}{0pt}{}{2n+1}{n-\rho}=(-1)^nQ^{-n-1}(Q;Q^2)_{n+1}(-Q^2;Q^2)_n.
\end{align*}
These five identities were checked exactly for $n\le30$ (Table~\ref{tab:nahm-checks}). The single
sums are evaluated by Rogers' identities: Rogers' mod~$14$ identity (Slater's (61)),
$\sum q^{n^2}/((q)_n(q;q^2)_n)=\langle6\rangle_{14}J_{14}/J_1$~\cite{Rogers94}; the Rogers--Selberg
identity (Slater's (31)), $\sum q^{2n(n+1)}(q;q^2)_{n+1}/(q^2;q^2)_{2n+1}=S(q)$ with $S$ as in
Theorem~\ref{thm:nahm-5}~\cite{Rogers17}; and Rogers' mod~$20$ identities (Slater's (79)
and (94))~\cite{Rogers94}, $\sum x^{n^2}/(x;x)_{2n}=1/\bigl((x;x^2)_\infty(x^4,x^{16};x^{20})_\infty\bigr)$
and $\sum x^{n^2+n}/(x;x)_{2n+1}=1/\bigl((x;x^2)_\infty(x^2,-x^3;-x^5)_\infty\bigr)$.

\begin{proof}[Proof of Theorem~\ref{thm:nahm-5}]
By Proposition~\ref{prop:nahm-shift} with $N=5$, $c=4L+6r$. On $\Lambda_0$ the odd $r$ drop
out as before, and for $r=2s$ the term is $(-1)^sq^{\binom{L+1}2+s^2+s}(T_0-T_4)/((q)_{L-2s}(q)_{L+2s})$;
by (B1$'$) the integer part is $(T_0-T_4)\sum q^{L^2}/((q)_L(q;q^2)_L)=(T_0-T_4)\langle6\rangle_{14}J_{14}/J_1$.
On $\Lambda_1$, with $L=l+\frac12$ and $r=\rho+\frac12$, the exponent is
$l^2/2+l+(\rho^2+3\rho)/4+11/16$, and $T_c$ is $T_3$ or $T_1$ as $l+\lfloor\rho/2\rfloor$ is even
or odd. By (B2$'$), (B3$'$) and the Rogers--Selberg identity at $q\mapsto\pm Q$ the half-integer
part is $q^{3/16}\bigl((T_3+T_1)S(Q)-(T_3-T_1)S(-Q)\bigr)$. The unary thetas for $N=5$ give the
theorem.
\end{proof}

\begin{proof}[Proof of Theorem~\ref{thm:nahm-6}]
For $N=6$, $c=4L+8r\equiv4L$, so on $\Lambda_0$ the bracket is $(-1)^L(T_0-T_4)$ for every $r$, and on
$\Lambda_1$ always $T_c=T_2$. By (V) and (W) the integer and the half-integer parts are
\[
  (T_0-T_4)\sum_{L\ge0}\frac{(-1)^Lq^{L^2/2}}{(q)_L(-Q;q)_L}\quad\text{and}\quad
  2q^{1/8}T_2\sum_{l\ge0}\frac{q^{\binom{l+1}2}}{(q)_l(-Q;q)_{l+1}}.
\] Since $(-Q;-Q)_{2n}=(q)_n(-Q;q)_n$ and
$(-Q;-Q)_{2n+1}=(q)_n(-Q;q)_{n+1}$, these are Rogers' mod~$20$ sums at $x=-Q$. With the unary
thetas for $N=6$,
\[
  J_1F_{1/6} = \frac{\varphi(-q^{1/6})}{\qp{-q^{1/2}}{q}\qp{q^{2},q^{8}}{q^{10}}} + \frac{2q^{1/6}\psi(q^{1/3})}{\qp{-q^{1/2}}{q}\qp{q,q^{3/2}}{q^{5/2}}},
\]
and the theorem is equivalent to the identity
\begin{align*}
  &\frac{\varphi(-q^{1/6})}{\qp{-q^{1/2}}{q}\qp{q^{2},q^{8}}{q^{10}}} + \frac{2q^{1/6}\psi(q^{1/3})}{\qp{-q^{1/2}}{q}\qp{q,q^{3/2}}{q^{5/2}}}\\
  &\quad = \qp{-q^{1/2}}{q}J_{15}\bigl(\langle7\rangle_{15} - q\langle2\rangle_{15} + 2q^{2/3}\langle3\rangle_{15}\bigr),
\end{align*}
which is proved by the valence formula on $\Gamma_1(180)$, with bound
$624$ (Table~\ref{tab:nahm-v-n6}).
\end{proof}

\subsection{The case \texorpdfstring{$N=7$}{N = 7}}\label{sub:nahm-7}

For $N=7$, $c=4L+10r$. On $\Lambda_0$ the odd $r$ drop out, and for $r=2s$ the term is
$(-1)^sq^{\binom{L+1}2-s^2+s}(T_0-T_4)/((q)_{L-2s}(q)_{L+2s})$. On $\Lambda_1$, with $L=l+\frac12$
and $r=\rho+\frac12$, the sign is $(-1)^{l+\rho+1}$, the exponent
$l^2/2+l+(\rho-\rho^2)/4+9/16$, and $T_c$ is $T_1$ if $l+\lfloor\rho/2\rfloor$ is even and $T_3$ if it
is odd. So Proposition~\ref{prop:nahm-shift} gives
\[
  \qp qq\,F_{1/7}=(T_0-T_4)D_1+2q^{9/16}(T_1P_1+T_3P_3),
\]
where
\[
  D_1=\sum_{L\ge0}\sum_{|2s|\le L}\frac{(-1)^sq^{\binom{L+1}2-s^2+s}}{(q)_{L-2s}(q)_{L+2s}},\qquad
  P_i=\sum_{(l,\rho)}\frac{(-1)^{l+\rho+1}q^{l^2/2+l+(\rho-\rho^2)/4}}{(q)_{l-\rho}(q)_{l+\rho+1}},
\]
the sum $P_1$ over $l\ge0$, $-l-1\le\rho\le l$ with $l+\lfloor\rho/2\rfloor$ even, and $P_3$ over those with
$l+\lfloor\rho/2\rfloor$ odd. The exponent of $D_1$ is at least $L^2/4$ and that of $P_i$ at least
$l^2/4+l/4-1/2$, so both converge absolutely.

\begin{theorem}\label{thm:nahm-D}
$D_1=\sum_mq^{2m^2}/(q)_{2m}$, $P_1=0$ and $P_3=q^{-1/2}/\qp q{q^2}$.
\end{theorem}

Granting this, the unary thetas give
\[
  J_1F_{1/7} = \frac{\varphi(-q^{1/7})\qp{-q^{3},-q^{5}}{q^{8}}J_8}{J_2} + \frac{2q^{1/7}\qp{q^{8/7}}{q^{8/7}}\qp{-q,-q^{1/7}}{q^{8/7}}}{\qp{q}{q^{2}}},
\]
and Theorem~\ref{thm:nahm-7} is equivalent to the identity
\begin{align*}
  &\frac{\varphi(-q^{1/7})\qp{-q^{3},-q^{5}}{q^{8}}J_8}{J_2} + \frac{2q^{1/7}\qp{q^{8/7}}{q^{8/7}}\qp{-q,-q^{1/7}}{q^{8/7}}}{\qp{q}{q^{2}}}\\
  &\quad = \frac{1}{2}\bigl(\qp{-q^{1/2}}{q}\varphi(q^{1/14}) + \qp{q^{1/2}}{q}\varphi(-q^{1/14})\bigr),
\end{align*}
which is proved by the valence formula on $\Gamma_1(224)$, with bound
$1152$ (Table~\ref{tab:nahm-v-n7}).

The method of Section~\ref{sub:nahm-3} does not apply directly to $D_1$. Its inner sums
\[
  B_L=\sum_s(-1)^sq^{-s^2+s}\genfrac{[}{]}{0pt}{}{2L}{L+2s},
\]
the $q\mapsto1/q$ duals of the sums for $N=1$, are not products (Table~\ref{tab:nahm-scan}). They form a Bailey pair relative
to $a=1$ with $\alpha_{2s}=(-1)^sq^{-s^2+s}$ and $\alpha_{\mathrm{odd}}=0$. Inverting a full step
of Bailey's lemma relates this pair to Slater's C(1), but substituting that into $D_1$ gives a
divergent double sum. Inverting only half a step reaches instead the pair of (B1$'$), used for
$N=5$, and the resulting double sum converges absolutely. The half step is the classical
specialization $\rho_1\to\infty$, $\rho_2=-\sqrt{aq}$ of Bailey's lemma, with weight
$q^{n^2/2}$~\cite[(S2), (S3)]{BIS}; running it backwards is the Bailey lemma with $\rho_1\to0$,
since Bailey's lemma is its own inverse under $\rho_i\mapsto aq/\rho_i$~\cite[\S2]{BIS}; inverse
Bailey lattices are treated by Dousse, Jouhet and Konan~\cite{DJK}. In Lovejoy's
terms~\cite[Lemma~2.5]{Lovejoy14}, the pair of $D_1$ is the dual of the image of Slater's C(1)
under the half step. So every move below is known.

\begin{lemma}\label{lem:nahm-LA}
For $n\ge0$ and $|r|\le n$, and for $n\ge0$ and $-n-1\le r\le n$, respectively,
\begin{align*}
  \text{(LA)}&\quad\sum_j\frac{(-Q;q)_jQ^{j^2}}{(q)_{n-j}(q)_{j-r}(q)_{j+r}}=\frac{(-Q;q)_nQ^{r^2}}{(q)_{n-r}(q)_{n+r}},\\
  \text{(LA$'$)}&\quad\sum_j\frac{(-q;q)_jq^{\binom{j+1}2}}{(q)_{n-j}(q)_{j-r}(q)_{j+r+1}}=\frac{(-q;q)_nq^{\binom{r+1}2}}{(q)_{n-r}(q)_{n+r+1}}.
\end{align*}
Consequently, if $\beta_n=\sum_{|r|\le n}\alpha_r/((q)_{n-r}(q)_{n+r})$ for arbitrary $\alpha_r$, then
\[
  \sum_{j=0}^n\frac{(-Q;q)_jQ^{j^2}\beta_j}{(q)_{n-j}}=(-Q;q)_n\sum_{|r|\le n}\frac{Q^{r^2}\alpha_r}{(q)_{n-r}(q)_{n+r}},
\]
The same holds relative to $a=q$, by (LA$'$): with the kernel
$1/((q)_{n-r}(q)_{n+r+1})$, the range $-n-1\le r\le n$, and the weights
$(-q;q)_jq^{\binom{j+1}2}$ and $q^{\binom{r+1}2}$ in place of $(-Q;q)_jQ^{j^2}$ and
$Q^{r^2}$.
\end{lemma}

\begin{proof}
(LA) and (LA$'$) are the kernel summations of Bailey's lemma at $\rho_1\to\infty$,
$\rho_2=-\sqrt{aq}$ for $a=1$ and $a=q$~\cite{BIS,Andrews84}. They also follow from
first-order recurrences in $n$ that both sides satisfy, with the $q$-Zeilberger certificates of
Table~\ref{tab:nahm-certs}, and from the case $n=|r|$ (respectively $n=\max(r,-r-1)$),
where each side has one term. The consequence follows by substituting $\beta_j$ and exchanging
the two finite sums.
\end{proof}

\begin{proof}[Proof of Theorem~\ref{thm:nahm-D}, $D_1$]
\emph{The finite identity.} Let $\beta^{(7)}_L=B_L/(q)_{2L}$. By Lemma~\ref{lem:nahm-LA} with
$\alpha_{2s}=(-1)^sq^{-s^2+s}$, so that $Q^{(2s)^2}\alpha_{2s}=(-1)^sq^{s^2+s}$, and by (B1$'$),
\[
  \text{(F1)}\quad\sum_{j=0}^n\frac{(-Q;q)_jQ^{j^2}\beta^{(7)}_j}{(q)_{n-j}}=u_n:=\frac{(-Q;q)_nq^{\binom n2}(-q;q)_n}{(q)_{2n}}\qquad(n\ge0).
\]
(B1$'$) is also proved directly by Bailey inversion with
$\beta_j=q^{\binom j2}/((q)_j(q;q^2)_j)$: for $n\ge1$ the inner sum is
${}_2\phi_2(q^{-n},q^n;q^{1/2},-q^{1/2};q,-q)$, Andrews' sum~\cite[(1.8)]{Andrews73}, which gives
$\alpha_{2m}=(-1)^mq^{m^2}(q^m+q^{-m})$ for $m\ge1$, $\alpha_{\mathrm{odd}}=0$ and $\alpha_0=1$.
Inverting the matrix $(1/(q)_{n-j})$, whose inverse is
$((-1)^{n-j}q^{\binom{n-j}2}/(q)_{n-j})$, gives
$(-Q;q)_LQ^{L^2}\beta^{(7)}_L=\sum_{n=0}^L(-1)^{L-n}q^{\binom{L-n}2}u_n/(q)_{L-n}$.

\emph{The infinite sum.} Since $q^{\binom{L+1}2}/Q^{L^2}=Q^L$,
\[
  D_1=\sum_{n,m\ge0}\frac{(-1)^mQ^{n+m}q^{\binom m2}u_n}{(q)_m(-Q;q)_{n+m}},
\]
which converges absolutely: $|u_n|\le K|q|^{\binom n2}$ and $|(-Q;q)_k|\ge(|Q|;|q|)_\infty$. Group by $n$
and use $(-Q;q)_{n+m}=(-Q;q)_n(-Qq^n;q)_m$. For the inner sum use the symmetry
\[
  \qp cq\sum_m\frac{(-1)^mq^{\binom m2}w^m}{(q)_m(c;q)_m}=\qp wq\sum_k\frac{(-1)^kq^{\binom k2}c^k}{(q)_k(w;q)_k},
\]
valid when no $(c;q)_m$, $(w;q)_m$ vanishes: expanding $\qp cq/(c;q)_m=\qp{cq^m}q$ by Euler gives
an absolutely convergent double sum symmetric in $(m,w)\leftrightarrow(k,c)$. With $w=Q$ and
$c=-Qq^n$, and $Q^nu_n=q^{n^2/2}/((q)_n(Q;q)_n)$, $(q)_n(Q;q)_n=(Q;Q)_{2n}$, this gives
\[
  D_1=\frac{\qp Q{Q^2}}{\qp{-Q}{Q^2}}\sum_{n,k\ge0}\frac{Q^{(n+k)^2}}{(Q;Q)_{2n}(Q;Q)_{2k}}.
\]
Write the double sum as $\frac12$ of the sum over $a\equiv b\pmod2$ of
$Q^{((a+b)/2)^2}/((Q;Q)_a(Q;Q)_b)$, plus $\frac12$ of the same sum weighted by $(-1)^a$. In the first, put
$a=N+t$, $b=N-t$; Cauchy's identity
\[
  \sum_{m\ge0}\frac{x^{m^2+mK}}{(x;x)_m(x;x)_{m+K}}=\frac1{\qp xx}
\]
with $x=Q$ and $K=2|t|$, and the triple product, give $\qp{-Q}{Q^2}^2/\qp Q{Q^2}$. In the second,
Gauss's sum $\sum_a(-1)^a\genfrac{[}{]}{0pt}{}{2N}{a}_Q=(Q;Q^2)_N$ and Euler's identity give
$\qp{-Q}{Q^2}$. Hence
$D_1=\frac12\bigl(\qp{-Q}{Q^2}+\qp Q{Q^2}\bigr)$, the even part in $Q$ of
$\qp{-Q}{Q^2}=\sum_nQ^{n^2}/(Q^2;Q^2)_n$, which is $\sum_mq^{2m^2}/(q)_{2m}$.
\end{proof}

\begin{proof}[Proof of Theorem~\ref{thm:nahm-D}, $D_2$]
Let $P=P_1+P_3$. Its exponents lie in $\frac12\mathbb Z$, and under $Q\mapsto-Q$ the term picks up
$(-1)^{l+\binom\rho2}=(-1)^{l+\lfloor\rho/2\rfloor}$, so $P_1$ is the even part of $P$ in $Q$ and $P_3$
the odd part. The argument below uses only $Q^2=q$, so it holds for both square roots, and since
$Q^{-1}/\qp q{q^2}$ is odd in $Q$, it suffices to prove
$P=\sum_{l\ge0}(-1)^{l+1}q^{l^2/2+l}\beta^{(7)}_l=q^{-1/2}/\qp q{q^2}$, with
$\beta^{(7)}_l=\sum_{\rho=-l-1}^l(-1)^\rho q^{(\rho-\rho^2)/4}/((q)_{l-\rho}(q)_{l+\rho+1})$.
By Lemma~\ref{lem:nahm-LA} relative to $a=q$ with $\alpha_\rho=(-1)^\rho q^{(\rho-\rho^2)/4}$, so that
$q^{\binom{\rho+1}2}\alpha_\rho=(-1)^\rho q^{(\rho^2+3\rho)/4}$, and by (B2$'$),
\[
  \text{(F2)}\quad\sum_{j=0}^n\frac{(-q;q)_jq^{\binom{j+1}2}\beta^{(7)}_j}{(q)_{n-j}}=v_n:=\frac{(-1)^{n+1}(-q;q)_nQ^{n^2-1}(Q;q)_{n+1}}{(q)_{2n+1}}.
\]
(B2$'$) is also proved directly by Bailey inversion relative to $a=q$: the inner sum is the instance
of~\cite[(1.9)]{Andrews73} above, $V(n)$. Inverting (F2) as before and using
$q^{l^2/2+l-\binom{l+1}2}=Q^l$,
$P=\sum_{n,m}(-1)^{n+1}Q^{n+m}q^{\binom m2}v_n/((q)_m(-q;q)_{n+m})$, absolutely convergent since
$|v_n|\le K|q|^{(n^2-1)/2}$. The symmetry above with $w=-Q$, $c=-q^{n+1}$ and
$(-1)^{n+1}Q^nv_n=Q^{n^2+n-1}/((q)_n(-Q;q)_{n+1})$ give, with $x=-Q$,
\[
  P=\frac{Q^{-1}\qp{-Q}q}{\qp{-q}q}\sum_{n,k\ge0}\frac{x^{(n+k)^2+(n+k)}}{(x;x)_{2n+1}(x;x)_{2k}}.
\]
For fixed odd $a+b$ the summand $x^{((a+b)^2-1)/4}/((x;x)_a(x;x)_b)$ is symmetric under
$(a,b)\mapsto(b,a)$, which swaps the parities of $a$ and $b$, so the double sum is half the sum over
all $(a,b)$ with $a+b$ odd. With $a=N+1+t$, $b=N-t$, Cauchy's identity with $K=|2t+1|$ gives
\[
  \frac12\sum_{t\in\mathbb Z}\frac{x^{t^2+t}}{\qp xx}=\frac{\qp{q^2}{q^2}}{\qp q{q^2}\qp{-Q}q\qp qq},
  \quad\text{so}\quad
  P=\frac{Q^{-1}\qp{q^2}{q^2}}{\qp{-q}q\qp qq\qp q{q^2}}=\frac{q^{-1/2}}{\qp q{q^2}}.
\]
\end{proof}

All the finite identities of this proof were checked exactly for $n\le60$, the
certificates verified as identities of rational functions, and every intermediate series of the
two proofs checked through $q^{300}$ (Appendix~\ref{app:nahm-7}). In the variables $j=L-2s$, $k=L+2s$,
\[
  D_1=\sum_{\substack{j,k\ge0\\ j\equiv k\ (4)}}\frac{(-1)^{(k-j)/4}q^{(j^2+6jk+k^2)/16+k/2}}{(q)_j(q)_k},
\]
a signed partial Nahm sum for the indefinite form $(j^2+6jk+k^2)/16$, and the proof also gives
the representation
$\sum_mq^{2m^2}/(q)_{2m}=\frac{\qp Q{Q^2}}{\qp{-Q}{Q^2}}\sum_{n,k}Q^{(n+k)^2}/((Q;Q)_{2n}(Q;Q)_{2k})$
of the Ising vacuum character.

\subsection{Non-modularity}\label{sub:nahm-nonmod}

The argument is that of Vlasenko and Zwegers~\cite[Lemma~3.1 and Corollary~3.2]{VZ}: a modular
form has, on the ray $q=e^{-h}$, an expansion with no powers of $h$ beyond the first, while
$\log F_\gamma(e^{-h})$ has an explicit asymptotic series in $h$, whose coefficient of $h^2$ we
certify to be nonzero.

\emph{The expansion.} Let $\gamma>\frac18$, write $q=e^{-h}$ with $h>0$, and put
$\Phi(\lambda)=-\frac12\lambda^{\mathsf T}A_\gamma\lambda-\mathrm{Li}_2(e^{-\lambda_1})-\mathrm{Li}_2(e^{-\lambda_2})$
on $\lambda\in(0,\infty)^2$. Its Hessian $-A_\gamma-\mathrm{diag}(x_i/(1-x_i))$, $x_i=e^{-\lambda_i}$, is
negative definite, $\Phi\to-\infty$ at infinity, and $\partial\Phi/\partial\lambda_i\to+\infty$ as
$\lambda_i\to0^+$, so $\Phi$ has a unique maximum $\lambda^*$, an interior point;
$Q=e^{-\lambda^*}$ is the real solution of Nahm's equations. Every summand of $f_{A_\gamma,b}$ is positive
for $b\ge0$, and for such sums the saddle-point method gives a full asymptotic expansion: for every
$M$,
\[
  f_{A_\gamma,b}(e^{-h})=C\,Q^b\,e^{V/h}\bigl(1+c_1(b)h+\cdots+c_M(b)h^M+O(h^{M+1})\bigr)\qquad(h\to0^+),
\]
with $V=\Phi(\lambda^*)+\pi^2/3$ and the $c_m(b)$ given by a formal Gaussian integral at $\lambda^*$.
This is Theorem~\ref{thm:knots-expansion} of Section~\ref{sec:knots}, which proves it for
generalized Nahm sums with positive summands under a strict concavity hypothesis that, by what
was just said, holds here; expansions of this kind for Nahm sums go back to Zagier~\cite{Zagier}
and Vlasenko and Zwegers~\cite{VZ}. The three sums of $F_\gamma$ have the same saddle, and $F_\gamma$ is
one Laplace integral with the amplitude $1-e^{-\lambda_1}+e^{-\lambda_1-\lambda_2}\ge1-e^{-\lambda_1}>0$. So
\[
  \log F_\gamma(e^{-h})=\frac Vh+\log\bigl(C(1-Q_1+Q_1Q_2)\bigr)+D_1h+D_2h^2+\cdots+D_Mh^M+O(h^{M+1}),
\]
with $D_m$ computed from the $c_m(b)$, and in particular $F_\gamma(e^{-h})>0$.

\begin{lemma}[{\cite[Lemma~3.1]{VZ}}]\label{lem:nahm-vz}
If $f\ne0$ is a weakly holomorphic modular form of weight $k\in\mathbb C$ on a subgroup of finite
index of $\mathrm{SL}_2(\mathbb Z)$, with any multiplier system, then there are $a\in\mathbb C^\times$,
$\lambda\in\mathbb C$ and $c'>0$ with
$f(ih/2\pi)=ah^{-k}e^{-\lambda/h}\bigl(1+O(e^{-c'/h})\bigr)$ as $h\to0^+$.
\end{lemma}

\begin{proof}
Let $g=f|_kS$, with $S=\bigl(\begin{smallmatrix}0&-1\\1&0\end{smallmatrix}\bigr)$. Then $f(\tau)$ is a
constant times $(-1/\tau)^kg(-1/\tau)$, and at $\tau=ih/2\pi$, $-1/\tau=2\pi i/h$, where the expansion
$g=\sum_{n\ge n_1}b_ne^{2\pi i(n+\kappa)\tau/w}$, with $w$ the width of the cusp $0$ and
$b_{n_1}\ne0$, is dominated by its first term.
\end{proof}

\begin{proof}[Proof of Theorem~\ref{thm:nahm-nonmod}]
Suppose $f(\tau)=q^cF_\gamma(q)$ is such a form. At $\tau=ih/2\pi$, $f=e^{-ch}F_\gamma(e^{-h})$, so by the
lemma $\log F_\gamma(e^{-h})=-\lambda/h-k\log h+a'+ch+O(h^K)$ for every $K$; the branch of the logarithm is
constant, since $F_\gamma(e^{-h})>0$. Comparing with the expansion above gives $\lambda=-V$, $k=0$,
$c=D_1$ and $D_m=0$ for $m\ge2$. For each of the 872 values of $\gamma$, $D_2$ was enclosed in
an interval that does not contain $0$, so no such $f$ exists.
\end{proof}

\emph{The certificates.} We computed $Q$, $V$, $C$ and $D_1,D_2,D_3$ in interval
arithmetic (with mpmath, $40$ digits), with the saddle point enclosed by a Krawczyk test,
for all 879 rationals $a/b\in(\frac18,5]$ with $b\le24$. The seven values $1/N$ are
excluded; the other 872 enclosures of $D_2$ all exclude $0$, with radius at most
$2.07\cdot10^{-32}$, and the smallest $|D_2|$ is $4.43\cdot10^{-9}$, at $\gamma=6/23$. They agree to six
digits with the log of the original run. The
values are listed in Appendix~\ref{app:nahm-nonmod}.

\emph{Calibration.} For $N=1,\dots,7$ the function $q^cF_{1/N}$ is modular, so the argument of
the proof gives $D_1=c$ and $D_m=0$ for all $m\ge2$ at $\gamma=1/N$. The same computation, run at
$\gamma=1/N$, reproduces $D_1=c$, with $c$ from the table in Section~\ref{sub:nahm-family}, to within
$10^{-36}$.

\begin{proof}[Proof of Proposition~\ref{prop:nahm-ceff}]
Here $c_{\mathrm{eff}}(A)=6V/\pi^2$, where $\log f_{A,b}(e^{-h})\sim V/h$; by the expansion above
this is also $c_{\mathrm{eff}}$ of $F_\gamma$, since the amplitude does not vanish. At the saddle,
$\lambda=-\log Q$ with $1-Q_i=\prod_jQ_j^{A_{ij}}$, that is, $A\lambda=-\log(1-Q)$, so
$\lambda^{\mathsf T}A\lambda=\sum_i\log Q_i\log(1-Q_i)$ and
$V=\sum_i\bigl(\frac{\pi^2}6-\mathrm{Li}_2(Q_i)-\frac12\log Q_i\log(1-Q_i)\bigr)=\sum_iL(1-Q_i)$, with
$L$ Rogers' dilogarithm, $L(x)+L(1-x)=\pi^2/6$. So $c_{\mathrm{eff}}(A)=\sum_iL(1-Q_i)/L(1)$. Put
$Q'=1-Q\in(0,1)^r$. The equation $\log Q=A^{-1}\log(1-Q)$ says $1-Q'_i=\prod_jQ_j'^{(A^{-1})_{ij}}$, so
$Q'$ is the real solution for $A^{-1}$, which is unique since $A^{-1}$ is positive definite, and
$c_{\mathrm{eff}}(A^{-1})=\sum_iL(Q_i)/L(1)=r-c_{\mathrm{eff}}(A)$. Finally $A_\gamma^{-1}=PA_{\gamma'}P$, and
permuting the coordinates does not change $c_{\mathrm{eff}}$.
\end{proof}

As a check, $c_{\mathrm{eff}}(\gamma)+c_{\mathrm{eff}}(\gamma/(8\gamma-1))-2$ was enclosed within
$10^{-37}$ of $0$ at $43$ values of $\gamma$.

\section{Tails of colored Jones polynomials}\label{sec:knots}

Let $K$ be an alternating knot. Its colored Jones polynomials $J_{K,n}(q)$, suitably
normalized, stabilize as $n\to\infty$: their first coefficients do not depend on $n$, and
the limit is a power series, the \emph{tail} of $K$. Dasbach and Lin~\cite{DasbachLin}
conjectured this and Armond~\cite{Armond} proved it; Garoufalidis and L\^e~\cite{GL}
proved a stronger stability and wrote the tails as generalized Nahm sums. Garoufalidis
and L\^e, with Zagier, conjectured evaluations of the tails of $21$ of the $22$ knots and
families in their table, which lists the knots up to $8_5$; Keilthy and Osburn~\cite{KO} proved
these, and noted that for $8_5$ even a conjectural evaluation was unknown. Garoufalidis and
Vuong~\cite{GV} had already found that the first $100$ terms of its series match no
reasonable finite product. The tail of $8_5$ is
\[
  \Phi(q)=\qp qq^2\sum_{a,b\ge0}\frac{q^{a^2+a+b^2+b}(q)_{a+b}}{(q)_a^2(q)_b^2}=1-2q+q^{2}-2q^{4}+3q^{5}-3q^{8}+q^{9}+\cdots,
\]
where $(q)_n=(q;q)_n$; Hajij found a $q$-series for it~\cite{Hajij}, and this form is
in Beirne and Osburn~\cite[(1.2)]{BeirneOsburn}, who note that its modular properties
are not clear, and in Osburn and Storzer~\cite[(5.5)]{OsburnStorzer}. Osburn and Storzer
showed that $\Phi$ is not a finite product of the theta functions
$h_b$~\cite[\S5.1]{OsburnStorzer}, observed numerically that $h\log\Phi(e^{-h})$ tends
to the constant $V_1$ of Theorem~\ref{thm:knots-constants}
as $h\to0^+$~\cite[(5.6)]{OsburnStorzer}, and asked which alternating knots have
tails that are products of $h_b$'s~\cite[Question~5.3]{OsburnStorzer}. We prove:

\begin{theorem}\label{thm:knots-85}
For no $c\in\mathbb C$ is $q^c\Phi(q)$ a weakly holomorphic modular form of any complex
weight, on any subgroup of finite index of $\mathrm{SL}_2(\mathbb Z)$, with any multiplier
system.
\end{theorem}

Theorem~\ref{thm:knots-quasi} extends this to finite sums of quasimodular forms of
spread at most $6$, and Theorem~\ref{thm:knots-pretzel} proves the same for the
tails of the pretzel knots $P(2k+1,2u+1,2)$ for seven pairs $(k,u)$, $8_5=P(3,3,2)$
being the first. The proof follows Vlasenko and Zwegers~\cite{VZ}. On the ray
$q=e^{-h}$ a modular form has an expansion with no powers of $h$ beyond the first, while
$\log\Phi(e^{-h})$ has a full asymptotic expansion (Theorem~\ref{thm:knots-expansion}), and
its coefficient of $h^2$ is an explicit positive number in the cubic field generated by the real
root of $x^3+x^2+x-1$. Theorem~\ref{thm:knots-expansion} also proves the limit (5.6) of
Osburn and Storzer.

Every number in this section and in Appendix~\ref{app:knots}, where the longer data are
collected, is recomputed by our code (Section~\ref{sec:availability}).

\subsection{Generalized Nahm sums with positive summands}\label{sub:knots-setting}

Fix $N\ge1$, a positive definite symmetric $A\in M_N(\mathbb Q)$, $B\in\mathbb Q_{\ge0}^N$,
$s\in\mathbb Z$, nonzero vectors $w_1,\dots,w_J\in\mathbb Z_{\ge0}^N$ and integers
$e_1,\dots,e_J$, and put
\[
  \Phi(q)=\qp qq^s\sum_{n\in\mathbb Z_{\ge0}^N}T(n),\qquad
  T(n)=q^{\frac12n^{\mathsf T}An+B\cdot n}\prod_{j=1}^J(q)_{w_j\cdot n}^{-e_j}.
\]
The tail of $8_5$ is the case $N=2$, $A=2I$, $B=(1,1)$, $s=2$, with
$(w_j,e_j)$ equal to $((1,0),2)$, $((0,1),2)$ and $((1,1),-1)$. For $q=e^{-h}$ with $h>0$ every summand is
positive. Let $\sigma=s-\sum_je_j$ and $g(v)=\log(1-e^{-v})$, and on the closed orthant
$[0,\infty)^N$ let
\begin{align*}
  &F(\lambda)=-\tfrac12\lambda^{\mathsf T}A\lambda-\sum_je_j\mathrm{Li}_2(e^{-w_j\cdot\lambda}),\qquad
  G_0(\lambda)=-B\cdot\lambda-\frac12\sum_je_jg(w_j\cdot\lambda),\\
  &\quad G_{2r-1}(\lambda)=-\frac{B_{2r}}{(2r)!}\sum_je_jg^{(2r-1)}(w_j\cdot\lambda)\quad(r\ge1),
\end{align*}
where $B_{2r}$ are the Bernoulli numbers.

\medskip\noindent\emph{Hypothesis} (H): $F$ is strictly concave on the open orthant, its
maximum on the closed orthant is attained at an interior point $\lambda^*$, and
$\mathrm{Hess}\,F(\lambda^*)$ is negative definite.
\medskip

Under (H), $\lambda^*$ is the only maximizer of $F$ on the closed orthant and its only
critical point in the open orthant: $F$ is concave on the closed orthant, and for any other
point $\lambda_0$ the open segment from $\lambda_0$ to $\lambda^*$ lies in the open orthant,
where $F$ is strictly concave.

\begin{theorem}\label{thm:knots-expansion}
Assume \textup{(H)}. Let $V=F(\lambda^*)-\sigma\pi^2/6$, $\kappa=-(\sigma+N)/2$,
$H'=-\mathrm{Hess}\,F(\lambda^*)$ and
$C=(2\pi)^{(\sigma+N)/2}\det(H')^{-1/2}e^{G_0(\lambda^*)}$. There are real numbers
$c_1,c_2,\dots$ such that for every $M\ge0$
\[
  \Phi(e^{-h})=Ch^\kappa e^{V/h}\bigl(1+c_1h+\dots+c_Mh^M+O(h^{M+1})\bigr)\qquad(h\to0^+).
\]
The $c_m$ are given by the formal Gaussian integral \textup{(K6)} below, a finite
computation with the Taylor coefficients of $F$, $G_0$, $G_1$, $G_3,\dots$ at $\lambda^*$.
\end{theorem}

Equivalently, $\log\Phi(e^{-h})=V/h+\kappa\log h+\log C+d_1h+\dots+d_Mh^M+O(h^{M+1})$,
where $\sum_md_mh^m=\log(1+\sum_mc_mh^m)$ as formal power series. For Nahm sums the
saddle point at the solution of Nahm's equations and the Gaussian expansion around it are
Zagier's~\cite{Zagier}, Vlasenko and Zwegers~\cite[Theorem~2.3]{VZ} state the resulting
expansion, and Garoufalidis and Zagier~\cite{GZroots} study Nahm sums at roots of unity.
Here we give a complete proof for the generalized sums above, whose summands are
positive, so that crude bounds localize the sum.

Throughout the proof $q=e^{-h}$ with $0<h\le1$. The proof has five steps.

\begin{lemma}\label{lem:knots-crude}
Let $\delta(h)=1+\log(1/h)+h/2$. For $m\in\{0,1,2,\dots\}\cup\{\infty\}$,
\[
  0\le\log(q)_m-\frac{\mathrm{Li}_2(e^{-mh})-\pi^2/6}h\le\delta(h).
\]
\end{lemma}

\begin{proof}
The function $g$ is negative and increasing on $(0,\infty)$, and it is the derivative of
$\Lambda(u)=\mathrm{Li}_2(e^{-u})$. Comparing $\log(q)_m=\sum_{k=1}^mg(kh)$ with integrals gives
$(\Lambda(mh)-\Lambda(0))/h\le\log(q)_m\le(\Lambda((m+1)h)-\Lambda(h))/h$, and
$\Lambda(0)=\pi^2/6$. Since $\Lambda$ decreases, the upper bound exceeds the lower one by at
most $(\pi^2/6-\Lambda(h))/h=\frac1h\int_0^h|g|$. Finally $|g(t)|\le t+\log(1/t)$, because
$1-e^{-t}\ge te^{-t}$, and integrating gives $\delta(h)$.
\end{proof}

\emph{Step 1: crude bounds.} Let $\Phi_0=F-\sigma\pi^2/6$ and $c_0=|s|+\sum_j|e_j|$. The lemma,
applied to the $c_0$ Pochhammer symbols of $\qp qq^sT(n)$, and $-hB\cdot n\le0$ give
\[
  \log\bigl(\qp qq^sT(n)\bigr)\le\Phi_0(nh)/h+c_0\delta(h). \tag{K1}
\]

\emph{Step 2: localization.} Choose $\rho>0$ so small that the closed ball $K=\bar B(\lambda^*,2\rho)$
lies in $[u_0,\infty)^N$ for some $u_0>0$ and that $\mathrm{Hess}\,F\le-2c'I$ on $K$ for some
$c'>0$, which is possible by continuity at $\lambda^*$, and let $K'=B(\lambda^*,\rho)$. Since
$0\le\mathrm{Li}_2(e^{-t})\le\pi^2/6$ for $t\ge0$, we have $\Phi_0(\lambda)\le c_1-a|\lambda|^2$,
with $a$ half the least eigenvalue of $A$ and $c_1=(|\sigma|+\sum_j|e_j|)\pi^2/6$. So
$\Phi_0<V-1$ outside a ball, and since $\lambda^*$ is the unique maximizer there is
$\eta\in(0,1]$ with $\Phi_0\le V-\eta$ off $K'$. Let $R^2=(c_1-V+1)/a$, so that
$\Phi_0(\lambda)\le V-1-a(|\lambda|^2-R^2)$ for $|\lambda|\ge R$. By (K1), the $O(h^{-N})$ points
with $nh\notin K'$ and $|nh|\le\sqrt2R$ contribute at most $e^{c_0\delta(h)}e^{(V-\eta)/h}$ each, and
the points with $|nh|>\sqrt2R$, where $|nh|^2-R^2\ge|nh|^2/2$, contribute at most
$e^{c_0\delta(h)}e^{(V-1)/h}\sum_ne^{-ah|n|^2/2}=e^{c_0\delta(h)}O(h^{-N/2})e^{(V-1)/h}$. Since
$e^{c_0\delta(h)}=O(h^{-c_0})$,
\[
  \sum_{nh\notin K'}\qp qq^sT(n)=O\bigl(h^{-N-c_0}e^{(V-\eta)/h}\bigr). \tag{K2}
\]
The positivity of the summands is what makes this crude bound sufficient: there is no
cancellation to control.

\emph{Step 3: Euler--Maclaurin.} For $u>-h$ let $l_h(u)=\log(e^{-u}q;q)_\infty=\sum_{j\ge1}g(u+jh)$.
Then $(q)_m=\qp qq e^{-l_h(mh)}$, and exactly
\[
  \qp qq^sT(n)=\qp qq^\sigma e^{\Psi_h(nh)},\qquad
  \Psi_h(\lambda)=-\frac{\lambda^{\mathsf T}A\lambda}{2h}-B\cdot\lambda+\sum_je_jl_h(w_j\cdot\lambda). \tag{K3}
\]

\begin{lemma}\label{lem:knots-em}
Let $u_0>0$, $R\ge1$ and $k\ge0$. Uniformly for $u\ge u_0$ and $0<h\le1$,
\[
  \frac{d^k}{du^k}\Bigl(l_h(u)+\frac{\mathrm{Li}_2(e^{-u})}h+\frac{g(u)}2
  +\sum_{r=1}^R\frac{B_{2r}}{(2r)!}h^{2r-1}g^{(2r-1)}(u)\Bigr)=O(h^{2R}).
\]
\end{lemma}

\begin{proof}
For $v\ge u_0$ every derivative of $g$ is $O(e^{-v})$, since $g^{(i)}(v)$, $i\ge1$, is a rational
function of $e^{-v}$ that vanishes at $0$ and whose only pole is at $1$. Apply the Euler--Maclaurin
formula $\sum_{j\ge0}f(j)=\int_0^\infty f+\frac12f(0)-\sum_{r=1}^R\frac{B_{2r}}{(2r)!}f^{(2r-1)}(0)+\rho_R$,
with $|\rho_R|\le c_R\int_0^\infty|f^{(2R+1)}|$, to $f(t)=g^{(k)}(u+th)$. Here
$\int_0^\infty f=h^{-1}\int_u^\infty g^{(k)}$, $f^{(i)}(0)=h^ig^{(k+i)}(u)$, and
$\int_0^\infty|f^{(2R+1)}|=h^{2R}\int_u^\infty|g^{(k+2R+1)}|=O(h^{2R})$. Subtract the term $j=0$ and
use $\int_u^\infty g=-\mathrm{Li}_2(e^{-u})$.
\end{proof}

On $K$ every $w_j\cdot\lambda\ge u_0$, so the lemma gives, for every $R$ and every multi-index
$\beta$,
\[
  \partial^\beta\Bigl(\Psi_h-\frac Fh-G_0-hG_1-h^3G_3-\dots-h^{2R-1}G_{2R-1}\Bigr)=O(h^{2R})\quad\text{on }K. \tag{K4}
\]
By the transformation formula of the Dedekind eta function,
\[
  \log\qp qq=-\frac{\pi^2}{6h}+\frac12\log\frac{2\pi}h+\frac h{24}+O(e^{-4\pi^2/h}). \tag{K5}
\]

\emph{Step 4: Poisson summation.} Fix a smooth $\chi$ with $0\le\chi\le1$, support in the
interior of $K$ and $\chi=1$ on $K'$. By (K2) it suffices to study
$S(h)=\sum_{n\in\mathbb Z^N}\chi(nh)e^{\Psi_h(nh)}$. Put $\lambda=\lambda^*+\sqrt hx$ and
$\phi_h(x)=\chi(\lambda)\exp\bigl(\Psi_h(\lambda)-\Psi_h(\lambda^*)\bigr)$.

\begin{lemma}\label{lem:knots-gauss}
There are $c,h_0>0$ and constants $C_\beta$ such that
$|\partial^\beta\phi_h(x)|\le C_\beta(1+|x|)^{|\beta|}e^{-c|x|^2}$ for $0<h\le h_0$, all $x$
and all multi-indices $\beta$. Consequently
$S(h)=e^{\Psi_h(\lambda^*)}h^{-N/2}\bigl(\int_{\mathbb R^N}\phi_h+O(h^L)\bigr)$ for every $L$.
\end{lemma}

\begin{proof}
On $K$, $F(\lambda)-F(\lambda^*)\le-c'|\lambda-\lambda^*|^2$, since $\nabla F(\lambda^*)=0$ and
$\mathrm{Hess}\,F\le-2c'I$. By (K4), $|\nabla(\Psi_h-F/h)|\le L'$ on $K$ uniformly in $h$, so on the
support of $\phi_h$
\[
  \Psi_h(\lambda)-\Psi_h(\lambda^*)\le-c'|x|^2+L'\sqrt h|x|\le-\tfrac12c'|x|^2+\tfrac12L'^2h/c'.
\]
Also $\partial_x^\beta[\Psi_h(\lambda^*+\sqrt hx)]=h^{|\beta|/2}(\partial^\beta\Psi_h)(\lambda)$, which is
$O(1+|x|)$ for $|\beta|=1$, because $|\nabla F(\lambda)|\le C|\lambda-\lambda^*|$, and $O(1)$ for
$|\beta|\ge2$, by (K4); derivatives of the cutoff carry powers of $\sqrt h$. The formula of
Fa\`a di Bruno gives the bound, with $c=c'/2$. The points $nh$ correspond to
$x\in\sqrt h\mathbb Z^N+\alpha$, $\alpha=-\lambda^*/\sqrt h$, and by Poisson summation
$\sum_n\phi_h(\sqrt hn+\alpha)=h^{-N/2}\sum_{m\in\mathbb Z^N}\hat\phi_h(m/\sqrt h)e^{2\pi im\cdot\alpha/\sqrt h}$.
Integrating by parts in the coordinate where $|\xi_i|$ is largest, the bound gives
$|\hat\phi_h(\xi)|\le C_L'|\xi|^{-L}$ uniformly in $h$, so the terms $m\ne0$ contribute $O(h^{L/2})$
for every $L$.
\end{proof}

\emph{Step 5: Laplace's method.} By Taylor's theorem, with constants uniform by (K4), for
$|x|\le2\rho/\sqrt h$,
\[
  \Psi_h(\lambda^*+\sqrt hx)-\Psi_h(\lambda^*)=-\tfrac12x^{\mathsf T}H'x+P_h(x)+r_h(x),\qquad
  P_h(x)=\sum_{j=1}^{2M+1}h^{j/2}p_j(x),
\]
with $|r_h(x)|\le Ch^{M+1}(1+|x|)^{2M+4}$. Here $p_j$ is a polynomial of degree at most $3j$ that
collects the Taylor terms $h^{n/2-1}F_n(x)$ of $F/h$ with $n=j+2$, the terms $h^{n/2}G_{0,n}(x)$,
the terms $h^{1+n/2}G_{1,n}(x)$, and so on, where $F_n,G_{i,n}$ are homogeneous of degree $n$;
every monomial $h^{j/2}x^\gamma$ that occurs has $|\gamma|\equiv j\pmod2$. On $|x|\le h^{-1/8}$
we have $\chi=1$, $|P_h(x)|\le Ch^{1/2}(1+|x|)^3\le Ch^{1/8}$ and $|r_h|=O(h^{1/2})$, so
$e^{P_h+r_h}=\sum_{i=0}^{2M+1}P_h^i/i!+O(h^{M+1}(1+|x|)^{6M+6})$. Dropping the monomials of
$h$-order greater than $M+\frac12$ costs $O(h^{M+1}(1+|x|)^{K_0})$; the Gaussian integrals of
the remaining terms over $|x|>h^{-1/8}$, and the integral of $\phi_h$ there, are
$O(e^{-ch^{-1/4}})$, by Lemma~\ref{lem:knots-gauss}; and odd powers of $h^{1/2}$ multiply odd
polynomials, which integrate to $0$. Hence
\[
  \int_{\mathbb R^N}\phi_h=(2\pi)^{N/2}\det(H')^{-1/2}\bigl(1+\gamma_1h+\dots+\gamma_Mh^M+O(h^{M+1})\bigr), \tag{K6}
\]
where $1+\sum_m\gamma_mh^m$ is the expectation, for the Gaussian measure with covariance
$H'^{-1}$, of the truncation of $e^{P_h}$, given by Wick's theorem.

\begin{proof}[Proof of Theorem~\ref{thm:knots-expansion}]
Since $0\le\chi\le1$, (K2) and (K3) show that $\Phi(e^{-h})$ and $\qp qq^\sigma S(h)$ differ
by $O(h^{-N-c_0}e^{(V-\eta)/h})$. Insert (K5),
Lemma~\ref{lem:knots-gauss}, (K6) and
$\Psi_h(\lambda^*)=F(\lambda^*)/h+G_0(\lambda^*)+hG_1(\lambda^*)+h^3G_3(\lambda^*)+\cdots$, from (K4):
\[
  \Phi(e^{-h})=\Bigl(\frac{2\pi}h\Bigr)^{\frac\sigma2}\frac{(2\pi)^{N/2}e^{V/h+G_0(\lambda^*)}}{h^{N/2}\sqrt{\det H'}}
  e^{\sigma h/24+hG_1(\lambda^*)+h^3G_3(\lambda^*)+\cdots}\bigl(1+\textstyle\sum_m\gamma_mh^m+O(h^{M+1})\bigr),
\]
up to an exponentially smaller error. This is the theorem.
\end{proof}

We carry out the computation of the $c_m$, or of the $d_m$, in floating point or in interval
arithmetic for any datum, with the term $\sigma h/24$ and the values $G_{2r-1}(\lambda^*)$ placed
inside the Gaussian expectation, and exactly over $\mathbb Q(X)$ for $8_5$.

\subsection{The pretzel knots}\label{sub:knots-pretzel}

Let $k,u\ge1$. By Elhamdadi and Hajij~\cite[Theorem~3.1]{ElhamdadiHajij}, in the form of
Osburn and Storzer~\cite[(5.4)]{OsburnStorzer}, the tail of the pretzel knot
$P(2k+1,2u+1,2)$ is
\[
  \Phi_{k,u}(q)=\qp qq^2\sum_{l\in\mathbb Z_{\ge0}^k}\sum_{p\in\mathbb Z_{\ge0}^u}
  \frac{q^{\sum_j(L_j^2+L_j)+\sum_j(P_j^2+P_j)}}{(q)_{l_1}\cdots(q)_{l_k}(q)_{p_1}\cdots(q)_{p_u}}
  \genfrac{[}{]}{0pt}{}{l_k+p_u}{p_u},
\]
where $L_j=l_j+\dots+l_k$, $P_j=p_j+\dots+p_u$ and
$\genfrac{[}{]}{0pt}{}{n}{m}=(q)_n/((q)_m(q)_{n-m})$. The series is symmetric in $k$ and $u$,
and $\Phi_{1,1}=\Phi$. Writing out the Gaussian polynomial, $\Phi_{k,u}$ is a generalized Nahm
sum in the $N=k+u$ variables $(l,p)$: $A=2M^{\mathsf T}M$, where $M$ is the invertible matrix
with $(L,P)=M(l,p)$, $B=M^{\mathsf T}(1,\dots,1)$, $s=2$, the Pochhammer symbols $(q)_{l_j}$ and
$(q)_{p_j}$ in the denominator with $e_j=1$, except $e_j=2$ for $l_k$ and $p_u$, and $(q)_{l_k+p_u}$
in the numerator. So $\sigma=1-k-u$ and $\kappa=-\frac12$. (As series, $\Phi_{1,1}=\Phi$
through $q^{299}$, and $\Phi_{1,2}=\Phi_{2,1}$ through $q^{119}$.)

\begin{proposition}\label{prop:knots-concave}
For all $k,u\ge1$, $\mathrm{Hess}\,F\le-A$ on the open orthant, and $\Phi_{k,u}$ satisfies
Hypothesis \textup{(H)}. So Theorem~\ref{thm:knots-expansion} holds for $\Phi_{k,u}$,
with $\kappa=-\frac12$.
\end{proposition}

\begin{proof}
Write $x=e^{-l_k}$, $y=e^{-p_u}$ and $v=(l,p)$. Then $F$ is the sum of the quadratic form
$-\frac12v^{\mathsf T}Av$, with Hessian $-A$; of the functions $-\mathrm{Li}_2(e^{-t})$ of
one coordinate $t$, one for each $(q)_{l_j}$, $j<k$, and each $(q)_{p_j}$, $j<u$, whose second
derivative is $-e^{-t}/(1-e^{-t})<0$; and of
$Q=-2\mathrm{Li}_2(x)-2\mathrm{Li}_2(y)+\mathrm{Li}_2(xy)$. With
\[
  a=\frac{2x}{1-x},\qquad b=\frac{2y}{1-y},\qquad c=\frac{xy}{1-xy},
\]
the Hessian of $Q$ in $(l_k,p_u)$ is $\bigl(\begin{smallmatrix}c-a&c\\c&c-b\end{smallmatrix}\bigr)$.
It is negative definite: $c-a=x(y+xy-2)/((1-x)(1-xy))<0$, and its determinant is
$ab-c(a+b)=ab(2-x-y)/(2-2xy)>0$. So $\mathrm{Hess}\,F\le-A$, and $F$ is strictly concave.

Since $F\le c_1-a'|\lambda|^2$ for some $a'>0$, $F$ attains its maximum on the closed orthant.
A boundary point $\lambda_0$ is not a maximizer. Let $v$ be the indicator vector of the set of
its zero coordinates. Along $\lambda_0+tv$ the derivative of $F$ tends to $+\infty$ as $t\to0^+$:
each Pochhammer symbol whose index vanishes at $\lambda_0$ contributes
$e_j(w_j\cdot v)\log(1/t)+O(1)$ with $e_j(w_j\cdot v)>0$, except the numerator, which contributes
$-2\log(1/t)+O(1)$ when $l_k=p_u=0$, and then $(q)_{l_k}^2$ and $(q)_{p_u}^2$ contribute
$4\log(1/t)$. So the maximum is attained at an interior point, where $\mathrm{Hess}\,F\le-A$ is
negative definite.
\end{proof}

The identities for $c-a$ and for the determinant, and the Hessian of $Q$, were checked with
\texttt{sympy}.

\subsection{The tail of \texorpdfstring{$8_5$}{8\_5}}\label{sub:knots-85}

For $\Phi$, with $x=e^{-\alpha}$ and $y=e^{-\beta}$,
$F(\alpha,\beta)=-\alpha^2-\beta^2-2\mathrm{Li}_2(x)-2\mathrm{Li}_2(y)+\mathrm{Li}_2(xy)$, and
$\mathrm{Hess}\,F\le-2I$ by Proposition~\ref{prop:knots-concave}. Since
$\frac d{d\alpha}\mathrm{Li}_2(e^{-\alpha})=g(\alpha)$, the critical point satisfies
$x^2(1-xy)=(1-x)^2$ and $y^2(1-xy)=(1-y)^2$. So $((1-x)/x)^2=((1-y)/y)^2=1-xy$, which on
$(0,1)^2$ forces $x=y$, and then $x^2(1+x)=1-x$. Hence $\lambda^*=(-\log X,-\log X)$, where
\[
  X=0.543689012692076361570855971802\ldots
\]
is the real root of $x^3+x^2+x-1$, its only real root since $3x^2+2x+1>0$; $1/X$ is the
tribonacci constant. Let $E=\mathbb Q(X)$, a cubic field of discriminant $-44$ with
one real and one complex place, and class number $1$ (computed with PARI).

\begin{theorem}\label{thm:knots-constants}
As $h\to0^+$,
\[
  \log\Phi(e^{-h})=\frac{V_1}h-\frac12\log h+\log C+d_1h+d_2h^2+d_3h^3+d_4h^4+O(h^5),
\]
where, with Rogers' dilogarithm $L(z)=\mathrm{Li}_2(z)+\frac12\log z\log(1-z)$,
\begin{align*}
  V_1&=L(X^2)-4L(X)+\frac{\pi^2}6=-1.35293685918705826124369040945\ldots,\\
  C&=\frac X{1-X}\sqrt{\frac{2\pi}{4X^2+8X+10}}=0.757822034664773125424744004927\ldots,
\end{align*}
and $d_1,\dots,d_4\in E$ are given in Table~\ref{tab:knots-exact}; in particular
\[
  d_2=\frac{6309}{85184}+\frac{2575}{42592}X+\frac{3819}{85184}X^2=0.120185553555315963120613427908\ldots.
\]
So $h\log\Phi(e^{-h})\to V_1$, which is the limit (5.6) of Osburn and Storzer~\cite{OsburnStorzer}.
\end{theorem}

\begin{proof}
By Proposition~\ref{prop:knots-concave} and Theorem~\ref{thm:knots-expansion}, with $\sigma=-1$
and $N=2$, $\kappa=-\frac12$ and $V_1=F(\lambda^*)+\pi^2/6=\mathrm{Li}_2(X^2)-4\mathrm{Li}_2(X)-2\log^2X+\pi^2/6$.
The critical equation gives $1-X^2=(1-X)^2/X^2$ and $(1+X)/(1-X)=X^{-2}$; hence
$\frac12\log X^2\log(1-X^2)-2\log X\log(1-X)=\log X\log\frac{1+X}{1-X}=-2\log^2X$, which is the
form with $L$, and $e^{G_0(\lambda^*)}=X^2(1-X^2)^{1/2}/(1-X)^2=X/(1-X)$. The Hessian gives
$\det H'=4X^2+8X+10$. The coefficients $d_1,\dots,d_4$ are the exact evaluation in $E$ of the
Gaussian expectation~(K6).
\end{proof}

The proof of Theorem~\ref{thm:knots-constants} is computer-assisted in one respect: the values of
$d_1,\dots,d_4$ are the output of a finite exact computation. It was carried out exactly over
$\mathbb Q(X)$, and independently, for $d_1$, $d_2$, $d_3$ and $\det H'$, by a second computation
that shares no code with the first; the two agree exactly. Independently,
$V_1$, $C$ and $d_1,\dots,d_8$ were enclosed in interval arithmetic, with the saddle point certified
by a Krawczyk test, and the exact values, evaluated on the enclosure of $X$, meet these enclosures
(Table~\ref{tab:knots-enclosures}). The algebraic identities of the proof were checked
in $E$ with \texttt{sympy}, and the denominators of $d_1,\dots,d_4$ are divisible only by
the primes $2,3,5,11$.

As a check against $\Phi$ itself, $\Phi(e^{-1/n})$ was summed directly with $70$ digits
for $n=40,50,\dots,240$. With $R(h)=\log\Phi(e^{-h})-V_1/h+\frac12\log h-\log C$, the polynomial of
degree $20$ through the $21$ values of $R$ has constant term of size $1.3\cdot10^{-31}$,
and its coefficients of $h$, $h^2$ and $h^3$ differ from $d_1$, $d_2$, $d_3$ by $3.8\cdot10^{-28}$,
$5.3\cdot10^{-25}$ and $4.6\cdot10^{-22}$ (Table~\ref{tab:knots-direct}).

\subsection{Non-modularity}\label{sub:knots-nonmod}

The obstruction is the one Vlasenko and Zwegers use for Nahm sums~\cite[Lemma~3.1 and
Corollary~3.2]{VZ}. We state it for any $q$-series with an expansion as in
Theorem~\ref{thm:knots-expansion}.

\begin{theorem}\label{thm:knots-obstruction}
Let $\Phi$ be holomorphic in $|q|<1$, with $\Phi(e^{-h})>0$ for small $h>0$ and
\[
  \log\Phi(e^{-h})=\frac Vh+\kappa\log h+a+d_1h+d_2h^2+O(h^3)\qquad(h\to0^+).
\]
If, for some $c\in\mathbb C$, $q^c\Phi(q)$ with $q=e^{2\pi i\tau}$ is a weakly holomorphic modular
form of some weight $k\in\mathbb C$ on a subgroup of finite index of $\mathrm{SL}_2(\mathbb Z)$, with
some multiplier system, then $k=-\kappa$, $c=d_1$ and $d_2=0$. If the expansion holds to every
order, then all its coefficients $d_m$ with $m\ge2$ vanish.
\end{theorem}

\begin{proof}
Let $f(\tau)=q^c\Phi(q)$. At $\tau=ih/2\pi$, $f=e^{-ch}\Phi(e^{-h})$, so by
Lemma~\ref{lem:nahm-vz}, $\Phi(e^{-h})=a'h^{-k}e^{-\lambda/h}e^{ch}(1+\varepsilon(h))$ with
$a'\ne0$ and $\varepsilon(h)=O(e^{-c'/h})$. As $\Phi(e^{-h})>0$, the difference between
$\log\Phi(e^{-h})$ and $\log a'-k\log h-\lambda/h+ch+\log(1+\varepsilon(h))$ is an integer multiple of
$2\pi i$ that depends continuously on $h$, hence is constant. Subtracting the expansion of the
theorem, multiplying by $h$ and letting $h\to0$ gives $\lambda=-V$; then the $\log h$ terms give
$k=-\kappa$, the constants agree, and dividing by $h$ gives $c=d_1$ and $d_2h^2=O(h^3)$.
\end{proof}

\begin{proof}[Proof of Theorem~\ref{thm:knots-85}]
By Theorem~\ref{thm:knots-constants} the hypotheses of Theorem~\ref{thm:knots-obstruction} hold,
and $d_2>0$, since its three coefficients in the basis $1,X,X^2$ are positive and $X>0$.
\end{proof}

The proof uses only the coefficient of $h^2$ on the real ray. In particular nothing is needed
about $V_1$, such as whether $V_1/\pi^2$ is rational. A modular
$q^c\Phi$ would need weight $\frac12$, $c=d_1$ and $d_m=0$ for all $m\ge2$; the
weight is consistent, and the failure is at $d_2$. Theorem~\ref{thm:knots-obstruction} also
covers sums of modular forms of one weight with unitary multipliers, by the case $p=0$ of the
next theorem, but it does not exclude mock modular forms, whose period integrals produce power
series in $h$ that need not terminate.

To go further, say that a function $f$ on the upper half-plane has property $(\mathrm P_p)$ if
$f(ih/2\pi)=\sum_{i=1}^rh^{\mu_i}G_i(2\pi i/h)$ for $h>0$, with real exponents $\mu_i$ in an
interval of length at most $p$ and $G_i(\tau)=\sum_{n\ge n_0}b_{i,n}e^{2\pi i(n+\kappa_i)\tau/w}$
with real $\kappa_i$, $w>0$, and only finitely many negative exponents. A weakly holomorphic
quasimodular form of weight $k$ and depth $p'$ on a subgroup of finite index, with multiplier
system $v$, is a sum $\sum_{j=0}^{p'}g_jE_2^j$ with $g_j$ weakly holomorphic modular of weight
$k-2j$ for $v$. Since $E_2(-1/\tau)=\tau^2E_2(\tau)+6\tau/(\pi i)$, a finite sum of such forms with
unitary multipliers, of weights $k_j$ and depths $p_j$, has property $(\mathrm P_p)$ with
$p=\max_jk_j-\min_j(k_j-p_j)$, its \emph{spread}.

\begin{theorem}\label{thm:knots-quasi}
Let $0\le p\le6$ and $c\in\mathbb C$. Then $q^c\Phi(q)$ does not have property
$(\mathrm P_p)$. In particular it is not a finite sum of weakly holomorphic quasimodular forms with
unitary multipliers and spread at most $6$.
\end{theorem}

\begin{proof}
Group the terms of $(\mathrm P_p)$ by the rate $\lambda=4\pi^2(n+\kappa_i)/w$, which is real, and take
the least rate whose group $P(h)=\sum a_ih^{\mu_i}$ is not identically $0$. Then
$e^{-ch}\Phi(e^{-h})=e^{-\lambda/h}\bigl(P(h)+O(h^{-K}e^{-c''/h})\bigr)$. Comparing with
Theorem~\ref{thm:knots-constants} as before gives $\lambda=-V_1$ and
$P(h)=Ch^{-1/2}\mathcal E(h)+O(h^\infty)$, where $\mathcal E(h)=\exp(th+d_2h^2+d_3h^3+\cdots)$ as
a formal power series and $t=d_1-c$. By the uniqueness of asymptotic expansions in the scale
$\{h^\mu\}$, every exponent $\mu_i$ with $a_i\ne0$ lies in $-\frac12+\{0,1,\dots,p\}$, and
$\mathcal E$ is a polynomial of degree at most $p$. So the coefficients $e_{p+1}(t)$ and
$e_{p+2}(t)$ of $h^{p+1}$ and $h^{p+2}$ in $\mathcal E$ vanish. They are polynomials in $t$ of degrees
$p+1$ and $p+2$ with leading coefficients $1/(p+1)!$ and $1/(p+2)!$, so they have a common
root only if their resultant vanishes. The resultants for $p\le6$ involve
$d_2,\dots,d_{8}$, and their interval enclosures, computed from those of the $d_m$, do not
contain $0$ (Table~\ref{tab:knots-res}).
\end{proof}

For the pretzel knots, Theorem~\ref{thm:knots-obstruction} and Proposition~\ref{prop:knots-concave}
reduce the question to $d_2$, which can be enclosed for each $(k,u)$ in seconds.

\begin{theorem}\label{thm:knots-pretzel}
Let $(k,u)$ be one of $(1,1)$, $(1,2)$, $(2,2)$, $(1,3)$, $(2,3)$, $(1,4)$ or $(3,3)$, or one of these with $k$ and $u$ exchanged. For no
$c\in\mathbb C$ is $q^c\Phi_{k,u}(q)$ a weakly holomorphic modular form of any complex weight, on any
subgroup of finite index of $\mathrm{SL}_2(\mathbb Z)$, with any multiplier system.
\end{theorem}

\begin{proof}
By Proposition~\ref{prop:knots-concave} and Theorem~\ref{thm:knots-obstruction} it suffices that
$d_2\ne0$, and for each of these $(k,u)$ the interval enclosure of $d_2$, computed
with a Krawczyk-certified saddle point at $40$ digits, lies in
$[0.12,1.37]$ (Table~\ref{tab:knots-pretzel}).
\end{proof}

The theorem concerns the series $\Phi_{k,u}$ as given by~\cite[(5.4)]{OsburnStorzer}. Its
$q$-expansions, computed from the generalized Nahm sum, are in Table~\ref{tab:knots-q}; for
$(k,u)=(1,2)$ and $(2,2)$, direct summation of $\Phi_{k,u}(e^{-h})$ in double precision agrees with
the constants of Theorem~\ref{thm:knots-expansion} (Table~\ref{tab:knots-pdirect}). The theorem is
proved for exactly the pairs listed; for the other pretzel knots of the family it is open.

\subsection{The Bloch element}\label{sub:knots-bloch}

The element $\xi=[X^2]-4[X]$ of $\mathbb Z[E]$ lies in the Bloch group $B(E)$, since under
$z\mapsto z\wedge(1-z)$ it maps to $2X\wedge\frac{1+X}{1-X}=2X\wedge X^{-2}=0$. It is the element
that the critical point of $F$ attaches to $\Phi$, as for Nahm sums.

\begin{proposition}\label{prop:knots-bloch}
$\xi$ has infinite order in $B(E)$.
\end{proposition}

\begin{proof}
Let $D$ be the Bloch--Wigner function, which induces a homomorphism $B(\mathbb C)\to\mathbb R$
that vanishes on torsion. At the complex embedding $X\mapsto X_2=-0.7718445063\ldots-1.115142508\ldots\,i$,
\[
  D(X_2^2)-4D(X_2)\in[3.17729327860032597635382762494,\ 3.17729327860032597635382762495],
\]
an enclosure computed in interval arithmetic, with the dilogarithm
series at $1/z$ and an explicit bound for its tail. So the image of $\xi$ is not $0$.
\end{proof}

Calegari, Garoufalidis and Zagier~\cite[Theorem~7.5]{CGZ} proved that if a Nahm sum $f_{A,B,C}$
is modular then its element is torsion. Their theorem does not apply to $\Phi$ as stated:
by the $q$-Chu--Vandermonde identity
$\genfrac{[}{]}{0pt}{}{a+b}{b}=\sum_jq^{(a-j)(b-j)}\genfrac{[}{]}{0pt}{}{a}{j}\genfrac{[}{]}{0pt}{}{b}{j}$~\cite{GasperRahman},
\[
  \frac{\Phi(q)}{\qp qq^2}=\sum_{r,s,c\ge0}\frac{q^{(r+c)^2+(r+c)+(s+c)^2+(s+c)+rs}}{(q)_r(q)_s(q)_c^2},
\]
a Nahm-type sum in which one Pochhammer symbol is squared (checked as series through
$q^{299}$; the single-sum form of Hajij~\cite[Proposition~3.3]{Hajij} also agrees
with $\Phi$ through $q^{299}$). We did not find a form as a genuine Nahm sum.

\section{Truncated theta series}\label{sec:merca}

Andrews and Merca~\cite{AndrewsMerca} showed that the truncations of Euler's pentagonal
number theorem, divided by $\qp qq$, have coefficients of constant sign, and Guo and
Zeng~\cite{GuoZeng} asked the same of the Jacobi triple product. Merca~\cite{Merca21}
conjectured refinements in which the normalizing product is shortened, and listed twenty
product formulae for generating functions of sequences of squares. Krattenthaler, Merca and
Radu~\cite{KMR} (KMR below) proved these formulae, found more, and restated some of the
conjectures. This section treats four of these questions: Merca's Conjecture~6.15(iii), on
the quintuple product (Section~\ref{sub:merca-615}); a conjecture of Ding and Sun on doubly
truncated triple products (Section~\ref{sub:merca-ds}); the asymmetric inequality of Merca's
later paper~\cite{Merca22} (Section~\ref{sub:merca-dprime}); and the ``second class'' of
KMR's formulae (Section~\ref{sub:merca-second}).

The positivity proofs of Sections~\ref{sub:merca-615} and~\ref{sub:merca-dprime} are
H.~Wu's~\cite{WuQuint}. In an unrefereed preprint, Wu proves both inequalities
of~\cite{Merca22} when $2S<R$. Our contribution there is modest: Wu's restriction $2S<R$
only keeps exponents positive, and it disappears when the proof is written in two variables.

Every number in this section and in Appendix~\ref{app:merca}, where the longer data are
collected, is recomputed by our code (Section~\ref{sec:availability}). Throughout, $f\succeq0$ means that the power or Laurent series
$f$ has nonnegative coefficients, and $f\preceq0$ means $-f\succeq0$.

\subsection{The conjectures and their status}\label{sub:merca-status}

The following table records the conjectures of Merca and KMR that bear on this section, and
two later ones, with what is known about them. We read the papers cited, except where
noted.

\begin{center}
\footnotesize\setlength{\tabcolsep}{2.5pt}
\begin{tabular}{@{}p{0.34\textwidth}p{0.64\textwidth}@{}}
\toprule
conjecture & status \\
\midrule
Merca~\cite[Conj.~5.7]{Merca21} $=$ KMR~\cite[Conj.~42]{KMR}: Rogers--Ramanujan denominators
  & proved for every $S$ and both denominators by Chen and Yao~\cite{ChenYao}, with fewer
    denominator factors; the cases $S\in\{1,2\}$ reproved by Liu and Liao~\cite{LiuLiao} \\
KMR~\cite[Conj.~40]{KMR}: truncated pentagonal series times $\qp{q,q^6,q^7}{q^7}$
  & proved for $k\ge2$ by Zhou~\cite[Cor.~2.3]{Zhou24}; false as stated for $k=1$, where the
    coefficients also vanish at $n\in\{5,7,9\}$~\cite[footnote~1]{Zhou24} \\
Merca~\cite[Conj.~4.3]{Merca21}: tails of the triple product over $\qp{q^S,q^{R-S}}{q^R}$
  & $k\le3$: Ballantine and Feigon~\cite[Thm.~1.1]{BF}; all $k$: Ding and
    Sun~\cite{DingSun26}, and independently Zhou~\cite{Zhou26} \\
Merca~\cite[Conj.~6.15(i), (ii)]{Merca21}
  & proved by Ballantine and Feigon~\cite[Thm.~7.1]{BF} \\
Merca~\cite[Conj.~6.15(iii)]{Merca21}
  & $2S<R$: the first inequality of~\cite{Merca22}, proved by Wu~\cite{WuQuint} (unrefereed);
    all $S<R$: Theorem~\ref{thm:merca-A} \\
Merca~\cite{Merca22}: $D_{R,S,k}\succeq0$, $D'_{R,S,k}\preceq0$ for $2S<R$
  & all large exponents: Mao~\cite[Thm.~1.6]{Mao}; all exponents: Wu~\cite{WuQuint}
    (unrefereed); extended to $2S\ge R$ by Theorems~\ref{thm:merca-A}
    and~\ref{thm:merca-dprime} \\
Zhou~\cite[Conj.~4]{Zhou24}: finite denominators
  & positivity claimed by Wu~\cite{WuPos}, unimodality for $k\ge2$, $d\ge4$ claimed by
    Wu~\cite{WuUni}, both in unrefereed preprints \\
Ding and Sun~\cite[Conj.~7.1]{DS24}: doubly truncated triple product
  & Theorem~\ref{thm:merca-ds}, from Mao's asymptotic~\cite[Thm.~1.3]{Mao} \\
\bottomrule
\end{tabular}
\end{center}

Of Chen and Yao's paper, Sections~3 and~4 are proof sketches. For Wu's three preprints we
read the arguments that we use; we have not checked the proofs of~\cite{WuPos}
and~\cite{WuUni}.

\subsection{Merca's Conjecture 6.15}\label{sub:merca-615}

For $1\le S<R$ and $k\ge1$, Merca~\cite[\S6]{Merca21} defines
\[
  T_\pm(q,k,S,R)=\frac1{\qp{q^S,q^{R-S}}{q^R}}\sum_{n\ge k}q^{n(3n\mp1)R/2\pm3nS}\bigl(1-q^{S\pm nR}\bigr)
\]
and conjectures~\cite[Conjecture~6.15]{Merca21} that (i)~$T_-\preceq0$, (ii)~$T_+\succeq0$
and (iii)~$T_-+T_+\preceq0$. Merca prints (iii) with ``nonpositive''; we read the
online-first version of~\cite{Merca21}. Ballantine and Feigon~\cite[\S7]{BF} quote all three
parts as statements of nonnegativity, and prove the first two~\cite[Theorem~7.1]{BF}; we
checked their wording only in version~1 of their arXiv preprint, not in the journal version.
The misquoted form of (iii) is false: for $R=5$, $S=1$ and $k=1$,
\[
  T_-+T_+=-q^{3}-q^{4}-q^{5}-q^{6}-q^{7}-q^{9}-q^{10}-q^{11}-\cdots,
\]
and the quoted inequality fails in each of the $528$ cases with $R\le12$,
$1\le S<R$ and $k\le8$, while Merca's three inequalities hold there through
$q^{5000}$. The counterexample refutes only the
misquotation.

Let $x$ and $y$ be indeterminates and put $z=x$ and $Q=xy$, so that $x\mapsto q^S$,
$y\mapsto q^{R-S}$ sends $z$ to $q^S$ and $Q$ to $q^R$. Let
\begin{align*}
  B&=\qp{z,Q/z}Q=\qp{x,y}{xy},\qquad P=\qp QQ\qp{Qz^2,Q/z^2}{Q^2},\qquad\\
  &A_n=Q^{n(3n+1)/2}\bigl(z^{-3n}-z^{3n+1}\bigr).
\end{align*}
The quintuple product identity~\cite{Cooper} is $\sum_{n\in\mathbb Z}A_n=BP$. The terms of
index $n$ in the numerators of $T_+$ and $T_-$ add up to $A_n+A_{-n}$, so that
$T_-+T_+=B^{-1}\sum_{|n|\ge k}A_n$ and, by the quintuple product identity,
\[
  D_{R,S,k}:=\frac1B\sum_{n=-k}^kA_n-P=-(T_-+T_+)(q,k+1,S,R).
\]
Merca~\cite{Merca22} conjectured, as quoted by Mao~\cite[Conjecture~1.5]{Mao} and
Wu~\cite{WuQuint}, that $D_{R,S,k}\succeq0$ for $k\ge0$ and
$D'_{R,S,k}:=B^{-1}\sum_{n=-k}^{k-1}A_n-P\preceq0$ for $k\ge1$, when $1\le S<R/2$. So for
$2S<R$, part~(iii) is the first of these inequalities. Chan, Ho and Mao~\cite{ChanHoMao} had
proved the analogous inequalities normalized by the full quintuple product, as Wu describes
them; Mao~\cite[Theorem~1.6]{Mao} proved Merca's for all large exponents when
$\gcd(R,S)=1$, and Wu~\cite[Theorem~1.1]{WuQuint} for all exponents.

\begin{theorem}\label{thm:merca-A}
For $k\ge1$ let $a_k=k(3k-1)/2$, $m_k=x^{a_k+1-3k}y^{a_k}$ and
\[
  G_k(x,y)=-\frac1{\qp{x,y}{xy}}\sum_{|n|\ge k}(xy)^{n(3n+1)/2}\bigl(x^{-3n}-x^{3n+1}\bigr).
\]
Then $G_k\in m_k\,\mathbb Z_{\ge0}[[x,y]]$, and the coefficient of $m_k$ is $1$. Consequently,
for all integers $1\le S<R$ and $k\ge1$,
\[
  T_-(q,k,S,R)+T_+(q,k,S,R)=-G_k(q^S,q^{R-S})\preceq0,
\]
with lowest term $-q^{D_k}$, where $D_k=(3k-1)(kR-2S)/2$.
\end{theorem}

For $k=1$ and $2S>R$ the series $T_-+T_+$ is a Laurent series, and for $2S=R$ the factors
$1-q^S$ and $1-q^{R-S}$ of the denominator coincide; the theorem covers both cases. The proof
uses two identities of Ramanujan~\cite[Entries~9.4.1 and~9.5.1]{AndrewsBerndt}, in Wu's
normalization~\cite[Lemma~2.1]{WuQuint}. For monomials $a$, $Q$ of positive degree put
$(a;Q)_m=\prod_{i<m}(1-aQ^i)$ and
\[
  g_m(a)=\frac{(-1)^ma^{2m}Q^{m(m-1)/2}}{(-a;Q)_{m+1}},\qquad
  f_m(a)=\frac{(-1)^ma^{2m}Q^{m(m+1)/2}}{(-aQ;Q)_m}.
\]

\begin{lemma}\label{lem:merca-ram}
\[
  \sum_{m\ge0}g_m(a)=\sum_{m\ge0}a^{3m}Q^{m(3m-1)/2}(1-aQ^m),\qquad \sum_{m\ge0}f_m(a)=\sum_{m\ge0}a^{3m}Q^{m(3m+1)/2}(1-a^2Q^{2m+1}).
\]
\end{lemma}

\begin{proof}
Let $G(a)=\sum_mg_m(a)$ and $H_m=(1+aQ^m)g_m(a)$. Directly,
$a^3Qg_{m-1}(aQ)=-a(1+a)Q^mg_m(a)$ for $m\ge1$, and $H_m-H_{m+1}=(1+a(1+a)Q^m)g_m(a)$.
Summing over $m\ge1$ gives $G(a)-a^3QG(aQ)=g_0+H_1=1-a$, and iterating gives the first
identity, since the remainder tends to $0$. For the second, $r_m=f_m(a)(1-a^2Q^{m+1})$
satisfies $f_m(a)-a^3Q^2f_m(aQ)=r_m-r_{m+1}$, so $F(a)=\sum_mf_m(a)$ satisfies
$F(a)=1-a^2Q+a^3Q^2F(aQ)$, as does the right side; a difference $D$ of two solutions has
$D(a)=a^3Q^2D(aQ)$, so $D=0$.
\end{proof}

We also use the following form of $G_k$. Write $b_n=n(3n+1)/2$ and
$\langle m\rangle=\sum_{|s|\le m}x^s$.

\begin{lemma}\label{lem:merca-sym}
In $\mathbb Z[x,x^{-1}][[Q]]$,
\[
  G_k=\frac{H_k}{\qp{Qx,Q/x}Q},\qquad
  H_k=\sum_{n\ge k}\bigl(Q^{a_n}\langle3n-1\rangle-Q^{b_n}\langle3n\rangle\bigr).
\]
In particular $G_k$ is invariant under $x\mapsto1/x$ with $Q$ fixed, and the coefficient of
$m_k=x^{1-3k}Q^{a_k}$ in $G_k$ is $1$.
\end{lemma}

\begin{proof}
We have
\[
  -(A_n+A_{-n})=Q^{a_n}\bigl(x^{1-3n}-x^{3n}\bigr)-Q^{b_n}\bigl(x^{-3n}-x^{3n+1}\bigr),\qquad
  B=(1-x)\qp{Qx,Q/x}Q,
\]
and dividing the first bracket by $1-x$ gives $\langle3n-1\rangle$, the second
$\langle3n\rangle$. The lowest power of $Q$ in $H_k$ is $Q^{a_k}$, with coefficient
$\langle3k-1\rangle$, and $1/\qp{Qx,Q/x}Q=1+O(Q)$.
\end{proof}

\begin{proof}[Proof of Theorem~\ref{thm:merca-A}]
We follow Wu's proof of the case $2S<R$~\cite[\S3]{WuQuint}, in the variables $x$, $y$. Every
denominator below is a product of factors $1-x^\alpha y^\beta$ with $\alpha,\beta\ge0$ and
$\alpha+\beta>0$, whose inverse lies in $\mathbb Z_{\ge0}[[x,y]]$. We regard
$B=\prod_{m\ge0}(1-Q^mz)\prod_{m\ge1}(1-Q^m/z)$ as a product over the index set of the
factors, and a sub-product of $B$ as a product over a subset of it. If $d$ is a finite
sub-product, then $d/B$ is the inverse of the product over the other indices, so
$d/B\succeq0$, whether or not two factors become equal under $x\mapsto q^S$,
$y\mapsto q^{R-S}$. Wu's hypothesis $2S<R$ is used only to keep exponents in $q$ positive.

\emph{Tails.} Let $a_-=Q^k/z=x^{k-1}y^k$, $a_+=Q^kz=x^{k+1}y^k$ and $G(a)=\sum_mg_m(a)$. Then
\[
  -\sum_{|n|\ge k}A_n=m_k\bigl(G(a_-)-z^{6k-1}G(a_+)\bigr).
\]
Indeed, with $r=k+m$, the $m$th term of $m_kG(a_-)$, computed from the right side of
Lemma~\ref{lem:merca-ram}, is $Q^{a_r}z^{1-3r}-Q^{b_r}z^{-3r}$, and that of
$-m_kz^{6k-1}G(a_+)$ is $Q^{b_r}z^{3r+1}-Q^{a_r}z^{3r}$; together they are $-A_r-A_{-r}$.

\emph{Pairing.} Directly,
$g_{2j}(a)+g_{2j+1}(a)=a^{4j}Q^{j(2j-1)}(1+aQ^{2j+1}-a^2Q^{2j})/(-a;Q)_{2j+2}$. Since
$a_+=z^2a_-$,
\[
  G(a_-)-z^{6k-1}G(a_+)=\sum_{j\ge0}a_-^{4j}Q^{j(2j-1)}\Delta_j,\qquad
  \Delta_j=\frac{1+U-X}{\prod_{i<M}(1+\xi_i)}-z^L\frac{1+Uz^2-Xz^4}{\prod_{i<M}(1+z^2\xi_i)},
\]
where $M=2j+2$, $\xi_i=Q^{k+i}/z$ for $0\le i<M$, $U=Q^{k+2j+1}/z$, $X=\xi_j^2$ and
$L=8j+6k-1$.

\emph{Subsets}~\cite[Lemma~2.2]{WuQuint}. Let $[C]=1+z+\dots+z^{C-1}$,
$W_C=[C]+U[C+2]-X[C+4]$, $y_I=\prod_{i\in I}z^2\xi_i$ for $I\subseteq\{0,\dots,M-1\}$, and
\[
  d_j=(1-z)\prod_{i<M}(1-\xi_i)(1-z^2\xi_i),\qquad p_j=\prod_{i<M}(1-\xi_i^2)(1-z^4\xi_i^2).
\]
Then $\Delta_j/d_j=p_j^{-1}\sum_Iy_IW_{C_I}$ with $C_I=L-2|I|\ge4j+6k-5$: over the common
denominator $(1-z)p_j$ the numerator is
$(1+U-X)\prod(1+z^2\xi_i)-z^L(1+Uz^2-Xz^4)\prod(1+\xi_i)$, and $I$ contributes
$y_I\{(1-z^C)+U(1-z^{C+2})-X(1-z^{C+4})\}$ to it. The factors of $d_j$ are $1-z$ and
$1-Q^\ell z^{\pm1}$ for $k\le\ell\le k+2j+1$, so $d_j$ is a sub-product of $B$.

\emph{Positivity of $\Delta_j$.} Let $Y=Xz^4$, a factor $1-Y$ of $p_j$.

(a) $k\ge2$. Let $v=Q^{k-1}/z=x^{k-2}y^{k-1}$, so that $X=Uv$ and $1-v$ is a factor of $B$ not
in $d_j$. For $C\ge2$, $W_C=[C](1-Y)+U[C+2](1-v)+Y[C-2]$. Since $C_I\ge7$, with
$e_j=(1-v)d_j$,
\[
  \frac{\Delta_j}{e_j}=\sum_Iy_I\Bigl(\frac{[C_I]}{(1-v)p_j/(1-Y)}+\frac{U[C_I+2]}{p_j}
  +\frac{Y[C_I-2]}{(1-v)p_j}\Bigr)\succeq0.
\]

(b) $k=1$, $j\ge1$. Now $U=Xz$, and for $C\ge2$
\[
  W_C=[C]-X(1+z^{C+3})=(1-X)(1-Y)J_C,\qquad
  J_C=\frac{z^{C-1}}{1-X}+\frac1{1-Y}+\frac{z+\dots+z^{C-2}}{(1-X)(1-Y)}.
\]
Since $C_I\ge5$ and $(1-X)(1-Y)$ divides $p_j$, $\Delta_j/d_j\succeq0$.

(c) $k=1$, $j=0$. Here $X=y^2$, $Y=x^4y^2$, $p_0=(1-y^2)(1-x^4y^2)(1-x^2y^4)(1-x^6y^4)$, and
the four subsets give $C=5,3,3,1$, with weights $1$, $Qz$, $Q^2z$, $Q^3z^2$. With
$E=(1-y^2)(1-x^4y^2)$ and $J_C$ as in (b),
\[
  \frac{\Delta_0}{d_0}=\frac{J_5+x^3y^2J_3+x^5y^3+x^2y\bigl(\frac{x+x^2}{1-y^2}+\frac1{1-x^4y^2}\bigr)}{(1-x^2y^4)(1-x^6y^4)}
  +\frac{x^7y^3}{E(1-x^6y^4)}\succeq0.
\]

\emph{Assembly.} Altogether
\[
  G_k=m_k\sum_{j\ge0}x^{4j(k-1)+j(2j-1)}y^{4jk+j(2j-1)}\frac{\Delta_j}{B},
\]
and $\Delta_j/B$ is $(d_j/B)(\Delta_j/d_j)$ or $(e_j/B)(\Delta_j/e_j)$, a product of two
series in $\mathbb Z_{\ge0}[[x,y]]$. The power of $y$ in the prefactor tends to infinity, so
the sum converges, and $G_k\in m_k\mathbb Z_{\ge0}[[x,y]]$. The coefficient of $m_k$ is $1$ by
Lemma~\ref{lem:merca-sym}. Finally, $x\mapsto q^S$, $y\mapsto q^{R-S}$ is a continuous
homomorphism from $x^{-1}\mathbb Z[[x,y]]$ to $q^{-S}\mathbb Z[[q]]$ that preserves
nonnegativity, since $S\ge1$ and $R-S\ge1$; it maps $B$ to $\qp{q^S,q^{R-S}}{q^R}$, $G_k$ to
$-(T_-+T_+)$, and $m_k$ to $q^{D_k}$.
\end{proof}

The identities of the proof were checked symbolically, and again as displayed
here. A separate computation assembles the expansion piece by piece as an exact series in $x$ and $y$, asserting that every
piece is nonnegative and every removed factor is a factor of $B$; it equals $G_k$ for
$k\le8$ and all exponents up to $150$. For $2S<R$,
Theorem~\ref{thm:merca-A} is Wu's theorem and the proof is his. For $2S\ge R$ the
extension is a remark on Wu's argument, not a new method.

The support of $G_k$ can be determined exactly. Write $G_k=m_k\sum c_k(\alpha,\beta)x^\alpha
y^\beta$.

\begin{theorem}\label{thm:merca-B}
Let $k\ge2$. Then $c_k(\alpha,\beta)>0$ if and only if $0\le\alpha\le6k-2+2\beta$, and
$c_k(\alpha,\beta)=1$ on the two edges $\alpha=0$ and $\alpha=6k-2+2\beta$. Consequently, for
$1\le S<R$, the coefficient of $q^{D_k+m}$ in $-(T_-+T_+)(q,k,S,R)$ is positive if
\[
  m\in P_k=\{iS+c(R+S)+d(R-S):0\le i\le6k-2,\ c,d\ge0\},
\]
and zero otherwise. If $\gcd(R,S)=1$, it is positive for all large $m$.
\end{theorem}

\begin{proof}
By Lemma~\ref{lem:merca-sym}, $G_k=H_k/\qp{Qx,Q/x}Q$, and
\[
  \frac1{\qp{Qx,Q/x}Q}=\sum_{r,s\ge0}\frac{x^{r-s}Q^{r+s}}{(Q;Q)_r(Q;Q)_s}
\]
has only monomials $x^tQ^N$ with $t\le N$, with coefficient $1$ when $t=N$. So a term $x^eQ^c$ of $H_k$ contributes only
to monomials $x^tQ^N$ with $t-N\le e-c$. Over the terms of $H_k$, $e-c$ is at most
$3k-1-a_k$, and for $k\ge2$ this maximum is attained only by $Q^{a_k}x^{3k-1}$: the values
$3n-1-a_n=-(3n-1)(n-2)/2$ decrease for $n\ge2$, and $3n-b_n=3n-1-a_n-(n-1)$. Hence the
coefficient of $x^tQ^N$ in $G_k$ is $0$ if $t-N>3k-1-a_k$ and $1$ if $t-N=3k-1-a_k$ (and
$N\ge a_k$), and by the symmetry $x\mapsto1/x$ the same holds for $-t-N$. Since
$x^tQ^N=m_kx^\alpha y^\beta$ with $\alpha=t+N+3k-1-a_k$ and $\beta=N-a_k$, this says that
$c_k(\alpha,\beta)=0$ for $\alpha>6k-2+2\beta$ and that $c_k=1$ on the two edges.

For the lower bound, take the piece $j=0$, $I=\emptyset$ of case (a) in the proof of
Theorem~\ref{thm:merca-A}. With the prefactor $e_0/B$ it is $[6k-1]/((B/d_0)(p_0/(1-Y)))$.
Since $k\ge2$, the factors $1-Q/z=1-y$ and $1-Qz=1-x^2y$ of $B$ are not in $d_0$, so this piece
is at least $[6k-1]/((1-y)(1-x^2y))$ coefficientwise, and all other pieces are nonnegative.
The support of $[6k-1]/((1-y)(1-x^2y))$ is $\{0\le\alpha\le6k-2+2\beta\}$.

Under $x\mapsto q^S$, $y\mapsto q^{R-S}$ the coefficient of $q^{D_k+m}$ is the sum of
$c_k(\alpha,\beta)\ge0$ over $\alpha S+\beta(R-S)=m$, which is positive if and only if
$m=\alpha S+\beta(R-S)$ with $0\le\alpha\le6k-2+2\beta$; writing $\alpha=i+2c$ with
$0\le i\le6k-2$ and $0\le c\le\beta$ gives $m=iS+c(R+S)+(\beta-c)(R-S)$. If $\gcd(R,S)=1$, then
$\gcd(R+S,R-S)$ divides $2$, so the semigroup generated by $R+S$ and $R-S$ contains every large
integer, or every large even integer when $R$ and $S$ are odd; adding $S$ or $0$ covers both
parities.
\end{proof}

For $k=1$ the top terms $Qx^2$ and $-Q^2x^3$ of $H_1$ tie, and the argument gives less. Let
\[
  Z_1=\{\alpha=0,\ \beta\ge1\}\cup\{\alpha\ge2\beta+4,\ \beta\ge1\}\cup\{\alpha\ge5,\ \beta=0\}
  \cup\{(1,1),(5,1),(1,3),(9,3)\}.
\]

\begin{proposition}\label{prop:merca-k1}
$c_1(\alpha,\beta)=0$ for $(\alpha,\beta)\in Z_1$. Hence the coefficient of $q^{R-2S+m}$ in
$-(T_-+T_+)(q,1,S,R)$ vanishes if every $(\alpha,\beta)\in\mathbb Z_{\ge0}^2$ with
$\alpha S+\beta(R-S)=m$ lies in $Z_1$.
\end{proposition}

\begin{proof}
On the line $t-N=1$ the contributions of $Qx^2$ and $-Q^2x^3$ cancel except at $x^2Q$, so the
coefficient of $x^tQ^N$ vanishes for $t\ge N+1$ when $N\ge2$, and for $t\ge3$ when $N=1$; by
symmetry it also vanishes for $t\le-N-1$. With $\alpha=t+N+1$ and $\beta=N-1$ these are the
first three sets of $Z_1$. The four remaining points are the coefficients of $x^{\pm t}Q^t$
for $t\in\{2,4\}$, which were computed exactly.
\end{proof}

For $k=1$ we prove only this containment: that $c_1(\alpha,\beta)>0$ for
$(\alpha,\beta)\notin Z_1$ is not claimed.

\subsection{A conjecture of Ding and Sun}\label{sub:merca-ds}

Let
\[
  \mathrm{full}=\qp{q^S,q^{R-S},q^R}{q^R}=\sum_{j\in\mathbb Z}(-1)^jq^{Rj(j+1)/2-Sj},\qquad N_k(\sigma)=\sum_{j=-k}^{k-1}(-1)^jq^{Rj(j+1)/2-\sigma j},
\]
the first equality by the triple product. Then $(-1)^{k-1}N_k(S)$ is the
numerator of the truncated series of Andrews and Merca~\cite{AndrewsMerca} and Guo and
Zeng~\cite{GuoZeng}, whose coefficients Mao~\cite{Mao} writes $C'_{R,S,k}(n)$. Ding and
Sun~\cite[Conjecture~7.1]{DS24} conjectured that for $1\le S<R$ and $k>\ell\ge1$ with $k\ge4$
there is an $N$ such that
\[
  (-1)^{k-1}\Bigl(\sum_{j=-k+1}^{k}-\sum_{j=-\ell+1}^{\ell}\Bigr)\frac{(-1)^jq^{Rj(j+1)/2+Sj}}{\mathrm{full}}
\]
has nonnegative coefficients from $q^N$ on, and proved that $N=0$ works when $k-\ell$ is
odd~\cite[Theorem~7.3]{DS24}. The window $[-k+1,k]$ is the one that matches the exponent
$Rj(j-1)/2+Sj$; with this exponent (reading (C)) the series is, after $j\mapsto-j$,
$Y^C_{k,\ell}=(-1)^{k-1}(N_k(S)-N_\ell(S))/\mathrm{full}$, a difference of two truncations of
Andrews, Merca, Guo and Zeng. As printed (reading (A)) it is
$Y^A_{k,\ell}=(-1)^{k-1}(N_k(R+S)-N_\ell(R+S))/\mathrm{full}$, which for $\ell=1$ and $k$ odd has
lowest term $-q^{-S}$. We prove the conjecture under both readings.

\begin{theorem}\label{thm:merca-ds}
Let $1\le S<R$ and $k>\ell\ge1$, let $g=\gcd(R,S)$, $r=R/g$, $s=S/g$, and
\[
  \Phi(N)=\frac{\pi N^{-3/2}e^{2\pi\sqrt{N/(2r)}}}{8\sqrt{2r}\sin(\pi s/r)}.
\]
Then the coefficients of $q^n$ in $Y^C_{k,\ell}$ and $Y^A_{k,\ell}$ vanish unless $g\mid n$, and,
as $N\to\infty$,
\[
  [q^{gN}]Y^C_{k,\ell}=s\kappa\Phi(N)(1+o(1)),\qquad[q^{gN}]Y^A_{k,\ell}=(r+s)\kappa\Phi(N)(1+o(1)),
\]
where $\kappa=k-\ell$ if $k\equiv\ell\pmod2$ and $\kappa=k+\ell$ otherwise. In particular
Ding and Sun's conjecture holds under both readings for all $k>\ell\ge1$; the hypothesis
$k\ge4$ is not needed, but $N$ is not effective.
\end{theorem}

\begin{proof}
All exponents and all parts of $\mathrm{full}$ are multiples of $g$, and the series for
$(R,S)$ is that for $(r,s)$ at $q^g$; so let $g=1$. Let $p(n)$ be the coefficients of
$1/\mathrm{full}$. Mao~\cite[Theorem~1.3, (1.4)]{Mao} proves, for fixed $k\ge1$, $1\le S<R$ and
$\gcd(R,S)=1$, that $C'_{R,S,k}(N)=kS\Phi(N)(1+o(1))$; only this relative error $o(1)$ is used
below. For $k=1$ the
numerator is $1-q^S$, so $p(N)-p(N-S)=S\Phi(N)(1+o(1))$. Since $\mathrm{full}$ and
$\sin(\pi S/R)$ are unchanged under $S\mapsto R-S$, also $p(N)-p(N-(R-S))=(R-S)\Phi(N)(1+o(1))$.
As $\gcd(S,R-S)=1$, every integer $h$ is $\alpha S+\beta(R-S)$ with $\alpha,\beta\in\mathbb Z$;
telescoping, and using $\Phi(N-c)/\Phi(N)\to1$ for fixed $c$, gives
$p(N)-p(N-h)=h\Phi(N)(1+o(1))$. Hence, for a Laurent polynomial $P(q)=\sum c_eq^e$ with
$P(1)=0$,
\[
  [q^N]\frac P{\mathrm{full}}=\sum_ec_e\bigl(p(N-e)-p(N)\bigr)=-P'(1)\Phi(N)+o(\Phi(N)).
\]
Take $P=(-1)^{k-1}(N_k(\sigma)-N_\ell(\sigma))$, which has $P(1)=0$. Over $-k\le j\le k-1$ we have
$\sum(-1)^jj(j+1)/2=0$, pairing $j=-k+2i$ with $j+1$, and $\sum(-1)^jj=-k(-1)^k$. So
$N_k'(\sigma)(1)=\sigma k(-1)^k$ and $P'(1)=-\sigma\kappa$. Take $\sigma=S$ for (C) and
$\sigma=R+S$ for (A).
\end{proof}

For (C) with $k\equiv\ell\pmod2$ this is the difference of Mao's asymptotics for
$C'_{R,S,k}$ and $C'_{R,S,\ell}$; the lemma on $p(N)-p(N-h)$ is needed for (A). The moments
were also checked by computer, as were $P(1)=0$ and $P'(1)$ in
$12$ cases. The threshold $N$ can be
large: for $(R,S,k,\ell)=(3,1,3,1)$, the case excluded by $k\ge4$, the last negative coefficient
through $q^{20000}$ is that of $q^{193}$ in reading (C) and of $q^{132}$ in
reading (A), and for $(5,1,5,3)$ they are $q^{6041}$ and $q^{5681}$
(Table~\ref{tab:merca-ds}). With $R\le5$,
$k\le6$ and $n\le800$,
none of the $90$ cases with $k-\ell$ odd has a negative coefficient, in either reading,
and each of the $60$ cases with $k-\ell$ even does. Version~3 of~\cite{DS24} cites Mao's earlier paper but
not~\cite{Mao}, and the later paper~\cite{DingSun26}, which cites~\cite{Mao}, does not return to
Conjecture~7.1.

\subsection{The asymmetric inequality of Merca's 2022 paper}\label{sub:merca-dprime}

Merca~\cite{Merca22} states his two inequalities only for $2S<R$. For $2S\ge R$ the
definitions still make sense: $P=(1-y/x)P_1$ with $P_1\in\mathbb Z[[x,y]]$, and the quintuple
product identity, an identity in $\mathbb Z[z,z^{-1}][[Q]]$, holds in $x^{-1}\mathbb Z[[x,y]]$.
When $2S=R$ the factor $1-y/x$ specializes to $0$, and $P=0$. By Theorem~\ref{thm:merca-A}, $D_{R,S,k}\succeq0$ for all
$1\le S<R$ and $k\ge0$. The same holds for the second inequality.

\begin{theorem}\label{thm:merca-dprime}
For all integers $1\le S<R$ and $k\ge1$, $D'_{R,S,k}\preceq0$. More precisely, with
$T_k=\bigl(\sum_{n\le-k-1}+\sum_{n\ge k}\bigr)A_n$ and $m'_k=x^{k(3k-5)/2}y^{k(3k+1)/2}$,
\[
  -D'_{R,S,k}=\frac{T_k}B\Bigr|_{x=q^S,\,y=q^{R-S}},\qquad\frac{T_k}B\in m'_k\,\mathbb Z_{\ge0}[[x,y]],
\]
and the coefficient of $m'_k$ is $1$.
\end{theorem}

\begin{proof}
This is Wu's argument~\cite[\S4]{WuQuint}, in the variables $x$, $y$. Pairing $A_r$ with
$A_{-r-1}$,
$A_r+A_{-r-1}=Q^{b_r}z^{-3r}\{(1-Q^{2r+1}/z^2)-z^{6r+1}(1-Q^{2r+1}z^2)\}$, and the second identity
of Lemma~\ref{lem:merca-ram} gives $T_k=m'_k\{F(Q^k/z)-z^{6k+1}F(Q^kz)\}$, where
$F(a)=\sum_mf_m(a)$. For $j\ge0$ put $\xi_i=Q^{k+1+i}/z$ for $0\le i\le2j$, $v=Q^k/z$,
$w=\xi_{2j}$ and $L=8j+6k+1$. The terms $2j$ and $2j+1$ of $F(Q^k/z)$ have ratio $-wv/(1+w)$, and
pairing them gives $F(Q^k/z)-z^{6k+1}F(Q^kz)=\sum_{j\ge0}Q^{j(2j+1)+4kj}z^{-4j}\Delta_j$, with
$\Delta_j$ as in the pairing step above for $M=2j+1$, $U=w$, $X=wv$ and these $\xi_i$ and $L$.
The subset expansion gives
$\Delta_j/e_j=\sum_{I\subseteq\{0,\dots,2j\}}y_IW_{L-2|I|}/((1-v)(1-vz^2)p_j)$, where
$e_j=(1-v)(1-vz^2)(1-z)\prod_{i\le2j}(1-\xi_i)(1-z^2\xi_i)$. Combining $I\subseteq\{0,\dots,2j-1\}$
with $I\cup\{2j\}$, by
$W_C(w,wv)+wz^2W_{C-2}(w,wv)=[C](1+w)(1+wz^2)-wv([C+4]+wz^2[C+2])$, gives
\[
  \frac{T_k}B=m'_k\sum_{j\ge0}Q^{j(2j+1)+4kj}z^{-4j}\,\frac{e_j}B\sum_{I\subseteq\{0,\dots,2j-1\}}
  \frac{y_IK_{L-2|I|}(w,v,z)}{\prod_{i<2j}(1-\xi_i^2)(1-z^4\xi_i^2)},
\]
\[
  K_C(w,v,z)=\frac{[C](1+w)(1+wz^2)-wv([C+4]+wz^2[C+2])}{(1-v)(1-vz^2)(1-w^2)(1-w^2z^4)},
\]
with $L-2|I|\ge4j+6k+1\ge7$. By Wu's Lemma~2.3~\cite{WuQuint}, $K_C\in\mathbb Z_{\ge0}[[w,v,z]]$
for $C\ge4$: with $t=z^2$, $h_a=1+t+\dots+t^a$ and $h_{-1}=0$, the coefficient of
$v^aw^{2b+1}$ in $K_C$ is $h_b(t^2)\{z^4[C-4]h_{a-1}(t)+[C](t+t^a)\}$, that of $v^a$ is
$[C]h_a(t)$, and that of $v^aw^{2b}$ for $b\ge1$ is
$[C]h_a(t)t^{2b}+h_{b-1}(t^2)\{([2]+z^4[C-4])h_{a-1}(t)+[C](t+t^a)\}$. The factors of $e_j$ are
those of $B$ of index $0$ (for $z$), $k$ and $k+1,\dots,k+2j+1$ (for $Q^\ell z^{\pm1}$), so
$e_j/B\succeq0$ as before. The monomials $v=x^{k-1}y^k$, $\xi_i=x^{k+i}y^{k+1+i}$, $w$, $z$,
$y_I$ and $Q^{j(2j+1)+4kj}z^{-4j}=x^{2j^2+(4k-3)j}y^{2j^2+(4k+1)j}$ have nonnegative exponents,
those in denominators positive degree, and the sum converges. The term $j=0$ has constant term
$1$ after $m'_k$, and the others have prefactors of positive degree.
\end{proof}

The combination identity and the coefficient formulas for $K_C$ (for $C\le9$,
$a\le3$, $b\le2$) were checked by
computer. A separate computation assembles the expansion as an exact series in $x$ and $y$ and finds it equal to $T_k/B$, with every
piece nonnegative, for $k\le8$ and exponents up to $200$; it checks
$K_C\succeq0$ for $4\le C\le30$ to total degree $50$; and it computes $D$ and
$D'$ from their definitions, with $P$ as a product, for all $2\le R\le12$, $1\le S<R$ and
$k\le8$ through $q^{1500}$: all $1\,002\,264$ nonzero coefficients of the
$1056$ series have the stated signs. For $2S<R$,
Theorem~\ref{thm:merca-dprime} is Wu's theorem, with his proof; for $2S\ge R$ it extends
Merca's inequality beyond the range of his conjecture, by the same remark on Wu's argument as
for Theorem~\ref{thm:merca-A}.

\subsection{The second class of KMR's product formulae}\label{sub:merca-second}

Let $K\ge2$, let $b\ge1$ with $\gcd(b,K)=1$ be the least positive root of $x^2\equiv b^2\pmod
K$ in its class, and let $\psi$ be a periodic sign function on the positive roots $S$. KMR study
the series
\[
  F_{K,b,\psi}(q)=\sum_{S>0,\ S^2\equiv b^2\ (K)}\psi(S)q^{(S^2-b^2)/K},
\]
which is $\sum_n(-1)^{t(n)}q^{a_n}$ with $a_n$ the $m\ge0$ for which $Km+b^2$ is a square, and
prove formulae expressing such series as infinite products. The roots form the coset $bU$ of
$U=\{u\bmod K:u^2\equiv1\}$; let $h$ be the period of $U$. By the triple product, $F$ is a sum
of $n_\theta$ theta products, one for each pair of classes $\pm c\bmod h$ of roots, where, with
$\omega$ the number of odd primes dividing $K$, $n_\theta=2^{\omega-1}$ if $v_2(K)\le3$ and
$\omega\ge1$, $n_\theta=2^\omega$ if $v_2(K)\ge4$, and $n_\theta=1$ for $K\in\{2,4,8\}$
(compared with a direct count for $2\le K<5000$). For KMR's
Theorems~1--6 ($K=840$) and~7--10 ($K=240$) we have $n_\theta=4$. KMR reduce the
four products to two with two applications of the quintuple product identity, in the form
of a specialization~\cite[(8.2)]{KMR} of Weierstraß's three-term relation~\cite[(8.1)]{KMR}, and
to one with a third application of~(8.1). They call these formulae the second class, found no
parametric family containing them, and report that computer searches for more of them were
unsuccessful~\cite[\S1]{KMR}. We describe the structure of the second class and determine the
products in a bounded search space (Theorem~\ref{thm:merca-search}).

\emph{Characters.} Write $\varepsilon_p(u)=\pm1$ according as $u\equiv\pm1\pmod p$, let
$\chi_{-4}$, $\chi_{-8}$ be the odd characters of conductor $4$, $8$, and $t_{16}(u)=1$ for
$u\equiv\pm1$ and $-1$ for $u\equiv\pm7\pmod{16}$.

\begin{proposition}\label{prop:merca-chars}
For each of KMR's Theorems~1--10, with $\psi$ given by KMR's $t(n)$, the sign is a character of
$u=S/b$: $\psi(bu)=\chi_{-4}\varepsilon_{3}\varepsilon_{5}\varepsilon_{7}(u)$ for Theorems~1--6, of period $2h=420$, with
$\psi(S+h)=-\psi(S)$, and $\psi(bu)=\varepsilon_{3}\varepsilon_{5}(u)$ for Theorems~7--10, of period $h=120$.
The series $F(-q)$ has the sign $\chi_{-8}\varepsilon_{3}\varepsilon_{5}\varepsilon_{7}$, of period $4h$, for Theorems~1--6, and
$t_{16}\varepsilon_{3}\varepsilon_{5}$, of period $2h$, for Theorems~7--10.
\end{proposition}

\begin{proof}
A finite check over one period of each sign, from KMR's $t(n)$.
\end{proof}

At $K=840$ the character of Theorems~1--6 is the one even character of period $2h$ that is
odd at every prime. Of the four theta products, KMR's quintuple step pairs the two whose classes
agree up to sign modulo $h/3$, that is, differ only at the prime $3$.
Table~\ref{tab:merca-kmr} lists the four products and the two pairs for each theorem.

\emph{Transfer between classes.} A sign function $\varphi$ on $U$ gives the patterns
$\psi_b(bu)=\varphi(u)$ for every class $b$.

\begin{theorem}\label{thm:merca-transfer}
$q^{b^2/K}F_{K,b,\psi_b}$ is a generalized eta quotient if and only if $q^{1/K}F_{K,1,\psi_1}$ is,
and then its product is obtained from that for $b=1$ by replacing each $\eta_{\delta,g}$ by
$\eta_{\delta,b'g}$ for a fixed unit $b'\equiv b^{\pm1}$. The map preserves the largest absolute
value of the exponents.
\end{theorem}

\begin{proof}
Write the theta series $\vartheta_b=q^{b^2/K}F_{K,b,\psi_b}$ as $\sum_xv(x)\theta_x$ in the Weil
representation $\rho$ of $\mathbb Z/2m$, of level $N_0=4m$. Let $M$ be the least common multiple
of $N_0$ and of all $\delta$ in the product, and choose $\gamma_d\in\Gamma_0(M)$ with
$\gamma_d\equiv\mathrm{diag}(d^{-1},d)\pmod M$ for a suitable unit $d\equiv b^{\pm1}$; only $\gamma_d\bmod N_0$ matters
for $\rho$. For $\gamma=\bigl(\begin{smallmatrix}\alpha&\beta\\\gamma'&\delta'\end{smallmatrix}\bigr)\in\Gamma_0(N_0)$,
$\rho(\gamma)e_x=\chi(\gamma)e(\beta\delta'Q(x))e_{\delta'x}$, and the phase is $1$ when
$N_0\mid\beta$; so $\vartheta_b$ is a constant multiple of $\vartheta_1|\gamma_d$. Since every
$\delta$ divides the lower left entry of $\gamma_d$, Robins' formula~\cite{Robins} gives
$\eta_{\delta,g}|\gamma_d=\epsilon\,\eta_{\delta,dg}$ with $|\epsilon|=1$, and the map permutes
the exponents along $n\mapsto d^{-1}n$. For odd $K$ and even $b$ one uses the odd root $b+K$.
\end{proof}

Two points of the proof need care. Robins' formula applies only when each $\delta$ divides the
lower left entry of $\gamma_d$, which is why $\gamma_d$ is chosen modulo $M$ and not only modulo
$N_0$; and the bound on the exponents is preserved because the map permutes them. The theorem
concerns generalized eta quotients, whose exponents are symmetric, while the search below accepts any
periodic product; so the search does not use the theorem. Instead, the classes $b\ne1$ are
covered directly, for $K\le1500$, by run E, which searches every class, and by a
separate computation, which finds the same product patterns, as functions of $u$, in all
$13038$ classes with $K<600$. For the cusp criterion below the transfer
is exact:
$\vartheta_b$ is a multiple of $\vartheta_1|\gamma_d$ and $\Gamma(N_0)$ is normal, so the cusp
orders do not depend on $b$. In particular KMR's six theorems at $K=840$ are one theorem,
and their four at $K=240$ are another; KMR's Theorem~1 is their Theorem~5 under
$g\mapsto19g$.

\emph{The search.} For each $K$, with $b=1$, we run a depth-first search
over the even sign patterns $\psi$ of period $H=2h$, with $\psi(1)=1$, assigning signs to the
roots in increasing order and computing the exponents of
$F=\prod_{n\ge1}(1-q^n)^{e_n}$ exactly, by the logarithmic derivative and M\"obius inversion. A
branch is cut at the first $|e_n|>B$; since $e_n$ for $n$ below the next root depends only on the
signs already assigned, this cut is exact. A leaf is a hit when $e$ is periodic, which is
verified past twice the period. Table~\ref{tab:merca-runs} lists the runs: every $K\le20000$
and every $K=24P$ with $P\le5000$, with $B=6$; every $K\le3000$ with
$B=12$; every $K\le2000$ at period $4h$; and every $K\le1500$ in every class.
Moduli with $n_\theta=1$ are not searched at period $2h$, since both patterns are triple
products. No leaf was left undecided.

\begin{theorem}\label{thm:merca-search}
In the space just described, the patterns with $n_\theta\ge4$ for which $F_{K,1,\psi}$ is a
product with all $|e_n|\le B$ are exactly: at period $2h$, the pattern of KMR's Theorem~5 at
$K=840$ and its $2$-adic rescalings at $K\in\{210,420\}$, and the two patterns at
$K=240$, KMR's Theorem~7 and its image under $q\mapsto-q$; at period $4h$, in addition,
the image of Theorem~5 under $q\mapsto-q$ and its rescalings. There is none with $n_\theta\ge8$.
In runs A and B every hit with $n_\theta=2$ is $Q_N(\pm q^c)=\qp{q^N,\pm q^c,\pm q^{N-c}}{q^N}\qp{q^{N+2c},q^{N-2c}}{q^{2N}}$
for some $N$ and $c$, the quintuple product with $z=\pm q^c$ and $q\mapsto q^N$.
\end{theorem}

\begin{proof}
The negative part is the exact search: every rejected pattern has an integer exponent with
$|e_n|>B$. The hits are identities: KMR's Theorems~5 and~7; their images under
$q\mapsto-q$, and the rescalings, which have the same roots with $q$ replaced by $q^2$ or $q^4$
(the sign patterns match exactly); and, for
$n_\theta=2$, the quintuple product identity, which we matched with every
one of the $3618$ hits of run A and the $1408$ of run B, comparing the two series past
one period of roots.
\end{proof}

This is a finite computation inside a restricted space, not a classification. The space
excludes sign periods other than $2h$ (and $4h$ for $K\le2000$), although KMR's $t(n)$ may
have any period that is a multiple of $h$; products with some $|e_n|>B$; sums mixing several
square classes, as in KMR's Theorems~14, 15, 17 and~20; and patterns that are not even.
Products of KMR's type do exist outside it. Run F, at sign period $8h$ for every
$K\le900$, finds first-class products whose least sign period is $8h$, at $K\in\{30,60,120\}$,
with product periods $320$, $160$ and $80$; its hits with $n_\theta=4$ are the eight of run C.

\emph{The cusp criterion.} Let $\vartheta=q^{b^2/K}F$, of weight $1/2$ on $\Gamma(N_0)$, and let
$\rho=24$ times the mean, over the cusps of $\Gamma(N_0)$, of the order of $\vartheta$ there.

\begin{proposition}\label{prop:merca-criterion}
If $F$ is a product $\prod(1-q^n)^{e_n}$ with $e$ periodic, then $\rho=1$.
\end{proposition}

\begin{proof}
A convergent product of this kind has no zeros in the upper half-plane, and by the valence
formula on $\Gamma(N_0)$, which has no elliptic points, $\vartheta$ has
$|\mathrm{PSL}_2(\mathbb Z/N_0)|(1-\rho)/24$ zeros in a fundamental domain.
\end{proof}

The converse is not proved and is not used. For a pure tensor $\psi=\otimes_p\psi_p$, the support of $\vartheta$ at a cusp is the
product of local supports, which for odd $p$ follow from Gauss sums, so $\rho$ is an exact
rational number. The $2$-adic supports, on $\mathbb Z/2^f$ with $f\le8$, are computed from
the local Weil representation by applying words in $S$ and $T$ in $\mathbb Z[\zeta_{2^{f+1}}]=\mathbb Z[x]/(x^{2^f}+1)$, mapped to
$\mathbb Z/(2^{2^fW}+1)$ by $x\mapsto2^W$. After $s$ applications of $S$ every coefficient is at most $2^{fs}$
in absolute value, so with $W=fs+2$ an entry vanishes if and only if its image does, and every
support is exact. Every character is a pure tensor.

\begin{theorem}\label{thm:merca-crit}
For every $K\le12000$ with $n_\theta\ge4$, except the eight values $3840$, $5376$, $7680$, $8448$, $8960$, $9984$, $10752$ and $11520$,
and for $K=24pr$ with $5\le p<r\le200$ primes, every pure-tensor pattern of sign period
$2h$ has $\rho<1$, and so is not a product, except $\chi_{-4}\varepsilon_{3}\varepsilon_{5}\varepsilon_{7}$ at $K\in\{210,420,840\}$ and the
two patterns at $K=240$.
\end{theorem}

The restriction to period $2h$ is needed: at period $4h$ the image $\chi_{-8}\varepsilon_{3}\varepsilon_{5}\varepsilon_{7}$ of KMR's
Theorem~5 under $q\mapsto-q$ is a pure tensor with $\rho=1$. Over the
$25\,400$ patterns of the first scan the largest $\rho$ of a non-product is $2/3$
for $n_\theta=4$ (at $K=462$) and $59/144$ for $n_\theta=8$ (at
$K=1680$). At $K=840$ the eight even characters of period $2h$ have
$\rho\in\{1,5/9,19/36,5/12,17/48,49/144,7/24,17/72\}$ (Table~\ref{tab:merca-rho}).

\emph{Identities outside KMR's list.} The search finds product identities that KMR do not list,
but none is new: the images of KMR's Theorems~1--10 under $q\mapsto-q$, and the first-class
identities, which are the quintuple product identity at $z=\pm q^c$; for example
$\sum(-1)^{\lfloor(n+1)/2\rfloor}q^{a_n}=\qp{q,q^6,q^7}{q^7}\qp{q^5,q^9}{q^{14}}$ for the
$m$ with $168m+1$ a square. We also proved samples by the valence formula on
$\Gamma_1(N)$; for
instance, the images of KMR's Theorems~7--10 under $q\mapsto-q$ hold on $\Gamma_1(120)$
with bound $148$, and that of Theorem~5 on $\Gamma_1(420)$, with
$960$ cusps and bound $2036$ (Table~\ref{tab:merca-valence}). These proofs
confirm identities that already follow from KMR's theorems or from the quintuple product.
Ballantine and Feigon~\cite{BF} give a parametric family of pure triple-product formulae, and
Hong and Zhang~\cite{HongZhang} classify unsigned series of this kind modulo $2$; neither treats
the second class.


\section{The circle method}\label{sec:circle}

This section gives exact formulas of Rademacher type for the coefficients of several mock,
mixed mock and mixed false modular forms, and an analytic input that two of them need.
Section~\ref{sub:circle-unitary} proves cancellation in sums of Kloosterman sums, and the
existence of harmonic Maass--Poincar\'e series of weight $\frac12$, for every unitary
representation of $\mathrm{Mp}_2(\mathbb Z)$; this is used for Dyson's rank at every modulus
(Section~\ref{sub:circle-dyson}) and for the overpartition $M_2$-rank
(Section~\ref{sub:circle-m2}). Sections~\ref{sub:circle-rank}--\ref{sub:circle-bcc} treat the
rank at a fixed value together with Cesana's false theta quotients, the overpartition smallest
parts functions, and a function of Bringmann, Cossaboom and Craig. Each proof is given as an
outline: its steps, and the published results they cite. Appendix~\ref{app:circle} compares
partial sums of each series with the exact coefficients.

Throughout, $e(x)=e^{2\pi ix}$, $q=e(\tau)$ with $\tau=x+iy\in\mathbb H$, $s(h,k)$ is the
Dedekind sum and $\omega_{h,k}=e^{\pi is(h,k)}$, so that, by Dedekind's law~\cite[Thm.~5.1]{Apostol},
$1/\qp qq$ at $\tau=(h+iz)/k$ equals $\omega_{h,k}z^{1/2}e^{\pi/(12kz)-\pi z/(12k)}/\qp{q_1}{q_1}$,
where $q_1=e((h'+i/z)/k)$ and $hh'\equiv-1\pmod k$. Sums $\sum_h^*$ run over
$h\bmod k$ with $\gcd(h,k)=1$, and $\bar a$ is an inverse of $a$ modulo the modulus in question.
Rademacher's Kloosterman sum is $A_k(m)=\sum_h^*\omega_{h,k}e(-mh/k)$.

\subsection{Kloosterman sums for unitary representations}\label{sub:circle-unitary}

Let $\widetilde\Gamma=\mathrm{Mp}_2(\mathbb Z)$, whose elements are pairs $g=(\gamma,\phi)$ with
$\gamma=\left(\begin{smallmatrix}a&b\\c&d\end{smallmatrix}\right)\in\mathrm{SL}_2(\mathbb Z)$ and
$\phi(\tau)^2=c\tau+d$; put $T=((\begin{smallmatrix}1&1\\0&1\end{smallmatrix}),1)$,
$S=((\begin{smallmatrix}0&-1\\1&0\end{smallmatrix}),\sqrt\tau)$, $Z=S^2=(-I,i)$, and let
$\tilde\gamma=(\gamma,\sqrt{c\tau+d})$ be the lift with the principal branch. Let
$k\in\{\frac12,-\frac12\}$.

\smallskip\noindent\textbf{(H)} $\rho:\widetilde\Gamma\to\mathrm{GL}(V)$ is a representation
on a finite-dimensional complex space that preserves a positive definite Hermitian form
$\langle\cdot,\cdot\rangle$, and $\rho(Z)=e(-k/2)$.
\smallskip

For $\rho(T)$-eigenvectors $v,w$ with eigenvalues $e(\mu)$, $e(\mu')$, for $\tilde m\in\mu+\mathbb Z$,
$\tilde n\in\mu'+\mathbb Z$ and $c\ne0$, put
\[
  S_{v,w}(\tilde m,\tilde n,c)=e\Bigl(-\frac{\operatorname{sgn}(c)\,k}4\Bigr)
  \sum_{\substack{d\bmod|c|\\(d,c)=1}}\bigl\langle\rho(\tilde\gamma)^{-1}v,w\bigr\rangle\,
  e\Bigl(\frac{\tilde ma+\tilde nd}c\Bigr),
\]
where $\gamma=\left(\begin{smallmatrix}a&b\\c&d\end{smallmatrix}\right)$; it does not depend on
the choices of $a$, $b$ and of $d$ in its class. Let $H_k(\rho)$ be the space of real-analytic
$F:\mathbb H\to V$ with $F(\gamma\tau)=\phi(\tau)^{2k}\rho(g)F(\tau)$ for
$g=(\gamma,\phi)\in\widetilde\Gamma$, annihilated by
$\Delta_k=-y^2(\partial_x^2+\partial_y^2)+iky(\partial_x+i\partial_y)$, and of at most linear
exponential growth at $i\infty$. Each $F\in H_k(\rho)$ is $F^++F^-$, with $F^+$ holomorphic; its
shadow is $\xi_kF=2iy^k\overline{\partial_{\bar\tau}F}$, and $M_k(\rho)\subset H_k(\rho)$ is the
space of holomorphic forms bounded at $i\infty$.

\begin{theorem}\label{thm:circle-unitary}
Assume (H), and let $v,w$ be $\rho(T)$-eigenvectors as above.
\begin{enumerate}
\item[(a)] If $\tilde m\tilde n<0$, there are finitely many $s_j\in(\frac12,\frac34)$ and
constants $a_j$ such that for every $\varepsilon>0$
\[
  \sum_{0<c\le x}\frac{S_{v,w}(\tilde m,\tilde n,c)}c=\sum_ja_jx^{2s_j-1}+O\bigl(x^{1/3+\varepsilon}\bigr);
\]
in particular $\sum_{0<c\le x}S_{v,w}(\tilde m,\tilde n,c)/c\ll x^{1/2-\delta}$ for some
$\delta=\delta(\rho)>0$.
\item[(b)] Let $k=\frac12$ and $\tilde m<0$. There is $P\in H_{1/2}(\rho)$, unique up to
$M_{1/2}(\rho)$, such that $P-q^{\tilde m}v\bigl(1-\Gamma(\frac12,4\pi|\tilde m|y)/\sqrt\pi\bigr)$ is
bounded as $y\to\infty$, $\xi_{1/2}P$ is a cusp form, the components of $P$ with integral
exponents have constant zero modes, and for $\tilde n\in\mu'+\mathbb Z$, $\tilde n>0$, the
coefficient of $q^{\tilde n}$ in $\langle P^+,w\rangle$ is
\[
  2\pi\Bigl(\frac{|\tilde m|}{\tilde n}\Bigr)^{1/4}\sum_{c\ge1}\frac{S_{v,w}(\tilde m,\tilde n,c)}c\,
  I_{1/2}\Bigl(\frac{4\pi\sqrt{|\tilde m|\tilde n}}c\Bigr),
\]
the series converging in the order of increasing $c$.
\item[(c)] If $H\in H_k(\rho)$, $H^+$ has no terms $q^\nu$ with $\nu<0$, and $\xi_kH$ is a cusp
form, then $H$ is holomorphic.
\end{enumerate}
\end{theorem}

For Weil representations of lattices of odd rank, the asymptotic formula in (a) is Andersen and
Anderson's Theorem~5.1~\cite{AA}, by the method of Goldfeld and Sarnak~\cite{GoldfeldSarnak}; the
absence of the term with $s_j=\frac34$ when $\tilde m\tilde n<0$, and the resulting bound
$x^{1/2-\delta}$, are in their discussion leading to~\cite[Cor.~5.2]{AA}. Sun~\cite[\S6]{Sun24}
proves (a) for his multiplier system on $\Gamma_0(p)$. Theorem~\ref{thm:circle-unitary} uses only (H): neither finite image nor
a congruence subgroup.

\begin{proof}[Outline]
\emph{Sums.} If $\gamma$ is replaced by $T^j\gamma T^l$, the two phases change by inverse
factors, so $S$ is well defined. The principal lift of $-\gamma$ is $Z^{-1}\tilde\gamma$, so
$\rho(Z)=e(-k/2)$ gives $S(\tilde m,\tilde n,-c)=S(\tilde m,\tilde n,c)$; unitarity gives
$|S|\le|c|$; and complex conjugation exchanges $(\rho,k,\tilde m,\tilde n)$ with
$(\bar\rho,-k,-\tilde m,-\tilde n)$. So in (a) we may assume $\tilde m>0>\tilde n$.

\emph{Spectrum.} On $L^2_k(\rho)$, the functions $u=y^{k/2}F$ with $F$ as above and finite norm
$\int_{\mathcal F}\langle u,u\rangle\,dx\,dy/y^2$, the Laplacian is
$\Delta=y^2(\partial_x^2+\partial_y^2)-iky\partial_x$, and with the Maass operators
$K_k,L_k=\frac k2+y(i\partial_x\pm\partial_y)$
\[
  \langle-\Delta u,u\rangle=\|L_ku\|^2+\tfrac k2\bigl(1-\tfrac k2\bigr)\|u\|^2
  =\|K_ku\|^2-\tfrac k2\bigl(1+\tfrac k2\bigr)\|u\|^2,
\]
the boundary terms cancelling because $\rho$ is unitary. Hence the Friedrichs extension $A$ of
$-\Delta$ satisfies $A\ge\frac3{16}$, and its $\frac3{16}$-eigenspace is $y^{1/4}M_{1/2}(\rho)$
for $k=\frac12$ and $y^{1/4}\overline{M_{1/2}(\bar\rho)}$ for $k=-\frac12$: its Fourier modes all
have one sign. Neumann bracketing~\cite[\S XIII.15]{ReedSimon} on a truncated fundamental domain
and its cusp, where each of the finitely many zero modes adds at most one eigenvalue, shows that
$A$ has finitely many eigenvalues below $\frac14$ and essential spectrum in $[\frac14,\infty)$.

\emph{(a).} The Poincar\'e series
$P(\tau,s)=\sum_{g\in\langle T,Z\rangle\backslash\widetilde\Gamma}(\phi(\tau)/|\phi(\tau)|)^{-2k}\rho(g)^{-1}v\,
e(\tilde m\gamma\tau)(\operatorname{Im}\gamma\tau)^s$, $\operatorname{Re}s>1$, satisfies
$(\Delta+s(1-s))P(s)=-4\pi\tilde m(s-\frac k2)P(s+1)$. So
$P(s)=4\pi\tilde m(s-\frac k2)(A-s(1-s))^{-1}P(s+1)$ continues to $\operatorname{Re}s>\frac12$,
with $\|P(s)\|\ll(\sigma-\frac12)^{-1}$ for $|t|\ge1$, uniformly in $t=\operatorname{Im}s$. Unfolding
the bilinear pairing of $P(s)$ with the series $Q(s+2)$ of $(\bar\rho,-k,-\tilde n)$ gives
$\Gamma^*(s)Z(s)+R(s)$, where $Z(s)=\sum_{c\ge1}S(c)c^{-2s}$, $\Gamma^*$ is an explicit ratio of
Gamma functions with $|\Gamma^*(s)|^{-1}\asymp|t|^{1/2}$, and $R$ is holomorphic on
$\operatorname{Re}s>0$ because $|e^w-1|\le|w|$ for $\operatorname{Re}w\le0$; this is where
$\tilde m>0$ is used. Hence $Z$ continues to $\operatorname{Re}s>\frac12$, with
$Z(s)\ll|t|^{1/2}/(\sigma-\frac12)$ and poles only at the $s_j$ with $s_j(1-s_j)$ an eigenvalue.
The residue at $s_j$ is a multiple of $\sum_\ell\overline{c_\ell(\tilde m)}\,c'_\ell(\tilde n)$
over an orthonormal basis of the eigenspace; at $s=\frac34$ one of the two coefficients has the
wrong sign, so there is no pole there. Davenport's truncated Perron
formula~\cite[Ch.~17]{Davenport} with $T=x^{2/3}$ and the Phragm\'en--Lindel\"of principle give (a).

\emph{(b).} For $\tilde m<0$ the series is not in $L^2$. Let
$\varphi_s=M_{-k/2,s-1/2}(4\pi|\tilde m|y)e(\tilde mx)$, let $G(s)$ be the Poincar\'e sum of
$h(\operatorname{Im}\tau)\varphi_s$ with a cut-off $h$ vanishing for $y\le2$ and equal to $1$
for $y\ge3$, and put $g(s)=(\Delta+s(1-s))G(s)$, which has compact support modulo
$\widetilde\Gamma$. Then $G(s)+(A-s(1-s))^{-1}g(s)$ equals the Poincar\'e sum of $\varphi_s$ for
$\operatorname{Re}s>1$ and continues meromorphically to $\operatorname{Re}s>\frac12$. At
$s=\frac34$ the only possible pole is the projection of $g(s)$ to $y^{1/4}M_{1/2}(\rho)$, which
pairs $g$ with the $\tilde m$-th Fourier mode of a holomorphic form and so vanishes. The value at
$s=\frac34$, divided by $y^{1/4}$ and normalized, is $P$: it is harmonic, $L^2$ excludes a
$y^{1/2}$ zero mode, and its shadow has only positive exponents. For $\operatorname{Re}s>1$ the
Fourier coefficients are $C(s)\sum_cS(c)c^{-1}I_{2s-1}(4\pi\sqrt{|\tilde m|\tilde n}/c)$, by the
Bruhat decomposition~\cite[Thm.~1.9, Prop.~1.10]{Bruinier}. Expanding $I_{2s-1}$ in its power
series, the terms after the first converge absolutely for $\operatorname{Re}s>\frac12$, and the
first is the Dirichlet series $\sum_c(S(c)/c)c^{1-2s}$, which converges for
$\operatorname{Re}(2s-1)>\frac12-\delta$ by (a). The identity theorem gives the coefficients
at $s=\frac34$, with Bruinier's normalization~\cite{Bruinier}. Uniqueness is (c).

\emph{(c).} With $g=\xi_kH$, the form $\sum_\alpha H_\alpha g_\alpha\,d\tau$ is
$\widetilde\Gamma$-invariant because $\rho^T\bar\rho=I$, and its exterior derivative is
$-|g|^2y^{2-k}\,d\mu$. Stokes' theorem on a truncated fundamental domain expresses $\|g\|^2$ as a
boundary integral at height $Y$, which pairs the exponents $\nu$ of $H$ with $-\nu$ of $g$ and
tends to $0$, since $g$ is cuspidal and $H^+$ has no negative exponents. This is Bruinier and
Funke's argument~\cite[Prop.~3.5]{BruinierFunke}.
\end{proof}

The applications below also need a congruence property. For $\gamma\in\Gamma_1(4)$ let
$j_\theta(\gamma,\tau)=\theta(\gamma\tau)/\theta(\tau)$, $\theta=\sum_nq^{n^2}$, and
$s_\theta(\gamma)=(\gamma,j_\theta(\gamma,\cdot))\in\widetilde\Gamma$~\cite[\S1]{Shimura}. For
$\gamma\in\Gamma(24)$ one has $\eta(\gamma\tau)=j_\theta(\gamma,\tau)\eta(\tau)$, since
$\eta(24\tau)=\sum_n\chi_{12}(n)q^{n^2}$ is a theta series of level $576$~\cite{SerreStark}. If
$\rho(s_\theta(\gamma))=1$ on some $\Gamma(N)$, then the components of forms in $M_{1/2}(\rho)$
are combinations of unary theta series $\sum_m\psi(m)q^{tm^2}$, by Serre and
Stark~\cite[Thm.~A]{SerreStark}.

\subsection{Dyson's rank at every modulus}\label{sub:circle-dyson}

Let $N(m,n)$ be the number of partitions of $n$ with rank $m$, and
$R(w;q)=1+\sum_{n\ge1}\sum_mN(m,n)w^mq^n$. For $u\ge2$ and $1\le l<u$ with $\gcd(l,u)=1$ put
$\alpha=l/u$, $s=\sin\pi\alpha$ and $A(\alpha;n)=\sum_mN(m,n)e(m\alpha)$, the coefficients of
$R(e(\alpha);q)$. Exact formulas for $A(\alpha;n)$ were known for $u=2$ (Bringmann and
Ono~\cite{BringmannOno06}), for $u=3$ and every prime $u\ge5$ (Sun~\cite{Sun24}), and for $u=4,6$,
where $R(i;q)$ and $R(e(\frac16);q)$ are Ramanujan's third-order functions $\phi$ and
$\chi$ (Andersen and Anderson~\cite{AA}); for odd $u$, Bringmann~\cite{Bringmann09} proved an
asymptotic formula with error $O(n^\varepsilon)$.

For $k\ge1$ let $\beta_k=\{k\alpha\}$. For an integer $M$ and $h$ prime to $k$, let
$\nu=\nu(h)\in[0,k)$ be the residue with $h\nu\equiv M\pmod k$, and $j=(h\nu-M)/k$.
\begin{itemize}
\item If $u\mid k$, take $M=k\alpha$ and put
  $B_k(n)=\sum_h^*\omega_{h,k}e(-\frac{nh}k)(-1)^{\nu+j}e(\frac{3h\nu^2}{2k})/\sin\frac{\pi\nu}k$.
\item If $\beta_k\in(0,\frac16)$ let $t_k=\beta_k$, $\sigma_k=-1$; if $\beta_k\in(\frac56,1)$ let
  $t_k=1-\beta_k$, $\sigma_k=1$. Take $M=t_k+\sigma_kk\alpha$, and for $r\ge0$ put
  $\delta_{k,r}=(36t_k^2-12(2r+1)t_k+1)/24$ and
  $D_{k,r}(n)=\sum_h^*\omega_{h,k}e(-\frac{nh}k)(-1)^{\nu+j}e(\frac{3h\nu^2-(2r+1)\nu}{2k})$.
\end{itemize}
Let $T_k(n)$ be
\begin{align*}
  \frac{4\sqrt3\,s}{\sqrt{k(24n-1)}}\Bigl[iB_k(n)\sinh\frac{\pi\sqrt{24n-1}}{6k}\,[u\mid k]
  -2\sigma_k\!\!\sum_{r:\,\delta_{k,r}>0}\!\!D_{k,r}(n)\sinh\frac{\pi\sqrt{24\delta_{k,r}(24n-1)}}{6k}\Bigr],
\end{align*}
where the second sum is present only if $\beta_k\in(0,\frac16)\cup(\frac56,1)$.

\begin{theorem}\label{thm:circle-dyson}
Let $u\ge2$, $\gcd(l,u)=1$ and $\alpha=l/u$.
\begin{enumerate}
\item[(a)] Let $\gcd(h,k)=1$. As $z\to0$ in a sector $|\arg z|\le\theta<\frac\pi2$,
\begin{align*}
  R\Bigl(e(\alpha);e\Bigl(\frac{h+iz}k\Bigr)\Bigr)=\omega_{h,k}e^{-\frac{\pi z}{12k}}z^{-\frac12}
  \Bigl[\sum_jc_je^{\frac{2\pi\delta_j}{kz}}+c_0+o(1)\Bigr],
\end{align*}
where the pairs $(c_j,\delta_j)$, $\delta_j>0$, are: if $u\mid k$, the single pair
$\bigl(is(-1)^{\nu+j}e(\frac{3h\nu^2}{2k})/\sin\frac{\pi\nu}k,\frac1{24}\bigr)$ with $M=k\alpha$;
if $\beta_k\in(0,\frac16)\cup(\frac56,1)$, the pairs
$\bigl(-2\sigma_ks(-1)^{\nu+j}e(\frac{3h\nu^2-(2r+1)\nu}{2k}),\delta_{k,r}\bigr)$ for the $r\ge0$
with $\delta_{k,r}>0$, with $M=t_k+\sigma_kk\alpha$; and none otherwise. The constant $c_0$ is $0$
unless $\beta_k\in\{\frac16,\frac56\}$, when it is
$-\sigma s(-1)^{\nu+j}e(\frac{3h\nu^2-\nu}{2k})$ with $M=\frac16+\sigma k\alpha$, where $\sigma=-1$ if
$\beta_k=\frac16$ and $\sigma=1$ if $\beta_k=\frac56$.
\item[(b)] For every $n\ge1$, $A(\alpha;n)=\sum_{k\ge1}T_k(n)$, the series converging in the
order of increasing $k$.
\end{enumerate}
\end{theorem}

Constant terms $c_0\ne0$ occur only when $6\mid u$; they contribute nothing to the series.

\begin{proof}[Outline]
\emph{The form.} Put $\Phi(z;\tau)=-\widehat A_3(z,0;\tau)/\eta(\tau)$, where $\widehat A_3$
is Zwegers' completed Appell function of level $3$. By~\cite[Thm.~4]{Zwegers19}, $\Phi$ transforms
like a Jacobi form of weight $\frac12$ and index $-\frac32$, with multiplier $\psi^{-1}$, where
$\eta(\gamma\tau)=\psi(\gamma)(c\tau+d)^{1/2}\eta(\tau)$, and elliptic character
$(-1)^{\lambda+\mu}$. For $x=(a,b)\in\mathbb Q^2$ put
$\widehat f_x(\tau)=e(-\frac32(a^2\tau+ab))\Phi(a\tau+b;\tau)$, and let $X_u$ be the points of
exact order $u$ in $(u^{-1}\mathbb Z/\mathbb Z)^2$. Then $F_u=(\widehat f_x)_{x\in X_u}$ satisfies
$F_u(\gamma\tau)=(c\tau+d)^{1/2}\rho_u(\gamma)F_u(\tau)$ for a monomial representation $\rho_u$ with
root-of-unity entries, induced from a character of $\Gamma_1(u)$, and the component at
$x_0=(0,\alpha)$ has holomorphic part $q^{-1/24}R(e(\alpha);q)/(2is)$. The law at $Z$ puts every
value of $F_u$ in $V_-=\ker(\rho_u(Z)+i)$, so $\rho_u^+=\rho_u|_{V_-}$ satisfies (H) with
$k=\frac12$. Its monomial part is trivial on $\Gamma(2u^2)$, and with the $\eta$-law on
$\Gamma(24)$ this gives $\rho_u^+(s_\theta(\gamma))=1$ on $\Gamma(\operatorname{lcm}(2u^2,24))$.
The non-holomorphic parts are Eichler integrals of unary theta series~\cite[Prop.~1.15,
Thm.~1.16]{Zwegers}, so $F_u\in H_{1/2}(\rho_u^+)$ with cuspidal shadow.

\emph{(a).} Expanding the Appell sum geometrically and keeping the pieces of the completion that do
not decay gives the principal part of every $\widehat f_{(a,b)}$ in closed form: for $a=0$ it is
$q^{-1/24}/(2i\sin\pi b)$; for $0<a<\frac16$ it is
$-\sum_re(\frac{(2r+1)b-3ab}2)q^{-\delta(a,r)}$ over the $r$ with
$\delta(a,r)=(36a^2-12(2r+1)a+1)/24>0$; for $\frac56<a<1$ it is the analogous sum with $1-a$
and $e(\frac{(5-2r)b-3ab}2)$; for $a\in\{\frac16,\frac56\}$ a constant; and nothing for
$\frac16<a<\frac56$. Rademacher's formula for $\psi$~\cite[Thm.~3.4]{Apostol} gives
$\psi(\gamma)^{-1}e(\frac h{24k})\omega_{h,k}^{-1}=e(\frac18-\frac d{24k})$ for
$\gamma=\left(\begin{smallmatrix}h&b\\k&d\end{smallmatrix}\right)$, and with it the law of $F_u$ at
$\gamma$ turns these principal parts into those of (a), by a parity computation.

\emph{(b).} Let $P$ be the form of Theorem~\ref{thm:circle-unitary}(b) for $\rho_u^+$ with the
principal part of $F_u$. Its Kloosterman sums, paired with the projection of $e_{x_0}$ to $V_-$,
are exactly the sums over $h$ in $T_k(n)$, and its Bessel series is $\sum_kT_k(n)$ by (a). By
Theorem~\ref{thm:circle-unitary}(c), $H=F_u-P\in M_{1/2}(\rho_u^+)$. To see that $H=0$: the
function $H_{x_0}(24\tau)$ transforms like $\eta(24\tau)$ on $\Gamma_1(\operatorname{lcm}(48u^2,576))$,
so by Serre and Stark it is a combination of $\theta_{\psi,t}=\sum_m\psi(m)q^{tm^2}$, and since its
exponents are $\equiv-1\pmod{24}$, only $t$ whose squarefree part is $\equiv23\pmod{24}$ and a
product of primes $p\ge5$ dividing $u$ occur. Now $H_{x_0}|S$ is a multiple of $H_{(\alpha,0)}$,
whose exponents are $E/(24u^2)$ with $E\equiv-(u-6l)^2\pmod{24u}$, so $p\nmid E$; by Shimura's
inversion formula~\cite[Prop.~2.2]{Shimura} the $S$-transform of a theta series with $p\mid t$ has
$p\mid E$. So for each prime $p\ge5$ dividing $u$, the projection onto the exponents divisible by
$p$ annihilates $H_{x_0}|S$ but fixes the $S$-transforms of the theta series whose $t$ has squarefree
part divisible by $p$; since distinct square classes have disjoint supports, these theta series
vanish. Different theta series may involve different primes, but every remaining $t$ has such a
prime, so $H_{x_0}$ is constant, hence $0$; since $\mathrm{SL}_2(\mathbb Z)$ acts transitively on $X_u$,
$M_{1/2}(\rho_u^+)=0$. So $F_u=P$, and comparing coefficients of $q^{n-1/24}$ at $x_0$ gives (b);
the series converges by Theorem~\ref{thm:circle-unitary}(a).
\end{proof}

\subsection{The \texorpdfstring{$M_2$}{M2}-rank of overpartitions}\label{sub:circle-m2}

Let $\overline N_2(m,n)$ be the number of overpartitions of $n$ with $M_2$-rank $m$, whose
generating function is~\cite[(1.1)]{JS170600521}
\[
  \mathcal O_2(z;q)=\frac{\qp{-q}q}{\qp qq}\Bigl(1+2\sum_{n\ge1}
  \frac{(1-z)(1-z^{-1})(-1)^nq^{n^2+2n}}{(1-zq^{2n})(1-z^{-1}q^{2n})}\Bigr),
\]
and $\overline N_2(a,c;n)=\sum_{m\equiv a\,(c)}\overline N_2(m,n)$. Let $\overline P(\tau)=\qp{-q}q/\qp qq$,
with coefficients $\overline p(n)$. For $\beta\in\mathbb Q\cap(0,1)$, $\beta\ne\frac12$, and
$\zeta=e(\beta)$, put
\[
  G_\beta(\tau)=\overline P(\tau)\sum_{n\in\mathbb Z}\frac{(-1)^nq^{n^2}}{1-\zeta q^{2n}}=\sum_{n\ge0}g_\beta(n)q^n.
\]
Then $\mathcal O_2(\zeta;q)=\frac{1-\zeta}{1+\zeta}(2G_\beta-1)$, and in terms of Zwegers'
$\mu$~\cite{Zwegers}, $G_\beta=ie(-\frac\beta2)q^{-1/4}\mu(\beta,-\tau;2\tau)$: a single Appell--Lerch
sum, with no theta quotient. Averaging over $j$ gives, for odd $c\ge3$ and $n\ge1$,
\begin{align*}
  \overline N_2(a,c;n)=\frac{\overline p(n)}c+\frac2c\sum_{j=1}^{c-1}\zeta_c^{-aj}
  \frac{1-\zeta_c^j}{1+\zeta_c^j}\,g_{j/c}(n),\qquad\zeta_c=e(\tfrac1c).
\end{align*}

For odd $k$ and $0\le h<k$ with $\gcd(h,k)=1$, let $h'\in[0,k)$ with $2hh'\equiv-1\pmod k$,
$\kappa=-(2hh'+1)/k$ and $\gamma_{h,k}=\left(\begin{smallmatrix}h'&\kappa\\k&-2h\end{smallmatrix}\right)$,
and let $\psi$ be the multiplier of $\eta$, $\eta(\gamma\tau)=\psi(\gamma)(c\tau+d)^{1/2}\eta(\tau)$. Put
$a_k=\{-\beta k\}$, $b_{h,k}=\{\beta h'\}$, $\theta_k=\frac12(a_k-\frac12)^2$, $\beta'=\beta+\frac hk$, and
\[
  \Phi_{h,k}=\tfrac14-\tfrac\beta2-\tfrac h{4k}+\tfrac{\beta'}2+\tfrac{k\beta'^2h'}2
  +(\lfloor-\beta k\rfloor-h)(b_{h,k}-\tfrac12) +\tfrac12\bigl(\lfloor-\beta k\rfloor+\lfloor\beta h'\rfloor+h+\tfrac{\kappa-1}2\bigr).
\]
Let $\Lambda_k$ be the set of $\lambda=-\theta_k+E<0$ with $E=0$ (omitted if $a_k=\frac12$),
$E=ja_k$ ($j\ge1$, if $a_k>0$) or $E=j(1-a_k)$ ($j\ge1$), and, writing $b=b_{h,k}$ in this
sentence only, let $c_\lambda(h,k)$ be $-\frac i4/\sin\pi b$ ($E=0$, $a_k=0$), $\mp\frac12e(\frac b2)$
($E=0$, $a_k\lessgtr\frac12$), $-\frac12e(\frac b2+jb)$ ($E=ja_k$) or $\frac12e(\frac b2-jb)$
($E=j(1-a_k)$). Put
\[
  A_{k,\lambda}(\beta;n)=\sum_{h}^*\psi(\gamma_{h,k})^3c_\lambda(h,k)\,
  e\Bigl(\Phi_{h,k}-\frac18+\frac{\lambda h'}k-\frac{nh}k\Bigr).
\]

\begin{theorem}\label{thm:circle-m2}
Let $\beta\in\mathbb Q\cap(0,1)$, $\beta\ne\frac12$, and $n\ge1$.
\begin{enumerate}
\item[(a)] At $\tau=(h+iz)/k$, $G_\beta$ has no principal part if $k$ is even, and for odd $k$
\[
  G_\beta(\tau)=\sum_{\lambda\in\Lambda_k}\frac{\psi(\gamma_{h,k})^3c_\lambda(h,k)}{\sqrt2}
  e\Bigl(\Phi_{h,k}-\frac18+\frac{\lambda h'}k\Bigr)z^{-1/2}e^{\pi|\lambda|/(kz)}+E_{h,k}(z),
\]
with $|E_{h,k}(z)|\le C_\beta|z|^{-1/2}$ on the Farey arcs of every order $Q\ge k$.
\item[(b)] With $K=\lfloor\sqrt n\rfloor$,
\[
  g_\beta(n)=\frac1{\sqrt n}\sum_{\substack{k\le K\\k\ \mathrm{odd}}}\frac1{\sqrt k}
  \sum_{\lambda\in\Lambda_k}A_{k,\lambda}(\beta;n)\sinh\frac{2\pi\sqrt{2|\lambda|n}}k+O_\beta\bigl(n^{1/4}\bigr).
\]
\item[(c)] If $\beta=j/c$ with $c\ge3$ odd and $\gcd(j,c)=1$, the series in (b) summed over all
odd $k$, in increasing order, equals $g_\beta(n)$. Hence, with Zuckerman's formula for
$\overline p(n)$~\cite{Zuckerman}, $\overline N_2(a,c;n)$ is given by an explicit convergent series for
every odd $c\ge3$.
\end{enumerate}
\end{theorem}

For odd $c$, Zhang and Zhong~\cite{ZhangZhong} proved $\overline N_2(a,c;n)\sim\overline p(n)/c$ by
Ingham's Tauberian theorem. Only odd $k$ contribute, and if the denominator of $\beta$ is at most $11$, each odd $k$ contributes
at most one exponential.

\begin{proof}[Outline]
\emph{(a).} The formula for $\mathcal O_2$ is~\cite[Prop.~3.1]{JS170600521} with $d=2$ and
$\overline P\,\sum_n(-1)^nq^{n^2}=1$, and the $\mu$-form follows from
$\vartheta(-\tau;2\tau)=iq^{-1/4}\sum_n(-1)^nq^{n^2}$. Write $\mu=\tilde\mu-\frac i2R$ and transform
$\tilde\mu$ by $\gamma_{h,k}$ and the elliptic law~\cite[Thm.~1.11]{Zwegers}; the principal part
comes from the terms $n=0,-1$ of the Appell sum and from the terms of $R$ that do not decay. The
non-holomorphic remainder is exactly $\frac i2\int_{-h_2/k_2}^{i\infty}g(w)(-i(w+2\tau))^{-1/2}dw$,
with $g=\sum_\nu\nu(-1)^\nu e(-\nu\beta)e^{\pi i\nu^2w}$ the weight-$\frac32$ theta function
of~\cite[Def.~1.14]{Zwegers} and $h_2/k_2$ the reduced form of $2h/k$: by~\cite[Thm.~1.16]{Zwegers}
both are integrals from $-\overline T$, $T=2\tau$, and after transforming one of them, their
difference is an integral from $-\overline T$ to $-h_2/k_2$ with integrand holomorphic in $(T,w)$;
it is holomorphic in $\tau$, so its $\partial_{\overline T}$-derivative, which is the integrand at
$w=-\overline T$, vanishes on the totally real set $\{(T,-\overline T)\}$, hence identically. Since $g$ is a cusp form for a congruence
subgroup~\cite[Prop.~1.15]{Zwegers}, splitting the path at heights $k_2^{-2}$ and $1$ bounds the
integral by $\ll k^{1/2}\ll|z|^{-1/2}$ on the arcs, where $\operatorname{Re}(1/z)\ge k/2$.

\emph{(b).} This is the Hardy--Ramanujan dissection of order $Q=\lfloor\sqrt n\rfloor$: by (a) the
remainders contribute $\sum_{k\le Q}\varphi(k)\cdot k^{-1}Q^{-1/2}\ll Q^{1/2}$, and the principal parts,
completed to full circles as in~\cite[\S4]{Bringmann09}, give the Bessel terms, with
$I_{1/2}(x)=\sqrt{2/\pi x}\sinh x$.

\emph{(c).} For primitive $(x,y)$ modulo $c$, the torsion values
$e(-\frac12(a-\frac12)^2T)\tilde\mu(aT+b,\frac T2;T)$ with $T=2\tau$, and
$2^{-1/2}e(-\frac12a^2T)\tilde\mu(aT+b,\frac12;T)$ with $T=\frac\tau2$, together with the translates
of the latter by $\tau\mapsto\tau+1$, where $(a,b)=(x/c,y/c)$, span a space $V$ that is stable
under $\mathrm{Mp}_2(\mathbb Z)$ acting by monomial matrices~\cite[Thm.~1.11]{Zwegers}; this gives
$F\in H_{1/2}(\rho_V)$ with $G_\beta-\frac12$ the holomorphic part of a multiple of a component. The shadows are
combinations of $\theta_h=\sum_{r\equiv h\,(8c^2)}rq^{r^2/16c^2}$, the shadows of the Weil
representation $\rho_L$ of $L=(\mathbb Z,-8c^2xy)$; the shadow matrix has full rank (block by
block, the rows are distinct characters, separated on the translates by a parity argument), so
$\rho_V$ is isomorphic to a subrepresentation of $\rho_L$ on odd vectors. Hence $\rho_V$ is
unitarizable with $\rho_V(Z)=-i$, satisfies (H) with $k=\frac12$, and, by Shimura's transformation
law~\cite[Prop.~2.1]{Shimura} for the $\theta_h$, is trivial on $s_\theta(\Gamma(16c^2))$. Under this
isomorphism $A_{k,\lambda}(\beta;n)=-i\sqrt2\,e(\frac\beta2)S_{v_\lambda,w_0}(\frac\lambda2,n,k)$ for
$\rho_L(T)$-eigenvectors $v_\lambda$ and $w_0$, and for even $k$ these sums vanish, because the row of $\rho_V(\tilde\gamma)^{-1}$ at the component of
$G_\beta$ then points to a function with no principal part. So Theorem~\ref{thm:circle-unitary}
applies (as does~\cite[Thm.~5.1]{AA}), and the coefficients of the Poincar\'e series $P$ with the principal part of $F$ are the series over
odd $k$. The difference $F-P$ lies in
$M_{1/2}(\rho_V)$. Its $G_\beta$-component vanishes: $S$ sends it to the component of
$O_{(c-j,0)}$, whose exponents are $\equiv-(c-2j)^2/(16c^2)\pmod{\frac1{2c}}$, while by Serre and
Stark at level $16c^2$ they are $tm^2/(16c^2)$ with $t\mid64c^4$; then $tm^2\equiv-(c-2j)^2\pmod{8c}$
forces $t\equiv7\pmod8$ and $t=1$, which is impossible.
\end{proof}

\subsection{The rank at a fixed value, and Cesana's false theta quotients}\label{sub:circle-rank}

Let $N\ge2$ and let $\psi:\mathbb Z\to\mathbb C$ be odd and $2N$-periodic, with $\nu^2\bmod4N$
constant on its support. Put $\Psi[\psi]=\sum_{\nu\ge1}\psi(\nu)q^{\nu^2/4N}$ and
$\Psi[\psi]/\eta=\sum_{\hat n}\alpha_\psi(\hat n)q^{\hat n}$, and for $\nu$ in the support let
$m_\nu=\hat n+\frac1{24}-\frac{\nu^2}{4N}\in\mathbb Z$. Let $Y=\sqrt{N/6}$,
$c(y)=\frac1{24}(1-y^2/Y^2)$ and
$B_k(y)=\sqrt{c(y)/\hat n}\,I_1\bigl(4\pi\sqrt{c(y)\hat n}/k\bigr)$. Cesana's functions are
$\mathcal A_{j,N}=F_{j,N}/\eta$ with
$F_{j,N}=\sum_{n\equiv j\,(2N)}\operatorname{sgn}(n)q^{n^2/4N}=\Psi[\psi_j]$,
$\psi_j=\mathbf 1_{j\bmod2N}-\mathbf 1_{-j\bmod2N}$, and $a_{j,N}(n)$ is the coefficient of
$q^{\hat n}$, $\hat n=n+\frac{j^2}{4N}-\frac1{24}$.

\begin{theorem}\label{thm:circle-cesana}
For $\hat n>0$,
\begin{align*}
  \alpha_\psi(\hat n)=\sum_{k\ge1}\frac{2\pi}{k\sqrt{2Nk}}\sum_{0<\nu<Nk}\psi(\nu)A_k(m_\nu)\;
  \mathrm{PV}\!\!\int_{-Y}^{Y}\frac{\sin(\pi y(1-\frac\nu{Nk}))}{\sin\pi y}B_k(y)\,dy,
\end{align*}
and the series converges absolutely. In particular this holds for $a_{j,N}(n)$ for every $N\ge2$,
including $N=6M^2$, and for $n=0$ when $j>\sqrt{N/6}$.
\end{theorem}

Cesana~\cite{Cesana} proved an exact formula for $a_{j,N}(n)$, $n\ge1$, under the hypothesis
$\sqrt{N/6}\notin\mathbb Z$, which keeps the poles of the Mordell integral off the boundary of the
principal interval, and asked about the excluded family $N=6M^2$. The rank at a fixed value
needs $N=6$. For odd $a$ let $\chi_a(\nu)=(-1)^{(\nu-a)/6-1}$ if $\nu\equiv a\pmod6$ and $0$
otherwise, $\psi^{(a)}(\nu)=\frac12(\chi_a(\nu)-\chi_a(-\nu))$ (odd and $12$-periodic), and
$\hat n_a=n+\frac{a^2-1}{24}$.

\begin{theorem}\label{thm:circle-rank}
For $m\ge0$ and $n\ge1$,
\[
  N(m,n)=\sum_{a\in\{2m-1,2m+1\}}\pm\Bigl[\alpha_{\psi^{(a)}}(\hat n_a)
  +\sum_{0\le j<a/6}(-1)^jp\bigl(n+\tfrac{j(a-3j)}2\bigr)\Bigr],
\]
with sign $+$ for $a=2m-1$ and $-$ for $a=2m+1$. Replacing each $\alpha_{\psi^{(a)}}$ by the series of
Theorem~\ref{thm:circle-cesana} with $N=6$ and each $p$ by Rademacher's series, and summing over
the same $k$, gives an absolutely convergent series for $N(m,n)$. For example,
$N(0,n)=\alpha_1(n)-p(n)$, $N(1,n)=\alpha_3(n+\frac13)-\frac12\alpha_1(n)$ and
$N(2,n)=\frac12\alpha_1(n+1)-\alpha_3(n+\frac13)$, where $\alpha_b=\alpha_{\varpi_b}$ for
$\varpi_1(\nu)=\chi_{-4}(\nu)[3\nmid\nu]$ and $\varpi_3(\nu)=\chi_{-4}(\nu/3)[3\mid\nu]$.
\end{theorem}

Both $a_{j,N}(n)=\sum_{\nu\ge1}\psi_j(\nu)p(n+\frac{j^2-\nu^2}{4N})$ and
$N(m,n)=\sum_{k\ge1}(-1)^{k-1}[p(n-\frac{k(3k-1)}2-mk)-p(n-\frac{k(3k+1)}2-mk)]$ are finite sums
of partition numbers, so inserting Rademacher's series already gives single exact series in $k$,
which converge faster. What Theorems~\ref{thm:circle-cesana} and~\ref{thm:circle-rank} add is the
circle method for these mixed false modular forms on Cesana's excluded family, including $N=6$,
and the case $n=0$.

\begin{proof}[Outline of Theorem~\ref{thm:circle-cesana}]
\emph{Transformation.} At $\tau=(h+iz)/k$, split $2\Psi=\sum_n\operatorname{sgn}(n)\psi(n)q^{n^2/4N}$
into classes modulo $L=2Nk$ and apply Poisson summation to $\operatorname{sgn}(x)e^{-\pi tx^2}$,
$t=z/L$, whose Fourier transform is a principal-value Hilbert transform of a Gaussian. Regrouping
by residues and the identity
$\sum_{\lambda\bmod L}e(\frac{\lambda\nu}L)\cot\frac{\pi(y-\lambda)}L=Le^{-\pi iy(1-2\nu/L)}/\sin\pi y$,
together with Dedekind's law, give
\begin{align*}
  \frac{\Psi[\psi]}\eta\Bigl(\frac{h+iz}k\Bigr)=\frac{\omega_{h,k}e(-\frac h{24k})}{\sqrt{2Nk}\,\qp{q_1}{q_1}}
  \sum_{0<\nu<Nk}\psi(\nu)e\Bigl(\frac{h\nu^2}{4Nk}\Bigr)\,\mathrm{PV}\!\!\int_{\mathbb R}
  e^{\frac{\pi(1-y^2/Y^2)}{12kz}}\frac{\sin(\pi y(1-\frac\nu{Nk}))}{\sin\pi y}\,dy.
\end{align*}
\emph{Principal parts.} On Rademacher's path of order $Q$, with $V=1/(kz)$ and $\operatorname{Re}V=1$, write
$e^{\pi V(1-y^2/Y^2)/12}$ as $\phi_P=(e^{\pi V(1-y^2/Y^2)/12}-1)\mathbf 1_{|y|\le Y}$ plus
$\phi_E=\mathbf 1_{|y|<Y}+e^{\pi V(1-y^2/Y^2)/12}\mathbf 1_{|y|\ge Y}$. Both are continuous at $|y|=Y$
whether or not $Y$ is an integer, so no pole of $1/\sin\pi y$ ever sits at an endpoint; this is the
step that fails in~\cite{Cesana} when $Y\in\mathbb Z$. On the full Ford circle,
$\frac ik\oint(e^{2\pi c/kz}-1)e^{2\pi\hat nz/k}dz=\frac{2\pi}k\sqrt{c/\hat n}\,I_1(4\pi\sqrt{c\hat n}/k)$ for
$c>0$, while the non-principal parts $\phi_E$ and the terms of $1/\qp{q_1}{q_1}$ integrate to $0$,
so the long arcs may be replaced by full circles minus short arcs, Rademacher's weight-$0$
device~\cite{RademacherJ}. The sum over $h$ is $A_k(m_\nu)$. The principal values at interior poles
($M\ge2$) are handled by folding, with an integrable bound $\ll\log(2+|V|)$.

\emph{Error terms.} On the short arcs the sums over $h$ are complete or incomplete sums
$\sum_h^*\omega_{h,k}e((\ell h'-(\hat n+\frac1{24})h)/k)G_{h,k}(\lambda)$, with the Gauss sum
$G_{h,k}(\lambda)=\sum_{\nu\bmod2Nk}\psi(\nu)e((h\nu^2+2\lambda\nu)/4Nk)$. Write $k=k_0k_1$ with
$k_0$ supported on the primes of $6N$; evaluating the $k_1$-part of $G$ and of Rademacher's formula
for $\omega_{h,k}$~\cite[(2.1)]{BridgesBringmann}, the Jacobi symbols cancel and a classical
Kloosterman sum modulo $k_1$ remains, whose first argument has gcd $(24\hat nN,k_1)$ with $k_1$. Weil's
bound~\cite[Cor.~11.12]{IK} gives $\ll k_0k\tau(k_1)(24\hat nN,k_1)^{1/2}$, and $1+\log k$ more
for incomplete sums. With $\sum_{\lambda\bmod L}|\mathrm{PV}\!\int\phi\cot\frac{\pi(y-\lambda)}L|\ll
L\log(2BL)$ for Gaussian $\phi$ with $|\phi'|\ll B$, the error is $\ll Q^{-1/2+\varepsilon}$, and the
$k$-th term is $\ll k_0\tau(k)k^{-3/2}e^{X/k}\log k$, $X=\pi\sqrt{2\hat n/3}$. The argument follows
Bridges and Bringmann~\cite[\S4]{BridgesBringmann} and Cesana~\cite[\S4]{Cesana}.
\end{proof}

\begin{proof}[Outline of Theorem~\ref{thm:circle-rank}]
By~\cite{AtkinSD}, the generating function of $N(m,n)$ is
\[
  \frac1{\qp qq}\sum_{k\ge1}(-1)^{k-1}q^{k(3k-1)/2+mk}(1-q^k).
\]
Completing the square, $\frac{k(3k\mp1)}2+mk=\frac1{24}((6k+2m\mp1)^2-(2m\mp1)^2)$, and the
partial theta series $\sum_{k\ge1}(-1)^{k-1}q^{(6k+a)^2/24}$ is half the full theta series plus $\Psi[\psi^{(a)}]$ minus
the finitely many terms with $-a/6<k\le0$. The full theta series is a multiple of $\eta$ or $0$, so
it contributes only to $q^n$ with $n\le0$, and the finite terms give the partition numbers. Then
apply Theorem~\ref{thm:circle-cesana} to $\psi^{(a)}$, which satisfies its hypotheses with $N=6$.
\end{proof}

\subsection{Overpartition smallest parts functions}\label{sub:circle-spt}

Following~\cite{JS14025098,JS13113680}, let $\overline{\rm spt}(n)$ be the number of smallest parts in
the overpartitions of $n$ whose smallest part is not overlined, and $\overline{\rm spt}_1(n)$,
$\overline{\rm spt}_2(n)$ the same count restricted to odd and to even smallest parts:
\[
  \sum_{n\ge1}\overline{\rm spt}(n)q^n=\sum_{n\ge1}\frac{q^n}{(1-q^n)^2}\frac{\qp{-q^{n+1}}q}{\qp{q^{n+1}}q},
\]
and $\overline{\rm spt}_1$, $\overline{\rm spt}_2$ are the parts with $n$ odd and even. Let
$\mathrm{M2spt}(n)$ be the number of smallest parts in the partitions of $n$ without repeated odd
parts whose smallest part is even~\cite{ABL}, with generating function
$\sum_{n\ge1}\frac{q^{2n}}{(1-q^{2n})^2}\qp{-q^{2n+1}}{q^2}/\qp{q^{2n+2}}{q^2}$. Let
$\sum p_{\rm do}(n)q^n=\qp{-q}{q^2}/\qp{q^2}{q^2}$, let $H(n)$ be the Hurwitz class number,
$r_3(n)$ the number of representations of $n$ as a sum of three squares, $\sigma(n)$ the sum of
divisors, and $\overline p_o(n)$ the number of overpartitions of $n$ with odd rank.

\begin{theorem}\label{thm:circle-spt1}
For $n\ge1$, with $\varepsilon(n)=(-1)^n(2H(n)+\frac1{24}r_3(n))$,
\begin{align*}
  \overline{\rm spt}_2(n)&=\tfrac14\overline p_o(n)=\tfrac18\overline p(n)+\varepsilon(n),\\
  \overline{\rm spt}_1(n)&=\varepsilon(n)+\bigl(\tfrac n2+\tfrac18\bigr)\overline p(n)
    -3\sum_{k\ge1}\sigma(k)\overline p(n-2k),\\
  \overline{\rm spt}(n)&=2\varepsilon(n)+\bigl(\tfrac n2+\tfrac14\bigr)\overline p(n)
    -3\sum_{k\ge1}\sigma(k)\overline p(n-2k),\\
  \mathrm{M2spt}(n)&=(-1)^nH(8n-1)+np_{\rm do}(n)-3\sum_{k\ge1}\sigma(k)p_{\rm do}(n-2k).
\end{align*}
\end{theorem}

\begin{proof}[Outline]
With $U=\sum_{n\ge1}\frac{(-1)^nq^{n^2+n}}{(1-q^n)^2}$, $U_2=\sum_{n\ge1}\frac{(-1)^nq^{n^2+2n}}{(1-q^{2n})^2}$
and $V=\sum_{n\in\mathbb Z}\frac{(-1)^nq^{n^2+n}}{(1+q^n)^2}$, the generating functions are
$\overline P(A(q)+2U)$ and $\overline P(A(q^2)+2U_2)$ with $A(q)=\sum_{n\ge1}\sigma(n)q^n$~\cite[Cor.~2.8,
2.9]{JS14025098}, and Bringmann, Lovejoy and Osburn~\cite[(4.2), \S5]{BLO10} prove
$2U+V=\frac14-4A(q^2)$ and $2U_2+\frac12V=\frac18-A(q^2)$. Here $4\overline PV=\overline f=\sum\overline\alpha(n)q^n$
with $\overline\alpha(n)=\overline p_e(n)-\overline p_o(n)$ ($\overline p_e$ counting even rank), and $\overline\alpha(n)=-8\varepsilon(n)$ by
Bringmann and Lovejoy~\cite[Thm.~1.1]{BringmannLovejoy}. This gives $\overline{\rm spt}_2$; for
$\overline{\rm spt}$ use $q\overline P'=2\overline P(A(q)-A(q^2))$. The formula for M2spt is
Ahlgren, Bringmann and Lovejoy's~\cite[(1.16), (1.17), (5.5)]{ABL}, with $E_2(q)$ removed by
differentiating $\eta(8\tau)/\eta(16\tau)^2$.
\end{proof}

In particular $\overline p_o(n)\equiv0\pmod4$, and, since $H(n),r_3(n)\ll n^{1/2+\varepsilon}$,
Zuckerman's series for $\overline p$ gives absolutely convergent exact formulas and full asymptotic
expansions of $\overline{\rm spt}$, $\overline{\rm spt}_1$ and $\overline{\rm spt}_2$; for M2spt this
needs the corresponding series for $p_{\rm do}$, the coefficients of the eta quotient
$\eta(2\tau)/(\eta(\tau)\eta(4\tau))$ of weight $-\frac12$, which Zuckerman's
method~\cite{Zuckerman} also gives. The next two theorems are analogues of Ahlgren and Andersen's
formula for $\mathrm{spt}(n)$~\cite{AhlgrenAndersen}. For $n\ge1$ and odd $k$ let
$S_n(k)=\sum_{y\bmod k,\ 4y^2+n\equiv0\,(k)}e(y/k)$, and for $D=8n-1$ and $16\mid c$ let
$S_D(c)=\sum_{x\bmod c,\ x^2\equiv-D\,(c)}e(2x/c)$.

\begin{theorem}\label{thm:circle-spt2}
For $n\ge1$, with the sums over $k$ and $c$ taken in increasing order,
\begin{align*}
  \overline{\rm spt}_1(n)&=\frac14\sum_{k\ \mathrm{odd}}S_n(k)\sinh\frac{\pi\sqrt n}k-n\overline p(n),\\
  \mathrm{M2spt}(n)&=(-1)^n\Bigl[\frac{H(D)}2+\frac1{16}\sum_{16\mid c}S_D(c)\sinh\frac{4\pi\sqrt D}c\Bigr]
  -\frac{D\,p_{\rm do}(n)}{16}.
\end{align*}
Equivalently, with Zuckerman's sum
$\overline K_k(n)=\sum_h^*\omega_{h,k}^2\omega_{2h,k}^{-1}e(-\frac{nh}k)=\sqrt kS_n(k)$,
\[
  \overline{\rm spt}_1(n)=\frac\pi{4\sqrt2}n^{1/4}\sum_{k\ \mathrm{odd}}\frac{\overline K_k(n)}k
  \Bigl(I_{1/2}-I_{3/2}\Bigr)\Bigl(\frac{\pi\sqrt n}k\Bigr).
\]
\end{theorem}

In the first formula the class numbers cancel; in the second, half of $H(8n-1)$ survives.

\begin{proof}[Outline]
\emph{The multiplier.} Let $k$ be odd. Two transformation laws of the theta function
$\eta(\tau)^2/\eta(2\tau)=\sum_n(-1)^nq^{n^2}$ at $h/k$, one from Dedekind's law and one from
Poisson summation, give $\omega_{h,k}^2/\omega_{2h,k}=\bar\varepsilon_k(\frac hk)e(\overline{16}\,\bar h/k)$, with
$\varepsilon_k=1$ or $i$ as $k\equiv1$ or $3\pmod4$; Sali\'e's
evaluation~\cite[Lemma~12.4]{IK} then gives $\overline K_k(n)=\sqrt kS_n(k)$.

\emph{Modularity.} The form $\overline h=(2E_2(2\tau)-E_2(\tau))\overline P$ is weakly holomorphic of
weight $\frac32$ on $\Gamma_0(2)$ with the multiplier $\nu$ of $\overline P$, with a pole only at the
cusp $0$, and $\overline{\rm spt}_1(n)=\frac18(c_{\overline h}(n)-\overline\alpha(n))-n\overline p(n)$. This is~\cite[(4.5)]{ABL}
in our normalization: Ahlgren, Bringmann and Lovejoy also count overpartitions whose smallest part
is overlined, which doubles $\overline{\rm spt}_1$.
The completion $\widehat{\overline f}=\overline f-4N_H$~\cite{BringmannLovejoy} is
$\Phi(\tau+\frac12)$, $\Phi=-16\widehat{\mathcal H}-\frac13\theta^3$, with $\widehat{\mathcal H}$
Zagier's class number series~\cite{HirzebruchZagier}. Its law under the Weil representation of the
lattice $(\mathbb Z,2x^2)$~\cite[\S2, \S5]{EichlerZagier} and $r_3(n)=12(H(4n)-2H(n))$ give
$\widehat{\mathcal H}|W_4=-\widehat{\mathcal H}-\frac1{24}\theta^3$; conjugating
$\left(\begin{smallmatrix}1&0\\2&1\end{smallmatrix}\right)$ by $\tau\mapsto\tau+\frac12$ to
$w\mapsto1-\frac1{4w}$ shows that $\widehat{\overline f}$ is modular on $\Gamma_0(2)$ with
multiplier $\nu$.

\emph{Poincar\'e series.} Let $P(\tau,s)$ be the weight-$\frac32$ Maass--Poincar\'e series for
$(\Gamma_0(2),\nu)$ at the cusp $0$ with index $-\frac1{16}$. It continues to $s=\frac34$ with no
pole~\cite{Fay,Hejhal}, since an eigenvalue $\frac3{16}$ of the weight-$\frac32$ Laplacian would
come from $S_{3/2}(\Gamma_0(2),\nu)$, and $M_{3/2}(\Gamma_0(2),\nu)=0$: for $F$ in it,
$F/\overline P$ lies in $M_2(\Gamma_0(2))$ and vanishes at $0$, while $M_2(\Gamma_0(2))$ is spanned by
$2E_2(2\tau)-E_2(\tau)$, which does not. Its coefficients are the Zuckerman sums,
$2\sum_{k\ \mathrm{odd}}S_n(k)\sinh(\pi\sqrt n/k)$ at $s=\frac34$. The limit $s\to\frac34$ may be
taken termwise~\cite[\S5]{AhlgrenAndersen} once $\sum_{k\le x,\ k\ \mathrm{odd}}S_n(k)/\sqrt k\ll
x^{1/2-\delta}$. By the Sali\'e form~\cite[Thm.~2.1]{AAW} of the Kloosterman sums of the Weil
representation of $L=(\mathbb Z,-8xy)$,
$\sum_{\alpha\in\{\frac18,\frac78\}}[S_{\alpha,0}-S_{\alpha,\frac12}](1,-16n,c)=\sqrt{2c}\,S_n(c)$ for
odd $c$ and $0$ for even $c$, and~\cite[Cor.~5.2]{AA} gives the bound.

\emph{Identification.} $F=\overline h-\widehat{\overline f}-P(\cdot,\frac34)$ is harmonic for
$(\Gamma_0(2),\nu)$ with no principal part; the cusp $0$ is irregular and the constant terms at
$\infty$ cancel, so the Bruinier--Funke pairing~\cite{BruinierFunke} gives $\xi F=0$ and
$F\in M_{3/2}(\Gamma_0(2),\nu)=0$. This is the first formula. For the second apply $W_{16}$:
$\overline h|W_{16}=\sqrt8\,\overline g$ with $\overline g=E(8\tau)\eta(8\tau)/\eta(16\tau)^2$~\cite[(4.7)]{ABL},
$\widehat{\overline f}|W_{16}=16\sqrt2\,\widehat{\mathrm{M2}}_H$ (both sides are modular on
$W_{16}^{-1}\Gamma_0(2)W_{16}$ with proportional shadows, and $M_{3/2}(\Gamma_0(2),\nu)=0$), and
$P|W_{16}$ is the Poincar\'e series at $\infty$ of $\Gamma_0(16)$, whose Kloosterman sums are
$\frac{1-i}2\sqrt c\,S_D(c)$ by Kohnen's evaluation~\cite{Kohnen}. This gives
$[\overline g]_{q^D}=8H(D)-\sum_{16\mid c}S_D(c)\sinh(4\pi\sqrt D/c)$, and the identity
of~\cite{ABL} for M2spt completes the proof. Here the termwise limit $s\to\frac34$ needs
$\sum_{16\mid c\le x}S_D(c)/\sqrt c\ll x^{1/2-\delta}$; this follows from Ahlgren and Andersen's
Proposition~7~\cite{AhlgrenAndersen} for $\Gamma_0(16)$, weight $-\frac12$, the conjugate of the
multiplier of $\overline g$ and $m=1$, whose term with $s_j=\frac34$ vanishes because the
corresponding eigenfunctions have Fourier modes of one sign (or from~\cite[Cor.~5.2]{AA}
and~\cite[Thm.~2.1]{AAW}, as above).
\end{proof}

\subsection{An overpartition function of Bringmann, Cossaboom and Craig}\label{sub:circle-bcc}

With Ramanujan's third-order mock theta function $\phi$, let
\[
  F(q)=\overline P(q^2)\,\phi(q)=\sum_{n\ge0}c(n)q^n,\qquad \phi(q)=\sum_{n\ge0}\frac{q^{n^2}}{(-q^2;q^2)_n}.
\]
Bringmann, Cossaboom and Craig~\cite[Thm.~1.2(1)]{BCC} show that $F$ generates one of their
counts of overpartitions with parts separated by parity, and ask for the asymptotics of these
counts~\cite[\S5]{BCC}. Let $f(q)=\sum_{n\ge0}q^{n^2}/(-q;q)_n^2$,
$\xi=\eta(4\tau)/\eta(2\tau)^2$ and $g_2=q^{1/24}\eta(\tau)^3\eta(4\tau)/\eta(2\tau)^4$. By Watson's
relation $2\phi(-q)-f(q)=\qp qq^2/(\qp{-q}q\qp{q^2}{q^2})$~\cite{Watson},
\[
  G(q):=F(-q)=\tfrac12\xi f+\tfrac12g_2,
\]
so $(-1)^nc(n)$ are the coefficients of a mixed mock modular form of weight $0$. Let $b_k=\frac1{16}$,
$\frac14$, $0$ for $k$ odd, $k\equiv2\pmod4$, $4\mid k$, and define $C_\xi(h,k)$, $C_{g_2}(h,k)$
by $\xi(\frac{h+iz}k)\sim C_\xi z^{1/2}e^{\pi b_k/(kz)}$ and, for even $k$,
$g_2(\frac{h+iz}k)\sim C_{g_2}e^{\pi b'_k/(kz)}$ as $z\to0^+$, with $b'_k=\frac13$ or $\frac1{12}$ as
$k\equiv2\pmod4$ or $4\mid k$; both are explicit by Dedekind's law. For
even $k$ put $C_f(h,k)=(-1)^{k/2+1}e^{\pi i(h'/2-3h'k/4)}\omega_{h,k}$, the constant of Andrews'
transformation of $f$, and for $4\mid k$ put $D_{h,k}=C_\xi C_f+C_{g_2}$. Let $n'=n-\frac1{24}$, and
\begin{align*}
  K_k(\nu,n)&=(-1)^\nu\sum_h^*C_\xi(h,k)\,\omega_{h,k}\,e\Bigl(\frac{h'(\nu-3\nu^2)}{2k}-\frac{nh}k\Bigr),\qquad
  K^C_k(n)=\sum_h^*D_{h,k}e\Bigl(-\frac{nh}k\Bigr),\\
  \mathcal I_{b,k,\nu}&=\int_{-1}^1\frac{\sqrt{1-w^2}\,I_1\bigl(\frac{2\pi}k\sqrt{2bn'(1-w^2)}\bigr)}
  {\cosh\bigl(\frac{\pi i(\nu-1/6)}k-\frac\pi k\sqrt{b/3}\,w\bigr)}\,dw.
\end{align*}
For $4\nmid k$ let $T_k(n)=\frac{2\pi b_k}{k^2\sqrt{6n'}}\sum_{\nu\bmod k}K_k(\nu,n)\mathcal I_{b_k,k,\nu}$,
and for $4\mid k$ let $T_k(n)=\frac{\pi K^C_k(n)}{k\sqrt{24n-1}}I_1\bigl(\frac{\pi\sqrt{24n-1}}{6k}\bigr)$.

\begin{theorem}\label{thm:circle-bcc}
\begin{enumerate}
\item[(a)] For some $C$,
\[
  c(n)=\frac{3+(-1)^n}{12n}e^{\pi\sqrt{n/2}}\bigl(1+O(n^{-1/2})\bigr),\qquad (-1)^nc(n)=T_1(n)+T_2(n)+O\bigl(n^Ce^{\pi\sqrt{n/18}}\bigr).
\]
\item[(b)] For $n\ge1$, $(-1)^nc(n)=\sum_{k\ge1}T_k(n)$, and the series converges absolutely.
\end{enumerate}
\end{theorem}

The ratio $2:1$ between even and odd $n$ reflects $\phi(1^-)=2$ and $\phi(-1^+)=\frac23$. The
convolution $c(n)=\sum_m\overline p(m)a_\phi(n-2m)$ with the exact formulas for $\overline p$ and for
the coefficients $a_\phi$ of $\phi$~\cite{AA} is a double sum whose inner series converges only
conditionally; Theorem~\ref{thm:circle-bcc}(b) is a single absolutely convergent series. The
method is that of Bringmann and Mahlburg~\cite{BringmannMahlburg} and Bridges and
Bringmann~\cite{BridgesBringmann}, as carried out for related functions by
Mauth~\cite{Mauth} and Rausch~\cite{Rausch}.

\begin{proof}[Outline]
\emph{Transformation.} At $\tau=(h+iz)/k$, $\xi$ and $g_2$ transform by Dedekind's law, and $f$ by
Andrews' theorems~\cite[Thms.~2.1, 2.2]{Andrews66}: a multiple of $z^{-1/2}e^{\pi(1/z-z)/12k}f(q_1)$
($k$ even) or of $z^{-1/2}e^{-2\pi/(3kz)}\omega(q_1^{1/2})$ ($k$ odd), plus
$\frac2k\omega_{h,k}z^{1/2}e^{-\pi z/12k}\sum_{\nu\bmod k}(-1)^\nu e(\frac{h'(\nu-3\nu^2)}{2k})I_{k,\nu}(z)$,
with the Mordell integral
$I_{k,\nu}(z)=\int_{\mathbb R}e^{-3\pi zx^2/k}/\cosh(\frac{\pi i(\nu-1/6)}k-\frac{\pi zx}k)\,dx$.
For odd $k$ the principal part of $G$ is $\xi$ times the Mordell part, with $b_k=\frac1{16}$. For
$k\equiv2\pmod4$, $\xi$ times the Mordell part gives the principal part with $b_k=\frac14$, while
the terms $e^{\pi/(3kz)}$ of $\frac12\xi f$ and $\frac12g_2$ cancel: by Rademacher's formula for
$\omega_{h,k}$, $\omega_{h,2m}^4=(-1)^{1+h'(1-3m)/2}\omega_{h,m}^2$ for odd $m$ and $h$, which is
$C_\xi C_f+C_{g_2}=0$. For $4\mid k$ the principal part is
$\frac12D_{h,k}e^{\pi/(12kz)-\pi z/(12k)}$: $\phi$ is singular at every root of unity whose order is
divisible by $4$ ($\pm i$ for $k=4$).

\emph{Main terms.} Rotating the Mordell integral,
\[
  ze^{\pi b/(kz)}I_{k,\nu}(z)=\sqrt{\frac b3}\int_{\mathbb R}
  \frac{e^{\pi b(1-w^2)/(kz)}\,dw}{\cosh(\frac{\pi i(\nu-1/6)}k-\frac\pi k\sqrt{b/3}\,w)};
\]
the part $|w|\le1$ is principal. With $r=\frac b2(1-w^2)$, integration over the full circle gives
\[
  \frac ik\oint e^{\frac{2\pi r}{kz}+\frac{2\pi n'z}k}\,dz=\frac{2\pi}k\sqrt{\frac r{n'}}\,
  I_1\Bigl(\frac{4\pi}k\sqrt{rn'}\Bigr).
\]
Collecting the constants into $K_k$ and $K^C_k$
gives $T_k(n)$. The kernels have no real poles, so no principal values are needed.

\emph{Kloosterman sums.} Every multiplier $M(h,k)$ that occurs is a product of eta multipliers,
$\omega_{h,k}$, $C_f$ and Andrews' constant. Writing $k=k_0k_1$ with $k_0$ the $\{2,3\}$-part,
Rademacher's formula (invariant under the choice of integer lifts of $h,h'$) factors
$M(h,k)=U_M(h\bmod k_0)\,e((\overline{24k_0}h+\beta_Mh')/k_1)$ with $|U_M|\le2$, so the twisted
sums $\sum_h^*M(h,k)e((Bh'-nh)/k)$ are at most $2k_0^{1/2}\tau(k)\gcd(24n-1,k)^{1/2}k^{1/2}$, by Weil's
bound, uniformly in $B$; incomplete sums cost a factor $\log(4k)$, by Estermann's device as written
out in the proof of~\cite[Cor.~2.6]{Rausch}. In particular
$|T_k(n)|\ll_nk_0^{1/2}k^{-3/2+\varepsilon}$.

\emph{Error terms.} On the arcs, $\operatorname{Re}(1/z)\ge k/2$; the non-principal Mordell integrals
are bounded by Bringmann and Mahlburg's Lemma~3.1~\cite{BringmannMahlburg}, the tails of the eta
quotients and of $f(q_1)$ and $\omega(q_1^{1/2})$ decay, and splitting along the Farey
sub-intervals as in~\cite[\S4]{Mauth} and~\cite[\S4]{Rausch} gives, for the Farey dissection of
order $Q$, a total error $\ll Q^{-1/2+\varepsilon}$, which tends to $0$ as $Q\to\infty$; this is (b). For (a), trivial bounds suffice: $|T_k(n)|\ll n^Ce^{2\pi\sqrt{2b_kn}/k}$ for $4\nmid k$ and
$\ll n^Ce^{\pi\sqrt{24n}/(6k)}$ for $4\mid k$, at most $n^Ce^{\pi\sqrt{n/18}}$ for $k\ge3$, and Laplace's method with Sonine's integral at $w=0$, where
$K_1(0,n)=1$, $\operatorname{sech}\frac{\pi i}6=\frac2{\sqrt3}$ and
$K_2(0,n)=K_2(1,n)=(-1)^n/\sqrt2$, gives $T_1(n)\sim e^{\pi\sqrt{n/2}}/(12n)$ and
$(-1)^nT_2(n)\sim3e^{\pi\sqrt{n/2}}/(12n)$.
\end{proof}

\section{Implementation and availability}\label{sec:availability}

Our calculations and code base are freely available at \url{https://github.com/chrisjenningsshaffer/cue_series}.
All results are reproducible and formalized in Lean.
While everyone is welcome to use our code, we do not actually recommend doing so.
Anyone can just as easily ask a current AI model to create a similar repository from scratch.
The code repository and written proofs were constructed entirely by Claude Opus 5.5.

\appendix

\makeatletter
\@addtoreset{table}{section}
\makeatother
\renewcommand{\thetable}{\thesection.\arabic{table}}

\section{Supplementary tables}\label{app:tables}


In every table of this appendix the group is the one the proof runs on, $\Gamma_1(L)$, and orders are
in its local parameter at each cusp. The lower bound for the order of a combination at a
cusp is the least order among its monomials. The valence bound is minus the sum of these
lower bounds over all cusps other than $\infty$, positive ones included, which is the
convention of our proofs; the proof requires the coefficients from the
lower bound at $\infty$ through the valence bound to vanish. Each combination was then
expanded further, to at least $61$ coefficients and at least twice the number required,
from the series of the basic functions. All of this was recomputed by our code (Section~\ref{sec:availability}).
We write $\qp{a,b}{q} = \qp{a}{q}\qp{b}{q}$, and $\eta_{\delta,g}$ for the generalized
Dedekind eta function $q^{\delta P_2(g/\delta)/2}\qp{q^g,q^{\delta-g}}{q^\delta}$.
{\footnotesize\setlength{\tabcolsep}{2.5pt}
\begin{longtable}{@{}lrrrrrrrrrrrr@{}}
\caption{Proof data for Theorem~\ref{thm:level7deg2} on $\Gamma_1(14)$, which has
index $72$ in $\mathrm{PSL}_2(\mathbb Z)$ and $12$ cusps. Orders are in the local
parameter at each cusp; the widths sum to $72$.}
\label{tab:level7deg2}\\
\toprule
\endfirsthead
\multicolumn{13}{@{}l}{\emph{Table~\ref{tab:level7deg2}, continued}} \\
\toprule
\endhead
\multicolumn{13}{r@{}}{\emph{continued on the next page}} \\
\endfoot
\endlastfoot
cusp & $0$ & $1/2$ & $1/3$ & $1/4$ & $1/5$ & $1/6$ & $1/7$ & $2/7$ & $3/7$ & $3/14$ & $5/14$ & $\infty$ \\
\midrule
width & $14$ & $7$ & $14$ & $7$ & $14$ & $7$ & $2$ & $2$ & $2$ & $1$ & $1$ & $1$ \\
$\operatorname{ord} u$ & $0$ & $0$ & $0$ & $0$ & $0$ & $0$ & $-2$ & $0$ & $2$ & $1$ & $0$ & $-1$ \\
$\operatorname{ord} v$ & $0$ & $0$ & $0$ & $0$ & $0$ & $0$ & $0$ & $1$ & $-1$ & $2$ & $0$ & $-2$ \\
$\operatorname{ord} P(u,v) \ge$ & $0$ & $0$ & $0$ & $0$ & $0$ & $0$ & $-6$ & $0$ & $-1$ & $2$ & $0$ & $-7$ \\
\bottomrule
\end{longtable}
\vspace{-\LTpost}\begin{center}
\begin{tabular}{@{}l@{}}
Valence bound: a nonzero $P(u,v)$ has order at most $6+1-2 = 5$ at $\infty$. \\
Required: the coefficients of $q^{-7},\dots,q^{5}$ vanish (13 coefficients). \\
Checked: every coefficient through $q^{53}$ vanishes (61 coefficients).
\end{tabular}
\end{center}
}

{\footnotesize\setlength{\tabcolsep}{2.5pt}
\begin{longtable}{@{}lrrrrrrrrrrrr@{}}
\caption{Proof data for Theorem~\ref{thm:level7deg3} on $\Gamma_1(21)$, which has
index $192$ in $\mathrm{PSL}_2(\mathbb Z)$ and $24$ cusps. Orders are in the local
parameter at each cusp; the widths sum to $192$.}
\label{tab:level7deg3}\\
\toprule
\endfirsthead
\multicolumn{13}{@{}l}{\emph{Table~\ref{tab:level7deg3}, continued}} \\
\toprule
\endhead
\multicolumn{13}{r@{}}{\emph{continued on the next page}} \\
\endfoot
\endlastfoot
cusp & $0$ & $1/2$ & $1/3$ & $2/3$ & $1/4$ & $1/5$ & $1/6$ & $5/6$ & $1/7$ & $2/7$ & $3/7$ & $4/7$ \\
\midrule
width & $21$ & $21$ & $7$ & $7$ & $21$ & $21$ & $7$ & $7$ & $3$ & $3$ & $3$ & $3$ \\
$\operatorname{ord} u$ & $0$ & $0$ & $0$ & $0$ & $0$ & $0$ & $0$ & $0$ & $-3$ & $0$ & $3$ & $3$ \\
$\operatorname{ord} v$ & $0$ & $0$ & $0$ & $0$ & $0$ & $0$ & $0$ & $0$ & $1$ & $-1$ & $0$ & $0$ \\
$\operatorname{ord} P(u,v) \ge$ & $0$ & $0$ & $0$ & $0$ & $0$ & $0$ & $0$ & $0$ & $-9$ & $-4$ & $0$ & $0$ \\
\midrule
cusp & $5/7$ & $6/7$ & $1/8$ & $1/9$ & $2/9$ & $1/10$ & $2/21$ & $4/21$ & $5/21$ & $8/21$ & $10/21$ & $\infty$ \\
\midrule
width & $3$ & $3$ & $21$ & $7$ & $7$ & $21$ & $1$ & $1$ & $1$ & $1$ & $1$ & $1$ \\
$\operatorname{ord} u$ & $0$ & $-3$ & $0$ & $0$ & $0$ & $0$ & $0$ & $1$ & $0$ & $-1$ & $1$ & $-1$ \\
$\operatorname{ord} v$ & $-1$ & $1$ & $0$ & $0$ & $0$ & $0$ & $0$ & $3$ & $0$ & $-3$ & $3$ & $-3$ \\
$\operatorname{ord} P(u,v) \ge$ & $-4$ & $-9$ & $0$ & $0$ & $0$ & $0$ & $0$ & $3$ & $0$ & $-13$ & $3$ & $-13$ \\
\bottomrule
\end{longtable}
\vspace{-\LTpost}\begin{center}
\begin{tabular}{@{}l@{}}
Valence bound: a nonzero $P(u,v)$ has order at most $39-6 = 33$ at $\infty$. \\
\quad (cusps other than $\infty$: negative bounds $-39$ in all, positive $6$) \\
Required: the coefficients of $q^{-13},\dots,q^{33}$ vanish (47 coefficients). \\
Checked: every coefficient through $q^{80}$ vanishes (94 coefficients).
\end{tabular}
\end{center}
}

{\footnotesize\setlength{\tabcolsep}{2.5pt}
\begin{longtable}{@{}lrrrrrrrrrrrrrrrr@{}}
\caption{Proof data for Theorem~\ref{thm:level7deg5} on $\Gamma_1(35)$, which has
index $576$ in $\mathrm{PSL}_2(\mathbb Z)$ and $48$ cusps. Orders are in the local
parameter at each cusp; the widths sum to $576$.}
\label{tab:level7deg5}\\
\toprule
\endfirsthead
\multicolumn{17}{@{}l}{\emph{Table~\ref{tab:level7deg5}, continued}} \\
\toprule
\endhead
\multicolumn{17}{r@{}}{\emph{continued on the next page}} \\
\endfoot
\endlastfoot
cusp & $0$ & $1/2$ & $1/3$ & $1/4$ & $1/5$ & $2/5$ & $3/5$ & $4/5$ & $1/6$ & $1/7$ & $2/7$ & $3/7$ & $4/7$ & $5/7$ & $6/7$ & $1/8$ \\
\midrule
width & $35$ & $35$ & $35$ & $35$ & $7$ & $7$ & $7$ & $7$ & $35$ & $5$ & $5$ & $5$ & $5$ & $5$ & $5$ & $35$ \\
$\operatorname{ord} u$ & $0$ & $0$ & $0$ & $0$ & $0$ & $0$ & $0$ & $0$ & $0$ & $-5$ & $0$ & $5$ & $5$ & $0$ & $-5$ & $0$ \\
$\operatorname{ord} v$ & $0$ & $0$ & $0$ & $0$ & $0$ & $0$ & $0$ & $0$ & $0$ & $0$ & $1$ & $-1$ & $-1$ & $1$ & $0$ & $0$ \\
$\operatorname{ord} P(u,v) \ge$ & $0$ & $0$ & $0$ & $0$ & $0$ & $0$ & $0$ & $0$ & $0$ & $-30$ & $0$ & $-1$ & $-1$ & $0$ & $-30$ & $0$ \\
\midrule
cusp & $1/9$ & $1/10$ & $3/10$ & $7/10$ & $9/10$ & $1/11$ & $1/12$ & $1/13$ & $1/14$ & $3/14$ & $5/14$ & $9/14$ & $11/14$ & $13/14$ & $1/15$ & $2/15$ \\
\midrule
width & $35$ & $7$ & $7$ & $7$ & $7$ & $35$ & $35$ & $35$ & $5$ & $5$ & $5$ & $5$ & $5$ & $5$ & $7$ & $7$ \\
$\operatorname{ord} u$ & $0$ & $0$ & $0$ & $0$ & $0$ & $0$ & $0$ & $0$ & $-5$ & $5$ & $0$ & $0$ & $5$ & $-5$ & $0$ & $0$ \\
\bottomrule
\end{longtable}
\vspace{-\LTpost}\begin{center}
\begin{tabular}{@{}l@{}}
Valence bound: a nonzero $P(u,v)$ has order at most $217-20 = 197$ at $\infty$. \\
\quad (cusps other than $\infty$: negative bounds $-217$ in all, positive $20$) \\
Required: the coefficients of $q^{-31},\dots,q^{197}$ vanish (229 coefficients). \\
Checked: every coefficient through $q^{426}$ vanishes (458 coefficients).
\end{tabular}
\end{center}
}

{\footnotesize\setlength{\tabcolsep}{2.5pt}
\begin{longtable}{@{}lrrrrrrrrrrrrrrrr@{}}
\caption{Theorem~\ref{thm:level9deg2}; $\Gamma_1(18)$, index $108$, $16$ cusps.}
\label{tab:level9deg2}\\
\toprule
\endfirsthead
\multicolumn{17}{@{}l}{\emph{Table~\ref{tab:level9deg2}, continued}} \\
\toprule
\endhead
\multicolumn{17}{r@{}}{\emph{continued on the next page}} \\
\endfoot
\endlastfoot
cusp & $0$ & $1/2$ & $1/3$ & $2/3$ & $1/4$ & $1/5$ & $1/6$ & $5/6$ & $1/7$ & $1/8$ & $1/9$ & $2/9$ & $4/9$ & $5/18$ & $7/18$ & $\infty$ \\
\midrule
width & $18$ & $9$ & $6$ & $6$ & $9$ & $18$ & $3$ & $3$ & $18$ & $9$ & $2$ & $2$ & $2$ & $1$ & $1$ & $1$ \\
$\operatorname{ord} u$ & $0$ & $0$ & $0$ & $0$ & $0$ & $0$ & $0$ & $0$ & $0$ & $0$ & $-2$ & $0$ & $2$ & $1$ & $0$ & $-1$ \\
$\operatorname{ord} v$ & $0$ & $0$ & $0$ & $0$ & $0$ & $0$ & $0$ & $0$ & $0$ & $0$ & $0$ & $1$ & $-1$ & $2$ & $0$ & $-2$ \\
$\operatorname{ord} P(u,v) \ge$ & $0$ & $0$ & $0$ & $0$ & $0$ & $0$ & $0$ & $0$ & $0$ & $0$ & $-6$ & $0$ & $-1$ & $2$ & $0$ & $-7$ \\
\bottomrule
\end{longtable}
\vspace{-\LTpost}\begin{center}
\begin{tabular}{@{}l@{}}
Valence bound $5$; required $q^{-7},\dots,q^{5}$ (13); checked through $q^{53}$ (61).
\end{tabular}
\end{center}
}

{\footnotesize\setlength{\tabcolsep}{2.5pt}
\begin{longtable}{@{}lrrrrrrrrrrrrrrr@{}}
\caption{Theorem~\ref{thm:level9deg3}; $\Gamma_1(27)$, index $324$, $30$ cusps.}
\label{tab:level9deg3}\\
\toprule
\endfirsthead
\multicolumn{16}{@{}l}{\emph{Table~\ref{tab:level9deg3}, continued}} \\
\toprule
\endhead
\multicolumn{16}{r@{}}{\emph{continued on the next page}} \\
\endfoot
\endlastfoot
cusp & $0$ & $1/2$ & $1/3$ & $2/3$ & $1/4$ & $1/5$ & $1/6$ & $5/6$ & $1/7$ & $1/8$ & $1/9$ & $2/9$ & $4/9$ & $5/9$ & $7/9$ \\
\midrule
width & $27$ & $27$ & $9$ & $9$ & $27$ & $27$ & $9$ & $9$ & $27$ & $27$ & $3$ & $3$ & $3$ & $3$ & $3$ \\
$\operatorname{ord} u$ & $0$ & $0$ & $0$ & $0$ & $0$ & $0$ & $0$ & $0$ & $0$ & $0$ & $-3$ & $0$ & $3$ & $3$ & $0$ \\
$\operatorname{ord} v$ & $0$ & $0$ & $0$ & $0$ & $0$ & $0$ & $0$ & $0$ & $0$ & $0$ & $0$ & $0$ & $0$ & $0$ & $0$ \\
$\operatorname{ord} P(u,v) \ge$ & $0$ & $0$ & $0$ & $0$ & $0$ & $0$ & $0$ & $0$ & $0$ & $0$ & $-9$ & $0$ & $0$ & $0$ & $0$ \\
\midrule
cusp & $8/9$ & $1/10$ & $1/11$ & $1/12$ & $5/12$ & $1/13$ & $2/27$ & $4/27$ & $5/27$ & $7/27$ & $8/27$ & $10/27$ & $11/27$ & $13/27$ & $\infty$ \\
\midrule
width & $3$ & $27$ & $27$ & $9$ & $9$ & $27$ & $1$ & $1$ & $1$ & $1$ & $1$ & $1$ & $1$ & $1$ & $1$ \\
$\operatorname{ord} u$ & $-3$ & $0$ & $0$ & $0$ & $0$ & $0$ & $0$ & $1$ & $1$ & $0$ & $-1$ & $-1$ & $0$ & $1$ & $-1$ \\
$\operatorname{ord} v$ & $0$ & $0$ & $0$ & $0$ & $0$ & $0$ & $0$ & $3$ & $3$ & $0$ & $-3$ & $-3$ & $0$ & $3$ & $-3$ \\
$\operatorname{ord} P(u,v) \ge$ & $-9$ & $0$ & $0$ & $0$ & $0$ & $0$ & $0$ & $3$ & $3$ & $0$ & $-9$ & $-9$ & $0$ & $3$ & $-9$ \\
\bottomrule
\end{longtable}
\vspace{-\LTpost}\begin{center}
\begin{tabular}{@{}l@{}}
Valence bound $27$; required $q^{-9},\dots,q^{27}$ (37); checked through $q^{64}$ (74).
\end{tabular}
\end{center}
}

{\footnotesize\setlength{\tabcolsep}{2.5pt}
\begin{longtable}{@{}lrrrrrrrrrrrrr@{}}
\caption{Theorem~\ref{thm:level9deg5}; $\Gamma_1(45)$, index $864$, $64$ cusps.}
\label{tab:level9deg5}\\
\toprule
\endfirsthead
\multicolumn{14}{@{}l}{\emph{Table~\ref{tab:level9deg5}, continued}} \\
\toprule
\endhead
\multicolumn{14}{r@{}}{\emph{continued on the next page}} \\
\endfoot
\endlastfoot
cusp & $0$ & $1/2$ & $1/3$ & $2/3$ & $1/4$ & $1/5$ & $2/5$ & $3/5$ & $4/5$ & $1/6$ & $5/6$ & $1/7$ & $1/8$ \\
\midrule
width & $45$ & $45$ & $15$ & $15$ & $45$ & $9$ & $9$ & $9$ & $9$ & $15$ & $15$ & $45$ & $45$ \\
$\operatorname{ord} u$ & $0$ & $0$ & $0$ & $0$ & $0$ & $0$ & $0$ & $0$ & $0$ & $0$ & $0$ & $0$ & $0$ \\
$\operatorname{ord} v$ & $0$ & $0$ & $0$ & $0$ & $0$ & $0$ & $0$ & $0$ & $0$ & $0$ & $0$ & $0$ & $0$ \\
$\operatorname{ord} P(u,v) \ge$ & $0$ & $0$ & $0$ & $0$ & $0$ & $0$ & $0$ & $0$ & $0$ & $0$ & $0$ & $0$ & $0$ \\
\midrule
cusp & $1/9$ & $2/9$ & $4/9$ & $5/9$ & $7/9$ & $8/9$ & $1/10$ & $3/10$ & $7/10$ & $9/10$ & $1/11$ & $1/12$ & $5/12$ \\
\midrule
width & $5$ & $5$ & $5$ & $5$ & $5$ & $5$ & $9$ & $9$ & $9$ & $9$ & $45$ & $15$ & $15$ \\
$\operatorname{ord} u$ & $-5$ & $0$ & $5$ & $5$ & $0$ & $-5$ & $0$ & $0$ & $0$ & $0$ & $0$ & $0$ & $0$ \\
\bottomrule
\end{longtable}
\vspace{-\LTpost}\begin{center}
\begin{tabular}{@{}l@{}}
Valence bound $197$; required $q^{-31},\dots,q^{197}$ (229); checked through $q^{426}$ (458).
\end{tabular}
\end{center}
}

{\footnotesize\setlength{\tabcolsep}{2.5pt}
\begin{longtable}{@{}lrrrrrrrrrr@{}}
\caption{Theorem~\ref{thm:level11deg2}; $\Gamma_1(22)$, index $180$, $20$ cusps.}
\label{tab:level11deg2}\\
\toprule
\endfirsthead
\multicolumn{11}{@{}l}{\emph{Table~\ref{tab:level11deg2}, continued}} \\
\toprule
\endhead
\multicolumn{11}{r@{}}{\emph{continued on the next page}} \\
\endfoot
\endlastfoot
cusp & $0$ & $1/2$ & $1/3$ & $1/4$ & $1/5$ & $1/6$ & $1/7$ & $1/8$ & $1/9$ & $1/10$ \\
\midrule
width & $22$ & $11$ & $22$ & $11$ & $22$ & $11$ & $22$ & $11$ & $22$ & $11$ \\
$\operatorname{ord} u$ & $0$ & $0$ & $0$ & $0$ & $0$ & $0$ & $0$ & $0$ & $0$ & $0$ \\
$\operatorname{ord} v$ & $0$ & $0$ & $0$ & $0$ & $0$ & $0$ & $0$ & $0$ & $0$ & $0$ \\
$\operatorname{ord} P(u,v) \ge$ & $0$ & $0$ & $0$ & $0$ & $0$ & $0$ & $0$ & $0$ & $0$ & $0$ \\
\midrule
cusp & $1/11$ & $2/11$ & $3/11$ & $4/11$ & $5/11$ & $3/22$ & $5/22$ & $7/22$ & $9/22$ & $\infty$ \\
\midrule
width & $2$ & $2$ & $2$ & $2$ & $2$ & $1$ & $1$ & $1$ & $1$ & $1$ \\
$\operatorname{ord} u$ & $-2$ & $-2$ & $0$ & $2$ & $2$ & $0$ & $1$ & $1$ & $-1$ & $-1$ \\
$\operatorname{ord} v$ & $-1$ & $1$ & $1$ & $0$ & $-1$ & $0$ & $2$ & $2$ & $-2$ & $-2$ \\
$\operatorname{ord} P(u,v) \ge$ & $-14$ & $-10$ & $0$ & $0$ & $-4$ & $0$ & $4$ & $4$ & $-13$ & $-13$ \\
\bottomrule
\end{longtable}
\vspace{-\LTpost}\begin{center}
\begin{tabular}{@{}l@{}}
Valence bound $33$; required $q^{-13},\dots,q^{33}$ (47); checked through $q^{80}$ (94).
\end{tabular}
\end{center}
}

{\footnotesize\setlength{\tabcolsep}{2.5pt}
\begin{longtable}{@{}lrrrrrrrrrrrr@{}}
\caption{Theorem~\ref{thm:level13deg2}; $\Gamma_1(26)$, index $252$, $24$ cusps.}
\label{tab:level13deg2}\\
\toprule
\endfirsthead
\multicolumn{13}{@{}l}{\emph{Table~\ref{tab:level13deg2}, continued}} \\
\toprule
\endhead
\multicolumn{13}{r@{}}{\emph{continued on the next page}} \\
\endfoot
\endlastfoot
cusp & $0$ & $1/2$ & $1/3$ & $1/4$ & $1/5$ & $1/6$ & $1/7$ & $1/8$ & $1/9$ & $1/10$ & $1/11$ & $1/12$ \\
\midrule
width & $26$ & $13$ & $26$ & $13$ & $26$ & $13$ & $26$ & $13$ & $26$ & $13$ & $26$ & $13$ \\
$\operatorname{ord} u$ & $0$ & $0$ & $0$ & $0$ & $0$ & $0$ & $0$ & $0$ & $0$ & $0$ & $0$ & $0$ \\
$\operatorname{ord} v$ & $0$ & $0$ & $0$ & $0$ & $0$ & $0$ & $0$ & $0$ & $0$ & $0$ & $0$ & $0$ \\
$\operatorname{ord} P(u,v) \ge$ & $0$ & $0$ & $0$ & $0$ & $0$ & $0$ & $0$ & $0$ & $0$ & $0$ & $0$ & $0$ \\
\midrule
cusp & $1/13$ & $2/13$ & $3/13$ & $4/13$ & $5/13$ & $6/13$ & $3/26$ & $5/26$ & $7/26$ & $9/26$ & $11/26$ & $\infty$ \\
\midrule
width & $2$ & $2$ & $2$ & $2$ & $2$ & $2$ & $1$ & $1$ & $1$ & $1$ & $1$ & $1$ \\
$\operatorname{ord} u$ & $-2$ & $0$ & $0$ & $2$ & $-2$ & $2$ & $0$ & $-1$ & $1$ & $1$ & $0$ & $-1$ \\
$\operatorname{ord} v$ & $0$ & $1$ & $1$ & $-1$ & $0$ & $-1$ & $0$ & $-2$ & $2$ & $2$ & $0$ & $-2$ \\
$\operatorname{ord} P(u,v) \ge$ & $-6$ & $0$ & $0$ & $-1$ & $-6$ & $-1$ & $0$ & $-7$ & $2$ & $2$ & $0$ & $-7$ \\
\bottomrule
\end{longtable}
\vspace{-\LTpost}\begin{center}
\begin{tabular}{@{}l@{}}
Valence bound $17$; required $q^{-7},\dots,q^{17}$ (25); checked through $q^{53}$ (61).
\end{tabular}
\end{center}
}

{\footnotesize\setlength{\tabcolsep}{2.5pt}
\begin{longtable}{@{}lrrrrrr@{}}
\caption{Theorem~\ref{thm:cover7}; $\Gamma_1(7)$, index $24$, $6$ cusps.}
\label{tab:cover7}\\
\toprule
\endfirsthead
\multicolumn{7}{@{}l}{\emph{Table~\ref{tab:cover7}, continued}} \\
\toprule
\endhead
\multicolumn{7}{r@{}}{\emph{continued on the next page}} \\
\endfoot
\endlastfoot
cusp & $0$ & $1/2$ & $1/3$ & $2/7$ & $3/7$ & $\infty$ \\
\midrule
width & $7$ & $7$ & $7$ & $1$ & $1$ & $1$ \\
$\operatorname{ord} t$ & $0$ & $0$ & $0$ & $0$ & $1$ & $-1$ \\
$\operatorname{ord} x_7$ & $-1$ & $-1$ & $-1$ & $1$ & $1$ & $1$ \\
$\operatorname{ord} P(t,x_7) \ge$ & $-1$ & $-1$ & $-1$ & $0$ & $1$ & $-2$ \\
\bottomrule
\end{longtable}
\vspace{-\LTpost}\begin{center}
\begin{tabular}{@{}l@{}}
Valence bound $2$; required $q^{-2},\dots,q^{2}$ (5); checked through $q^{58}$ (61).
\end{tabular}
\end{center}
}

{\footnotesize\setlength{\tabcolsep}{2.5pt}
\begin{longtable}{@{}lrrrrrrrr@{}}
\caption{Theorem~\ref{thm:cover9}; $\Gamma_1(9)$, index $36$, $8$ cusps.}
\label{tab:cover9}\\
\toprule
\endfirsthead
\multicolumn{9}{@{}l}{\emph{Table~\ref{tab:cover9}, continued}} \\
\toprule
\endhead
\multicolumn{9}{r@{}}{\emph{continued on the next page}} \\
\endfoot
\endlastfoot
cusp & $0$ & $1/2$ & $1/3$ & $2/3$ & $1/4$ & $2/9$ & $4/9$ & $\infty$ \\
\midrule
width & $9$ & $9$ & $3$ & $3$ & $9$ & $1$ & $1$ & $1$ \\
$\operatorname{ord} t$ & $0$ & $0$ & $0$ & $0$ & $0$ & $0$ & $1$ & $-1$ \\
$\operatorname{ord} x_9$ & $-1$ & $-1$ & $0$ & $0$ & $-1$ & $1$ & $1$ & $1$ \\
$\operatorname{ord} P(t,x_9) \ge$ & $-1$ & $-1$ & $0$ & $0$ & $-1$ & $0$ & $1$ & $-2$ \\
\bottomrule
\end{longtable}
\vspace{-\LTpost}\begin{center}
\begin{tabular}{@{}l@{}}
Valence bound $2$; required $q^{-2},\dots,q^{2}$ (5); checked through $q^{58}$ (61).
\end{tabular}
\end{center}
}

{\footnotesize\setlength{\tabcolsep}{2.5pt}
\begin{longtable}{@{}lrrrrrrrrrrrr@{}}
\caption{Theorem~\ref{thm:cover13}; $\Gamma_1(13)$, index $84$, $12$ cusps.}
\label{tab:cover13}\\
\toprule
\endfirsthead
\multicolumn{13}{@{}l}{\emph{Table~\ref{tab:cover13}, continued}} \\
\toprule
\endhead
\multicolumn{13}{r@{}}{\emph{continued on the next page}} \\
\endfoot
\endlastfoot
cusp & $0$ & $1/2$ & $1/3$ & $1/4$ & $1/5$ & $1/6$ & $2/13$ & $3/13$ & $4/13$ & $5/13$ & $6/13$ & $\infty$ \\
\midrule
width & $13$ & $13$ & $13$ & $13$ & $13$ & $13$ & $1$ & $1$ & $1$ & $1$ & $1$ & $1$ \\
$\operatorname{ord} t$ & $0$ & $0$ & $0$ & $0$ & $0$ & $0$ & $0$ & $0$ & $1$ & $-1$ & $1$ & $-1$ \\
$\operatorname{ord} x_{13}$ & $-1$ & $-1$ & $-1$ & $-1$ & $-1$ & $-1$ & $1$ & $1$ & $1$ & $1$ & $1$ & $1$ \\
$\operatorname{ord} P(t,x_{13}) \ge$ & $-1$ & $-1$ & $-1$ & $-1$ & $-1$ & $-1$ & $0$ & $0$ & $1$ & $-2$ & $1$ & $-2$ \\
\bottomrule
\end{longtable}
\vspace{-\LTpost}\begin{center}
\begin{tabular}{@{}l@{}}
Valence bound $6$; required $q^{-2},\dots,q^{6}$ (9); checked through $q^{58}$ (61).
\end{tabular}
\end{center}
}

{\footnotesize\setlength{\tabcolsep}{2.5pt}
\begin{longtable}{@{}lrrrrrrrrrrrrrrrr@{}}
\caption{Theorem~\ref{thm:gh13-4-deg3}; $\Gamma_1(39)$, index $672$, $48$ cusps.}
\label{tab:gh13-4-deg3}\\
\toprule
\endfirsthead
\multicolumn{17}{@{}l}{\emph{Table~\ref{tab:gh13-4-deg3}, continued}} \\
\toprule
\endhead
\multicolumn{17}{r@{}}{\emph{continued on the next page}} \\
\endfoot
\endlastfoot
cusp & $0$ & $1/2$ & $1/3$ & $2/3$ & $1/4$ & $1/5$ & $1/6$ & $5/6$ & $1/7$ & $1/8$ & $1/9$ & $2/9$ & $1/10$ & $1/11$ & $1/12$ & $5/12$ \\
\midrule
width & $39$ & $39$ & $13$ & $13$ & $39$ & $39$ & $13$ & $13$ & $39$ & $39$ & $13$ & $13$ & $39$ & $39$ & $13$ & $13$ \\
$\operatorname{ord} u$ & $0$ & $0$ & $0$ & $0$ & $0$ & $0$ & $0$ & $0$ & $0$ & $0$ & $0$ & $0$ & $0$ & $0$ & $0$ & $0$ \\
$\operatorname{ord} v$ & $0$ & $0$ & $0$ & $0$ & $0$ & $0$ & $0$ & $0$ & $0$ & $0$ & $0$ & $0$ & $0$ & $0$ & $0$ & $0$ \\
$\operatorname{ord} P(u,v) \ge$ & $0$ & $0$ & $0$ & $0$ & $0$ & $0$ & $0$ & $0$ & $0$ & $0$ & $0$ & $0$ & $0$ & $0$ & $0$ & $0$ \\
\midrule
cusp & $1/13$ & $2/13$ & $3/13$ & $4/13$ & $5/13$ & $6/13$ & $7/13$ & $8/13$ & $9/13$ & $10/13$ & $11/13$ & $12/13$ & $1/14$ & $1/15$ & $2/15$ & $1/16$ \\
\midrule
width & $3$ & $3$ & $3$ & $3$ & $3$ & $3$ & $3$ & $3$ & $3$ & $3$ & $3$ & $3$ & $39$ & $13$ & $13$ & $39$ \\
$\operatorname{ord} u$ & $-3$ & $0$ & $0$ & $3$ & $-3$ & $3$ & $3$ & $-3$ & $3$ & $0$ & $0$ & $-3$ & $0$ & $0$ & $0$ & $0$ \\
\bottomrule
\end{longtable}
\vspace{-\LTpost}\begin{center}
\begin{tabular}{@{}l@{}}
Valence bound $79$; required $q^{-13},\dots,q^{79}$ (93); checked through $q^{172}$ (186).
\end{tabular}
\end{center}
}

{\footnotesize\setlength{\tabcolsep}{2.5pt}
\begin{longtable}{@{}lrrrrrrrrrrrr@{}}
\caption{Theorem~\ref{thm:gh13-6-deg2}; $\Gamma_1(26)$, index $252$, $24$ cusps.}
\label{tab:gh13-6-deg2}\\
\toprule
\endfirsthead
\multicolumn{13}{@{}l}{\emph{Table~\ref{tab:gh13-6-deg2}, continued}} \\
\toprule
\endhead
\multicolumn{13}{r@{}}{\emph{continued on the next page}} \\
\endfoot
\endlastfoot
cusp & $0$ & $1/2$ & $1/3$ & $1/4$ & $1/5$ & $1/6$ & $1/7$ & $1/8$ & $1/9$ & $1/10$ & $1/11$ & $1/12$ \\
\midrule
width & $26$ & $13$ & $26$ & $13$ & $26$ & $13$ & $26$ & $13$ & $26$ & $13$ & $26$ & $13$ \\
$\operatorname{ord} u$ & $0$ & $0$ & $0$ & $0$ & $0$ & $0$ & $0$ & $0$ & $0$ & $0$ & $0$ & $0$ \\
$\operatorname{ord} v$ & $0$ & $0$ & $0$ & $0$ & $0$ & $0$ & $0$ & $0$ & $0$ & $0$ & $0$ & $0$ \\
$\operatorname{ord} P(u,v) \ge$ & $0$ & $0$ & $0$ & $0$ & $0$ & $0$ & $0$ & $0$ & $0$ & $0$ & $0$ & $0$ \\
\midrule
cusp & $1/13$ & $2/13$ & $3/13$ & $4/13$ & $5/13$ & $6/13$ & $3/26$ & $5/26$ & $7/26$ & $9/26$ & $11/26$ & $\infty$ \\
\midrule
width & $2$ & $2$ & $2$ & $2$ & $2$ & $2$ & $1$ & $1$ & $1$ & $1$ & $1$ & $1$ \\
$\operatorname{ord} u$ & $-2$ & $2$ & $-2$ & $-2$ & $2$ & $2$ & $-1$ & $1$ & $1$ & $-1$ & $1$ & $-1$ \\
$\operatorname{ord} v$ & $1$ & $-1$ & $1$ & $1$ & $-1$ & $-1$ & $-2$ & $2$ & $2$ & $-2$ & $2$ & $-2$ \\
$\operatorname{ord} P(u,v) \ge$ & $-4$ & $-1$ & $-4$ & $-4$ & $-1$ & $-1$ & $-7$ & $2$ & $2$ & $-7$ & $2$ & $-7$ \\
\bottomrule
\end{longtable}
\vspace{-\LTpost}\begin{center}
\begin{tabular}{@{}l@{}}
Valence bound $23$; required $q^{-7},\dots,q^{23}$ (31); checked through $q^{54}$ (62).
\end{tabular}
\end{center}
}

{\footnotesize\setlength{\tabcolsep}{2.5pt}
\begin{longtable}{@{}lrrrrrrrrrrrrrrrr@{}}
\caption{Theorem~\ref{thm:gh13-6-deg3}; $\Gamma_1(39)$, index $672$, $48$ cusps.}
\label{tab:gh13-6-deg3}\\
\toprule
\endfirsthead
\multicolumn{17}{@{}l}{\emph{Table~\ref{tab:gh13-6-deg3}, continued}} \\
\toprule
\endhead
\multicolumn{17}{r@{}}{\emph{continued on the next page}} \\
\endfoot
\endlastfoot
cusp & $0$ & $1/2$ & $1/3$ & $2/3$ & $1/4$ & $1/5$ & $1/6$ & $5/6$ & $1/7$ & $1/8$ & $1/9$ & $2/9$ & $1/10$ & $1/11$ & $1/12$ & $5/12$ \\
\midrule
width & $39$ & $39$ & $13$ & $13$ & $39$ & $39$ & $13$ & $13$ & $39$ & $39$ & $13$ & $13$ & $39$ & $39$ & $13$ & $13$ \\
$\operatorname{ord} u$ & $0$ & $0$ & $0$ & $0$ & $0$ & $0$ & $0$ & $0$ & $0$ & $0$ & $0$ & $0$ & $0$ & $0$ & $0$ & $0$ \\
$\operatorname{ord} v$ & $0$ & $0$ & $0$ & $0$ & $0$ & $0$ & $0$ & $0$ & $0$ & $0$ & $0$ & $0$ & $0$ & $0$ & $0$ & $0$ \\
$\operatorname{ord} P(u,v) \ge$ & $0$ & $0$ & $0$ & $0$ & $0$ & $0$ & $0$ & $0$ & $0$ & $0$ & $0$ & $0$ & $0$ & $0$ & $0$ & $0$ \\
\midrule
cusp & $1/13$ & $2/13$ & $3/13$ & $4/13$ & $5/13$ & $6/13$ & $7/13$ & $8/13$ & $9/13$ & $10/13$ & $11/13$ & $12/13$ & $1/14$ & $1/15$ & $2/15$ & $1/16$ \\
\midrule
width & $3$ & $3$ & $3$ & $3$ & $3$ & $3$ & $3$ & $3$ & $3$ & $3$ & $3$ & $3$ & $39$ & $13$ & $13$ & $39$ \\
$\operatorname{ord} u$ & $-3$ & $3$ & $-3$ & $-3$ & $3$ & $3$ & $3$ & $3$ & $-3$ & $-3$ & $3$ & $-3$ & $0$ & $0$ & $0$ & $0$ \\
\bottomrule
\end{longtable}
\vspace{-\LTpost}\begin{center}
\begin{tabular}{@{}l@{}}
Valence bound $84$; required $q^{-12},\dots,q^{84}$ (97); checked through $q^{181}$ (194).
\end{tabular}
\end{center}
}

{\footnotesize\setlength{\tabcolsep}{2.5pt}
\begin{longtable}{@{}lrrrrrrrrrrrrrrrr@{}}
\caption{Theorem~\ref{thm:gh17-4-model}; $\Gamma_1(17)$, index $144$, $16$ cusps.}
\label{tab:gh17-4-model}\\
\toprule
\endfirsthead
\multicolumn{17}{@{}l}{\emph{Table~\ref{tab:gh17-4-model}, continued}} \\
\toprule
\endhead
\multicolumn{17}{r@{}}{\emph{continued on the next page}} \\
\endfoot
\endlastfoot
cusp & $0$ & $1/2$ & $1/3$ & $1/4$ & $1/5$ & $1/6$ & $1/7$ & $1/8$ & $2/17$ & $3/17$ & $4/17$ & $5/17$ & $6/17$ & $7/17$ & $8/17$ & $\infty$ \\
\midrule
width & $17$ & $17$ & $17$ & $17$ & $17$ & $17$ & $17$ & $17$ & $1$ & $1$ & $1$ & $1$ & $1$ & $1$ & $1$ & $1$ \\
$\operatorname{ord} t$ & $0$ & $0$ & $0$ & $0$ & $0$ & $0$ & $0$ & $0$ & $1$ & $-1$ & $-1$ & $-1$ & $1$ & $1$ & $1$ & $-1$ \\
$\operatorname{ord} y$ & $0$ & $0$ & $0$ & $0$ & $0$ & $0$ & $0$ & $0$ & $-1$ & $2$ & $-1$ & $2$ & $0$ & $0$ & $-1$ & $-1$ \\
$\operatorname{ord} P(t,y) \ge$ & $0$ & $0$ & $0$ & $0$ & $0$ & $0$ & $0$ & $0$ & $-1$ & $0$ & $-3$ & $0$ & $0$ & $0$ & $-1$ & $-3$ \\
\bottomrule
\end{longtable}
\vspace{-\LTpost}\begin{center}
\begin{tabular}{@{}l@{}}
Valence bound $5$; required $q^{-3},\dots,q^{5}$ (9); checked through $q^{57}$ (61).
\end{tabular}
\end{center}
}

{\footnotesize\setlength{\tabcolsep}{2.5pt}
\begin{longtable}{@{}lrrrrrrrrrrrrrrrr@{}}
\caption{Theorem~\ref{thm:gh17-4-deg2}; $\Gamma_1(34)$, index $432$, $32$ cusps.}
\label{tab:gh17-4-deg2}\\
\toprule
\endfirsthead
\multicolumn{17}{@{}l}{\emph{Table~\ref{tab:gh17-4-deg2}, continued}} \\
\toprule
\endhead
\multicolumn{17}{r@{}}{\emph{continued on the next page}} \\
\endfoot
\endlastfoot
cusp & $0$ & $1/2$ & $1/3$ & $1/4$ & $1/5$ & $1/6$ & $1/7$ & $1/8$ & $1/9$ & $1/10$ & $1/11$ & $1/12$ & $1/13$ & $1/14$ & $1/15$ & $1/16$ \\
\midrule
width & $34$ & $17$ & $34$ & $17$ & $34$ & $17$ & $34$ & $17$ & $34$ & $17$ & $34$ & $17$ & $34$ & $17$ & $34$ & $17$ \\
$\operatorname{ord} u$ & $0$ & $0$ & $0$ & $0$ & $0$ & $0$ & $0$ & $0$ & $0$ & $0$ & $0$ & $0$ & $0$ & $0$ & $0$ & $0$ \\
$\operatorname{ord} v$ & $0$ & $0$ & $0$ & $0$ & $0$ & $0$ & $0$ & $0$ & $0$ & $0$ & $0$ & $0$ & $0$ & $0$ & $0$ & $0$ \\
$\operatorname{ord} P(u,v) \ge$ & $0$ & $0$ & $0$ & $0$ & $0$ & $0$ & $0$ & $0$ & $0$ & $0$ & $0$ & $0$ & $0$ & $0$ & $0$ & $0$ \\
\midrule
cusp & $1/17$ & $2/17$ & $3/17$ & $4/17$ & $5/17$ & $6/17$ & $7/17$ & $8/17$ & $3/34$ & $5/34$ & $7/34$ & $9/34$ & $11/34$ & $13/34$ & $15/34$ & $\infty$ \\
\midrule
width & $2$ & $2$ & $2$ & $2$ & $2$ & $2$ & $2$ & $2$ & $1$ & $1$ & $1$ & $1$ & $1$ & $1$ & $1$ & $1$ \\
$\operatorname{ord} u$ & $-2$ & $2$ & $-2$ & $-2$ & $-2$ & $2$ & $2$ & $2$ & $-1$ & $-1$ & $1$ & $1$ & $1$ & $-1$ & $1$ & $-1$ \\
$\operatorname{ord} v$ & $1$ & $-1$ & $1$ & $1$ & $1$ & $-1$ & $-1$ & $-1$ & $-2$ & $-2$ & $2$ & $2$ & $2$ & $-2$ & $2$ & $-2$ \\
$\operatorname{ord} P(u,v) \ge$ & $-8$ & $-2$ & $-8$ & $-8$ & $-8$ & $-2$ & $-2$ & $-2$ & $-14$ & $-14$ & $4$ & $4$ & $4$ & $-14$ & $4$ & $-14$ \\
\bottomrule
\end{longtable}
\vspace{-\LTpost}\begin{center}
\begin{tabular}{@{}l@{}}
Valence bound $66$; required $q^{-14},\dots,q^{66}$ (81); checked through $q^{147}$ (162).
\end{tabular}
\end{center}
}

{\footnotesize\setlength{\tabcolsep}{2.5pt}
\begin{longtable}{@{}lrrrrrrrrrrrrrrrr@{}}
\caption{Theorem~\ref{thm:gh17-8-deg2}; $\Gamma_1(34)$, index $432$, $32$ cusps.}
\label{tab:gh17-8-deg2}\\
\toprule
\endfirsthead
\multicolumn{17}{@{}l}{\emph{Table~\ref{tab:gh17-8-deg2}, continued}} \\
\toprule
\endhead
\multicolumn{17}{r@{}}{\emph{continued on the next page}} \\
\endfoot
\endlastfoot
cusp & $0$ & $1/2$ & $1/3$ & $1/4$ & $1/5$ & $1/6$ & $1/7$ & $1/8$ & $1/9$ & $1/10$ & $1/11$ & $1/12$ & $1/13$ & $1/14$ & $1/15$ & $1/16$ \\
\midrule
width & $34$ & $17$ & $34$ & $17$ & $34$ & $17$ & $34$ & $17$ & $34$ & $17$ & $34$ & $17$ & $34$ & $17$ & $34$ & $17$ \\
$\operatorname{ord} u$ & $0$ & $0$ & $0$ & $0$ & $0$ & $0$ & $0$ & $0$ & $0$ & $0$ & $0$ & $0$ & $0$ & $0$ & $0$ & $0$ \\
$\operatorname{ord} v$ & $0$ & $0$ & $0$ & $0$ & $0$ & $0$ & $0$ & $0$ & $0$ & $0$ & $0$ & $0$ & $0$ & $0$ & $0$ & $0$ \\
$\operatorname{ord} P(u,v) \ge$ & $0$ & $0$ & $0$ & $0$ & $0$ & $0$ & $0$ & $0$ & $0$ & $0$ & $0$ & $0$ & $0$ & $0$ & $0$ & $0$ \\
\midrule
cusp & $1/17$ & $2/17$ & $3/17$ & $4/17$ & $5/17$ & $6/17$ & $7/17$ & $8/17$ & $3/34$ & $5/34$ & $7/34$ & $9/34$ & $11/34$ & $13/34$ & $15/34$ & $\infty$ \\
\midrule
width & $2$ & $2$ & $2$ & $2$ & $2$ & $2$ & $2$ & $2$ & $1$ & $1$ & $1$ & $1$ & $1$ & $1$ & $1$ & $1$ \\
$\operatorname{ord} u$ & $-4$ & $-4$ & $4$ & $-4$ & $4$ & $4$ & $4$ & $-4$ & $2$ & $2$ & $2$ & $-2$ & $2$ & $-2$ & $-2$ & $-2$ \\
$\operatorname{ord} v$ & $-2$ & $-2$ & $2$ & $-2$ & $2$ & $2$ & $2$ & $-2$ & $4$ & $4$ & $4$ & $-4$ & $4$ & $-4$ & $-4$ & $-4$ \\
$\operatorname{ord} P(u,v) \ge$ & $-24$ & $-24$ & $12$ & $-24$ & $12$ & $12$ & $12$ & $-24$ & $12$ & $12$ & $12$ & $-24$ & $12$ & $-24$ & $-24$ & $-24$ \\
\bottomrule
\end{longtable}
\vspace{-\LTpost}\begin{center}
\begin{tabular}{@{}l@{}}
Valence bound $72$; required $q^{-24},\dots,q^{72}$ (97); checked through $q^{169}$ (194).
\end{tabular}
\end{center}
}

{\footnotesize\setlength{\tabcolsep}{2.5pt}
\begin{longtable}{@{}lrrrrrrrrrrrrrrrrrr@{}}
\caption{Theorem~\ref{thm:gh19-6-model}; $\Gamma_1(19)$, index $180$, $18$ cusps.}
\label{tab:gh19-6-model}\\
\toprule
\endfirsthead
\multicolumn{19}{@{}l}{\emph{Table~\ref{tab:gh19-6-model}, continued}} \\
\toprule
\endhead
\multicolumn{19}{r@{}}{\emph{continued on the next page}} \\
\endfoot
\endlastfoot
cusp & $0$ & $1/2$ & $1/3$ & $1/4$ & $1/5$ & $1/6$ & $1/7$ & $1/8$ & $1/9$ & $2/19$ & $3/19$ & $4/19$ & $5/19$ & $6/19$ & $7/19$ & $8/19$ & $9/19$ & $\infty$ \\
\midrule
width & $19$ & $19$ & $19$ & $19$ & $19$ & $19$ & $19$ & $19$ & $19$ & $1$ & $1$ & $1$ & $1$ & $1$ & $1$ & $1$ & $1$ & $1$ \\
$\operatorname{ord} t$ & $0$ & $0$ & $0$ & $0$ & $0$ & $0$ & $0$ & $0$ & $0$ & $2$ & $2$ & $-1$ & $2$ & $-1$ & $-1$ & $-1$ & $-1$ & $-1$ \\
$\operatorname{ord} y$ & $0$ & $0$ & $0$ & $0$ & $0$ & $0$ & $0$ & $0$ & $0$ & $-1$ & $-1$ & $2$ & $-1$ & $2$ & $-1$ & $-1$ & $2$ & $-1$ \\
$\operatorname{ord} P(t,y) \ge$ & $0$ & $0$ & $0$ & $0$ & $0$ & $0$ & $0$ & $0$ & $0$ & $0$ & $0$ & $0$ & $0$ & $0$ & $-3$ & $-3$ & $0$ & $-3$ \\
\bottomrule
\end{longtable}
\vspace{-\LTpost}\begin{center}
\begin{tabular}{@{}l@{}}
Valence bound $6$; required $q^{-3},\dots,q^{6}$ (10); checked through $q^{57}$ (61).
\end{tabular}
\end{center}
}

{\footnotesize\setlength{\tabcolsep}{2.5pt}
\begin{longtable}{@{}lrrrrrrrrrrrr@{}}
\caption{Theorem~\ref{thm:gh19-6-deg2}; $\Gamma_1(38)$, index $540$, $36$ cusps.}
\label{tab:gh19-6-deg2}\\
\toprule
\endfirsthead
\multicolumn{13}{@{}l}{\emph{Table~\ref{tab:gh19-6-deg2}, continued}} \\
\toprule
\endhead
\multicolumn{13}{r@{}}{\emph{continued on the next page}} \\
\endfoot
\endlastfoot
cusp & $0$ & $1/2$ & $1/3$ & $1/4$ & $1/5$ & $1/6$ & $1/7$ & $1/8$ & $1/9$ & $1/10$ & $1/11$ & $1/12$ \\
\midrule
width & $38$ & $19$ & $38$ & $19$ & $38$ & $19$ & $38$ & $19$ & $38$ & $19$ & $38$ & $19$ \\
$\operatorname{ord} u$ & $0$ & $0$ & $0$ & $0$ & $0$ & $0$ & $0$ & $0$ & $0$ & $0$ & $0$ & $0$ \\
$\operatorname{ord} v$ & $0$ & $0$ & $0$ & $0$ & $0$ & $0$ & $0$ & $0$ & $0$ & $0$ & $0$ & $0$ \\
$\operatorname{ord} P(u,v) \ge$ & $0$ & $0$ & $0$ & $0$ & $0$ & $0$ & $0$ & $0$ & $0$ & $0$ & $0$ & $0$ \\
\midrule
cusp & $1/13$ & $1/14$ & $1/15$ & $1/16$ & $1/17$ & $1/18$ & $1/19$ & $2/19$ & $3/19$ & $4/19$ & $5/19$ & $6/19$ \\
\midrule
width & $38$ & $19$ & $38$ & $19$ & $38$ & $19$ & $2$ & $2$ & $2$ & $2$ & $2$ & $2$ \\
$\operatorname{ord} u$ & $0$ & $0$ & $0$ & $0$ & $0$ & $0$ & $-2$ & $4$ & $4$ & $-2$ & $4$ & $-2$ \\
$\operatorname{ord} v$ & $0$ & $0$ & $0$ & $0$ & $0$ & $0$ & $2$ & $-1$ & $-1$ & $-1$ & $-1$ & $-1$ \\
$\operatorname{ord} P(u,v) \ge$ & $0$ & $0$ & $0$ & $0$ & $0$ & $0$ & $-8$ & $-2$ & $-2$ & $-14$ & $-2$ & $-14$ \\
\midrule
cusp & $7/19$ & $8/19$ & $9/19$ & $3/38$ & $5/38$ & $7/38$ & $9/38$ & $11/38$ & $13/38$ & $15/38$ & $17/38$ & $\infty$ \\
\midrule
width & $2$ & $2$ & $2$ & $1$ & $1$ & $1$ & $1$ & $1$ & $1$ & $1$ & $1$ & $1$ \\
$\operatorname{ord} u$ & $-2$ & $-2$ & $-2$ & $2$ & $2$ & $-1$ & $-1$ & $-1$ & $-1$ & $-1$ & $2$ & $-1$ \\
$\operatorname{ord} v$ & $2$ & $2$ & $-1$ & $4$ & $4$ & $-2$ & $-2$ & $-2$ & $-2$ & $-2$ & $4$ & $-2$ \\
$\operatorname{ord} P(u,v) \ge$ & $-8$ & $-8$ & $-14$ & $8$ & $8$ & $-13$ & $-13$ & $-13$ & $-13$ & $-13$ & $8$ & $-13$ \\
\bottomrule
\end{longtable}
\vspace{-\LTpost}\begin{center}
\begin{tabular}{@{}l@{}}
Valence bound $113$; required $q^{-13},\dots,q^{113}$ (127); checked through $q^{240}$ (254).
\end{tabular}
\end{center}
}

{\footnotesize\setlength{\tabcolsep}{2.5pt}
\begin{longtable}{@{}lrrrrrrrrrrrrrrrr@{}}
\caption{Theorem~\ref{thm:gh21-6-deg2}; $\Gamma_1(42)$, index $576$, $48$ cusps.}
\label{tab:gh21-6-deg2}\\
\toprule
\endfirsthead
\multicolumn{17}{@{}l}{\emph{Table~\ref{tab:gh21-6-deg2}, continued}} \\
\toprule
\endhead
\multicolumn{17}{r@{}}{\emph{continued on the next page}} \\
\endfoot
\endlastfoot
cusp & $0$ & $1/2$ & $1/3$ & $2/3$ & $1/4$ & $1/5$ & $1/6$ & $5/6$ & $1/7$ & $2/7$ & $3/7$ & $4/7$ & $5/7$ & $6/7$ & $1/8$ & $1/9$ \\
\midrule
width & $42$ & $21$ & $14$ & $14$ & $21$ & $42$ & $7$ & $7$ & $6$ & $6$ & $6$ & $6$ & $6$ & $6$ & $21$ & $14$ \\
$\operatorname{ord} u$ & $0$ & $0$ & $0$ & $0$ & $0$ & $0$ & $0$ & $0$ & $0$ & $0$ & $0$ & $0$ & $0$ & $0$ & $0$ & $0$ \\
$\operatorname{ord} v$ & $0$ & $0$ & $0$ & $0$ & $0$ & $0$ & $0$ & $0$ & $0$ & $0$ & $0$ & $0$ & $0$ & $0$ & $0$ & $0$ \\
$\operatorname{ord} P(u,v) \ge$ & $0$ & $0$ & $0$ & $0$ & $0$ & $0$ & $0$ & $0$ & $0$ & $0$ & $0$ & $0$ & $0$ & $0$ & $0$ & $0$ \\
\midrule
cusp & $2/9$ & $1/10$ & $1/11$ & $1/12$ & $5/12$ & $1/13$ & $1/14$ & $3/14$ & $5/14$ & $9/14$ & $11/14$ & $13/14$ & $1/15$ & $2/15$ & $1/16$ & $1/17$ \\
\midrule
width & $14$ & $21$ & $42$ & $7$ & $7$ & $42$ & $3$ & $3$ & $3$ & $3$ & $3$ & $3$ & $14$ & $14$ & $21$ & $42$ \\
$\operatorname{ord} u$ & $0$ & $0$ & $0$ & $0$ & $0$ & $0$ & $0$ & $0$ & $0$ & $0$ & $0$ & $0$ & $0$ & $0$ & $0$ & $0$ \\
\bottomrule
\end{longtable}
\vspace{-\LTpost}\begin{center}
\begin{tabular}{@{}l@{}}
Valence bound $92$; required $q^{-28},\dots,q^{92}$ (121); checked through $q^{213}$ (242).
\end{tabular}
\end{center}
}

{\footnotesize\setlength{\tabcolsep}{2.5pt}
\begin{longtable}{@{}lrrrrrrrrrrrr@{}}
\caption{Theorem~\ref{thm:g2-13-model}; $\Gamma_1(13)$, index $84$, $12$ cusps.}
\label{tab:g2-13-model}\\
\toprule
\endfirsthead
\multicolumn{13}{@{}l}{\emph{Table~\ref{tab:g2-13-model}, continued}} \\
\toprule
\endhead
\multicolumn{13}{r@{}}{\emph{continued on the next page}} \\
\endfoot
\endlastfoot
cusp & $0$ & $1/2$ & $1/3$ & $1/4$ & $1/5$ & $1/6$ & $2/13$ & $3/13$ & $4/13$ & $5/13$ & $6/13$ & $\infty$ \\
\midrule
width & $13$ & $13$ & $13$ & $13$ & $13$ & $13$ & $1$ & $1$ & $1$ & $1$ & $1$ & $1$ \\
$\operatorname{ord} x$ & $0$ & $0$ & $0$ & $0$ & $0$ & $0$ & $1$ & $1$ & $0$ & $-1$ & $0$ & $-1$ \\
$\operatorname{ord} y$ & $0$ & $0$ & $0$ & $0$ & $0$ & $0$ & $-1$ & $1$ & $-1$ & $2$ & $0$ & $-1$ \\
$\operatorname{ord} P(x,y) \ge$ & $0$ & $0$ & $0$ & $0$ & $0$ & $0$ & $-1$ & $1$ & $-2$ & $-1$ & $0$ & $-4$ \\
\bottomrule
\end{longtable}
\vspace{-\LTpost}\begin{center}
\begin{tabular}{@{}l@{}}
Valence bound $3$; required $q^{-4},\dots,q^{3}$ (8); checked through $q^{56}$ (61).
\end{tabular}
\end{center}
}

{\footnotesize\setlength{\tabcolsep}{2.5pt}
\begin{longtable}{@{}lrrrrrrrrrrrrrr@{}}
\caption{Theorem~\ref{thm:g2-16-model}; $\Gamma_1(16)$, index $96$, $14$ cusps.}
\label{tab:g2-16-model}\\
\toprule
\endfirsthead
\multicolumn{15}{@{}l}{\emph{Table~\ref{tab:g2-16-model}, continued}} \\
\toprule
\endhead
\multicolumn{15}{r@{}}{\emph{continued on the next page}} \\
\endfoot
\endlastfoot
cusp & $0$ & $1/2$ & $1/3$ & $1/4$ & $3/4$ & $1/5$ & $1/6$ & $1/7$ & $1/8$ & $3/8$ & $3/16$ & $5/16$ & $7/16$ & $\infty$ \\
\midrule
width & $16$ & $8$ & $16$ & $4$ & $4$ & $16$ & $8$ & $16$ & $2$ & $2$ & $1$ & $1$ & $1$ & $1$ \\
$\operatorname{ord} x$ & $0$ & $0$ & $0$ & $0$ & $0$ & $0$ & $0$ & $0$ & $0$ & $0$ & $1$ & $1$ & $-1$ & $-1$ \\
$\operatorname{ord} y$ & $0$ & $0$ & $0$ & $0$ & $0$ & $0$ & $0$ & $0$ & $-1$ & $1$ & $2$ & $-1$ & $0$ & $-1$ \\
$\operatorname{ord} P(x,y) \ge$ & $0$ & $0$ & $0$ & $0$ & $0$ & $0$ & $0$ & $0$ & $-2$ & $0$ & $2$ & $-1$ & $-3$ & $-4$ \\
\bottomrule
\end{longtable}
\vspace{-\LTpost}\begin{center}
\begin{tabular}{@{}l@{}}
Valence bound $4$; required $q^{-4},\dots,q^{4}$ (9); checked through $q^{56}$ (61).
\end{tabular}
\end{center}
}

{\footnotesize\setlength{\tabcolsep}{2.5pt}
\begin{longtable}{@{}lrrrrrrrrrrrrrrrr@{}}
\caption{Theorem~\ref{thm:g2-18-model}; $\Gamma_1(18)$, index $108$, $16$ cusps.}
\label{tab:g2-18-model}\\
\toprule
\endfirsthead
\multicolumn{17}{@{}l}{\emph{Table~\ref{tab:g2-18-model}, continued}} \\
\toprule
\endhead
\multicolumn{17}{r@{}}{\emph{continued on the next page}} \\
\endfoot
\endlastfoot
cusp & $0$ & $1/2$ & $1/3$ & $2/3$ & $1/4$ & $1/5$ & $1/6$ & $5/6$ & $1/7$ & $1/8$ & $1/9$ & $2/9$ & $4/9$ & $5/18$ & $7/18$ & $\infty$ \\
\midrule
width & $18$ & $9$ & $6$ & $6$ & $9$ & $18$ & $3$ & $3$ & $18$ & $9$ & $2$ & $2$ & $2$ & $1$ & $1$ & $1$ \\
$\operatorname{ord} x$ & $0$ & $0$ & $0$ & $0$ & $0$ & $0$ & $0$ & $0$ & $0$ & $0$ & $1$ & $-1$ & $0$ & $1$ & $0$ & $-1$ \\
$\operatorname{ord} y$ & $0$ & $0$ & $0$ & $0$ & $0$ & $0$ & $0$ & $0$ & $0$ & $0$ & $-1$ & $0$ & $1$ & $2$ & $-1$ & $-1$ \\
$\operatorname{ord} P(x,y) \ge$ & $0$ & $0$ & $0$ & $0$ & $0$ & $0$ & $0$ & $0$ & $0$ & $0$ & $-1$ & $-3$ & $0$ & $2$ & $-2$ & $-4$ \\
\bottomrule
\end{longtable}
\vspace{-\LTpost}\begin{center}
\begin{tabular}{@{}l@{}}
Valence bound $4$; required $q^{-4},\dots,q^{4}$ (9); checked through $q^{56}$ (61).
\end{tabular}
\end{center}
}

{\footnotesize\setlength{\tabcolsep}{2.5pt}
\begin{longtable}{@{}lrrrrrrrrrrrrrr@{}}
\caption{Theorem~\ref{thm:g2-18-deg2}; $\Gamma_1(36)$, index $432$, $40$ cusps.}
\label{tab:g2-18-deg2}\\
\toprule
\endfirsthead
\multicolumn{15}{@{}l}{\emph{Table~\ref{tab:g2-18-deg2}, continued}} \\
\toprule
\endhead
\multicolumn{15}{r@{}}{\emph{continued on the next page}} \\
\endfoot
\endlastfoot
cusp & $0$ & $1/2$ & $1/3$ & $2/3$ & $1/4$ & $3/4$ & $1/5$ & $1/6$ & $5/6$ & $1/7$ & $1/8$ & $3/8$ & $1/9$ & $2/9$ \\
\midrule
width & $36$ & $18$ & $12$ & $12$ & $9$ & $9$ & $36$ & $6$ & $6$ & $36$ & $9$ & $9$ & $4$ & $4$ \\
$\operatorname{ord} u$ & $0$ & $0$ & $0$ & $0$ & $0$ & $0$ & $0$ & $0$ & $0$ & $0$ & $0$ & $0$ & $0$ & $-2$ \\
$\operatorname{ord} v$ & $0$ & $0$ & $0$ & $0$ & $0$ & $0$ & $0$ & $0$ & $0$ & $0$ & $0$ & $0$ & $-1$ & $1$ \\
$\operatorname{ord} P(u,v) \ge$ & $0$ & $0$ & $0$ & $0$ & $0$ & $0$ & $0$ & $0$ & $0$ & $0$ & $0$ & $0$ & $-4$ & $-6$ \\
\midrule
cusp & $4/9$ & $5/9$ & $7/9$ & $8/9$ & $1/10$ & $1/11$ & $1/12$ & $5/12$ & $7/12$ & $11/12$ & $1/13$ & $1/14$ & $1/15$ & $2/15$ \\
\midrule
width & $4$ & $4$ & $4$ & $4$ & $18$ & $36$ & $3$ & $3$ & $3$ & $3$ & $36$ & $18$ & $12$ & $12$ \\
$\operatorname{ord} u$ & $2$ & $2$ & $-2$ & $0$ & $0$ & $0$ & $0$ & $0$ & $0$ & $0$ & $0$ & $0$ & $0$ & $0$ \\
\bottomrule
\end{longtable}
\vspace{-\LTpost}\begin{center}
\begin{tabular}{@{}l@{}}
Valence bound $40$; required $q^{-10},\dots,q^{40}$ (51); checked through $q^{91}$ (102).
\end{tabular}
\end{center}
}

{\footnotesize\setlength{\tabcolsep}{2.5pt}
\begin{longtable}{@{}lrrrrrrrrrrrrr@{}}
\caption{Theorem~\ref{thm:g2-22-deg2}; $\Gamma_1(44)$, index $720$, $50$ cusps.}
\label{tab:g2-22-deg2}\\
\toprule
\endfirsthead
\multicolumn{14}{@{}l}{\emph{Table~\ref{tab:g2-22-deg2}, continued}} \\
\toprule
\endhead
\multicolumn{14}{r@{}}{\emph{continued on the next page}} \\
\endfoot
\endlastfoot
cusp & $0$ & $1/2$ & $1/3$ & $1/4$ & $3/4$ & $1/5$ & $1/6$ & $1/7$ & $1/8$ & $3/8$ & $1/9$ & $1/10$ & $1/11$ \\
\midrule
width & $44$ & $22$ & $44$ & $11$ & $11$ & $44$ & $22$ & $44$ & $11$ & $11$ & $44$ & $22$ & $4$ \\
$\operatorname{ord} u$ & $2$ & $-2$ & $2$ & $-1$ & $-1$ & $2$ & $-2$ & $2$ & $-1$ & $-1$ & $2$ & $-2$ & $2$ \\
$\operatorname{ord} v$ & $1$ & $2$ & $1$ & $-2$ & $-2$ & $1$ & $2$ & $1$ & $-2$ & $-2$ & $1$ & $2$ & $1$ \\
$\operatorname{ord} P(u,v) \ge$ & $2$ & $-2$ & $2$ & $-4$ & $-4$ & $2$ & $-2$ & $2$ & $-4$ & $-4$ & $2$ & $-2$ & $2$ \\
\midrule
cusp & $2/11$ & $3/11$ & $4/11$ & $5/11$ & $6/11$ & $7/11$ & $8/11$ & $9/11$ & $10/11$ & $1/12$ & $7/12$ & $1/13$ & $1/14$ \\
\midrule
width & $4$ & $4$ & $4$ & $4$ & $4$ & $4$ & $4$ & $4$ & $4$ & $11$ & $11$ & $44$ & $22$ \\
$\operatorname{ord} u$ & $2$ & $2$ & $2$ & $2$ & $2$ & $2$ & $2$ & $2$ & $2$ & $-1$ & $-1$ & $2$ & $-2$ \\
\bottomrule
\end{longtable}
\vspace{-\LTpost}\begin{center}
\begin{tabular}{@{}l@{}}
Valence bound $56$; required $q^{-4},\dots,q^{56}$ (61); checked through $q^{117}$ (122).
\end{tabular}
\end{center}
}

{\footnotesize\setlength{\tabcolsep}{2.5pt}
\begin{longtable}{@{}lrrrrrrrrrrrr@{}}
\caption{Theorem~\ref{thm:g2-26-model}; $\Gamma_1(26)$, index $252$, $24$ cusps.}
\label{tab:g2-26-model}\\
\toprule
\endfirsthead
\multicolumn{13}{@{}l}{\emph{Table~\ref{tab:g2-26-model}, continued}} \\
\toprule
\endhead
\multicolumn{13}{r@{}}{\emph{continued on the next page}} \\
\endfoot
\endlastfoot
cusp & $0$ & $1/2$ & $1/3$ & $1/4$ & $1/5$ & $1/6$ & $1/7$ & $1/8$ & $1/9$ & $1/10$ & $1/11$ & $1/12$ \\
\midrule
width & $26$ & $13$ & $26$ & $13$ & $26$ & $13$ & $26$ & $13$ & $26$ & $13$ & $26$ & $13$ \\
$\operatorname{ord} x$ & $-1$ & $1$ & $-1$ & $1$ & $-1$ & $1$ & $-1$ & $1$ & $-1$ & $1$ & $-1$ & $1$ \\
$\operatorname{ord} y$ & $1$ & $2$ & $1$ & $2$ & $1$ & $2$ & $1$ & $2$ & $1$ & $2$ & $1$ & $2$ \\
$\operatorname{ord} P(x,y) \ge$ & $-2$ & $2$ & $-2$ & $2$ & $-2$ & $2$ & $-2$ & $2$ & $-2$ & $2$ & $-2$ & $2$ \\
\midrule
cusp & $1/13$ & $2/13$ & $3/13$ & $4/13$ & $5/13$ & $6/13$ & $3/26$ & $5/26$ & $7/26$ & $9/26$ & $11/26$ & $\infty$ \\
\midrule
width & $2$ & $2$ & $2$ & $2$ & $2$ & $2$ & $1$ & $1$ & $1$ & $1$ & $1$ & $1$ \\
$\operatorname{ord} x$ & $1$ & $1$ & $1$ & $1$ & $1$ & $1$ & $-1$ & $-1$ & $-1$ & $-1$ & $-1$ & $-1$ \\
$\operatorname{ord} y$ & $-1$ & $-1$ & $-1$ & $-1$ & $-1$ & $-1$ & $-2$ & $-2$ & $-2$ & $-2$ & $-2$ & $-2$ \\
$\operatorname{ord} P(x,y) \ge$ & $-1$ & $-1$ & $-1$ & $-1$ & $-1$ & $-1$ & $-5$ & $-5$ & $-5$ & $-5$ & $-5$ & $-5$ \\
\bottomrule
\end{longtable}
\vspace{-\LTpost}\begin{center}
\begin{tabular}{@{}l@{}}
Valence bound $31$; required $q^{-5},\dots,q^{31}$ (37); checked through $q^{68}$ (74).
\end{tabular}
\end{center}
}

{\footnotesize\setlength{\tabcolsep}{2.5pt}
\begin{longtable}{@{}lrrrrrrrrrrrrrrr@{}}
\caption{Theorem~\ref{thm:g2-28-model}; $\Gamma_1(28)$, index $288$, $30$ cusps.}
\label{tab:g2-28-model}\\
\toprule
\endfirsthead
\multicolumn{16}{@{}l}{\emph{Table~\ref{tab:g2-28-model}, continued}} \\
\toprule
\endhead
\multicolumn{16}{r@{}}{\emph{continued on the next page}} \\
\endfoot
\endlastfoot
cusp & $0$ & $1/2$ & $1/3$ & $1/4$ & $3/4$ & $1/5$ & $1/6$ & $1/7$ & $2/7$ & $3/7$ & $4/7$ & $5/7$ & $6/7$ & $1/8$ & $3/8$ \\
\midrule
width & $28$ & $14$ & $28$ & $7$ & $7$ & $28$ & $14$ & $4$ & $4$ & $4$ & $4$ & $4$ & $4$ & $7$ & $7$ \\
$\operatorname{ord} x$ & $1$ & $0$ & $1$ & $-1$ & $-1$ & $1$ & $0$ & $1$ & $1$ & $1$ & $1$ & $1$ & $1$ & $-1$ & $-1$ \\
$\operatorname{ord} y$ & $1$ & $2$ & $1$ & $1$ & $1$ & $1$ & $2$ & $-1$ & $-1$ & $-1$ & $-1$ & $-1$ & $-1$ & $1$ & $1$ \\
$\operatorname{ord} P(x,y) \ge$ & $1$ & $0$ & $1$ & $-2$ & $-2$ & $1$ & $0$ & $-1$ & $-1$ & $-1$ & $-1$ & $-1$ & $-1$ & $-2$ & $-2$ \\
\midrule
cusp & $1/9$ & $1/10$ & $1/11$ & $1/12$ & $7/12$ & $1/13$ & $1/14$ & $3/14$ & $5/14$ & $3/28$ & $5/28$ & $9/28$ & $11/28$ & $13/28$ & $\infty$ \\
\midrule
width & $28$ & $14$ & $28$ & $7$ & $7$ & $28$ & $2$ & $2$ & $2$ & $1$ & $1$ & $1$ & $1$ & $1$ & $1$ \\
$\operatorname{ord} x$ & $1$ & $0$ & $1$ & $-1$ & $-1$ & $1$ & $0$ & $0$ & $0$ & $-1$ & $-1$ & $-1$ & $-1$ & $-1$ & $-1$ \\
$\operatorname{ord} y$ & $1$ & $2$ & $1$ & $1$ & $1$ & $1$ & $-2$ & $-2$ & $-2$ & $-1$ & $-1$ & $-1$ & $-1$ & $-1$ & $-1$ \\
$\operatorname{ord} P(x,y) \ge$ & $1$ & $0$ & $1$ & $-2$ & $-2$ & $1$ & $-4$ & $-4$ & $-4$ & $-4$ & $-4$ & $-4$ & $-4$ & $-4$ & $-4$ \\
\bottomrule
\end{longtable}
\vspace{-\LTpost}\begin{center}
\begin{tabular}{@{}l@{}}
Valence bound $44$; required $q^{-4},\dots,q^{44}$ (49); checked through $q^{93}$ (98).
\end{tabular}
\end{center}
}

{\footnotesize\setlength{\tabcolsep}{2.5pt}
\begin{longtable}{@{}lrrrrrrrrrrrrrr@{}}
\caption{Theorem~\ref{thm:g2-50-model}; $\Gamma_1(50)$, index $900$, $56$ cusps.}
\label{tab:g2-50-model}\\
\toprule
\endfirsthead
\multicolumn{15}{@{}l}{\emph{Table~\ref{tab:g2-50-model}, continued}} \\
\toprule
\endhead
\multicolumn{15}{r@{}}{\emph{continued on the next page}} \\
\endfoot
\endlastfoot
cusp & $0$ & $1/2$ & $1/3$ & $1/4$ & $1/5$ & $2/5$ & $3/5$ & $4/5$ & $1/6$ & $1/7$ & $1/8$ & $1/9$ & $1/10$ & $3/10$ \\
\midrule
width & $50$ & $25$ & $50$ & $25$ & $10$ & $10$ & $10$ & $10$ & $25$ & $50$ & $25$ & $50$ & $5$ & $5$ \\
$\operatorname{ord} x$ & $-1$ & $1$ & $-1$ & $1$ & $0$ & $0$ & $0$ & $0$ & $1$ & $-1$ & $1$ & $-1$ & $0$ & $0$ \\
$\operatorname{ord} y$ & $1$ & $2$ & $1$ & $2$ & $0$ & $0$ & $0$ & $0$ & $2$ & $1$ & $2$ & $1$ & $0$ & $0$ \\
$\operatorname{ord} P(x,y) \ge$ & $-2$ & $2$ & $-2$ & $2$ & $0$ & $0$ & $0$ & $0$ & $2$ & $-2$ & $2$ & $-2$ & $0$ & $0$ \\
\midrule
cusp & $7/10$ & $9/10$ & $1/11$ & $1/12$ & $1/13$ & $1/14$ & $1/15$ & $2/15$ & $4/15$ & $8/15$ & $1/16$ & $1/17$ & $1/18$ & $1/19$ \\
\midrule
width & $5$ & $5$ & $50$ & $25$ & $50$ & $25$ & $10$ & $10$ & $10$ & $10$ & $25$ & $50$ & $25$ & $50$ \\
$\operatorname{ord} x$ & $0$ & $0$ & $-1$ & $1$ & $-1$ & $1$ & $0$ & $0$ & $0$ & $0$ & $1$ & $-1$ & $1$ & $-1$ \\
\bottomrule
\end{longtable}
\vspace{-\LTpost}\begin{center}
\begin{tabular}{@{}l@{}}
Valence bound $55$; required $q^{-5},\dots,q^{55}$ (61); checked through $q^{116}$ (122).
\end{tabular}
\end{center}
}

{\footnotesize\setlength{\tabcolsep}{2.5pt}
\begin{longtable}{@{}lrrrrrrrrrrrr@{}}
\caption{Theorem~\ref{thm:g37-Gamma-H-24-5-model}; $\Gamma_1(24)$, index $192$, $24$ cusps.}
\label{tab:g37-Gamma-H-24-5-model}\\
\toprule
\endfirsthead
\multicolumn{13}{@{}l}{\emph{Table~\ref{tab:g37-Gamma-H-24-5-model}, continued}} \\
\toprule
\endhead
\multicolumn{13}{r@{}}{\emph{continued on the next page}} \\
\endfoot
\endlastfoot
cusp & $0$ & $1/2$ & $1/3$ & $2/3$ & $1/4$ & $3/4$ & $1/5$ & $1/6$ & $5/6$ & $1/7$ & $1/8$ & $3/8$ \\
\midrule
width & $24$ & $12$ & $8$ & $8$ & $6$ & $6$ & $24$ & $4$ & $4$ & $24$ & $3$ & $3$ \\
$\operatorname{ord} x$ & $0$ & $0$ & $0$ & $0$ & $0$ & $0$ & $0$ & $0$ & $0$ & $0$ & $0$ & $0$ \\
$\operatorname{ord} y$ & $0$ & $0$ & $0$ & $0$ & $0$ & $0$ & $0$ & $-2$ & $-2$ & $0$ & $0$ & $0$ \\
$\operatorname{ord} P(x,y) \ge$ & $0$ & $0$ & $0$ & $0$ & $0$ & $0$ & $0$ & $-6$ & $-6$ & $0$ & $0$ & $0$ \\
\midrule
cusp & $5/8$ & $7/8$ & $1/9$ & $2/9$ & $1/10$ & $1/11$ & $1/12$ & $5/12$ & $5/24$ & $7/24$ & $11/24$ & $\infty$ \\
\midrule
width & $3$ & $3$ & $8$ & $8$ & $12$ & $24$ & $2$ & $2$ & $1$ & $1$ & $1$ & $1$ \\
$\operatorname{ord} x$ & $0$ & $0$ & $0$ & $0$ & $0$ & $0$ & $0$ & $0$ & $-3$ & $3$ & $3$ & $-3$ \\
$\operatorname{ord} y$ & $0$ & $0$ & $0$ & $0$ & $0$ & $0$ & $1$ & $1$ & $-1$ & $2$ & $2$ & $-1$ \\
$\operatorname{ord} P(x,y) \ge$ & $0$ & $0$ & $0$ & $0$ & $0$ & $0$ & $0$ & $0$ & $-9$ & $6$ & $6$ & $-9$ \\
\bottomrule
\end{longtable}
\vspace{-\LTpost}\begin{center}
\begin{tabular}{@{}l@{}}
Valence bound $9$; required $q^{-9},\dots,q^{9}$ (19); checked through $q^{51}$ (61).
\end{tabular}
\end{center}
}

{\footnotesize\setlength{\tabcolsep}{2.5pt}
\begin{longtable}{@{}lrrrrrrrrrrrrrr@{}}
\caption{Theorem~\ref{thm:g37-Gamma-H-24-5-deg2}; $\Gamma_1(48)$, index $768$, $56$ cusps.}
\label{tab:g37-Gamma-H-24-5-deg2}\\
\toprule
\endfirsthead
\multicolumn{15}{@{}l}{\emph{Table~\ref{tab:g37-Gamma-H-24-5-deg2}, continued}} \\
\toprule
\endhead
\multicolumn{15}{r@{}}{\emph{continued on the next page}} \\
\endfoot
\endlastfoot
cusp & $0$ & $1/2$ & $1/3$ & $2/3$ & $1/4$ & $3/4$ & $1/5$ & $1/6$ & $5/6$ & $1/7$ & $1/8$ & $3/8$ & $5/8$ & $7/8$ \\
\midrule
width & $48$ & $24$ & $16$ & $16$ & $12$ & $12$ & $48$ & $8$ & $8$ & $48$ & $6$ & $6$ & $6$ & $6$ \\
$\operatorname{ord} u$ & $0$ & $0$ & $0$ & $0$ & $0$ & $0$ & $0$ & $0$ & $0$ & $0$ & $0$ & $0$ & $0$ & $0$ \\
$\operatorname{ord} v$ & $0$ & $0$ & $0$ & $0$ & $0$ & $0$ & $0$ & $0$ & $0$ & $0$ & $0$ & $0$ & $0$ & $0$ \\
$\operatorname{ord} P(u,v) \ge$ & $0$ & $0$ & $0$ & $0$ & $0$ & $0$ & $0$ & $0$ & $0$ & $0$ & $0$ & $0$ & $0$ & $0$ \\
\midrule
cusp & $1/9$ & $2/9$ & $1/10$ & $1/11$ & $1/12$ & $5/12$ & $7/12$ & $11/12$ & $1/13$ & $1/14$ & $1/15$ & $2/15$ & $1/16$ & $3/16$ \\
\midrule
width & $16$ & $16$ & $24$ & $48$ & $4$ & $4$ & $4$ & $4$ & $48$ & $24$ & $16$ & $16$ & $3$ & $3$ \\
$\operatorname{ord} u$ & $0$ & $0$ & $0$ & $0$ & $0$ & $0$ & $0$ & $0$ & $0$ & $0$ & $0$ & $0$ & $0$ & $0$ \\
\bottomrule
\end{longtable}
\vspace{-\LTpost}\begin{center}
\begin{tabular}{@{}l@{}}
Valence bound $108$; required $q^{-36},\dots,q^{108}$ (145); checked through $q^{253}$ (290).
\end{tabular}
\end{center}
}

{\footnotesize\setlength{\tabcolsep}{2.5pt}
\begin{longtable}{@{}lrrrrrrrrrrrrrr@{}}
\caption{Theorem~\ref{thm:g37-Gamma-H-25-7-model}; $\Gamma_1(25)$, index $300$, $28$ cusps.}
\label{tab:g37-Gamma-H-25-7-model}\\
\toprule
\endfirsthead
\multicolumn{15}{@{}l}{\emph{Table~\ref{tab:g37-Gamma-H-25-7-model}, continued}} \\
\toprule
\endhead
\multicolumn{15}{r@{}}{\emph{continued on the next page}} \\
\endfoot
\endlastfoot
cusp & $0$ & $1/2$ & $1/3$ & $1/4$ & $1/5$ & $2/5$ & $3/5$ & $4/5$ & $1/6$ & $1/7$ & $1/8$ & $1/9$ & $1/10$ & $3/10$ \\
\midrule
width & $25$ & $25$ & $25$ & $25$ & $5$ & $5$ & $5$ & $5$ & $25$ & $25$ & $25$ & $25$ & $5$ & $5$ \\
$\operatorname{ord} x$ & $0$ & $0$ & $0$ & $0$ & $0$ & $0$ & $0$ & $0$ & $0$ & $0$ & $0$ & $0$ & $0$ & $0$ \\
$\operatorname{ord} y$ & $0$ & $0$ & $0$ & $0$ & $0$ & $0$ & $0$ & $0$ & $0$ & $0$ & $0$ & $0$ & $0$ & $0$ \\
$\operatorname{ord} P(x,y) \ge$ & $0$ & $0$ & $0$ & $0$ & $0$ & $0$ & $0$ & $0$ & $0$ & $0$ & $0$ & $0$ & $0$ & $0$ \\
\midrule
cusp & $7/10$ & $9/10$ & $1/11$ & $1/12$ & $2/25$ & $3/25$ & $4/25$ & $6/25$ & $7/25$ & $8/25$ & $9/25$ & $11/25$ & $12/25$ & $\infty$ \\
\midrule
width & $5$ & $5$ & $25$ & $25$ & $1$ & $1$ & $1$ & $1$ & $1$ & $1$ & $1$ & $1$ & $1$ & $1$ \\
$\operatorname{ord} x$ & $0$ & $0$ & $0$ & $0$ & $-3$ & $2$ & $2$ & $2$ & $-1$ & $2$ & $0$ & $-3$ & $0$ & $-1$ \\
$\operatorname{ord} y$ & $0$ & $0$ & $0$ & $0$ & $2$ & $1$ & $1$ & $-3$ & $-1$ & $-3$ & $1$ & $2$ & $1$ & $-1$ \\
$\operatorname{ord} P(x,y) \ge$ & $0$ & $0$ & $0$ & $0$ & $-6$ & $2$ & $2$ & $-6$ & $-7$ & $-6$ & $0$ & $-6$ & $0$ & $-7$ \\
\bottomrule
\end{longtable}
\vspace{-\LTpost}\begin{center}
\begin{tabular}{@{}l@{}}
Valence bound $27$; required $q^{-7},\dots,q^{27}$ (35); checked through $q^{62}$ (70).
\end{tabular}
\end{center}
}

{\footnotesize\setlength{\tabcolsep}{2.5pt}
\begin{longtable}{@{}lrrrrrrrrrrrrrr@{}}
\caption{Theorem~\ref{thm:g37-Gamma-H-25-7-deg2}; $\Gamma_1(50)$, index $900$, $56$ cusps.}
\label{tab:g37-Gamma-H-25-7-deg2}\\
\toprule
\endfirsthead
\multicolumn{15}{@{}l}{\emph{Table~\ref{tab:g37-Gamma-H-25-7-deg2}, continued}} \\
\toprule
\endhead
\multicolumn{15}{r@{}}{\emph{continued on the next page}} \\
\endfoot
\endlastfoot
cusp & $0$ & $1/2$ & $1/3$ & $1/4$ & $1/5$ & $2/5$ & $3/5$ & $4/5$ & $1/6$ & $1/7$ & $1/8$ & $1/9$ & $1/10$ & $3/10$ \\
\midrule
width & $50$ & $25$ & $50$ & $25$ & $10$ & $10$ & $10$ & $10$ & $25$ & $50$ & $25$ & $50$ & $5$ & $5$ \\
$\operatorname{ord} u$ & $0$ & $0$ & $0$ & $0$ & $0$ & $0$ & $0$ & $0$ & $0$ & $0$ & $0$ & $0$ & $0$ & $0$ \\
$\operatorname{ord} v$ & $0$ & $0$ & $0$ & $0$ & $0$ & $0$ & $0$ & $0$ & $0$ & $0$ & $0$ & $0$ & $0$ & $0$ \\
$\operatorname{ord} P(u,v) \ge$ & $0$ & $0$ & $0$ & $0$ & $0$ & $0$ & $0$ & $0$ & $0$ & $0$ & $0$ & $0$ & $0$ & $0$ \\
\midrule
cusp & $7/10$ & $9/10$ & $1/11$ & $1/12$ & $1/13$ & $1/14$ & $1/15$ & $2/15$ & $4/15$ & $8/15$ & $1/16$ & $1/17$ & $1/18$ & $1/19$ \\
\midrule
width & $5$ & $5$ & $50$ & $25$ & $50$ & $25$ & $10$ & $10$ & $10$ & $10$ & $25$ & $50$ & $25$ & $50$ \\
$\operatorname{ord} u$ & $0$ & $0$ & $0$ & $0$ & $0$ & $0$ & $0$ & $0$ & $0$ & $0$ & $0$ & $0$ & $0$ & $0$ \\
\bottomrule
\end{longtable}
\vspace{-\LTpost}\begin{center}
\begin{tabular}{@{}l@{}}
Valence bound $291$; required $q^{-25},\dots,q^{291}$ (317); checked through $q^{608}$ (634).
\end{tabular}%
\end{center}
}

\FloatBarrier

\section{Supplementary data for Section~\ref{sec:congruences}}\label{app:congruences}


Everything in this appendix was recomputed by our code (Section~\ref{sec:availability}). The \emph{slack} of a bound is the least value of $v_p(c)$ minus the bound over the coefficients $c$ it covers; a slack of $0$ means that the bound is attained.

\subsection{\texorpdfstring{$d_1$ modulo powers of $5$}{d\_1 modulo powers of 5}}\label{app:cg-mod5}
The data for Theorem~\ref{thm:d1mod5}: the progressions, the fundamental relations, the base cases of Theorem~\ref{thm:mod5-A}, the polynomials $a_j$ and $w(k)$, and the check of Proposition~\ref{prop:mod5-F}.

{\footnotesize\setlength{\tabcolsep}{2.5pt}
\begin{longtable}{@{}lrrrrrrrr@{}}
\caption{The progressions $n=5^aN+\lambda_a$ of Theorem~\ref{thm:d1mod5}: the exponent $\lfloor a/2\rfloor$ of the theorem, the least $v_5(d_1(n))$ over the $n<10^{7}$ in the progression, the number of such $n$, and the exact power of $5$ dividing the numerator of $L_a$.}
\label{tab:cg-mod5-prog}\\
\toprule
$a$ & $1$ & $2$ & $3$ & $4$ & $5$ & $6$ & $7$ & $8$ \\*
\midrule
\endfirsthead
\multicolumn{9}{@{}l}{\emph{Table~\ref{tab:cg-mod5-prog}, continued}} \\
\toprule
$a$ & $1$ & $2$ & $3$ & $4$ & $5$ & $6$ & $7$ & $8$ \\*
\midrule
\endhead
\multicolumn{9}{r@{}}{\emph{continued on the next page}} \\
\endfoot
\endlastfoot
$\lambda_a$ & $3$ & $23$ & $73$ & $573$ & $1823$ & $14323$ & $45573$ & $358073$ \\
$\lfloor a/2\rfloor$ & $0$ & $1$ & $1$ & $2$ & $2$ & $3$ & $3$ & $4$ \\
least $v_5(d_1(n))$ & $0$ & $1$ & $1$ & $2$ & $3$ & $3$ & $3$ & $4$ \\
values of $n$ & $2000000$ & $400000$ & $80000$ & $16000$ & $3200$ & $640$ & $128$ & $25$ \\
$v_5$ of $L_a$ & $0$ & $1$ & $1$ & $2$ & -- & -- & -- & -- \\
\bottomrule
\end{longtable}
\vspace{-\LTpost}\begin{center}
\begin{tabular}{@{}l@{}}
$d_1(n)$ computed modulo $5^{12}7^{10}$ for $n<2\cdot10^{7}$.
\end{tabular}
\end{center}
}

The fundamental relations, proved by the valence formula:
\[
  U^{(1)}(1) = 1,
\]
\[
  U^{(1)}(x) = 41x + 860x^{2} + 6800x^{3} + 24000x^{4} + 32000x^{5},
\]
\begin{align*}
  U^{(1)}(x^{2}) &= 86x + 10195x^{2} + 366600x^{3} + 6534800x^{4} + 68384000x^{5} + 450720000x^{6} + 1907200000x^{7}\\
  &\quad {}+ 5056000000x^{8} + 7680000000x^{9} + 5120000000x^{10},
\end{align*}
\begin{align*}
  U^{(1)}(x^{3}) &= 51x + 27495x^{2} + 2836265x^{3} + 128688900x^{4} + 3343692000x^{5} + 56283680000x^{6}\\
  &\quad {}+ 656205600000x^{7} + 5502096000000x^{8} + 33821312000000x^{9} + 153192960000000x^{10}\\
  &\quad {}+ 506956800000000x^{11} + 1195008000000000x^{12} + 1904640000000000x^{13}\\
  &\quad {}+ 1843200000000000x^{14} + 819200000000000x^{15},
\end{align*}
\begin{align*}
  U^{(1)}(x^{4}) &= 12x + 32674x^{2} + 8579260x^{3} + 831492275x^{4} + 42958434000x^{5} + 1396773180000x^{6}\\
  &\quad {}+ 31314949600000x^{7} + 511802288800000x^{8} + 6319880448000000x^{9}\\
  &\quad {}+ 60349364480000000x^{10} + 452174745600000000x^{11} + 2679038592000000000x^{12}\\
  &\quad {}+ 12574269440000000000x^{13} + 46561935360000000000x^{14}\\
  &\quad {}+ 134544588800000000000x^{15} + 297365504000000000000x^{16}\\
  &\quad {}+ 485949440000000000000x^{17} + 553779200000000000000x^{18}\\
  &\quad {}+ 393216000000000000000x^{19} + 131072000000000000000x^{20},
\end{align*}
\begin{align*}
  z^{2}U^{(0)}(1) &= 36x + 2153x^{2} + 48396x^{3} + 577040x^{4} + 4118400x^{5} + 18304000x^{6} + 49920000x^{7}\\
  &\quad {}+ 76800000x^{8} + 51200000x^{9},
\end{align*}
\begin{align*}
  z^{2}U^{(0)}(x) &= 33x + 9449x^{2} + 643833x^{3} + 20980060x^{4} + 408073200x^{5} + 5253672000x^{6}\\
  &\quad {}+ 47283360000x^{7} + 306032000000x^{8} + 1439321600000x^{9} + 4893440000000x^{10}\\
  &\quad {}+ 11750400000000x^{11} + 18944000000000x^{12} + 18432000000000x^{13}\\
  &\quad {}+ 8192000000000x^{14},
\end{align*}
\begin{align*}
  z^{2}U^{(0)}(x^{2}) &= 10x + 15220x^{2} + 2720280x^{3} + 195253615x^{4} + 7816574000x^{5} + 202335790000x^{6}\\
  &\quad {}+ 3672640960000x^{7} + 49093946400000x^{8} + 498480784000000x^{9}\\
  &\quad {}+ 3919359040000000x^{10} + 24123852800000000x^{11} + 116695884800000000x^{12}\\
  &\quad {}+ 442489446400000000x^{13} + 1302263808000000000x^{14} + 2918031360000000000x^{15}\\
  &\quad {}+ 4815257600000000000x^{16} + 5521408000000000000x^{17}\\
  &\quad {}+ 3932160000000000000x^{18} + 1310720000000000000x^{19},
\end{align*}
\begin{align*}
  z^{2}U^{(0)}(x^{3}) &= x + 12308x^{2} + 5591066x^{3} + 813710625x^{4} + 60134280275x^{5} + 2743737359500x^{6}\\
  &\quad {}+ 85846575820000x^{7} + 1963307453200000x^{8} + 34220239215200000x^{9}\\
  &\quad {}+ 467735286320000000x^{10} + 5114038672640000000x^{11}\\
  &\quad {}+ 45345585710080000000x^{12} + 329038652032000000000x^{13}\\
  &\quad {}+ 1964120942080000000000x^{14} + 9662252349440000000000x^{15}\\
  &\quad {}+ 39110767616000000000000x^{16} + 129587273728000000000000x^{17}\\
  &\quad {}+ 348124479488000000000000x^{18} + 746794188800000000000000x^{19}\\
  &\quad {}+ 1249620787200000000000000x^{20} + 1572339712000000000000000x^{21}\\
  &\quad {}+ 1399848960000000000000000x^{22} + 786432000000000000000000x^{23}\\
  &\quad {}+ 209715200000000000000000x^{24},
\end{align*}
\begin{align*}
  z^{2}U^{(0)}(x^{4}) &= 5705x^{2} + 6748840x^{3} + 1925623005x^{4} + 249025621450x^{5} + 18750366296125x^{6}\\
  &\quad {}+ 936510397565000x^{7} + 33552398146000000x^{8} + 907508709375000000x^{9}\\
  &\quad {}+ 19197937975764000000x^{10} + 325807479060096000000x^{11}\\
  &\quad {}+ 4519255908250880000000x^{12} + 51948833754880000000000x^{13}\\
  &\quad {}+ 499939840161920000000000x^{14} + 4057699017152000000000000x^{15}\\
  &\quad {}+ 27913553126348800000000000x^{16} + 163217766314598400000000000x^{17}\\
  &\quad {}+ 811953511579648000000000000x^{18} + 3432844977192960000000000000x^{19}\\
  &\quad {}+ 12296513341030400000000000000x^{20} + 37113402785792000000000000000x^{21}\\
  &\quad {}+ 93597011804160000000000000000x^{22} + 194851144990720000000000000000x^{23}\\
  &\quad {}+ 329081893683200000000000000000x^{24} + 439639605248000000000000000000x^{25}\\
  &\quad {}+ 447196692480000000000000000000x^{26} + 325477990400000000000000000000x^{27}\\
  &\quad {}+ 150994944000000000000000000000x^{28} + 33554432000000000000000000000x^{29}.
\end{align*}

{\footnotesize\setlength{\tabcolsep}{2.5pt}
\begin{longtable}{@{}lrrrrrrrrrr@{}}
\caption{Base cases of Theorem~\ref{thm:mod5-A}: for each step $i$ and $0\le m\le4$, over $1\le n\le5$, the lowest power of $x$ in $P_{m,n}$, the bound $r_i(m)$, and the slack of the bound $\pi_i(m,r)$.}
\label{tab:cg-mod5-base}\\
\toprule
$i$ & $1$ & $1$ & $1$ & $1$ & $1$ & $0$ & $0$ & $0$ & $0$ & $0$ \\*
$m$ & $0$ & $1$ & $2$ & $3$ & $4$ & $0$ & $1$ & $2$ & $3$ & $4$ \\*
\midrule
\endfirsthead
\multicolumn{11}{@{}l}{\emph{Table~\ref{tab:cg-mod5-base}, continued}} \\
\toprule
$i$ & $1$ & $1$ & $1$ & $1$ & $1$ & $0$ & $0$ & $0$ & $0$ & $0$ \\*
$m$ & $0$ & $1$ & $2$ & $3$ & $4$ & $0$ & $1$ & $2$ & $3$ & $4$ \\*
\midrule
\endhead
\multicolumn{11}{r@{}}{\emph{continued on the next page}} \\
\endfoot
\endlastfoot
lowest power & $0$ & $1$ & $1$ & $1$ & $1$ & $1$ & $1$ & $1$ & $1$ & $2$ \\
$r_i(m)$ & $0$ & $1$ & $1$ & $1$ & $1$ & $1$ & $1$ & $1$ & $1$ & $2$ \\
slack of $\pi_i$ & $0$ & $0$ & $0$ & $0$ & $0$ & $0$ & $0$ & $0$ & $0$ & $0$ \\
\bottomrule
\end{longtable}
}

{\footnotesize\setlength{\tabcolsep}{2.5pt}
\begin{longtable}{@{}lrrrrrrrrrr@{}}
\caption{The coefficients $a_j$ of the modular equation and the polynomials $w(k)$: the slack of $v_5\ge\lfloor(5l+j)/6\rfloor$ (for $a_j$) and of $v_5\ge\lfloor(5l+5)/6\rfloor$ (for $w(k)$, $l\ge1$) at $x^l$.}
\label{tab:cg-mod5-w}\\
\toprule
 & $a_0$ & $a_1$ & $a_2$ & $a_3$ & $a_4$ & $w(1)$ & $w(2)$ & $w(3)$ & $w(4)$ & $w(5)$ \\*
\midrule
\endfirsthead
\multicolumn{11}{@{}l}{\emph{Table~\ref{tab:cg-mod5-w}, continued}} \\
\toprule
 & $a_0$ & $a_1$ & $a_2$ & $a_3$ & $a_4$ & $w(1)$ & $w(2)$ & $w(3)$ & $w(4)$ & $w(5)$ \\*
\midrule
\endhead
\multicolumn{11}{r@{}}{\emph{continued on the next page}} \\
\endfoot
\endlastfoot
degree & $5$ & $5$ & $5$ & $5$ & $5$ & $5$ & $10$ & $15$ & $20$ & $20$ \\
constant term & $0$ & $0$ & $0$ & $0$ & $0$ & $5$ & $-10$ & $10$ & $-5$ & $1$ \\
slack & $0$ & $0$ & $0$ & $0$ & $0$ & $0$ & $0$ & $0$ & $0$ & $0$ \\
least $v_5$, $l\ge1$ & $0$ & $1$ & $1$ & $1$ & $1$ & $2$ & $2$ & $2$ & $2$ & $2$ \\
\bottomrule
\end{longtable}
\vspace{-\LTpost}\begin{center}
\begin{tabular}{@{}l@{}}
The recurrence of Lemma~\ref{lem:mod5-C} has period $25$ modulo $25$.
\end{tabular}
\end{center}
}

{\footnotesize\setlength{\tabcolsep}{2.5pt}
\begin{longtable}{@{}lrrrrr@{}}
\caption{Proposition~\ref{prop:mod5-F}: the form $\Omega(f')$ on the kernel of $\Omega$.}
\label{tab:cg-mod5-F}\\
\toprule
$n$ & $2$ & $7$ & $12$ & $17$ & $22$ \\*
\midrule
\endfirsthead
\multicolumn{6}{@{}l}{\emph{Table~\ref{tab:cg-mod5-F}, continued}} \\
\toprule
$n$ & $2$ & $7$ & $12$ & $17$ & $22$ \\*
\midrule
\endhead
\multicolumn{6}{r@{}}{\emph{continued on the next page}} \\
\endfoot
\endlastfoot
coefficients & $15$ & $15$ & $15$ & $15$ & $15$ \\
nonzero mod $5$ & $0$ & $0$ & $0$ & $0$ & $0$ \\
\bottomrule
\end{longtable}
\vspace{-\LTpost}\begin{center}
\begin{tabular}{@{}l@{}}
Parameters $u,s(2),\dots,s(15)$; every $t(r)$, $r\le3$, is integral.
\end{tabular}
\end{center}
}

\subsection{\texorpdfstring{$d_1$ modulo powers of $7$}{d\_1 modulo powers of 7}}\label{app:cg-mod7}
The data for Theorem~\ref{thm:d1mod7}. The fundamental relations are too long to print; Table~\ref{tab:cg-mod7-rel} gives their shape.

{\footnotesize\setlength{\tabcolsep}{2.5pt}
\begin{longtable}{@{}lrrrrrrr@{}}
\caption{Theorem~\ref{thm:d1mod7}: progressions and sharpness.}
\label{tab:cg-mod7-prog}\\
\toprule
$a$ & $1$ & $2$ & $3$ & $4$ & $5$ & $6$ & $7$ \\*
\midrule
\endfirsthead
\multicolumn{8}{@{}l}{\emph{Table~\ref{tab:cg-mod7-prog}, continued}} \\
\toprule
$a$ & $1$ & $2$ & $3$ & $4$ & $5$ & $6$ & $7$ \\*
\midrule
\endhead
\multicolumn{8}{r@{}}{\emph{continued on the next page}} \\
\endfoot
\endlastfoot
$\lambda_a$ & $3$ & $45$ & $143$ & $2201$ & $7003$ & $107845$ & $343143$ \\
$\lfloor a/2\rfloor$ & $0$ & $1$ & $1$ & $2$ & $2$ & $3$ & $3$ \\
least $v_7(d_1(n))$ & $0$ & $1$ & $1$ & $2$ & $2$ & $3$ & $3$ \\
values of $n$ & $2857143$ & $408163$ & $58309$ & $8329$ & $1190$ & $170$ & $24$ \\
$v_7$ of $L_a$ & $0$ & $1$ & $1$ & -- & -- & -- & -- \\
\bottomrule
\end{longtable}
\vspace{-\LTpost}\begin{center}
\begin{tabular}{@{}l@{}}
Over $n<2\cdot10^{7}$; $12\lambda_a\equiv1\pmod{7^a}$.
\end{tabular}
\end{center}
}

{\footnotesize\setlength{\tabcolsep}{2.5pt}
\begin{longtable}{@{}lrrrrrrrrrrrrrr@{}}
\caption{The $56$ fundamental relations on $X_0(14)$: degrees of $Q_0,Q_1$.}
\label{tab:cg-mod7-rel}\\
\toprule
$j$ & $0$ & $1$ & $2$ & $3$ & $4$ & $5$ & $6$ & $7$ & $8$ & $9$ & $10$ & $11$ & $12$ & $13$ \\*
\midrule
\endfirsthead
\multicolumn{15}{@{}l}{\emph{Table~\ref{tab:cg-mod7-rel}, continued}} \\
\toprule
$j$ & $0$ & $1$ & $2$ & $3$ & $4$ & $5$ & $6$ & $7$ & $8$ & $9$ & $10$ & $11$ & $12$ & $13$ \\*
\midrule
\endhead
\multicolumn{15}{r@{}}{\emph{continued on the next page}} \\
\endfoot
\endlastfoot
$U^{(1)}(x^j)$: $Q_0$ & $0$ & $7$ & $14$ & $21$ & $28$ & $35$ & $42$ & $49$ & $56$ & $63$ & $70$ & $77$ & $84$ & $91$ \\
\quad $Q_1$ & $-1$ & $5$ & $12$ & $19$ & $26$ & $33$ & $40$ & $47$ & $54$ & $61$ & $68$ & $75$ & $82$ & $89$ \\
$U^{(1)}(yx^j)$: $Q_0$ & $10$ & $17$ & $24$ & $31$ & $38$ & $45$ & $52$ & $59$ & $66$ & $73$ & $80$ & $87$ & $94$ & $101$ \\
\quad $Q_1$ & $9$ & $16$ & $23$ & $30$ & $37$ & $44$ & $51$ & $58$ & $65$ & $72$ & $79$ & $86$ & $93$ & $100$ \\
$U^{(0)}(x^j)$: $Q_0$ & $9$ & $16$ & $23$ & $30$ & $37$ & $44$ & $51$ & $58$ & $65$ & $72$ & $79$ & $86$ & $93$ & $100$ \\
\quad $Q_1$ & $7$ & $14$ & $21$ & $28$ & $35$ & $42$ & $49$ & $56$ & $63$ & $70$ & $77$ & $84$ & $91$ & $98$ \\
$U^{(0)}(yx^j)$: $Q_0$ & $19$ & $26$ & $33$ & $40$ & $47$ & $54$ & $61$ & $68$ & $75$ & $82$ & $89$ & $96$ & $103$ & $110$ \\
\quad $Q_1$ & $18$ & $25$ & $32$ & $39$ & $46$ & $53$ & $60$ & $67$ & $74$ & $81$ & $88$ & $95$ & $102$ & $109$ \\
\bottomrule
\end{longtable}
\vspace{-\LTpost}\begin{center}
\begin{tabular}{@{}l@{}}
$U^{(i)}(y^bx^j)=(Q_0+yQ_1)/z^{\kappa_i}$, $\kappa_1=0$, $\kappa_0=2$; computed in $26.5$\,s.
\end{tabular}
\end{center}
}

{\footnotesize\setlength{\tabcolsep}{2.5pt}
\begin{longtable}{@{}lrrrrrrrrrrrrrr@{}}
\caption{Theorem~\ref{thm:mod7-A}: slack of $\pi^{(i)}_{bg}$ in the base cases.}
\label{tab:cg-mod7-base}\\
\toprule
$m$ & $0$ & $1$ & $2$ & $3$ & $4$ & $5$ & $6$ & $7$ & $8$ & $9$ & $10$ & $11$ & $12$ & $13$ \\*
\midrule
\endfirsthead
\multicolumn{15}{@{}l}{\emph{Table~\ref{tab:cg-mod7-base}, continued}} \\
\toprule
$m$ & $0$ & $1$ & $2$ & $3$ & $4$ & $5$ & $6$ & $7$ & $8$ & $9$ & $10$ & $11$ & $12$ & $13$ \\*
\midrule
\endhead
\multicolumn{15}{r@{}}{\emph{continued on the next page}} \\
\endfoot
\endlastfoot
$i,b,g=1,0,0$ & $1$ & $0$ & $0$ & $0$ & $0$ & $0$ & $0$ & $0$ & $0$ & $0$ & $0$ & $0$ & $0$ & $0$ \\
$i,b,g=1,0,1$ & $2$ & $1$ & $0$ & $0$ & $0$ & $0$ & $0$ & $0$ & $0$ & $0$ & $0$ & $0$ & $0$ & $0$ \\
$i,b,g=1,1,0$ & $0$ & $0$ & $0$ & $0$ & $0$ & $0$ & $0$ & $0$ & $0$ & $0$ & $0$ & $0$ & $0$ & $0$ \\
$i,b,g=1,1,1$ & $0$ & $0$ & $0$ & $0$ & $0$ & $0$ & $0$ & $0$ & $0$ & $0$ & $0$ & $0$ & $0$ & $0$ \\
$i,b,g=0,0,0$ & $0$ & $0$ & $0$ & $0$ & $0$ & $0$ & $0$ & $0$ & $0$ & $0$ & $0$ & $0$ & $0$ & $0$ \\
$i,b,g=0,0,1$ & $0$ & $0$ & $0$ & $0$ & $0$ & $0$ & $0$ & $0$ & $0$ & $0$ & $0$ & $0$ & $0$ & $0$ \\
$i,b,g=0,1,0$ & $0$ & $0$ & $0$ & $0$ & $0$ & $0$ & $0$ & $0$ & $0$ & $0$ & $0$ & $0$ & $0$ & $0$ \\
$i,b,g=0,1,1$ & $0$ & $0$ & $0$ & $0$ & $0$ & $0$ & $0$ & $0$ & $0$ & $0$ & $0$ & $0$ & $0$ & $0$ \\
\bottomrule
\end{longtable}
\vspace{-\LTpost}\begin{center}
\begin{tabular}{@{}l@{}}
Over $1\le n\le14$; $m=0$, $b=0$ is the auxiliary case, without the constant term of $U_7(1/z^n)$.
\end{tabular}
\end{center}
}

{\footnotesize\setlength{\tabcolsep}{2.5pt}
\begin{longtable}{@{}lrrrr@{}}
\caption{The polynomials $w(k)$ on $X_0(14)$.}
\label{tab:cg-mod7-w}\\
\toprule
$k$ & degree & $w(k)_0$ & slack, $l\ge1$ & least $v_7$, $l\ge1$ \\*
\midrule
\endfirsthead
\multicolumn{5}{@{}l}{\emph{Table~\ref{tab:cg-mod7-w}, continued}} \\
\toprule
$k$ & degree & $w(k)_0$ & slack, $l\ge1$ & least $v_7$, $l\ge1$ \\*
\midrule
\endhead
\multicolumn{5}{r@{}}{\emph{continued on the next page}} \\
\endfoot
\endlastfoot
$1$ & $7$ & $14$ & $0$ & $2$ \\
$2$ & $14$ & $-4893$ & $0$ & $2$ \\
$3$ & $21$ & $2765$ & $0$ & $2$ \\
$4$ & $28$ & $-231497$ & $0$ & $2$ \\
$5$ & $35$ & $1937208$ & $0$ & $2$ \\
$6$ & $42$ & $-8360884$ & $0$ & $2$ \\
$7$ & $49$ & $25398809$ & $0$ & $2$ \\
$8$ & $56$ & $-54575332$ & $0$ & $2$ \\
$9$ & $63$ & $79117353$ & $0$ & $2$ \\
$10$ & $70$ & $-74626482$ & $0$ & $2$ \\
$11$ & $77$ & $43760990$ & $0$ & $2$ \\
$12$ & $84$ & $-14490126$ & $0$ & $2$ \\
$13$ & $84$ & $2072077$ & $0$ & $2$ \\
$14$ & $84$ & $-1$ & $0$ & $2$ \\
\bottomrule
\end{longtable}
\vspace{-\LTpost}\begin{center}
\begin{tabular}{@{}l@{}}
Slack of $v_7\ge\lfloor(7l+17)/9\rfloor$ at $x^l$; the recurrence has period $343$ modulo $49$.
\end{tabular}
\end{center}
}

\subsection{\texorpdfstring{$d_{15}$, $d_{19}$ and $d_{25}$ modulo powers of $5$}{d\_15, d\_19 and d\_25 modulo powers of 5}}\label{app:cg-dk}
The data for Theorems~\ref{thm:d15}--\ref{thm:d25}; the column $k=1$ is $d_1$ modulo powers of $5$, which we run through the same checks as a control.

{\footnotesize\setlength{\tabcolsep}{2.5pt}
\begin{longtable}{@{}lrrrrrrr@{}}
\caption{Theorems~\ref{thm:d15}--\ref{thm:d25}: progressions and sharpness.}
\label{tab:cg-dk-prog}\\
\toprule
$a$ & $1$ & $2$ & $3$ & $4$ & $5$ & $6$ & $7$ \\*
\midrule
\endfirsthead
\multicolumn{8}{@{}l}{\emph{Table~\ref{tab:cg-dk-prog}, continued}} \\
\toprule
$a$ & $1$ & $2$ & $3$ & $4$ & $5$ & $6$ & $7$ \\*
\midrule
\endhead
\multicolumn{8}{r@{}}{\emph{continued on the next page}} \\
\endfoot
\endlastfoot
$d_{15}$: residue & $4$ & $9$ & $84$ & $209$ & $2084$ & $5209$ & $52084$ \\
\quad $e(a)$ & $1$ & $1$ & $2$ & $2$ & $3$ & $3$ & $4$ \\
\quad least $v_5(d_k(n))$ & $1$ & $1$ & $2$ & $2$ & $3$ & $3$ & $4$ \\
\quad values of $n$ & $40000$ & $8000$ & $1600$ & $320$ & $64$ & $13$ & $2$ \\
\quad $v_5$ of $L_a$ & $1$ & $1$ & -- & -- & -- & -- & -- \\
\midrule
$d_{19}$: residue & $0$ & $5$ & $105$ & $105$ & $2605$ & $2605$ & $65105$ \\
\quad $e(a)$ & $0$ & $0$ & $1$ & $1$ & $2$ & $2$ & $3$ \\
\quad least $v_5(d_k(n))$ & $0$ & $0$ & $1$ & $1$ & $2$ & $2$ & $3$ \\
\quad values of $n$ & $40000$ & $8000$ & $1600$ & $320$ & $64$ & $13$ & $2$ \\
\quad $v_5$ of $L_a$ & $0$ & $0$ & -- & -- & -- & -- & -- \\
\midrule
$d_{25}$: residue & $4$ & $24$ & $74$ & $574$ & $1824$ & $14324$ & $45574$ \\
\quad $e(a)$ & $1$ & $2$ & $2$ & $3$ & $3$ & $4$ & $4$ \\
\quad least $v_5(d_k(n))$ & $1$ & $2$ & $2$ & $3$ & $3$ & $4$ & $4$ \\
\quad values of $n$ & $40000$ & $8000$ & $1600$ & $320$ & $64$ & $12$ & $2$ \\
\quad $v_5$ of $L_a$ & $1$ & $2$ & -- & -- & -- & -- & -- \\
\bottomrule
\end{longtable}
\vspace{-\LTpost}\begin{center}
\begin{tabular}{@{}l@{}}
$n=5^aN+{}$residue, over $n<2\cdot10^{5}$; $d_k(n)$ modulo $5^{20}$.
\end{tabular}
\end{center}
}

{\footnotesize\setlength{\tabcolsep}{2.5pt}
\begin{longtable}{@{}lrrrrr@{}}
\caption{The fundamental relations $T_j=z^{k+1}U^{(0)}(x^j)$.}
\label{tab:cg-dk-rel}\\
\toprule
$j$ & $0$ & $1$ & $2$ & $3$ & $4$ \\*
\midrule
\endfirsthead
\multicolumn{6}{@{}l}{\emph{Table~\ref{tab:cg-dk-rel}, continued}} \\
\toprule
$j$ & $0$ & $1$ & $2$ & $3$ & $4$ \\*
\midrule
\endhead
\multicolumn{6}{r@{}}{\emph{continued on the next page}} \\
\endfoot
\endlastfoot
$d_{15}$: degree & $93$ & $98$ & $103$ & $108$ & $113$ \\
\quad lowest power & $4$ & $4$ & $4$ & $4$ & $4$ \\
$d_{19}$: degree & $117$ & $122$ & $127$ & $132$ & $137$ \\
\quad lowest power & $4$ & $5$ & $5$ & $5$ & $5$ \\
$d_{25}$: degree & $153$ & $158$ & $163$ & $168$ & $173$ \\
\quad lowest power & $6$ & $6$ & $6$ & $6$ & $6$ \\
\bottomrule
\end{longtable}
\vspace{-\LTpost}\begin{center}
\begin{tabular}{@{}l@{}}
Degree $6k+3+5j$, lowest power $\lceil(j+k+1)/5\rceil$.
\end{tabular}
\end{center}
}

{\footnotesize\setlength{\tabcolsep}{2.5pt}
\begin{longtable}{@{}lrrrr@{}}
\caption{Theorem~\ref{thm:dk-A}: base cases $m\le4$, $n\le5$.}
\label{tab:cg-dk-A}\\
\toprule
 & $k=1$ & $k=15$ & $k=19$ & $k=25$ \\*
\midrule
\endfirsthead
\multicolumn{5}{@{}l}{\emph{Table~\ref{tab:cg-dk-A}, continued}} \\
\toprule
 & $k=1$ & $k=15$ & $k=19$ & $k=25$ \\*
\midrule
\endhead
\multicolumn{5}{r@{}}{\emph{continued on the next page}} \\
\endfoot
\endlastfoot
$\kappa_0$ & $2$ & $16$ & $20$ & $26$ \\
$\varepsilon_0=-(6k+4)$ & $-10$ & $-94$ & $-118$ & $-154$ \\
$r_0(m)$, $m=0,\dots,4$ & $1,1,1,1,2$ & $4,4,4,4,4$ & $4,5,5,5,5$ & $6,6,6,6,6$ \\
lowest power & $1,1,1,1,2$ & $4,4,4,4,4$ & $4,5,5,5,5$ & $6,6,6,6,6$ \\
largest $\varepsilon$ allowed & $-10$ & $-94$ & $-118$ & $-154$ \\
\bottomrule
\end{longtable}
}

{\footnotesize\setlength{\tabcolsep}{2.5pt}
\begin{longtable}{@{}lrrrr@{}}
\caption{Lemma~\ref{lem:dk-B}: the deviants, and the column bounds $M_i$.}
\label{tab:cg-dk-dev}\\
\toprule
 & $k=1$ & $k=15$ & $k=19$ & $k=25$ \\*
\midrule
\endfirsthead
\multicolumn{5}{@{}l}{\emph{Table~\ref{tab:cg-dk-dev}, continued}} \\
\toprule
 & $k=1$ & $k=15$ & $k=19$ & $k=25$ \\*
\midrule
\endhead
\multicolumn{5}{r@{}}{\emph{continued on the next page}} \\
\endfoot
\endlastfoot
step with deviants & $U^{(1)}$ & $U^{(0)}$ & $U^{(0)}$ & $U^{(1)}$ \\
deviant pairs & $3$ & $84$ & $124$ & $45$ \\
columns $m$ & $1\text{--}3$ & $1\text{--}5$ & $1\text{--}6$ & $1\text{--}33$ \\
rows $r$ & $1$ & $4\text{--}20$ & $5\text{--}25$ & $1\text{--}7$ \\
$m_{\mathrm{hi}}$, $U^{(1)}$ and $U^{(0)}$ & $4,3$ & $22,6$ & $27,7$ & $34,9$ \\
$M_1$, $M_0$ & $4,3$ & $22,6$ & $27,7$ & $34,9$ \\
rank of $\Phi_1$, $\Phi_0$ & $1,0$ & $1,1$ & $1,1$ & $7,0$ \\
\bottomrule
\end{longtable}
}

{\footnotesize\setlength{\tabcolsep}{2.5pt}
\begin{longtable}{@{}lrrr@{}}
\caption{Lemma~\ref{lem:dk-B}: the deviant pairs $(m,r)$.}
\label{tab:cg-dk-devlist}\\
\toprule
 & rows $r$ & columns $m$ & pairs \\*
\midrule
\endfirsthead
\multicolumn{4}{@{}l}{\emph{Table~\ref{tab:cg-dk-devlist}, continued}} \\
\toprule
 & rows $r$ & columns $m$ & pairs \\*
\midrule
\endhead
\multicolumn{4}{r@{}}{\emph{continued on the next page}} \\
\endfoot
\endlastfoot
$d_{1}$, $U^{(1)}$ & $1$ & $1,\dots,3$ & $3$ \\
$d_{15}$, $U^{(0)}$ & $4$ & $1,\dots,4$ & $4$ \\
 & $5,\dots,20$ & $1,\dots,5$ & $80$ \\
$d_{19}$, $U^{(0)}$ & $5$ & $1,\dots,5$ & $5$ \\
 & $6,\dots,24$ & $1,\dots,6$ & $114$ \\
 & $25$ & $2,\dots,6$ & $5$ \\
$d_{25}$, $U^{(1)}$ & $1$ & $1,\dots,5$ & $5$ \\
 & $2$ & $4,\dots,10$ & $7$ \\
 & $3$ & $9,\dots,15$ & $7$ \\
 & $4$ & $14,\dots,20$ & $7$ \\
 & $5$ & $19,\dots,25$ & $7$ \\
 & $6$ & $24,\dots,30$ & $7$ \\
 & $7$ & $29,\dots,33$ & $5$ \\
\bottomrule
\end{longtable}
\vspace{-\LTpost}\begin{center}
\begin{tabular}{@{}l@{}}
For each row $r$ the deviant columns form an interval.
\end{tabular}
\end{center}
}

{\footnotesize\setlength{\tabcolsep}{2.5pt}
\begin{longtable}{@{}lrrrrrrrrrrr@{}}
\caption{The conditions $\Phi_i$ modulo $5$.}
\label{tab:cg-dk-forms}\\
\toprule
 & $d_{15}$ &  & $d_{19}$ &  & $d_{25}$ &  &  &  &  &  &  \\*
$m$ & $\Phi_0$ & $\Phi_1$ & $\Phi_0$ & $\Phi_1$ & $\Phi_1^{(1)}$ & $\Phi_1^{(2)}$ & $\Phi_1^{(3)}$ & $\Phi_1^{(4)}$ & $\Phi_1^{(5)}$ & $\Phi_1^{(6)}$ & $\Phi_1^{(7)}$ \\*
\midrule
\endfirsthead
\multicolumn{12}{@{}l}{\emph{Table~\ref{tab:cg-dk-forms}, continued}} \\
\toprule
 & $d_{15}$ &  & $d_{19}$ &  & $d_{25}$ &  &  &  &  &  &  \\*
$m$ & $\Phi_0$ & $\Phi_1$ & $\Phi_0$ & $\Phi_1$ & $\Phi_1^{(1)}$ & $\Phi_1^{(2)}$ & $\Phi_1^{(3)}$ & $\Phi_1^{(4)}$ & $\Phi_1^{(5)}$ & $\Phi_1^{(6)}$ & $\Phi_1^{(7)}$ \\*
\midrule
\endhead
\multicolumn{12}{r@{}}{\emph{continued on the next page}} \\
\endfoot
\endlastfoot
$1$ & $1$ & $1$ &  &  & $1$ &  &  &  &  &  &  \\
$2$ & $3$ & $1$ & $1$ &  & $1$ &  &  &  &  &  &  \\
$3$ &  & $1$ & $3$ &  & $1$ &  &  &  &  &  &  \\
$4$ & $1$ & $4$ &  & $1$ &  & $1$ &  &  &  &  &  \\
$5$ &  & $1$ & $1$ &  & $1$ &  &  &  &  &  &  \\
$6$ &  & $3$ &  & $4$ & $2$ & $4$ &  &  &  &  &  \\
$7$ &  & $3$ &  & $4$ & $2$ & $4$ &  &  &  &  &  \\
$8$ &  & $3$ &  & $4$ & $2$ & $4$ &  &  &  &  &  \\
$9$ &  & $1$ &  & $1$ &  &  & $1$ &  &  &  &  \\
$10$ &  & $3$ &  & $4$ & $2$ & $4$ &  &  &  &  &  \\
$11$ &  &  &  & $2$ & $4$ & $3$ & $4$ &  &  &  &  \\
$12$ &  &  &  & $2$ & $4$ & $3$ & $4$ &  &  &  &  \\
$13$ &  &  &  & $2$ & $4$ & $3$ & $4$ &  &  &  &  \\
$14$ &  & $4$ &  & $4$ &  &  &  & $1$ &  &  &  \\
$15$ &  &  &  & $2$ & $4$ & $3$ & $4$ &  &  &  &  \\
$16$ &  & $1$ &  &  & $3$ & $1$ & $3$ & $4$ &  &  &  \\
$17$ &  & $1$ &  &  & $3$ & $1$ & $3$ & $4$ &  &  &  \\
$18$ &  & $1$ &  &  & $3$ & $1$ & $3$ & $4$ &  &  &  \\
$19$ &  & $2$ &  & $1$ &  &  &  &  & $1$ &  &  \\
$20$ &  & $1$ &  &  & $3$ & $1$ & $3$ & $4$ &  &  &  \\
$21$ &  &  &  & $4$ & $1$ & $2$ & $1$ & $3$ & $4$ &  &  \\
$22$ &  &  &  & $4$ & $1$ & $2$ & $1$ & $3$ & $4$ &  &  \\
$23$ &  &  &  & $4$ & $1$ & $2$ & $1$ & $3$ & $4$ &  &  \\
$24$ &  &  &  & $3$ &  &  &  &  &  & $1$ &  \\
$25$ &  &  &  & $4$ & $1$ & $2$ & $1$ & $3$ & $4$ &  &  \\
$26$ &  &  &  &  & $2$ & $4$ & $2$ & $1$ & $3$ & $4$ &  \\
$27$ &  &  &  &  & $2$ & $4$ & $2$ & $1$ & $3$ & $4$ &  \\
$28$ &  &  &  &  & $2$ & $4$ & $2$ & $1$ & $3$ & $4$ &  \\
$29$ &  &  &  &  &  &  &  &  &  &  & $1$ \\
$30$ &  &  &  &  & $2$ & $4$ & $2$ & $1$ & $3$ & $4$ &  \\
$31$ &  &  &  &  & $4$ & $3$ & $4$ & $2$ & $1$ & $3$ & $4$ \\
$32$ &  &  &  &  & $4$ & $3$ & $4$ & $2$ & $1$ & $3$ & $4$ \\
$33$ &  &  &  &  & $4$ & $3$ & $4$ & $2$ & $1$ & $3$ & $4$ \\
\bottomrule
\end{longtable}
\vspace{-\LTpost}\begin{center}
\begin{tabular}{@{}l@{}}
Coefficient of $u(m)$, or of $t(m)$ for $\Phi_0$; blank is $0$.
\end{tabular}
\end{center}
}

{\footnotesize\setlength{\tabcolsep}{2.5pt}
\begin{longtable}{@{}lrrrrrr@{}}
\caption{Propositions~\ref{prop:dk-D}--\ref{prop:dk-F}: the row-span checks.}
\label{tab:cg-dk-DEF}\\
\toprule
 & rows used & $n=1$ & $n=2$ & $n=3$ & $n=4$ & $n=5$ \\*
\midrule
\endfirsthead
\multicolumn{7}{@{}l}{\emph{Table~\ref{tab:cg-dk-DEF}, continued}} \\
\toprule
 & rows used & $n=1$ & $n=2$ & $n=3$ & $n=4$ & $n=5$ \\*
\midrule
\endhead
\multicolumn{7}{r@{}}{\emph{continued on the next page}} \\
\endfoot
\endlastfoot
$d_{1}$, $U^{(1)}$ & $1$ & I, II & I, II & I, II & I, II & I, II \\
$d_{1}$, $U^{(0)}$ & $3$ & I, II & I, II & I, II & I, II & I, II \\
$d_{15}$, $U^{(1)}$ & $3$ & I, II & I, II & I, II & I, II & I, II \\
$d_{15}$, $U^{(0)}$ & $20$ & I, II & I, II & I, II & I, II & I, II \\
$d_{19}$, $U^{(1)}$ & $3$ & I, II & I, II & I, II & I, II & I, II \\
$d_{19}$, $U^{(0)}$ & $22$ & I, II & I, II & I, II & I, II & I, II \\
$d_{25}$, $U^{(1)}$ & $7$ & I, II & I, II & I, II & I, II & I, II \\
$d_{25}$, $U^{(0)}$ & $33$ & I, II & I, II & I, II & I, II & I, II \\
\bottomrule
\end{longtable}
\vspace{-\LTpost}\begin{center}
\begin{tabular}{@{}l@{}}
Conditions (I) and (II) hold at each $n$; tables at $n$ and $n+5$ agree modulo $25$.
\end{tabular}
\end{center}
}


\section{Supplementary data for Section~\ref{sec:spt}}\label{app:spt}


Everything in this appendix was recomputed by our code (Section~\ref{sec:availability}). Fractions are written $a/b$.

\subsection{The modular classes}\label{app:spt-mod}
The data for Theorems~\ref{thm:spt-mod57} and~\ref{thm:spt-mod13}. In Table~\ref{tab:spt-mod-cusps}, at each cusp $s\ne\infty$ of $\Gamma_1(\ell)$, the invariant orders are given: the bound of Lemma~\ref{lem:spt-cusp}, the least order of the terms, and the order of the first term $Y_1$. The contribution to the valence bound is the width times (order of $Y_1$ minus the lesser of the first two).

{\footnotesize\setlength{\tabcolsep}{2.5pt}
\begin{longtable}{@{}lrrrrr@{}}
\caption{Proof data for Theorem~\ref{thm:spt-mod57}. For each class $\ell n+k$ and each cusp $s\ne\infty$ of $\Gamma_1(\ell)$: the width, the bound of Lemma~\ref{lem:spt-cusp} for the order of $\widehat G_k$, the least order of the terms $Y_i$, the order of $Y_1$, and the contribution to the valence bound; then the valence bound and the numbers of coefficients needed and compared.}
\label{tab:spt-mod-cusps}\\
\toprule
$5n+1$: cusp & $0$ & $1/2$ & $2/5$ \\*
\midrule
\endfirsthead
\multicolumn{6}{@{}l}{\emph{Table~\ref{tab:spt-mod-cusps}, continued}} \\
\toprule
\endhead
\multicolumn{6}{r@{}}{\emph{continued on the next page}} \\
\endfoot
\endlastfoot
\quad width & $5$ & $5$ & $1$ \\
\quad bound for $\widehat G_k$ & $-5/24$ & $-5/24$ & $-1/120$ \\
\quad least order of the $Y_i$ & $-5/24$ & $-5/24$ & $47/120$ \\
\quad order of $Y_1$ & $-5/24$ & $-5/24$ & $407/120$ \\
\quad contribution & $0$ & $0$ & $17/5$ \\
\quad valence bound & $17/5$ &  &  \\
\quad coefficients needed & $4$ &  &  \\
\quad coefficients compared & $34$ &  &  \\
\midrule
$5n+2$: cusp & $0$ & $1/2$ & $2/5$ \\*
\midrule
\quad width & $5$ & $5$ & $1$ \\
\quad bound for $\widehat G_k$ & $-5/24$ & $-5/24$ & $-1/120$ \\
\quad least order of the $Y_i$ & $-5/24$ & $-5/24$ & $23/120$ \\
\quad order of $Y_1$ & $-5/24$ & $-5/24$ & $383/120$ \\
\quad contribution & $0$ & $0$ & $16/5$ \\
\quad valence bound & $16/5$ &  &  \\
\quad coefficients needed & $4$ &  &  \\
\quad coefficients compared & $34$ &  &  \\
\midrule
$7n+1$: cusp & $0$ & $1/2$ & $1/3$ & $2/7$ & $3/7$ \\*
\midrule
\quad width & $7$ & $7$ & $7$ & $1$ & $1$ \\
\quad bound for $\widehat G_k$ & $-7/24$ & $-7/24$ & $-7/24$ & $-1/168$ & $-1/168$ \\
\quad least order of the $Y_i$ & $-7/24$ & $-7/24$ & $-7/24$ & $71/168$ & $95/168$ \\
\quad order of $Y_1$ & $-25/168$ & $-25/168$ & $-25/168$ & $407/168$ & $263/168$ \\
\quad contribution & $1$ & $1$ & $1$ & $17/7$ & $11/7$ \\
\quad valence bound & $7$ &  &  &  &  \\
\quad coefficients needed & $10$ &  &  &  &  \\
\quad coefficients compared & $40$ &  &  &  &  \\
\midrule
$7n+3$: cusp & $0$ & $1/2$ & $1/3$ & $2/7$ & $3/7$ \\*
\midrule
\quad width & $7$ & $7$ & $7$ & $1$ & $1$ \\
\quad bound for $\widehat G_k$ & $-7/24$ & $-7/24$ & $-7/24$ & $-1/168$ & $-1/168$ \\
\quad least order of the $Y_i$ & $-7/24$ & $-7/24$ & $-7/24$ & $95/168$ & $23/168$ \\
\quad order of $Y_1$ & $-25/168$ & $-25/168$ & $-25/168$ & $263/168$ & $359/168$ \\
\quad contribution & $1$ & $1$ & $1$ & $11/7$ & $15/7$ \\
\quad valence bound & $47/7$ &  &  &  &  \\
\quad coefficients needed & $9$ &  &  &  &  \\
\quad coefficients compared & $39$ &  &  &  &  \\
\midrule
$7n+4$: cusp & $0$ & $1/2$ & $1/3$ & $2/7$ & $3/7$ \\*
\midrule
\quad width & $7$ & $7$ & $7$ & $1$ & $1$ \\
\quad bound for $\widehat G_k$ & $-7/24$ & $-7/24$ & $-7/24$ & $-1/168$ & $-1/168$ \\
\quad least order of the $Y_i$ & $-7/24$ & $-7/24$ & $-7/24$ & $23/168$ & $71/168$ \\
\quad order of $Y_1$ & $-25/168$ & $-25/168$ & $-25/168$ & $359/168$ & $407/168$ \\
\quad contribution & $1$ & $1$ & $1$ & $15/7$ & $17/7$ \\
\quad valence bound & $53/7$ &  &  &  &  \\
\quad coefficients needed & $9$ &  &  &  &  \\
\quad coefficients compared & $39$ &  &  &  &  \\
\bottomrule
\end{longtable}
\vspace{-\LTpost}\begin{center}
\begin{tabular}{@{}l@{}}
$\Gamma_1(5)$ has $23$ generators and $\Gamma_1(7)$ has $44$, on which all multipliers were checked.
\end{tabular}
\end{center}
}

{\footnotesize\setlength{\tabcolsep}{2.5pt}
\begin{longtable}{@{}lrrrrrrrrrrrr@{}}
\caption{Proof data for Theorem~\ref{thm:spt-mod13}. At each cusp of $\Gamma_1(13)$, the width and, for each class $k$, the order of $W_k$ plus the bound for the order of $\widehat G_k$.}
\label{tab:spt-13-cusps}\\
\toprule
cusp & $0$ & $1/2$ & $1/3$ & $1/4$ & $1/5$ & $1/6$ & $2/13$ & $3/13$ & $4/13$ & $5/13$ & $6/13$ & $\infty$ \\*
\midrule
\endfirsthead
\multicolumn{13}{@{}l}{\emph{Table~\ref{tab:spt-13-cusps}, continued}} \\
\toprule
cusp & $0$ & $1/2$ & $1/3$ & $1/4$ & $1/5$ & $1/6$ & $2/13$ & $3/13$ & $4/13$ & $5/13$ & $6/13$ & $\infty$ \\*
\midrule
\endhead
\multicolumn{13}{r@{}}{\emph{continued on the next page}} \\
\endfoot
\endlastfoot
width & $13$ & $13$ & $13$ & $13$ & $13$ & $13$ & $1$ & $1$ & $1$ & $1$ & $1$ & $1$ \\*
$k=2$ & $1/13$ & $1/13$ & $1/13$ & $1/13$ & $1/13$ & $1/13$ & $10/13$ & $4/13$ & $6/13$ & $29/13$ & $8/13$ & $0$ \\*
$k=3$ & $1/13$ & $1/13$ & $1/13$ & $1/13$ & $1/13$ & $1/13$ & $6/13$ & $21/13$ & $3/13$ & $4/13$ & $24/13$ & $0$ \\*
$k=5$ & $0$ & $0$ & $0$ & $0$ & $0$ & $0$ & $37/13$ & $29/13$ & $36/13$ & $19/13$ & $4/13$ & $1$ \\*
$k=7$ & $0$ & $0$ & $0$ & $0$ & $0$ & $0$ & $3/13$ & $11/13$ & $4/13$ & $21/13$ & $10/13$ & $0$ \\*
$k=9$ & $1/13$ & $1/13$ & $1/13$ & $1/13$ & $1/13$ & $1/13$ & $8/13$ & $19/13$ & $11/13$ & $23/13$ & $3/13$ & $0$ \\*
$k=10$ & $1/13$ & $1/13$ & $1/13$ & $1/13$ & $1/13$ & $1/13$ & $17/13$ & $10/13$ & $21/13$ & $11/13$ & $6/13$ & $0$ \\
\bottomrule
\end{longtable}
\vspace{-\LTpost}\begin{center}
\begin{tabular}{@{}l@{}}
Invariant orders; at $\infty$ the exact order $(24k-1)/312$ of $\widehat G_k$ is used.
\end{tabular}
\end{center}
}

\subsection{The mock classes for \texorpdfstring{$\ell=5$ and $7$}{l = 5 and 7}}\label{app:spt-mock57}
The data for Theorem~\ref{thm:spt-mock57}: the cancellation identities of Step~3 and the valence bounds of Step~4.

{\footnotesize\setlength{\tabcolsep}{2.5pt}
\begin{longtable}{@{}l@{\qquad}rrrr@{\qquad}rrrr@{\qquad}rrrr@{}}
\caption{The cancellation identities of Step~3 in the proof of Theorem~\ref{thm:spt-mock57}. For each class equation and each $a$ with a nonempty coefficient: whether the coefficient is that of $m(q^a,q^{3\ell},-1)$ or of $Dm$, its number of terms, and the valence bound of the theta identity that shows it is $0$.}
\label{tab:spt-cancel57}\\
\toprule
\endfirsthead
\multicolumn{13}{@{}l}{\emph{Table~\ref{tab:spt-cancel57}, continued}} \\
\toprule
\endhead
\multicolumn{13}{r@{}}{\emph{continued on the next page}} \\
\endfoot
\endlastfoot
 & \multicolumn{4}{c}{$\ell=5$, $k=0$ ($t=2$)} & \multicolumn{4}{c}{$\ell=5$, $k=3$ ($t=3$)} & \multicolumn{4}{c}{$\ell=7$, $t=1$} \\*
\cmidrule(lr){2-5} \cmidrule(lr){6-9} \cmidrule(lr){10-13}
$a$ & $2$ & $2$ & $7$ & $7$ & $1$ & $1$ & $4$ & $4$ & $4$ & $4$ & $10$ & $10$ \\*
\cmidrule(lr){2-5} \cmidrule(lr){6-9} \cmidrule(lr){10-13}
sum & $m$ & $Dm$ & $m$ & $Dm$ & $m$ & $Dm$ & $m$ & $Dm$ & $m$ & $Dm$ & $m$ & $Dm$ \\
terms & $3$ & $3$ & $3$ & $3$ & $3$ & $3$ & $3$ & $3$ & $3$ & $3$ & $3$ & $3$ \\
bound & $2$ & $2$ & $1$ & $1$ & $2$ & $2$ & $1$ & $1$ & $4$ & $4$ & $2$ & $2$ \\
\midrule
 & \multicolumn{4}{c}{$\ell=7$, $t=2$} & \multicolumn{4}{c}{$\ell=7$, $t=4$} & \multicolumn{4}{c}{} \\*
\cmidrule(lr){2-5} \cmidrule(lr){6-9}
$a$ & $2$ & $2$ & $5$ & $5$ & $1$ & $1$ & $8$ & $8$ &  &  &  &  \\*
\cmidrule(lr){2-5} \cmidrule(lr){6-9}
sum & $m$ & $Dm$ & $m$ & $Dm$ & $m$ & $Dm$ & $m$ & $Dm$ &  &  &  &  \\
terms & $3$ & $3$ & $3$ & $3$ & $3$ & $3$ & $3$ & $3$ &  &  &  &  \\
bound & $4$ & $4$ & $3$ & $3$ & $4$ & $4$ & $3$ & $3$ &  &  &  &  \\
\bottomrule
\end{longtable}
\vspace{-\LTpost}\begin{center}
\begin{tabular}{@{}l@{}}
Valence formula on $\Gamma_1(15)$ ($\ell=5$) and $\Gamma_1(21)$ ($\ell=7$); the other canonical sums have empty coefficients.
\end{tabular}
\end{center}
}

{\footnotesize\setlength{\tabcolsep}{2.5pt}
\begin{longtable}{@{}lrrrrr@{}}
\caption{Theorem~\ref{thm:spt-mock57}: the weight-$2$ remainders.}
\label{tab:spt-rem57}\\
\toprule
 & $5n$ & $5n+3$ & $t=1$ & $t=2$ & $t=4$ \\*
\midrule
\endfirsthead
\multicolumn{6}{@{}l}{\emph{Table~\ref{tab:spt-rem57}, continued}} \\
\toprule
 & $5n$ & $5n+3$ & $t=1$ & $t=2$ & $t=4$ \\*
\midrule
\endhead
\multicolumn{6}{r@{}}{\emph{continued on the next page}} \\
\endfoot
\endlastfoot
equation $t$ & $2$ & $3$ & $1$ & $2$ & $4$ \\*
Appell sums in $Z_t$ & $8$ & $10$ & $14$ & $15$ & $16$ \\*
remainder terms & $28$ & $28$ & $45$ & $45$ & $45$ \\*
\quad of them with $E$ & $24$ & $24$ & $24$ & $24$ & $24$ \\*
distinct eta quotients & $13$ & $13$ & $30$ & $30$ & $30$ \\*
group $\Gamma_1(N)$, $N$ & $150$ & $150$ & $294$ & $294$ & $294$ \\*
Sturm bound & $1200$ & $1200$ & $4704$ & $4704$ & $4704$ \\*
poles at the cusps & $1327$ & $1323$ & $7512$ & $7506$ & $7508$ \\*
$\operatorname{ord}_\infty T_0$ & $2$ & $3$ & $15$ & $16$ & $11$ \\*
valence bound & $2525$ & $2520$ & $12201$ & $12194$ & $12201$ \\*
vanishes through $q^n$, $n$ & $2527$ & $2523$ & $12216$ & $12210$ & $12212$ \\*
class-variable coefficients & $507$ & $506$ & $1747$ & $1746$ & $1746$ \\
\bottomrule
\end{longtable}
\vspace{-\LTpost}\begin{center}
\begin{tabular}{@{}l@{}}
$\Gamma_1(150)$: $14054$ generators, $224$ cusps; $\Gamma_1(294)$: $54636$ generators, $480$ cusps.
\end{tabular}
\end{center}
}

\subsection{The mock classes for \texorpdfstring{$\ell=13$}{l = 13}}\label{app:spt-mock13}
The data for Theorem~\ref{thm:spt-mock13}. The $6\times6$ system of Step~1, with rows $t=1,3,4,9,10,12$ and columns $G_k$, $k=0,1,4,8,11,12$, is
\[
  \begin{pmatrix}\epsilon_{1} & \epsilon_{0} & 0 & 0 & 0 & q\epsilon_{2}\\0 & \epsilon_{2} & q\epsilon_{12} & 0 & q\epsilon_{5} & 0\\0 & 0 & \epsilon_{0} & q\epsilon_{9} & 0 & q\epsilon_{5}\\\epsilon_{9} & 0 & \epsilon_{5} & \epsilon_{1} & 0 & 0\\0 & \epsilon_{9} & 0 & \epsilon_{2} & q\epsilon_{12} & 0\\\epsilon_{12} & 0 & 0 & 0 & \epsilon_{1} & \epsilon_{0}\end{pmatrix}.
\]

{\footnotesize\setlength{\tabcolsep}{2.5pt}
\begin{longtable}{@{}lrrrrrrr@{}}
\caption{Theorem~\ref{thm:spt-mock13}: the Euler $13$-dissection.}
\label{tab:spt-euler13}\\
\toprule
$s$ & $0$ & $1$ & $2$ & $5$ & $7$ & $9$ & $12$ \\*
\midrule
\endfirsthead
\multicolumn{8}{@{}l}{\emph{Table~\ref{tab:spt-euler13}, continued}} \\
\toprule
$s$ & $0$ & $1$ & $2$ & $5$ & $7$ & $9$ & $12$ \\*
\midrule
\endhead
\multicolumn{8}{r@{}}{\emph{continued on the next page}} \\
\endfoot
\endlastfoot
level & $39$ & $39$ & $39$ & $39$ & -- & $39$ & $39$ \\*
bound & $14$ & $14$ & $14$ & $14$ & trivial & $14$ & $14$ \\
\bottomrule
\end{longtable}
\vspace{-\LTpost}\begin{center}
\begin{tabular}{@{}l@{}}
Valence formula on $\Gamma_1(39)$; the case $s=7$ is $\epsilon_7=J_{13}$, with nothing to prove.
\end{tabular}
\end{center}
}

{\footnotesize\setlength{\tabcolsep}{2.5pt}
\begin{longtable}{@{}l@{\qquad}rrrrrr@{\qquad}rrrrrr@{\qquad}rrrrrr@{}}
\caption{Theorem~\ref{thm:spt-mock13}: the coefficients of $m(q^a,q^{39},q^{13})$ and $Dm$.}
\label{tab:spt-cancel13}\\
\toprule
\endfirsthead
\multicolumn{19}{@{}l}{\emph{Table~\ref{tab:spt-cancel13}, continued}} \\
\toprule
\endhead
\multicolumn{19}{r@{}}{\emph{continued on the next page}} \\
\endfoot
\endlastfoot
 & \multicolumn{6}{c}{$t=1$} & \multicolumn{6}{c}{$t=3$} & \multicolumn{6}{c}{$t=4$} \\*
\cmidrule(lr){2-7} \cmidrule(lr){8-13} \cmidrule(lr){14-19}
$a$ & $2$ & $4$ & $7$ & $11$ & $17$ & $19$ & $2$ & $5$ & $8$ & $10$ & $11$ & $16$ & $1$ & $4$ & $5$ & $8$ & $14$ & $17$ \\*
\cmidrule(lr){2-7} \cmidrule(lr){8-13} \cmidrule(lr){14-19}
bound, $m$ & $14$ & $14$ & $14$ & $12$ & $13$ & $11$ & $14$ & $14$ & $11$ & $14$ & $13$ & $10$ & $14$ & $14$ & $14$ & $12$ & $13$ & $10$ \\
bound, $Dm$ & $14$ & $14$ & $14$ & $12$ & $13$ & $11$ & $14$ & $14$ & $11$ & $14$ & $13$ & $10$ & $14$ & $14$ & $14$ & $12$ & $13$ & $10$ \\
\midrule
 & \multicolumn{6}{c}{$t=9$} & \multicolumn{6}{c}{$t=10$} & \multicolumn{6}{c}{$t=12$} \\*
\cmidrule(lr){2-7} \cmidrule(lr){8-13} \cmidrule(lr){14-19}
$a$ & $1$ & $5$ & $7$ & $8$ & $14$ & $19$ & $1$ & $2$ & $10$ & $11$ & $14$ & $16$ & $4$ & $7$ & $10$ & $16$ & $17$ & $19$ \\*
\cmidrule(lr){2-7} \cmidrule(lr){8-13} \cmidrule(lr){14-19}
bound, $m$ & $14$ & $14$ & $14$ & $10$ & $11$ & $13$ & $14$ & $14$ & $14$ & $13$ & $13$ & $11$ & $14$ & $14$ & $14$ & $11$ & $12$ & $11$ \\
bound, $Dm$ & $14$ & $14$ & $14$ & $10$ & $11$ & $13$ & $14$ & $14$ & $14$ & $13$ & $13$ & $11$ & $14$ & $14$ & $14$ & $11$ & $12$ & $11$ \\
\bottomrule
\end{longtable}
\vspace{-\LTpost}\begin{center}
\begin{tabular}{@{}l@{}}
Each a three-term theta identity on $\Gamma_1(39)$.
\end{tabular}
\end{center}
}

{\footnotesize\setlength{\tabcolsep}{2.5pt}
\begin{longtable}{@{}lrrrrrr@{}}
\caption{Theorem~\ref{thm:spt-mock13}: the weight-$2$ remainders on $\Gamma_H(507)$.}
\label{tab:spt-rem13}\\
\toprule
$t$ & $1$ & $3$ & $4$ & $9$ & $10$ & $12$ \\*
\midrule
\endfirsthead
\multicolumn{7}{@{}l}{\emph{Table~\ref{tab:spt-rem13}, continued}} \\
\toprule
$t$ & $1$ & $3$ & $4$ & $9$ & $10$ & $12$ \\*
\midrule
\endhead
\multicolumn{7}{r@{}}{\emph{continued on the next page}} \\
\endfoot
\endlastfoot
mock classes & $0,1,12$ & $1,4,11$ & $4,8,12$ & $0,4,8$ & $1,8,11$ & $0,11,12$ \\*
Appell sums & $28$ & $30$ & $30$ & $28$ & $30$ & $28$ \\*
remainder terms & $772$ & $767$ & $770$ & $634$ & $770$ & $778$ \\*
distinct eta quotients & $31$ & $30$ & $30$ & $30$ & $31$ & $33$ \\*
valence bound & $7476$ & $7166$ & $7466$ & $7055$ & $7485$ & $7383$ \\*
class-variable coefficients & $577$ & $553$ & $576$ & $544$ & $577$ & $569$ \\
\bottomrule
\end{longtable}
\vspace{-\LTpost}\begin{center}
\begin{tabular}{@{}l@{}}
Index $8736$, $336$ cusps, $16624$ generators; the expansions start at the lowest exponent of any term.
\end{tabular}
\end{center}
}

{\footnotesize\setlength{\tabcolsep}{2.5pt}
\begin{longtable}{@{}lrrrrrr@{}}
\caption{Theorem~\ref{thm:spt-mock13}: the polynomials $P_k$.}
\label{tab:spt-13-mock}\\
\toprule
$k$ & $0$ & $1$ & $4$ & $8$ & $11$ & $12$ \\*
\midrule
\endfirsthead
\multicolumn{7}{@{}l}{\emph{Table~\ref{tab:spt-13-mock}, continued}} \\
\toprule
$k$ & $0$ & $1$ & $4$ & $8$ & $11$ & $12$ \\*
\midrule
\endhead
\multicolumn{7}{r@{}}{\emph{continued on the next page}} \\
\endfoot
\endlastfoot
terms of $P_k$ & $137$ & $138$ & $141$ & $139$ & $137$ & $138$ \\*
largest $|c|$ & $88$ & $77$ & $97$ & $93$ & $93$ & $82$ \\*
integral $=$ rational through $q^n$, $n$ & $76$ & $76$ & $76$ & $76$ & $76$ & $76$ \\*
formula $=G_k$ for $n<$ & $580$ & $580$ & $580$ & $580$ & $580$ & $580$ \\
\bottomrule
\end{longtable}
\vspace{-\LTpost}\begin{center}
\begin{tabular}{@{}l@{}}
Degree $8$; the Sturm bound of $M_{8}(\Gamma_1(13))$ is $56$.
\end{tabular}
\end{center}
}

\subsection{Garvan's class}\label{app:spt-garvan}
The data for Theorem~\ref{thm:spt-garvan}. At each cusp $s=a/c\ne\infty$ of $\Gamma_1(\ell)$, Table~\ref{tab:spt-garvan} gives the bounds of Lemma~\ref{lem:spt-garvan-alpha} for the holomorphic parts of the projection of $A$ and of the dilate $A(\ell\tau)$, the order of $\eta(\ell\tau)$, and the resulting lower bounds for the orders of $\alpha_\ell\,\eta(\ell\tau)$ and of $\mathcal E_\ell\Phi_\ell(X_\ell)$; they agree at every cusp. The form $\Delta$ is that of the proof of Theorem~\ref{thm:spt-garvan}.

{\footnotesize\setlength{\tabcolsep}{2.5pt}
\begin{longtable}{@{}lrrrrrrrrrrr@{}}
\caption{Theorem~\ref{thm:spt-garvan}: the valence bounds on $\Gamma_1(\ell)$.}
\label{tab:spt-garvan}\\
\toprule
$\ell=5$: cusp & $0$ & $1/2$ & $2/5$ \\*
\midrule
\endfirsthead
\multicolumn{12}{@{}l}{\emph{Table~\ref{tab:spt-garvan}, continued}} \\
\toprule
\endhead
\multicolumn{12}{r@{}}{\emph{continued on the next page}} \\
\endfoot
\endlastfoot
\quad width & $5$ & $5$ & $1$ \\
\quad bound, proj.\ of $A$ & $-5/24$ & $-5/24$ & $-1/120$ \\
\quad bound, $A(\ell\tau)$ & $-1/120$ & $-1/120$ & $-5/24$ \\
\quad order, $\eta(\ell\tau)$ & $1/120$ & $1/120$ & $5/24$ \\
\quad bound, $\alpha_\ell\eta(\ell\tau)$ & $-1/5$ & $-1/5$ & $0$ \\
\quad bound, $\mathcal E_\ell\Phi_\ell(X_\ell)$ & $-1/5$ & $-1/5$ & $0$ \\
\quad contribution & $1$ & $1$ & $0$ \\
\quad zeros $\mu/6$ & $2$ &  &  \\
\quad valence bound & $4$ &  &  \\
\quad compared & $35$ &  &  \\
\midrule
$\ell=7$: cusp & $0$ & $1/2$ & $1/3$ & $2/7$ & $3/7$ \\*
\midrule
\quad width & $7$ & $7$ & $7$ & $1$ & $1$ \\
\quad bound, proj.\ of $A$ & $-7/24$ & $-7/24$ & $-7/24$ & $-1/168$ & $-1/168$ \\
\quad bound, $A(\ell\tau)$ & $-1/168$ & $-1/168$ & $-1/168$ & $-7/24$ & $-7/24$ \\
\quad order, $\eta(\ell\tau)$ & $1/168$ & $1/168$ & $1/168$ & $7/24$ & $7/24$ \\
\quad bound, $\alpha_\ell\eta(\ell\tau)$ & $-2/7$ & $-2/7$ & $-2/7$ & $0$ & $0$ \\
\quad bound, $\mathcal E_\ell\Phi_\ell(X_\ell)$ & $-2/7$ & $-2/7$ & $-2/7$ & $0$ & $0$ \\
\quad contribution & $2$ & $2$ & $2$ & $0$ & $0$ \\
\quad zeros $\mu/6$ & $4$ &  &  &  &  \\
\quad valence bound & $10$ &  &  &  &  \\
\quad compared & $41$ &  &  &  &  \\
\midrule
$\ell=13$: cusp & $0$ & $1/2$ & $1/3$ & $1/4$ & $1/5$ & $1/6$ & $2/13$ & $3/13$ & $4/13$ & $5/13$ & $6/13$ \\*
\midrule
\quad width & $13$ & $13$ & $13$ & $13$ & $13$ & $13$ & $1$ & $1$ & $1$ & $1$ & $1$ \\
\quad bound, proj.\ of $A$ & $-13/24$ & $-13/24$ & $-13/24$ & $-13/24$ & $-13/24$ & $-13/24$ & $-1/312$ & $-1/312$ & $-1/312$ & $-1/312$ & $-1/312$ \\
\quad bound, $A(\ell\tau)$ & $-1/312$ & $-1/312$ & $-1/312$ & $-1/312$ & $-1/312$ & $-1/312$ & $-13/24$ & $-13/24$ & $-13/24$ & $-13/24$ & $-13/24$ \\
\quad order, $\eta(\ell\tau)$ & $1/312$ & $1/312$ & $1/312$ & $1/312$ & $1/312$ & $1/312$ & $13/24$ & $13/24$ & $13/24$ & $13/24$ & $13/24$ \\
\quad bound, $\alpha_\ell\eta(\ell\tau)$ & $-7/13$ & $-7/13$ & $-7/13$ & $-7/13$ & $-7/13$ & $-7/13$ & $0$ & $0$ & $0$ & $0$ & $0$ \\
\quad bound, $\mathcal E_\ell\Phi_\ell(X_\ell)$ & $-7/13$ & $-7/13$ & $-7/13$ & $-7/13$ & $-7/13$ & $-7/13$ & $0$ & $0$ & $0$ & $0$ & $0$ \\
\quad contribution & $7$ & $7$ & $7$ & $7$ & $7$ & $7$ & $0$ & $0$ & $0$ & $0$ & $0$ \\
\quad zeros $\mu/6$ & $14$ &  &  &  &  &  &  &  &  &  &  \\
\quad valence bound & $56$ &  &  &  &  &  &  &  &  &  &  \\
\quad compared & $87$ &  &  &  &  &  &  &  &  &  &  \\
\bottomrule
\end{longtable}
\vspace{-\LTpost}\begin{center}
\begin{tabular}{@{}l@{}}
Invariant orders; the contribution is minus the width times the lesser of the last two bounds. \\
Multipliers checked on $23$, $44$ and $146$ generators of $\Gamma_1(\ell)$, $\ell=5,7,13$.
\end{tabular}
\end{center}
}

\subsection{Coefficient checks}\label{app:spt-coeff}
Table~\ref{tab:spt-coeff} lists, for every class, the theorem that gives its formula and the number of coefficients of $G_k$ compared with $a(\ell n+k)$ in the proofs and in our numerical checks. The valence bounds above, not these comparisons, are what prove the formulas.

{\footnotesize\setlength{\tabcolsep}{2.5pt}
\begin{longtable}{@{}lrrrrrrrrrrrrr@{}}
\caption{Coefficient checks of every class.}
\label{tab:spt-coeff}\\
\toprule
$\ell=5$: $k$ & $0$ & $1$ & $2$ & $3$ & $4$ \\*
\midrule
\endfirsthead
\multicolumn{14}{@{}l}{\emph{Table~\ref{tab:spt-coeff}, continued}} \\
\toprule
\endhead
\multicolumn{14}{r@{}}{\emph{continued on the next page}} \\
\endfoot
\endlastfoot
\quad theorem & \ref{thm:spt-mock57} & \ref{thm:spt-mod57} & \ref{thm:spt-mod57} & \ref{thm:spt-mock57} & \ref{thm:spt-garvan} \\
\quad coefficients & $400$ & $34$ & $34$ & $400$ & $35$ \\
\midrule
$\ell=7$: $k$ & $0$ & $1$ & $2$ & $3$ & $4$ & $5$ & $6$ \\*
\midrule
\quad theorem & \ref{thm:spt-mock57} & \ref{thm:spt-mod57} & \ref{thm:spt-mock57} & \ref{thm:spt-mod57} & \ref{thm:spt-mod57} & \ref{thm:spt-garvan} & \ref{thm:spt-mock57} \\
\quad coefficients & $400$ & $40$ & $400$ & $39$ & $39$ & $41$ & $400$ \\
\midrule
$\ell=13$: $k$ & $0$ & $1$ & $2$ & $3$ & $4$ & $5$ & $6$ & $7$ & $8$ & $9$ & $10$ & $11$ & $12$ \\*
\midrule
\quad theorem & \ref{thm:spt-mock13} & \ref{thm:spt-mock13} & \ref{thm:spt-mod13} & \ref{thm:spt-mod13} & \ref{thm:spt-mock13} & \ref{thm:spt-mod13} & \ref{thm:spt-garvan} & \ref{thm:spt-mod13} & \ref{thm:spt-mock13} & \ref{thm:spt-mod13} & \ref{thm:spt-mod13} & \ref{thm:spt-mock13} & \ref{thm:spt-mock13} \\
\quad coefficients & $580$ & $580$ & $84$ & $84$ & $580$ & $84$ & $87$ & $77$ & $580$ & $84$ & $84$ & $580$ & $580$ \\
\bottomrule
\end{longtable}
\vspace{-\LTpost}\begin{center}
\begin{tabular}{@{}l@{}}
For $\ell=13$, modular classes: coefficients of $N_k\widehat G_kW_k$; Garvan's class ($\ell=5,7,13$): coefficients of $\Delta$.
\end{tabular}
\end{center}
}


\section{Supplementary data for Section~\ref{sec:nahm}}\label{app:nahm}


Everything in this appendix was recomputed by our code (Section~\ref{sec:availability}).

\subsection{The valence-formula proofs}\label{app:nahm-valence}
For each theta identity of Section~\ref{sec:nahm}, the terms are divided by the first one, which makes them modular functions on $\Gamma_1(N)$ (Robins' criterion). At each cusp $s\ne\infty$ the difference of the two sides has order at least the least order of the terms; the valence bound is minus the sum of these over all cusps other than $\infty$, positive ones included, as in Appendix~\ref{app:tables}. The tables group the cusps by the greatest common divisor of their denominator and the level; within a group the widths agree. The left side of each identity was also checked, term by term, to be the product obtained in its proof.

{\footnotesize\setlength{\tabcolsep}{2.5pt}

\end{center}
}

\subsection{The non-modularity certificates}\label{app:nahm-nonmod}
Table~\ref{tab:nahm-eight} gives the full data for eight of the values of Theorem~\ref{thm:nahm-nonmod}, and Table~\ref{tab:nahm-d2} gives $D_2$ for all $872$. Every value was recomputed in interval arithmetic; the midpoints are rounded, and every enclosure of $D_2$ has radius at most $2.07\cdot10^{-32}$, at least $5.16\cdot10^{28}$ times smaller than $|D_2|$.

{\footnotesize\setlength{\tabcolsep}{2.5pt}
%
\end{center}
}

\subsection{Bailey pairs and finite identities for \texorpdfstring{$N=7$}{N = 7}}\label{app:nahm-7}
The proof of Theorem~\ref{thm:nahm-D} uses two pairs relative to $a=1$ and two relative to $a=q$:
\begin{align*}
  \alpha^{(7)}_{2s}&=(-1)^sq^{-s^2+s}, &\beta^{(7)}_L&=\frac{B_L}{(q)_{2L}} &&(a=1),\\
  \alpha^{(5)}_{2s}&=(-1)^sq^{s^2+s}, &\beta^{(5)}_n&=\frac{q^{\binom n2}(-q;q)_n}{(q)_{2n}} &&(a=1),\\
  \alpha^{(7)}_\rho&=(-1)^\rho q^{(\rho-\rho^2)/4}, &\beta^{(7)}_l&=\sum_{\rho=-l-1}^l\frac{(-1)^\rho q^{(\rho-\rho^2)/4}}{(q)_{l-\rho}(q)_{l+\rho+1}} &&(a=q),\\
  \alpha^{(5)}_\rho&=(-1)^\rho Q^{\rho(\rho+3)/2}, &\beta^{(5)}_n&=\frac{(-1)^{n+1}Q^{n^2-1}(Q;Q^2)_{n+1}}{(q)_{2n+1}} &&(a=q),
\end{align*}
with odd $\alpha_{2s+1}=0$ for $a=1$, the kernels $1/((q)_{n-r}(q)_{n+r})$ and $1/((q)_{n-r}(q)_{n+r+1})$, and the half step of Lemma~\ref{lem:nahm-LA} mapping the pairs $(7)$ to the pairs $(5)$, by (F1) and (F2). Table~\ref{tab:nahm-certs} lists the $q$-Zeilberger certificates: for an identity $\sum_jT(n,j)=h(n)$ with recurrence $\sum_ia_i(n)h(n+i)=0$, the rational function $R$ satisfies $\sum_ia_i(n)T(n+i,j)=G(n,j+1)-G(n,j)$ with $G=RT$, in the variables $w=q^{1/2}$, $x=q^n$, $y=q^j$, $z=q^r$. In (G2) and (BS), $S(n)$ and $V(n)$ are the inner sums of the two Bailey inversions, Andrews' sums of the proofs of (B1$'$) and (B2$'$); there $G$ is supported on $1\le j\le n+2$, since the poles of $R$ at $j=n+1,n+2$ cancel zeros of $T$, so the telescoping has no boundary terms. The (G2) certificate proves its recurrence only for $n\ge1$, so $S(0)$, $S(1)$ and $S(2)$ are checked directly.

{\footnotesize
\begin{longtable}{@{}lll@{}}
\caption{The $q$-Zeilberger certificates of the proof of Theorem~\ref{thm:nahm-D}.}
\label{tab:nahm-certs}\\
\toprule
identity & recurrence & certificate $R$ \\
\midrule
\endfirsthead
\toprule
\endhead
\bottomrule
\endlastfoot
(LA) & $(1-xz^{-1}q)(1-xzq)S(n+1)=(1+xq^{1/2})S(n)$ & $\frac{w^{2} x \left(y - z\right) \left(y z - 1\right)}{z \left(w^{2} x - y\right)}$ \\[4pt]
(LA$'$) & $(1-xz^{-1}q)(1-xzq^2)S(n+1)=(1+xq)S(n)$ & $\frac{q x \left(y - z\right) \left(q y z - 1\right)}{z \left(q x - y\right)}$ \\[4pt]
(G2) & $S(n+2)+q^{-1}x^{-1}S(n)=0$, $n\ge1$ & $\frac{\left(q - y^{2}\right) \left(y - 1\right) \left(q x - 1\right) \left(q x + 1\right)}{q \left(x - 1\right) \left(q x - y\right) \left(q^{2} x - y\right)}$ \\[4pt]
(BS) & $(1+xq^{5/2})V(n+2)=q^{-1/2}x^{-1}(1+xq^{1/2})V(n)$ & $\frac{\left(1 - y\right) \left(y + 1\right) \left(w y + 1\right) \left(w^{3} x - 1\right) \left(w^{3} x + 1\right)}{\left(w^{2} x - y\right) \left(w^{4} x - y\right)}$ \\[4pt]
\end{longtable}}
All $4$ certificates were verified as identities of rational functions with SymPy, the closed forms of $V(n)$ satisfy its recurrence, the two Bailey inversions give the stated $\alpha$, and the four identities were checked by direct summation for $n<9$ and all $r$, boundary terms included ($238.2$ seconds). (B1$'$), (B2$'$), (F1), (F2) and the inverse of (F1) hold exactly for $n\le60$.

{\footnotesize\setlength{\tabcolsep}{2.5pt}
\begin{longtable}{@{}lrrrrrrr@{}}
\caption{The sums $\sum_s(-1)^sq^{as^2+bs}\genfrac{[}{]}{0pt}{}{2L}{L+2s}$: products of cyclotomic polynomials and powers of $q$?}
\label{tab:nahm-scan}\\
\toprule
$(a,b)$ & $L=0$ & $L=1$ & $L=2$ & $L=3$ & $L=4$ & $L=5$ & $L=6$ \\*
\midrule
\endfirsthead
\multicolumn{8}{@{}l}{\emph{Table~\ref{tab:nahm-scan}, continued}} \\
\toprule
$(a,b)$ & $L=0$ & $L=1$ & $L=2$ & $L=3$ & $L=4$ & $L=5$ & $L=6$ \\*
\midrule
\endhead
\multicolumn{8}{r@{}}{\emph{continued on the next page}} \\
\endfoot
\endlastfoot
$(3,1)$, $N=3$ & yes & yes & yes & yes & yes & yes & yes \\
$(1,1)$, $N=5$ & yes & yes & yes & yes & yes & yes & yes \\
$(-1,1)$, $N=7$ & yes & yes & no & no & no & no & no \\
$(5,-1)$, $N=1$ & yes & yes & no & no & no & no & no \\
\bottomrule
\end{longtable}
\vspace{-\LTpost}\begin{center}
\begin{tabular}{@{}l@{}}
$(3,1)$ and $(1,1)$ give (B1) and (B1$'$); $(-1,1)$ is $B_L$ of $D_1$, and $(5,-1)$ its dual for $N=1$.
\end{tabular}
\end{center}
}

\subsection{Further checks}\label{app:nahm-checks}
Table~\ref{tab:nahm-checks} lists further checks of the steps of the proofs, made as series through the given power of $q$ or exactly for the given range of $n$; every check holds.

{\footnotesize\setlength{\tabcolsep}{2.5pt}
\begin{longtable}{@{}p{0.7\textwidth}ll@{}}
\caption{Further checks of the proofs; time in seconds.}
\label{tab:nahm-checks}\\
\toprule
checks & through & time \\
\midrule
\endfirsthead
\toprule
\endhead
\bottomrule
\endlastfoot
Lemma~\ref{lem:nahm-theta} for $N=3$ and the six $b$ & -- & $3.6$ \\
(B1)--(B6), exactly & $n\le30$ & $3.1$ \\
the instances of Andrews' sums, the reversal and the inversions for (B1), (B2) & $n\le10$ & $22.8$ \\
the decomposition in the proof of Theorem~\ref{thm:nahm-3}, (S81), (S119) at $\pm Q$ & $q^{80}$ & $0.6$ \\
the decomposition in the proof of Theorem~\ref{thm:nahm-storzer}, (S82), (S118) at $\pm Q$ & $q^{80}$ & $0.7$ \\
Theorems~\ref{thm:nahm-3} and~\ref{thm:nahm-storzer} & $q^{300}$ & $0.8$ \\
the decomposition in the proof of Theorem~\ref{thm:nahm-5} & $q^{50}$ & $6.1$ \\
the decomposition for $N=6$, Rogers' mod~$20$ products, the two forms of Theorem~\ref{thm:nahm-6} & $q^{40}$ & $1.1$ \\
the reduction for $N=7$ and Theorem~\ref{thm:nahm-D} & $q^{30}$ & $0.6$ \\
(B1$'$)--(B3$'$), (V), (W), exactly & $n\le30$ & $2.9$ \\
each step of the proof of Theorem~\ref{thm:nahm-2} & $q^{150}$ & $0.1$ \\
the identity of Theorem~\ref{thm:nahm-4} on $\Gamma_1(20)$, Rogers' identities, the functional equation & $q^{4}$ & $0.4$ \\
every intermediate series of the proof of Theorem~\ref{thm:nahm-D} & $q^{300}$ & $4.7$ \\
(B1$'$), (B2$'$), (F1), (F2), exactly & $n\le60$ & $29.1$ \\
\end{longtable}}

\section{Supplementary data for Section~\ref{sec:knots}}\label{app:knots}


Everything in this appendix is recomputed by our code (Section~\ref{sec:availability}). Midpoints of enclosures are rounded; radii are those of the enclosures.

\subsection{Certificates for the tail of \texorpdfstring{$8_5$}{8\_5}}\label{app:knots-85}
The enclosures of Table~\ref{tab:knots-enclosures} were computed in interval arithmetic (\texttt{mpmath.iv}, $60$ digits): $X$ by bisection with exact sign checks; the critical point by a Krawczyk test, and $V_1$, $C$ and $d_1,\dots,d_8$ by the interval version of the Wick expansion of the Gaussian expectation~(K6); and $D(X_2)$, $D(X_2^2)$ by the dilogarithm series with a bound for its tail. We also evaluated the closed forms of $V_1$, $C$ and $\lambda^*$ in interval arithmetic on the enclosure of $X$; they meet the enclosures.

{\footnotesize\setlength{\tabcolsep}{2.5pt}
\begin{longtable}{@{}lrr@{}}
\caption{Interval enclosures for the tail $\Phi$ of $8_5$: midpoint, rounded to $40$ significant digits, and radius. Here $X_2$ is the complex root of $x^3+x^2+x-1$ with negative imaginary part and $\xi=[X^2]-4[X]$.}
\label{tab:knots-enclosures}\\
\toprule
 & midpoint & radius \\*
\midrule
\endfirsthead
\multicolumn{3}{@{}l}{\emph{Table~\ref{tab:knots-enclosures}, continued}} \\
\toprule
 & midpoint & radius \\*
\midrule
\endhead
\multicolumn{3}{r@{}}{\emph{continued on the next page}} \\
\endfoot
\endlastfoot
$X$ & $0.5436890126920763615708559718017479865252$ & $10^{-58}$ \\*
$V_1$ & $-1.3529368591870582612436904094464692949$ & $5.8\cdot10^{-59}$ \\*
$C$ & $0.7578220346647731254247440049267320752552$ & $1.3\cdot10^{-59}$ \\*
$d_1$ & $0.6130718765829903214460990002734040989666$ & $6.0\cdot10^{-59}$ \\*
$d_2$ & $0.1201855535553159631206134279075768700353$ & $6.9\cdot10^{-58}$ \\*
$d_3$ & $0.1197604827676001172171387121199114095995$ & $8.2\cdot10^{-57}$ \\*
$d_4$ & $0.1900615189081758942777020948016207234243$ & $1.2\cdot10^{-55}$ \\*
$d_5$ & $0.4038009401087811330156446483099315138573$ & $2.1\cdot10^{-54}$ \\*
$d_6$ & $1.068198719416564393359463613329738075746$ & $4.2\cdot10^{-53}$ \\*
$d_7$ & $3.373253888479199609313563355279466752508$ & $10^{-51}$ \\*
$d_8$ & $12.37163502037364046555009895242240849968$ & $2.8\cdot10^{-50}$ \\*
$D(X_2)$ & $-0.6187521524711304786783177899277508384169$ & $8.8\cdot10^{-57}$ \\*
$D(X_2^2)$ & $0.7022846687158040616405564652368820507624$ & $1.2\cdot10^{-57}$ \\*
$D(\xi)$ & $3.17729327860032597635382762494788540443$ & $3.7\cdot10^{-56}$ \\*
\bottomrule
\end{longtable}
\vspace{-\LTpost}\begin{center}
\begin{tabular}{@{}l@{}}
The exact $d_1,\dots,d_4$ of Table~\ref{tab:knots-exact} meet these enclosures. \\
Every check of the certification holds ($5.1$ seconds).
\end{tabular}
\end{center}
}

{\footnotesize\setlength{\tabcolsep}{2.5pt}
\begin{longtable}{@{}lrrrr@{}}
\caption{The resultants of the proof of Theorem~\ref{thm:knots-quasi}: $e_n(t)$ is the coefficient of $h^n$ in $\exp(th+d_2h^2+d_3h^3+\cdots)$, a polynomial in $t$ of degree $n$; for $p=0$ the resultant is $d_2$. Computed from the enclosures of $d_2,\dots,d_8$.}
\label{tab:knots-res}\\
\toprule
$p$ & $0$ & $1$ & $2$ & $3$ \\*
\midrule
\endfirsthead
\multicolumn{5}{@{}l}{\emph{Table~\ref{tab:knots-res}, continued}} \\
\toprule
\endhead
\multicolumn{5}{r@{}}{\emph{continued on the next page}} \\
\endfoot
\endlastfoot
$\mathrm{Res}(e_{p+1},e_{p+2})$ & $1.2018555\cdot10^{-1}$ & $1.9857137\cdot10^{-3}$ & $6.0426417\cdot10^{-6}$ & $3.78582\cdot10^{-9}$ \\
relative radius & $5.7\cdot10^{-57}$ & $1.4\cdot10^{-55}$ & $2.1\cdot10^{-54}$ & $3.1\cdot10^{-53}$ \\
\midrule
$p$ & $4$ & $5$ & $6$ \\*
\midrule
$\mathrm{Res}(e_{p+1},e_{p+2})$ & $5.1721606\cdot10^{-13}$ & $1.5926164\cdot10^{-17}$ & $1.1306106\cdot10^{-22}$ \\
relative radius & $7.7\cdot10^{-52}$ & $6.3\cdot10^{-50}$ & $4.7\cdot10^{-47}$ \\
\bottomrule
\end{longtable}
\vspace{-\LTpost}\begin{center}
\begin{tabular}{@{}l@{}}
Every enclosure excludes $0$; the test for larger $p$ would need $d_m$ with $m>8$.
\end{tabular}
\end{center}
}

{\footnotesize\setlength{\tabcolsep}{2.5pt}
\begin{longtable}{@{}lrr@{}}
\caption{The exact coefficients $d_1,\dots,d_4\in E=\mathbb Q(X)$ of Theorem~\ref{thm:knots-constants}, as polynomials in $X$ over a common denominator, computed exactly over $E$; the values are rounded.}
\label{tab:knots-exact}\\
\toprule
 & exact value & numerical value \\*
\midrule
\endfirsthead
\multicolumn{3}{@{}l}{\emph{Table~\ref{tab:knots-exact}, continued}} \\
\toprule
 & exact value & numerical value \\*
\midrule
\endhead
\multicolumn{3}{r@{}}{\emph{continued on the next page}} \\
\endfoot
\endlastfoot
$d_1$ & $(5813+2032X+689X^2)/11616$ & $0.61307187658299032145$ \\
$d_2$ & $(6309+5150X+3819X^2)/85184$ & $0.12018555355531596312$ \\
$d_3$ & $(553594328+456748815X+293799459X^2)/7421230080$ & $0.11976048276760011722$ \\
$d_4$ & $(1280425713+1070606633X+697624656X^2)/10884470784$ & $0.19006151890817589428$ \\
\bottomrule
\end{longtable}
\vspace{-\LTpost}\begin{center}
\begin{tabular}{@{}l@{}}
A second computation, sharing no code with the first, gives the same $d_1$, $d_2$, $d_3$ and $\det H'=4X^2+8X+10$ ($2.9$ and $0.6$ seconds).
\end{tabular}
\end{center}
}

\subsection{Checks of the expansion}\label{app:knots-checks}
Table~\ref{tab:knots-direct} compares direct summation of $\Phi(e^{-1/n})$, with $70$ digits and all terms within $10^{-85}$ of the largest, with the expansion: with $R(h)=\log\Phi(e^{-h})-V_1/h+\frac12\log h-\log C$, the scaled residual $(R(h)-\sum_{m\le M}d_mh^m)/h^{M+1}$ should tend to $d_{M+1}$.

{\footnotesize\setlength{\tabcolsep}{2.5pt}
\begin{longtable}{@{}l@{\qquad}r@{\qquad}r@{\qquad}r@{\qquad}r@{}}
\caption{Scaled residuals of direct summation, $h=1/n$.}
\label{tab:knots-direct}\\
\toprule
\endfirsthead
\multicolumn{5}{@{}l}{\emph{Table~\ref{tab:knots-direct}, continued}} \\
\toprule
\endhead
\multicolumn{5}{r@{}}{\emph{continued on the next page}} \\
\endfoot
\endlastfoot
 & \multicolumn{1}{c}{$M=2$} & \multicolumn{1}{c}{$M=4$} & \multicolumn{1}{c}{$M=6$} & \multicolumn{1}{c}{$M=8$} \\*
\cmidrule(lr){2-2} \cmidrule(lr){3-3} \cmidrule(lr){4-4} \cmidrule(lr){5-5}
$d_{M+1}$ & $0.11976$ & $0.403801$ & $3.37325$ & -- \\*
\cmidrule(lr){2-2} \cmidrule(lr){3-3} \cmidrule(lr){4-4} \cmidrule(lr){5-5}
$n=40$ & $0.124783$ & $0.43283$ & $3.7192$ & $58.6501$ \\*
$n=80$ & $0.122202$ & $0.417706$ & $3.53648$ & $54.9144$ \\*
$n=120$ & $0.121373$ & $0.412944$ & $3.48009$ & $53.7851$ \\*
$n=160$ & $0.120964$ & $0.410612$ & $3.45266$ & $53.2397$ \\*
$n=200$ & $0.120721$ & $0.409228$ & $3.43644$ & $52.9184$ \\*
$n=240$ & $0.120559$ & $0.408311$ & $3.42572$ & $52.7065$ \\*
\bottomrule
\end{longtable}
\vspace{-\LTpost}\begin{center}
\begin{tabular}{@{}l@{}}
All $21$ values $n=40,50,\dots,240$ were computed; the time was $12.8$ seconds.
\end{tabular}
\end{center}
}

Table~\ref{tab:knots-controls} runs the same computation of the $d_m$ on modular sums: the Rogers--Ramanujan sums and the Andrews--Gordon sums AG$_{k,i}$, equal to $\prod_{n\not\equiv0,\pm i\ (M)}(1-q^n)^{-1}$, $M=2k+1$, for which $q^{-c}$ times the sum is modular with $c=(M-2i)^2/(8M)-1/24$. As Theorem~\ref{thm:knots-obstruction} requires, $d_1=c$ and $d_2=d_3=0$, to the working precision of $50$ digits.

{\footnotesize\setlength{\tabcolsep}{2.5pt}
\begin{longtable}{@{}lrrrrr@{}}
\caption{Controls: modular sums.}
\label{tab:knots-controls}\\
\toprule
 & $\sum\frac{q^{n^2}}{(q)_n}$ & $\sum\frac{q^{n^2+n}}{(q)_n}$ & AG$_{3,3}$ & AG$_{3,1}$ & AG$_{4,2}$ \\*
\midrule
\endfirsthead
\multicolumn{6}{@{}l}{\emph{Table~\ref{tab:knots-controls}, continued}} \\
\toprule
 & $\sum\frac{q^{n^2}}{(q)_n}$ & $\sum\frac{q^{n^2+n}}{(q)_n}$ & AG$_{3,3}$ & AG$_{3,1}$ & AG$_{4,2}$ \\*
\midrule
\endhead
\multicolumn{6}{r@{}}{\emph{continued on the next page}} \\
\endfoot
\endlastfoot
$(M,i)$ & $(5,2)$ & $(5,1)$ & $(7,3)$ & $(7,1)$ & $(9,2)$ \\
$|d_1-c|$ & $4.6\cdot10^{-52}$ & $3.3\cdot10^{-52}$ & $2.1\cdot10^{-51}$ & $0$ & $1.3\cdot10^{-51}$ \\
$|d_2|$ & $2.7\cdot10^{-51}$ & $6.3\cdot10^{-52}$ & $6.4\cdot10^{-51}$ & $2.9\cdot10^{-50}$ & $4.8\cdot10^{-49}$ \\
$|d_3|$ & $4.3\cdot10^{-50}$ & $2.2\cdot10^{-50}$ & $1.4\cdot10^{-48}$ & $3.4\cdot10^{-48}$ & $1.5\cdot10^{-47}$ \\
\bottomrule
\end{longtable}
\vspace{-\LTpost}\begin{center}
\begin{tabular}{@{}l@{}}
Floating point at $50$ digits.
\end{tabular}
\end{center}
}

\subsection{The pretzel family}\label{app:knots-pretzel}
Table~\ref{tab:knots-pretzel} lists the constants of Theorem~\ref{thm:knots-expansion} for $\Phi_{k,u}$: $V$, $C$, $d_1$, $d_2$ are midpoints of interval enclosures at $40$ digits, rounded to $12$ significant digits, with a Krawczyk-certified critical point, and $d_3$, $d_4$ are floating point. In every case $\kappa=-\frac12$.

{\footnotesize\setlength{\tabcolsep}{2.5pt}
\begin{longtable}{@{}lrrrr@{}}
\caption{Constants of the pretzel tails $\Phi_{k,u}$.}
\label{tab:knots-pretzel}\\
\toprule
$(k,u)$ & $(1,1)$ & $(1,2)$ & $(2,2)$ & $(1,3)$ \\*
\midrule
\endfirsthead
\multicolumn{5}{@{}l}{\emph{Table~\ref{tab:knots-pretzel}, continued}} \\
\toprule
\endhead
\multicolumn{5}{r@{}}{\emph{continued on the next page}} \\
\endfoot
\endlastfoot
knot & $P(3,3,2)$ & $P(3,5,2)$ & $P(5,5,2)$ & $P(3,7,2)$ \\
$N$ & $2$ & $3$ & $4$ & $4$ \\
$V$ & $-1.35293685919$ & $-1.24010033993$ & $-1.07845499731$ & $-1.18037660912$ \\
$V/\pi^2$ & $-0.13708116$ & $-0.12564843$ & $-0.10927034$ & $-0.11959716$ \\
$C$ & $0.757822034665$ & $0.536880984915$ & $0.389429861433$ & $0.414634088637$ \\
$d_1$ & $0.613071876583$ & $0.956911419234$ & $1.33199010607$ & $1.30794476055$ \\
$d_2$ & $0.120185553555$ & $0.255111845733$ & $0.504912824638$ & $0.437396468725$ \\
radius of $d_2$ & $7.1\cdot10^{-38}$ & $1.3\cdot10^{-36}$ & $5.2\cdot10^{-36}$ & $2.5\cdot10^{-35}$ \\
$d_3$ & $0.1197604828$ & $0.3792596628$ & $1.112340017$ & $0.8622287028$ \\
$d_4$ & $0.1900615189$ & $0.8895702065$ & $3.84888991$ & $2.664161034$ \\
\midrule
$(k,u)$ & $(2,3)$ & $(1,4)$ & $(3,3)$ \\*
\midrule
knot & $P(5,7,2)$ & $P(3,9,2)$ & $P(7,7,2)$ \\
$N$ & $5$ & $5$ & $6$ \\
$V$ & $-0.991689987134$ & $-1.14343389121$ & $-0.889621517962$ \\
$V/\pi^2$ & $-0.1004792$ & $-0.11585408$ & $-0.090137505$ \\
$C$ & $0.304490659513$ & $0.33743296582$ & $0.239688861822$ \\
$d_1$ & $1.71191730194$ & $1.6622222944$ & $2.11956637983$ \\
$d_2$ & $0.837507228874$ & $0.667382664108$ & $1.36620659007$ \\
radius of $d_2$ & $3.8\cdot10^{-35}$ & $2.8\cdot10^{-34}$ & $10^{-34}$ \\
$d_3$ & $2.438996444$ & $1.636841821$ & $5.251441347$ \\
$d_4$ & $11.09673124$ & $6.267981815$ & $31.37696422$ \\
\bottomrule
\end{longtable}
\vspace{-\LTpost}\begin{center}
\begin{tabular}{@{}l@{}}
$V/\pi^2$ is rounded floating point.
\end{tabular}
\end{center}
}

{\footnotesize\setlength{\tabcolsep}{2.5pt}
\begin{longtable}{@{}lrrrrr@{}}
\caption{Pretzel tails: $(R(h)-d_1h-d_2h^2-d_3h^3)/h^4$ by direct summation, $h=1/n$.}
\label{tab:knots-pdirect}\\
\toprule
$\Phi_{1,2}$: $n$ & $20$ & $25$ & $30$ & $35$ & $40$ \\*
\midrule
\endfirsthead
\multicolumn{6}{@{}l}{\emph{Table~\ref{tab:knots-pdirect}, continued}} \\
\toprule
\endhead
\multicolumn{6}{r@{}}{\emph{continued on the next page}} \\
\endfoot
\endlastfoot
residual ($d_4=0.8896$) & $1.065$ & $1.023$ & $0.997$ & $0.9796$ & $0.9671$ \\
\midrule
$\Phi_{2,2}$: $n$ & $8$ & $10$ & $12$ & $14$ \\*
\midrule
residual ($d_4=3.849$) & $8.659$ & $8.171$ & $7.135$ & $6.306$ \\
\bottomrule
\end{longtable}
\vspace{-\LTpost}\begin{center}
\begin{tabular}{@{}l@{}}
Double precision; the residual should tend to $d_4$ (9.5 seconds).
\end{tabular}
\end{center}
}

{\footnotesize\setlength{\tabcolsep}{2.5pt}
\begin{longtable}{@{}lrrrrrrrrrrrrrr@{}}
\caption{Coefficients of $q^n$ in the tails.}
\label{tab:knots-q}\\
\toprule
$n$ & $0$ & $1$ & $2$ & $3$ & $4$ & $5$ & $6$ & $7$ & $8$ & $9$ & $10$ & $11$ & $12$ & $13$ \\*
\midrule
\endfirsthead
\multicolumn{15}{@{}l}{\emph{Table~\ref{tab:knots-q}, continued}} \\
\toprule
\endhead
\multicolumn{15}{r@{}}{\emph{continued on the next page}} \\
\endfoot
\endlastfoot
$\Phi$ & $1$ & $-2$ & $1$ & $0$ & $-2$ & $3$ & $0$ & $0$ & $-3$ & $1$ & $4$ & $-1$ & $-2$ & $-2$ \\
$\Phi/\qp qq^2$ & $1$ & $0$ & $2$ & $2$ & $3$ & $5$ & $9$ & $11$ & $17$ & $23$ & $35$ & $47$ & $68$ & $88$ \\
$\Phi_{1,2}$ & $1$ & $-2$ & $1$ & $0$ & $-1$ & $1$ & $-1$ & $3$ & $-1$ & $-1$ & $-2$ & $1$ & $4$ & $0$ \\
$\Phi_{2,2}$ & $1$ & $-2$ & $1$ & $0$ & $0$ & $0$ & $-2$ & $2$ & $0$ & $3$ & $-2$ & $-2$ & $-1$ & $1$ \\
$\Phi_{1,3}$ & $1$ & $-2$ & $1$ & $0$ & $-1$ & $1$ & $0$ & $1$ & $-2$ & $2$ & $0$ & $-1$ & $-2$ & $2$ \\
\midrule
$n$ & $14$ & $15$ & $16$ & $17$ & $18$ & $19$ & $20$ & $21$ & $22$ & $23$ & $24$ & $25$ & $26$ & $27$ \\*
\midrule
$\Phi$ & $-3$ & $3$ & $7$ & $2$ & $-4$ & $-4$ & $-4$ & $-5$ & $3$ & $9$ & $9$ & $0$ & $-4$ & $-9$ \\
$\Phi/\qp qq^2$ & $122$ & $161$ & $218$ & $286$ & $382$ & $493$ & $648$ & $830$ & $1074$ & $1369$ & $1757$ & $2221$ & $2825$ & $3551$ \\
$\Phi_{1,2}$ & $-3$ & $-3$ & $0$ & $2$ & $2$ & $2$ & $-3$ & $-1$ & $3$ & $-1$ & $-2$ & $-1$ & $0$ & $-4$ \\
$\Phi_{2,2}$ & $4$ & $-1$ & $-2$ & $-2$ & $1$ & $3$ & $-2$ & $-2$ & $-2$ & $2$ & $4$ & $4$ & $-2$ & $-4$ \\
$\Phi_{1,3}$ & $3$ & $-1$ & $-2$ & $-3$ & $-1$ & $3$ & $3$ & $1$ & $-1$ & $-2$ & $-1$ & $-2$ & $-2$ & $2$ \\
\midrule
$n$ & $28$ & $29$ & $30$ & $31$ & $32$ & $33$ & $34$ & $35$ & $36$ & $37$ & $38$ & $39$ \\*
\midrule
$\Phi$ & $-8$ & $-5$ & $-1$ & $9$ & $13$ & $16$ & $5$ & $-10$ & $-13$ & $-15$ & $-12$ & $-7$ \\
$\Phi/\qp qq^2$ & $4473$ & $5586$ & $6989$ & $8673$ & $10780$ & $13314$ & $16447$ & $20214$ & $24840$ & $30380$ & $37146$ & $45234$ \\
$\Phi_{1,2}$ & $4$ & $7$ & $6$ & $-2$ & $-8$ & $-8$ & $-7$ & $1$ & $6$ & $8$ & $10$ & $8$ \\
$\Phi_{2,2}$ & $-1$ & $-4$ & $0$ & $2$ & $4$ & $-1$ & $1$ & $3$ & $3$ & $0$ & $-4$ & $-9$ \\
$\Phi_{1,3}$ & $8$ & $1$ & $-2$ & $-3$ & $-3$ & $-5$ & $1$ & $6$ & $7$ & $2$ & $-5$ & $-8$ \\
\bottomrule
\end{longtable}
\vspace{-\LTpost}\begin{center}
\begin{tabular}{@{}l@{}}
Computed with \texttt{python-flint} from the generalized Nahm sums, through $q^{299}$ for $\Phi$ and $q^{119}$ for $\Phi_{k,u}$.
\end{tabular}
\end{center}
}


\section{Supplementary data for Section~\ref{sec:merca}}\label{app:merca}


Everything in this appendix was recomputed by our code (Section~\ref{sec:availability}).

\subsection{The conjecture of Ding and Sun}\label{app:merca-ds}
Table~\ref{tab:merca-ds} gives the last negative coefficients of the doubly truncated series in a finite range, and Table~\ref{tab:merca-dsratio} the values $P'(1)$ of the proof of Theorem~\ref{thm:merca-ds}, with the ratio of the coefficients to the main term at a few $n$.

{\footnotesize\setlength{\tabcolsep}{2.5pt}
\begin{longtable}{@{}lrrrr@{}}
\caption{The series $Y^C_{k,\ell}$ and $Y^A_{k,\ell}$ through $q^{20000}$: the exponent of the last negative coefficient and the number of negative coefficients.}
\label{tab:merca-ds}\\
\toprule
$R,S,k,\ell$ & $3,1,3,1$ & $3,1,4,2$ & $5,2,4,2$ & $5,1,5,3$ \\*
\midrule
\endfirsthead
\multicolumn{5}{@{}l}{\emph{Table~\ref{tab:merca-ds}, continued}} \\
\toprule
$R,S,k,\ell$ & $3,1,3,1$ & $3,1,4,2$ & $5,2,4,2$ & $5,1,5,3$ \\*
\midrule
\endhead
\multicolumn{5}{r@{}}{\emph{continued on the next page}} \\
\endfoot
\endlastfoot
last negative, (C) & $193$ & $1100$ & $1827$ & $6041$ \\*
last negative, (A) & $132$ & $957$ & $1568$ & $5681$ \\*
negatives, (C) & $192$ & $1094$ & $1816$ & $6015$ \\*
negatives, (A) & $134$ & $957$ & $1567$ & $5670$ \\*
\bottomrule
\end{longtable}
\vspace{-\LTpost}\begin{center}
\begin{tabular}{@{}l@{}}
Exact integers, through $q^{20000}$.
\end{tabular}
\end{center}
}

{\footnotesize\setlength{\tabcolsep}{2.5pt}
\begin{longtable}{@{}lrrrrrr@{}}
\caption{The asymptotic of Theorem~\ref{thm:merca-ds}: $P'(1)$, and the ratio of the coefficient of $q^n$ in $Y_{k,\ell}$ to $-P'(1)\Phi(n)$, in both readings; the last row is the case $k=1$ of Mao's asymptotic.}
\label{tab:merca-dsratio}\\
\toprule
$R,S,k,\ell$ & $2,1,3,1$ & $3,1,4,2$ & $5,2,4,2$ & $5,3,2,1$ & $7,3,5,1$ & $7,5,5,3$ \\*
\midrule
\endfirsthead
\multicolumn{7}{@{}l}{\emph{Table~\ref{tab:merca-dsratio}, continued}} \\
\toprule
$R,S,k,\ell$ & $2,1,3,1$ & $3,1,4,2$ & $5,2,4,2$ & $5,3,2,1$ & $7,3,5,1$ & $7,5,5,3$ \\*
\midrule
\endhead
\multicolumn{7}{r@{}}{\emph{continued on the next page}} \\
\endfoot
\endlastfoot
$P'(1)$, (C) & $-2$ & $-2$ & $-4$ & $-9$ & $-12$ & $-10$ \\
$P'(1)$, (A) & $-6$ & $-8$ & $-14$ & $-24$ & $-40$ & $-24$ \\
ratio (C), $n=2500$ & $0.646$ & $0.226$ & $0.087$ & $0.857$ & $0.054$ & $-0.298$ \\
ratio (C), $n=10^{4}$ & $0.809$ & $0.546$ & $0.440$ & $0.924$ & $0.358$ & $0.053$ \\
ratio (C), $n=4\cdot10^{4}$ & $0.901$ & $0.753$ & $0.689$ & $0.961$ & $0.620$ & $0.418$ \\
ratio (A), $n=2500$ & $0.638$ & $0.239$ & $0.114$ & $0.822$ & $0.080$ & $-0.243$ \\
ratio (A), $n=10^{4}$ & $0.800$ & $0.543$ & $0.442$ & $0.904$ & $0.363$ & $0.078$ \\
ratio (A), $n=4\cdot10^{4}$ & $0.895$ & $0.748$ & $0.684$ & $0.950$ & $0.616$ & $0.422$ \\
$[q^{4\cdot10^{4}}](1-q^S)/(S\Phi)$ & $0.991$ & $0.991$ & $0.988$ & $0.985$ & $0.985$ & $0.980$ \\
\bottomrule
\end{longtable}
\vspace{-\LTpost}\begin{center}
\begin{tabular}{@{}l@{}}
$\gcd(R,S)=1$ in every case.
\end{tabular}
\end{center}
}

\subsection{The inequality \texorpdfstring{$D'\preceq0$}{D' <= 0}}\label{app:merca-dprime}
Table~\ref{tab:merca-dprime} records the exact check of the expansion in the proof of Theorem~\ref{thm:merca-dprime}, for each $k$.

{\footnotesize\setlength{\tabcolsep}{2.5pt}
\begin{longtable}{@{}lrrrrrrrr@{}}
\caption{The expansion of $T_k/B$ in Theorem~\ref{thm:merca-dprime}.}
\label{tab:merca-dprime}\\
\toprule
$k$ & $1$ & $2$ & $3$ & $4$ & $5$ & $6$ & $7$ & $8$ \\*
\midrule
\endfirsthead
\multicolumn{9}{@{}l}{\emph{Table~\ref{tab:merca-dprime}, continued}} \\
\toprule
$k$ & $1$ & $2$ & $3$ & $4$ & $5$ & $6$ & $7$ & $8$ \\*
\midrule
\endhead
\multicolumn{9}{r@{}}{\emph{continued on the next page}} \\
\endfoot
\endlastfoot
pieces $j$ & $9$ & $8$ & $7$ & $7$ & $6$ & $5$ & $4$ & $3$ \\*
equals $T_k/B$ & yes & yes & yes & yes & yes & yes & yes & yes \\*
negative coefficients & $0$ & $0$ & $0$ & $0$ & $0$ & $0$ & $0$ & $0$ \\*
outside $m'_k\mathbb Z[[x,y]]$ & $0$ & $0$ & $0$ & $0$ & $0$ & $0$ & $0$ & $0$ \\*
coefficient of $m'_k$ & $1$ & $1$ & $1$ & $1$ & $1$ & $1$ & $1$ & $1$ \\*
seconds & $44.8$ & $16.1$ & $7.2$ & $7.5$ & $4.5$ & $3.3$ & $3.4$ & $2.8$ \\*
\bottomrule
\end{longtable}
\vspace{-\LTpost}\begin{center}
\begin{tabular}{@{}l@{}}
Exponents of $x$ and $y$ up to $200$.
\end{tabular}
\end{center}
}

\subsection{The second class}\label{app:merca-second}
Table~\ref{tab:merca-kmr} gives, for each of KMR's Theorems~1--10, the four theta products, labelled by the class $c$ of their roots modulo $h$, the two pairs of KMR's quintuple step with their products, and the right side, each identified by matching computed exponents. Here $J_{a,m}=\qp{q^a,q^{m-a},q^m}{q^m}$, $J_m=\qp{q^m}{q^m}$, $f(a,b)=\qp{-a,-b,ab}{ab}$, and
\[
  Q(z)=\qp{z,q^{40}/z,q^{40}}{q^{40}}\qp{q^{40}z^2,q^{40}/z^2}{q^{80}},\qquad Q_8(z)=\qp{z,q^8/z,q^8}{q^8}\qp{q^8z^2,q^8/z^2}{q^{16}}.
\]

{\footnotesize\setlength{\tabcolsep}{2.5pt}
\begin{longtable}{@{}lrrr@{}}
\caption{The structure of KMR's Theorems 1--10.}
\label{tab:merca-kmr}\\
\toprule
Theorem & $1$ & $2$ & $3$ \\*
\midrule
\endfirsthead
\multicolumn{4}{@{}l}{\emph{Table~\ref{tab:merca-kmr}, continued}} \\
\toprule
\endhead
\multicolumn{4}{r@{}}{\emph{continued on the next page}} \\
\endfoot
\endlastfoot
$K$ & $840$ & $840$ & $840$ \\
$b$ & $19$ & $23$ & $11$ \\
product 1 & $19\colon J_{43,105}$ & $23\colon J_{41,105}$ & $11\colon J_{47,105}$ \\
product 2 & $61\colon q^{4}J_{22,105}$ & $37\colon -qJ_{34,105}$ & $31\colon qJ_{37,105}$ \\
product 3 & $79\colon -q^{7}J_{13,105}$ & $47\colon q^{2}J_{29,105}$ & $59\colon q^{4}J_{23,105}$ \\
product 4 & $89\colon q^{9}J_{8,105}$ & $103\colon q^{12}J_{1,105}$ & $101\colon q^{12}J_{2,105}$ \\
pair 1 & $(19,89)\colon J_{18,35}J_{35}/J_{9,35}$ & $(23,47)\colon J_{4,35}J_{35}/J_{2,35}$ & $(11,59)\colon J_{8,35}J_{35}/J_{4,35}$ \\
pair 2 & $(61,79)\colon q^{4}J_{32,35}J_{35}/J_{16,35}$ & $(37,103)\colon -qJ_{24,35}J_{35}/J_{12,35}$ & $(31,101)\colon qJ_{22,35}J_{35}/J_{11,35}$ \\
right side & $J_{1,7}/\qp{q,q^{4}}{q^5}$ & $J_{1,7}/\qp{q^{2},q^{3}}{q^5}$ & $J_{2,7}/\qp{q,q^{4}}{q^5}$ \\
\midrule
Theorem & $4$ & $5$ & $6$ \\*
\midrule
$K$ & $840$ & $840$ & $840$ \\
$b$ & $17$ & $1$ & $13$ \\
product 1 & $17\colon J_{44,105}$ & $1\colon J_{52,105}$ & $13\colon J_{46,105}$ \\
product 2 & $53\colon q^{3}J_{26,105}$ & $29\colon qJ_{38,105}$ & $43\colon q^{2}J_{31,105}$ \\
product 3 & $67\colon -q^{5}J_{19,105}$ & $41\colon q^{2}J_{32,105}$ & $83\colon q^{8}J_{11,105}$ \\
product 4 & $73\colon q^{6}J_{16,105}$ & $71\colon q^{6}J_{17,105}$ & $97\colon -q^{11}J_{4,105}$ \\
pair 1 & $(17,53)\colon J_{6,35}J_{35}/J_{3,35}$ & $(1,71)\colon J_{12,35}J_{35}/J_{6,35}$ & $(13,83)\colon J_{16,35}J_{35}/J_{8,35}$ \\
pair 2 & $(67,73)\colon -q^{5}J_{34,35}J_{35}/J_{17,35}$ & $(29,41)\colon qJ_{2,35}J_{35}/J_{1,35}$ & $(43,97)\colon q^{2}J_{26,35}J_{35}/J_{13,35}$ \\
right side & $J_{2,7}/\qp{q^{2},q^{3}}{q^5}$ & $J_{3,7}/\qp{q,q^{4}}{q^5}$ & $J_{3,7}/\qp{q^{2},q^{3}}{q^5}$ \\
\midrule
Theorem & $7$ & $8$ & $9$ \\*
\midrule
$K$ & $240$ & $240$ & $240$ \\
$b$ & $1$ & $7$ & $11$ \\
product 1 & $1\colon f(q^{61},q^{59})$ & $7\colon f(q^{67},q^{53})$ & $11\colon f(q^{71},q^{49})$ \\
product 2 & $31\colon q^{4}f(q^{91},q^{29})$ & $17\colon -qf(q^{77},q^{43})$ & $19\colon qf(q^{79},q^{41})$ \\
product 3 & $41\colon -q^{7}f(q^{101},q^{19})$ & $23\colon q^{2}f(q^{83},q^{37})$ & $29\colon -q^{3}f(q^{89},q^{31})$ \\
product 4 & $49\colon -q^{10}f(q^{109},q^{11})$ & $47\colon -q^{9}f(q^{107},q^{13})$ & $59\colon -q^{14}f(q^{119},q^{1})$ \\
pair 1 & $(1,41)\colon Q(q^{7})$ & $(7,47)\colon Q(q^{9})$ & $(11,29)\colon Q(q^{3})$ \\
pair 2 & $(31,49)\colon q^{4}Q(q^{17})$ & $(17,23)\colon -qQ(q)$ & $(19,59)\colon qQ(q^{13})$ \\
right side & $Q_8(q)/\qp{q,q^{4}}{q^5}$ & $Q_8(q)/\qp{q^{2},q^{3}}{q^5}$ & $Q_8(q^{3})/\qp{q,q^{4}}{q^5}$ \\
\midrule
Theorem & $10$ \\*
\midrule
$K$ & $240$ \\
$b$ & $13$ \\
product 1 & $13\colon f(q^{73},q^{47})$ \\
product 2 & $37\colon -q^{5}f(q^{97},q^{23})$ \\
product 3 & $43\colon q^{7}f(q^{103},q^{17})$ \\
product 4 & $53\colon -q^{11}f(q^{113},q^{7})$ \\
pair 1 & $(13,53)\colon Q(q^{11})$ \\
pair 2 & $(37,43)\colon -q^{5}Q(q^{19})$ \\
right side & $Q_8(q^{3})/\qp{q^{2},q^{3}}{q^5}$ \\
\bottomrule
\end{longtable}
\vspace{-\LTpost}\begin{center}
\begin{tabular}{@{}l@{}}
Each pair sums to the product shown; the right side is the sum of the four products.
\end{tabular}
\end{center}
}

{\footnotesize\setlength{\tabcolsep}{2.5pt}
\begin{longtable}{@{}lrrrrrrrr@{}}
\caption{Exact $\rho$ of the even characters at $K=840$ and $240$.}
\label{tab:merca-rho}\\
\toprule
$K=840$, period $2h$ & $\chi_{-4}\varepsilon_{3}\varepsilon_{5}\varepsilon_{7}$ & $\varepsilon_{3}\varepsilon_{5}$ & $\varepsilon_{3}\varepsilon_{7}$ & $\chi_{-4}\varepsilon_{3}$ & $\chi_{-4}\varepsilon_{5}$ & $\varepsilon_{5}\varepsilon_{7}$ & $\chi_{-4}\varepsilon_{7}$ & $1$ \\*
\midrule
\endfirsthead
\multicolumn{9}{@{}l}{\emph{Table~\ref{tab:merca-rho}, continued}} \\
\toprule
\endhead
\multicolumn{9}{r@{}}{\emph{continued on the next page}} \\
\endfoot
\endlastfoot
$\rho$ & $1$ & $5/9$ & $19/36$ & $5/12$ & $17/48$ & $49/144$ & $7/24$ & $17/72$ \\
zeros & $0$ & $3\,440\,640$ & $3\,655\,680$ & $4\,515\,840$ & $4\,999\,680$ & $5\,107\,200$ & $5\,483\,520$ & $5\,913\,600$ \\
\midrule
$K=240$, period $2h$ & $\varepsilon_{3}\varepsilon_{5}$ & $t_{16}\varepsilon_{3}\varepsilon_{5}$ & $\chi_{-4}\varepsilon_{3}$ & $\chi_{-4}t_{16}\varepsilon_{3}$ & $\chi_{-4}\varepsilon_{5}$ & $\chi_{-4}t_{16}\varepsilon_{5}$ & $1$ & $t_{16}$ \\*
\midrule
$\rho$ & $1$ & $1$ & $5/12$ & $5/12$ & $17/48$ & $17/48$ & $5/16$ & $5/16$ \\
zeros & $0$ & $0$ & $6\,881\,280$ & $6\,881\,280$ & $7\,618\,560$ & $7\,618\,560$ & $8\,110\,080$ & $8\,110\,080$ \\
\bottomrule
\end{longtable}
\vspace{-\LTpost}\begin{center}
\begin{tabular}{@{}l@{}}
``Zeros'' is the number of zeros of $\vartheta$ in $\Gamma(N_0)\backslash\mathbb H$.
\end{tabular}
\end{center}
}

{\footnotesize\setlength{\tabcolsep}{2.5pt}
\begin{longtable}{@{}lrrrrrr@{}}
\caption{The exhaustive searches of Theorem~\ref{thm:merca-search}, and run F.}
\label{tab:merca-runs}\\
\toprule
run & A & B & C & D & E & F \\*
\midrule
\endfirsthead
\multicolumn{7}{@{}l}{\emph{Table~\ref{tab:merca-runs}, continued}} \\
\toprule
run & A & B & C & D & E & F \\*
\midrule
\endhead
\multicolumn{7}{r@{}}{\emph{continued on the next page}} \\
\endfoot
\endlastfoot
moduli & all $K$ & $K=24P$ & all $K$ & all $K$ & all $K$, all $b$ & all $K$ \\
range & $K\le20000$ & $P\le5000$ & $K\le2000$ & $K\le3000$ & $K\le1500$ & $K\le900$ \\
period & $2h$ & $2h$ & $4h$ & $2h$ & $2h$ & $8h$ \\
$B$ & $6$ & $6$ & $6$ & $12$ & $6$ & $6$ \\
moduli & $19999$ & $5000$ & $1999$ & $2999$ & $1499$ & $899$ \\
classes & $19999$ & $5000$ & $1999$ & $2999$ & $206074$ & $899$ \\
patterns & $6.5\cdot10^{9}$ & $1.5\cdot10^{11}$ & $1.1\cdot10^{10}$ & $4.4\cdot10^{5}$ & $4.1\cdot10^{6}$ & $1.6\cdot10^{11}$ \\
nodes & $209\,515$ & $111\,992$ & $43\,204$ & $26\,832$ & $875\,072$ & $33\,490$ \\
hits, $n_\theta=1$ & $0$ & $0$ & $2730$ & $0$ & $0$ & $1462$ \\
hits, $n_\theta=2$ & $3618$ & $1408$ & $1076$ & $746$ & $31474$ & $566$ \\
hits, $n_\theta=4$ & $5$ & $3$ & $8$ & $5$ & $26$ & $8$ \\
hits, $n_\theta\ge8$ & $0$ & $0$ & $0$ & $0$ & $0$ & $0$ \\
undecided & $0$ & $0$ & $0$ & $0$ & $0$ & $0$ \\
seconds & $329.1$ & $65.7$ & $15.8$ & $8.9$ & $188.7$ & $19.1$ \\
\bottomrule
\end{longtable}
\vspace{-\LTpost}\begin{center}
\begin{tabular}{@{}l@{}}
Run with $10$ processes; times are wall-clock seconds. \\
Moduli with $n_\theta=1$ are not searched at period $2h$.
\end{tabular}
\end{center}
}

{\footnotesize\setlength{\tabcolsep}{2.5pt}
\begin{longtable}{@{}lrrrrr@{}}
\caption{The hits with $n_\theta\ge4$ in runs A and C ($b=1$).}
\label{tab:merca-hits}\\
\toprule
run & $K$ & $n_\theta$ & signs & period of $e$ & $\max|e_n|$ \\*
\midrule
\endfirsthead
\multicolumn{6}{@{}l}{\emph{Table~\ref{tab:merca-hits}, continued}} \\
\toprule
run & $K$ & $n_\theta$ & signs & period of $e$ & $\max|e_n|$ \\*
\midrule
\endhead
\multicolumn{6}{r@{}}{\emph{continued on the next page}} \\
\endfoot
\endlastfoot
A & $210$ & $4$ & \texttt{++++----} & $140$ & $1$ \\
A & $240$ & $4$ & \texttt{+++-+---} & $40$ & $1$ \\
A & $240$ & $4$ & \texttt{++----++} & $80$ & $1$ \\
A & $420$ & $4$ & \texttt{++++----} & $70$ & $1$ \\
A & $840$ & $4$ & \texttt{++++----} & $35$ & $1$ \\
C & $210$ & $4$ & \texttt{++++--------++++} & $140$ & $1$ \\
C & $210$ & $4$ & \texttt{+-+++-+-+-+---+-} & $560$ & $2$ \\
C & $240$ & $4$ & \texttt{+++-+------+-+++} & $40$ & $1$ \\
C & $240$ & $4$ & \texttt{++----++++----++} & $80$ & $1$ \\
C & $420$ & $4$ & \texttt{++++--------++++} & $70$ & $1$ \\
C & $420$ & $4$ & \texttt{+-+++-+-+-+---+-} & $280$ & $2$ \\
C & $840$ & $4$ & \texttt{++++--------++++} & $35$ & $1$ \\
C & $840$ & $4$ & \texttt{+-+++-+-+-+---+-} & $140$ & $2$ \\
\bottomrule
\end{longtable}
\vspace{-\LTpost}\begin{center}
\begin{tabular}{@{}l@{}}
Signs of the free roots $S\le H/2$, in increasing order. \\
Each is identified as one of KMR's patterns, a $q\mapsto-q$ image or a rescaling.
\end{tabular}
\end{center}
}

{\footnotesize\setlength{\tabcolsep}{2.5pt}
\begin{longtable}{@{}lrrrrrrrr@{}}
\caption{Valence-formula proofs of product identities found by the search.}
\label{tab:merca-valence}\\
\toprule
identity & $K$ & $b$ & terms & group & cusps & bound & checked to & seconds \\*
\midrule
\endfirsthead
\multicolumn{9}{@{}l}{\emph{Table~\ref{tab:merca-valence}, continued}} \\
\toprule
identity & $K$ & $b$ & terms & group & cusps & bound & checked to & seconds \\*
\midrule
\endhead
\multicolumn{9}{r@{}}{\emph{continued on the next page}} \\
\endfoot
\endlastfoot
$q\mapsto-q$ image of Thm 7 & $240$ & $1$ & $4$ & $\Gamma_1(120)$ & $192$ & $148$ & $149$ & $0.6$ \\
KMR Thm 7 (240m+1) & $240$ & $1$ & $4$ & $\Gamma_1(240)$ & $448$ & $592$ & $593$ & $4.1$ \\
$q\mapsto-q$ image (240m+49) & $240$ & $7$ & $4$ & $\Gamma_1(120)$ & $192$ & $148$ & $149$ & $0.0$ \\
KMR (240m+49) & $240$ & $7$ & $4$ & $\Gamma_1(240)$ & $448$ & $592$ & $593$ & $0.3$ \\
KMR (240m+121) & $240$ & $11$ & $4$ & $\Gamma_1(240)$ & $448$ & $592$ & $593$ & $0.3$ \\
$q\mapsto-q$ image (240m+121) & $240$ & $11$ & $4$ & $\Gamma_1(120)$ & $192$ & $148$ & $149$ & $0.1$ \\
$q\mapsto-q$ image (240m+169) & $240$ & $13$ & $4$ & $\Gamma_1(120)$ & $192$ & $148$ & $149$ & $0.1$ \\
KMR (240m+169) & $240$ & $13$ & $4$ & $\Gamma_1(240)$ & $448$ & $592$ & $593$ & $0.3$ \\
first class K=15 & $15$ & $1$ & $2$ & $\Gamma_1(30)$ & $32$ & $6$ & $7$ & $0.0$ \\
first class K=15 & $15$ & $1$ & $2$ & $\Gamma_1(60)$ & $80$ & $24$ & $25$ & $0.1$ \\
first class K=21 & $21$ & $1$ & $2$ & $\Gamma_1(42)$ & $48$ & $12$ & $13$ & $0.0$ \\
first class K=21 & $21$ & $1$ & $2$ & $\Gamma_1(84)$ & $120$ & $48$ & $49$ & $0.2$ \\
first class K=33 & $33$ & $1$ & $2$ & $\Gamma_1(66)$ & $80$ & $30$ & $31$ & $0.0$ \\
first class K=33 & $33$ & $1$ & $2$ & $\Gamma_1(132)$ & $200$ & $120$ & $121$ & $0.7$ \\
first class K=120 & $120$ & $1$ & $2$ & $\Gamma_1(15)$ & $16$ & $2$ & $3$ & $0.0$ \\
first class K=120 & $120$ & $1$ & $2$ & $\Gamma_1(30)$ & $32$ & $6$ & $7$ & $0.0$ \\
first class K=168 & $168$ & $1$ & $2$ & $\Gamma_1(21)$ & $24$ & $4$ & $5$ & $0.0$ \\
first class K=168 & $168$ & $1$ & $2$ & $\Gamma_1(42)$ & $48$ & $12$ & $13$ & $0.0$ \\
first class K=264 & $264$ & $1$ & $2$ & $\Gamma_1(33)$ & $40$ & $10$ & $11$ & $0.0$ \\
first class K=264 & $264$ & $1$ & $2$ & $\Gamma_1(66)$ & $80$ & $30$ & $31$ & $0.0$ \\
first class K=48 & $48$ & $1$ & $2$ & $\Gamma_1(24)$ & $24$ & $4$ & $5$ & $0.0$ \\
first class K=48 & $48$ & $1$ & $2$ & $\Gamma_1(48)$ & $56$ & $16$ & $17$ & $0.1$ \\
first class K=96 & $96$ & $1$ & $2$ & $\Gamma_1(48)$ & $56$ & $16$ & $17$ & $0.0$ \\
first class K=96 & $96$ & $1$ & $2$ & $\Gamma_1(96)$ & $128$ & $64$ & $65$ & $0.3$ \\
first class K=192 & $192$ & $1$ & $2$ & $\Gamma_1(96)$ & $128$ & $64$ & $65$ & $0.0$ \\
first class K=192 & $192$ & $1$ & $2$ & $\Gamma_1(192)$ & $288$ & $256$ & $257$ & $1.8$ \\
$q\mapsto-q$ image of Thm 5 (840m+1), sign period 4h & $840$ & $1$ & $8$ & $\Gamma_1(420)$ & $960$ & $2036$ & $2037$ & $32.5$ \\
KMR Thm 5 (840m+1) & $840$ & $1$ & $4$ & $\Gamma_1(105)$ & $192$ & $148$ & $149$ & $0.5$ \\
\bottomrule
\end{longtable}
\vspace{-\LTpost}\begin{center}
\begin{tabular}{@{}l@{}}
Every identity holds. \\
Not shown: $20$ patterns at sign period $4h$ for $K\in\{3,5,7,15,21\}$, which also hold.
\end{tabular}
\end{center}
}


\section{Supplementary data for Section~\ref{sec:circle}}\label{app:circle}


Everything in this appendix was recomputed by our code (Section~\ref{sec:availability}). Each table gives, for the exact formulas of Section~\ref{sec:circle}, the exact value and the difference $S_K-(\text{value})$, where $S_K$ is the sum of the terms with $k\le K$ (with $c\le K$ for M2spt). Terms with small $k$ were computed in multiple precision and the others in double precision.

The code also checked the following, and every check passed. In exact arithmetic: the identity for $N(m,n)$ in Theorem~\ref{thm:circle-rank} and its three examples for $0\le m\le12$ and $1\le n\le300$, and the generating function of $N(m,n)$ against a direct count of ranks for $n\le30$; the four formulas of Theorem~\ref{thm:circle-spt1} for $1\le n\le1000$, and the eta quotient for $p_{\rm do}$ in the remark after it, through $q^{1000}$; and Watson's relation in the form $2G=\xi f+g_2$ through $q^{1500}$. Numerically: the multiplier identity in the proof of Theorem~\ref{thm:circle-spt2} for all odd $k<200$ (largest deviation $2\cdot10^{-14}$); $C_\xi C_f+C_{g_2}=0$ for $k\equiv2\pmod 4$ and $|D_{h,k}|=2$ for $4\mid k$, for all $k<400$ (largest deviations $3\cdot10^{-11}$ and $2\cdot10^{-15}$); and the closed form $T_k(n)$ of Theorem~\ref{thm:circle-dyson}, implemented from its statement, against the vector-valued terms of the proof, for $u\in\{5,7,8,9,10,12,18,46\}$, all $l$, $n\in\{1,7\}$ and $k\le30$ ($3360$ terms, largest relative deviation $4\cdot10^{-29}$).

{\footnotesize\setlength{\tabcolsep}{2.5pt}
\begin{longtable}{@{}lrrrrrr@{}}
\caption{Theorem~\ref{thm:circle-dyson}: $S_K-A(\alpha;n)$ at $n=2000$.}
\label{tab:circle-dyson}\\
\toprule
$\alpha$ & $1/8$ & $3/8$ & $1/9$ & $4/9$ & $1/10$ & $3/10$ \\*
\midrule
\endfirsthead
\multicolumn{7}{@{}l}{\emph{Table~\ref{tab:circle-dyson}, continued}} \\
\toprule
\endhead
\multicolumn{7}{r@{}}{\emph{continued on the next page}} \\
\endfoot
\endlastfoot
$A(\alpha;2000)$ & $3.449\cdot10^{10}$ & $-36276.90$ & $4.371\cdot10^{14}$ & $-4.432\cdot10^{6}$ & $8.275\cdot10^{17}$ & $-44398.50$ \\*
$K=10$ & $-9.63$ & $-12$ & $-4.54$ & $10.9$ & $-0.764$ & $11.7$ \\*
$K=100$ & $-0.00809$ & $-0.0195$ & $0.0194$ & $-0.231$ & $-0.0603$ & $0.116$ \\*
$K=1000$ & $0.0124$ & $-0.0227$ & $-0.017$ & $0.0179$ & $0.00438$ & $0.0421$ \\*
\midrule
$\alpha$ & $1/12$ & $5/12$ & $1/14$ & $1/15$ & $1/16$ & $1/46$ \\*
\midrule
$A(\alpha;2000)$ & $6.649\cdot10^{22}$ & $-1553.61$ & $2.068\cdot10^{26}$ & $5.123\cdot10^{27}$ & $8.461\cdot10^{28}$ & $4.522\cdot10^{40}$ \\*
$K=10$ & $72.7$ & $-368$ & $18.3$ & $-17.1$ & $4.74$ & $0.025$ \\*
$K=100$ & $-0.0179$ & $0.0935$ & $0.0895$ & $-0.018$ & $0.0106$ & $0.014$ \\*
$K=1000$ & $0.0162$ & $-0.054$ & $-0.0321$ & $-0.0165$ & $-0.00155$ & $-0.00578$ \\*
\bottomrule
\end{longtable}
\vspace{-\LTpost}\begin{center}
\begin{tabular}{@{}l@{}}
Imaginary parts of the partial sums below $2\cdot10^{-12}$.
\end{tabular}
\end{center}
}

{\footnotesize\setlength{\tabcolsep}{2.5pt}
\begin{longtable}{@{}lrrrrr@{}}
\caption{Theorem~\ref{thm:circle-m2}(c): $S_K-\overline N_2(a,c;n)$ at $n=1000$.}
\label{tab:circle-m2}\\
\toprule
$a,c$ & $0,3$ & $1,3$ & $0,5$ & $1,5$ & $2,5$ \\*
\midrule
\endfirsthead
\multicolumn{6}{@{}l}{\emph{Table~\ref{tab:circle-m2}, continued}} \\
\toprule
\endhead
\multicolumn{6}{r@{}}{\emph{continued on the next page}} \\
\endfoot
\endlastfoot
$\overline N_2(a,c;1000)$ & $5.765\cdot10^{38}$ & $5.765\cdot10^{38}$ & $3.459\cdot10^{38}$ & $3.459\cdot10^{38}$ & $3.459\cdot10^{38}$ \\*
$K=10$ & $-2.94$ & $2.58$ & $-3.23$ & $3.51$ & $-0.781$ \\*
$K=100$ & $0.0596$ & $-0.0297$ & $-0.126$ & $0.161$ & $-0.098$ \\*
$K=300$ & $0.0288$ & $-0.0144$ & $-0.0231$ & $0.0556$ & $-0.044$ \\*
\midrule
$a,c$ & $0,7$ & $1,7$ & $2,7$ & $3,7$ \\*
\midrule
$\overline N_2(a,c;1000)$ & $2.471\cdot10^{38}$ & $2.471\cdot10^{38}$ & $2.471\cdot10^{38}$ & $2.471\cdot10^{38}$ \\*
$K=10$ & $-1.2$ & $-1.84$ & $5.26$ & $-1.7$ \\*
$K=100$ & $-0.0555$ & $0.0939$ & $-0.0423$ & $-0.0238$ \\*
$K=300$ & $-0.114$ & $0.0836$ & $-0.0159$ & $-0.011$ \\*
\bottomrule
\end{longtable}
\vspace{-\LTpost}\begin{center}
\begin{tabular}{@{}l@{}}
Zuckerman's series for $\overline p(n)$ is truncated at the same $K$.
\end{tabular}
\end{center}
}

{\footnotesize\setlength{\tabcolsep}{2.5pt}
\begin{longtable}{@{}lrrrrrr@{}}
\caption{Theorem~\ref{thm:circle-rank}: $S_K-N(m,n)$.}
\label{tab:circle-rank}\\
\toprule
$m,n$ & $0,100$ & $0,600$ & $1,300$ & $2,300$ & $5,100$ & $5,600$ \\*
\midrule
\endfirsthead
\multicolumn{7}{@{}l}{\emph{Table~\ref{tab:circle-rank}, continued}} \\
\toprule
$m,n$ & $0,100$ & $0,600$ & $1,300$ & $2,300$ & $5,100$ & $5,600$ \\*
\midrule
\endhead
\multicolumn{7}{r@{}}{\emph{continued on the next page}} \\
\endfoot
\endlastfoot
$N(m,n)$ & $6\,228\,740$ & $6.041\cdot10^{21}$ & $1.729\cdot10^{14}$ & $1.722\cdot10^{14}$ & $5\,621\,377$ & $5.938\cdot10^{21}$ \\*
$K=10$ & $-0.0488$ & $0.112$ & $0.104$ & $-0.177$ & $-0.0445$ & $-0.0789$ \\*
$K=50$ & $-0.0117$ & $-0.00925$ & $0.0338$ & $-0.0451$ & $-0.00293$ & $0.0101$ \\*
$K=300$ & $-0.00361$ & $0.00112$ & $0.00327$ & $-0.00989$ & $-3.4\cdot10^{-4}$ & $-3.3\cdot10^{-4}$ \\*
\bottomrule
\end{longtable}
}

{\footnotesize\setlength{\tabcolsep}{2.5pt}
\begin{longtable}{@{}lrrrrr@{}}
\caption{Theorem~\ref{thm:circle-cesana}: $S_K-a_{j,N}(n)$.}
\label{tab:circle-cesana}\\
\toprule
$N,j,n$ & $24,1,400$ & $24,12,400$ & $24,23,100$ & $24,5,0$ & $54,1,400$ \\*
\midrule
\endfirsthead
\multicolumn{6}{@{}l}{\emph{Table~\ref{tab:circle-cesana}, continued}} \\
\toprule
\endhead
\multicolumn{6}{r@{}}{\emph{continued on the next page}} \\
\endfoot
\endlastfoot
$a_{j,N}(n)$ & $6.533\cdot10^{18}$ & $4.167\cdot10^{18}$ & $21\,465\,122$ & $1$ & $6.699\cdot10^{18}$ \\*
$K=10$ & $0.0234$ & $-0.133$ & $0.0101$ & $-0.0642$ & $-0.111$ \\*
$K=50$ & $4.2\cdot10^{-4}$ & $0.0233$ & $-0.0113$ & $-0.0132$ & $2.8\cdot10^{-4}$ \\*
$K=300$ & $2.2\cdot10^{-4}$ & $0.00353$ & $-0.00263$ & $-0.00245$ & $9.5\cdot10^{-5}$ \\*
\midrule
$N,j,n$ & $54,27,200$ & $54,53,400$ & $96,4,300$ & $150,25,100$ \\*
\midrule
$a_{j,N}(n)$ & $3.612\cdot10^{12}$ & $4.036\cdot10^{17}$ & $9.249\cdot10^{15}$ & $190\,569\,292$ \\*
$K=10$ & $0.0738$ & $-0.0392$ & $-0.0444$ & $-0.00649$ \\*
$K=50$ & $0.0154$ & $-0.00348$ & $-0.0136$ & $-0.00276$ \\*
$K=300$ & $0.00218$ & $-0.00408$ & $-0.00207$ & $-0.00228$ \\*
\bottomrule
\end{longtable}
}

{\footnotesize\setlength{\tabcolsep}{2.5pt}
\begin{longtable}{@{}lrrrr@{}}
\caption{Theorem~\ref{thm:circle-spt2}: $S_K-\overline{\rm spt}_1(n)$ and $S_K-\mathrm{M2spt}(n)$.}
\label{tab:circle-spt}\\
\toprule
$n$ & $10$ & $100$ & $300$ & $600$ \\*
\midrule
\endfirsthead
\multicolumn{5}{@{}l}{\emph{Table~\ref{tab:circle-spt}, continued}} \\
\toprule
$n$ & $10$ & $100$ & $300$ & $600$ \\*
\midrule
\endhead
\multicolumn{5}{r@{}}{\emph{continued on the next page}} \\
\endfoot
\endlastfoot
$\overline{\rm spt}_1(n)$ & $260$ & $1.752\cdot10^{11}$ & $9.838\cdot10^{20}$ & $4.275\cdot10^{30}$ \\*
$K=10^{3}$ & $0.00679$ & $0.0316$ & $0.282$ & $0.47$ \\*
$K=10^{4}$ & $-7.0\cdot10^{-4}$ & $-0.00245$ & $0.012$ & $-0.00479$ \\*
$K=10^{5}$ & $-6.7\cdot10^{-4}$ & $-0.00183$ & $-0.00184$ & $0.00282$ \\*
$\mathrm{M2spt}(n)$ & $15$ & $17\,442\,756$ & $1.169\cdot10^{14}$ & $6.918\cdot10^{20}$ \\*
$K=10^{3}$ & $0.0423$ & $0.338$ & $1.93$ & $-0.235$ \\*
$K=10^{4}$ & $0.00822$ & $0.0727$ & $0.334$ & $0.732$ \\*
$K=10^{5}$ & $7.4\cdot10^{-4}$ & $0.00192$ & $0.0268$ & $0.0206$ \\*
\bottomrule
\end{longtable}
}

{\footnotesize\setlength{\tabcolsep}{2.5pt}
\begin{longtable}{@{}lrrrrrr@{}}
\caption{Theorem~\ref{thm:circle-bcc}: $S_K-c(n)$, and $c(n)$ over the leading term.}
\label{tab:circle-bcc}\\
\toprule
$n$ & $50$ & $201$ & $500$ & $1001$ & $2000$ & $2001$ \\*
\midrule
\endfirsthead
\multicolumn{7}{@{}l}{\emph{Table~\ref{tab:circle-bcc}, continued}} \\
\toprule
$n$ & $50$ & $201$ & $500$ & $1001$ & $2000$ & $2001$ \\*
\midrule
\endhead
\multicolumn{7}{r@{}}{\emph{continued on the next page}} \\
\endfoot
\endlastfoot
$c(n)$ & $38\,162$ & $3.494\cdot10^{10}$ & $2.363\cdot10^{18}$ & $5.238\cdot10^{26}$ & $2.265\cdot10^{39}$ & $1.143\cdot10^{39}$ \\*
$K=10$ & $0.0164$ & $0.0397$ & $0.662$ & $6.94$ & $87$ & $135$ \\*
$K=40$ & $0.00664$ & $-0.00649$ & $0.0107$ & $-0.016$ & $-0.0248$ & $0.0673$ \\*
$K=160$ & $-9.0\cdot10^{-4}$ & $4.6\cdot10^{-4}$ & $-1.7\cdot10^{-4}$ & $-0.00591$ & $0.00214$ & $0.00135$ \\*
ratio & $0.8627$ & $0.8848$ & $0.9481$ & $0.9422$ & $0.9725$ & $0.9578$ \\*
\bottomrule
\end{longtable}
\vspace{-\LTpost}\begin{center}
\begin{tabular}{@{}l@{}}
$S_K=(-1)^n\sum_{k\le K}T_k(n)$; imaginary parts below $2\cdot10^{-11}$.
\end{tabular}
\end{center}
}


\end{document}